\documentclass[11pt,oneside,openany]{book}
\usepackage[letterpaper,left=1.12in,right=1.12in,top=1.07in,bottom=1.03in,headheight=16pt,headsep=18pt]{geometry}
\usepackage[T1]{fontenc}
\usepackage{amsmath,amsthm,amssymb,mathtools}
\usepackage[tt=false,semibold]{libertine}
\usepackage[libertine,timesmathacc,smallerops]{newtxmath}
\usepackage[lining,scaled=.8]{FiraMono}
\usepackage[cal=boondox,frak=euler]{mathalpha}
\usepackage{microtype,xcolor,enumitem}
\usepackage{booktabs,titlesec,fancyhdr,array,tabularx}
\definecolor{ink}{RGB}{28,74,98}
\usepackage[unicode,colorlinks,linkcolor=ink,citecolor=ink,urlcolor=ink,bookmarksnumbered]{hyperref}
\usepackage{bookmark}

\setlist{leftmargin=*,topsep=4pt,itemsep=2pt,parsep=1pt}
\allowdisplaybreaks[1]
\numberwithin{equation}{section}

\theoremstyle{plain}
\newtheorem{thm}{Theorem}[section]

\newtheorem{prop}[thm]{Proposition}
\newtheorem{lem}[thm]{Lemma}

\newtheorem{cor}[thm]{Corollary}
\newtheorem{mainthm}{Theorem}

\theoremstyle{definition}
\newtheorem{defn}[thm]{Definition}
\newtheorem{ex}[thm]{Example}
\newtheorem{rem}[thm]{Remark}

\titleformat{\chapter}[display]
  {\normalfont\bfseries\raggedright}
  {\small\color{ink}\MakeUppercase{\chaptertitlename}\enspace\thechapter}
  {7pt}{\huge}
\titlespacing*{\chapter}{0pt}{-16pt}{18pt}
\titleformat{\section}{\Large\bfseries\raggedright}{\thesection}{.65em}{}
\titlespacing*{\section}{0pt}{16pt plus 3pt minus 3pt}{6pt}
\titleformat{\subsection}{\large\bfseries\raggedright}{\thesubsection}{.6em}{}
\titlespacing*{\subsection}{0pt}{11pt plus 2pt minus 2pt}{4pt}

\newcommand{\F}{\mathbf F}
\newcommand{\C}{\mathbf C}
\newcommand{\R}{\mathbf R}
\newcommand{\Z}{\mathbf Z}
\newcommand{\Q}{\mathbf Q}
\newcommand{\cO}{\mathcal O}
\newcommand{\OO}{\mathcal O}
\newcommand{\fp}{\mathfrak p}

\newcommand{\bk}{k}

\newcommand{\GL}{\mathrm{GL}}
\newcommand{\SL}{\mathrm{SL}}
\newcommand{\PGL}{\mathrm{PGL}}
\newcommand{\Sp}{\mathrm{Sp}}

\newcommand{\Mat}{\operatorname{Mat}}

\newcommand{\bG}{\mathbf G}

\newcommand{\bM}{\mathbf M}

\newcommand{\bA}{\mathbf A}

\newcommand{\bS}{\mathbf S}
\newcommand{\bT}{\mathbf T}

\newcommand{\fg}{\mathfrak g}
\newcommand{\g}{\mathfrak g}

\newcommand{\h}{\mathfrak h}
\newcommand{\bh}{\mathfrak h}

\newcommand{\bl}{\mathfrak l}
\newcommand{\frl}{\mathfrak l}

\newcommand{\n}{\mathfrak n}

\newcommand{\avec}{\mathfrak a}

\newcommand{\frA}{\mathfrak A}
\newcommand{\frP}{\mathfrak P}
\newcommand{\frB}{\mathfrak B}

\newcommand{\Hom}{\operatorname{Hom}}
\newcommand{\End}{\operatorname{End}}

\newcommand{\Ind}{\operatorname{Ind}}
\newcommand{\cind}{\operatorname{c\!-\!Ind}}
\newcommand{\Stab}{\operatorname{Stab}}
\newcommand{\Irr}{\operatorname{Irr}}
\newcommand{\Fix}{\operatorname{Fix}}
\newcommand{\Rad}{\operatorname{rad}}

\newcommand{\Ad}{\operatorname{Ad}}

\newcommand{\Lie}{\operatorname{Lie}}

\newcommand{\gr}{\operatorname{gr}}
\newcommand{\pr}{\operatorname{pr}}

\newcommand{\rk}{\operatorname{rk}}

\newcommand{\tr}{\operatorname{tr}}
\newcommand{\Tr}{\operatorname{Tr}}
\newcommand{\diag}{\operatorname{diag}}
\newcommand{\Span}{\operatorname{span}}
\newcommand{\depth}{\operatorname{depth}}

\newcommand{\Supp}{\operatorname{Supp}}

\newcommand{\id}{\operatorname{id}}
\newcommand{\im}{\operatorname{im}}

\newcommand{\Tan}{\operatorname{Tan}}

\newcommand{\norm}[1]{\mathrm{N}_{#1}}

\newcommand{\aff}{\operatorname{aff}}

\newcommand{\nr}{\mathrm{nr}}
\newcommand{\scov}{\mathrm{sc}}

\newcommand{\Endsp}{E^{\rm last}}
\newcommand{\Cdir}{\mathcal C}

\newcommand{\cE}{\mathcal E}
\newcommand{\cA}{\mathcal A}

\newcommand{\cB}{\mathcal B}

\newcommand{\cL}{\mathcal L}

\newcommand{\Mult}{\mathcal H}
\newcommand{\leg}{\mathcal V}
\newcommand{\I}{\mathcal I}
\newcommand{\ffac}{\mathcal F}
\newcommand{\sympV}{\mathsf{V}}

\newcommand{\GE}{\textup{(GE1)}}
\newcommand{\GEt}{\textup{(GE2)}}
\newcommand{\arx}[1]{\href{https://arxiv.org/abs/#1}{\texttt{arXiv:#1}}}

\newcommand{\paperheader}[2]{%
\thispagestyle{empty}%
\begin{center}
\vspace*{12pt}
{\fontsize{25}{29}\selectfont\bfseries #1\par}
\vspace{16pt}
{\large #2\par}
\end{center}
\vspace{10pt}\noindent{\color{ink}\rule{\linewidth}{.5pt}}\par\medskip
\noindent\textsc{Abstract.}\enspace}

\newcommand{\introchapter}{%
\chapter*{Introduction}%
\phantomsection\label{I:intro}%
\markboth{Introduction}{}%
\addcontentsline{toc}{chapter}{Introduction}}
\hypersetup{pdftitle={Construction of supercuspidal representations},
  pdfauthor={Jiu-Kang Yu and Jun Yu}}
\usepackage{needspace}
\begin{document}
\paperheader{Construction of\\supercuspidal representations}{Jiu-Kang Yu \quad and \quad Jun Yu}
Let $G$ be the group of rational points of a connected reductive
group over a nonarchimedean local field. We construct supercuspidal
representations of $G$ by a method that also gives types for
arbitrary Bernstein components. We start with a point of the
enlarged building and a path of constituents along its positive
filtration. We impose opposition at every positive depth in the
link of the corresponding reduced point. Among the directions
admitted at $0+$, keep those with a unique admitted opposite.
The cone on these directions is a vector space. A single fixed
space condition on a representation of its pointwise fixer
governs the construction. When the vector space is zero we
obtain types for supercuspidal components. If the center is compact, these
pairs themselves induce the supercuspidal representations.

We determine exactly which irreducible representations of the
pro-unipotent radical of a parahoric admit a supercuspidal
completion and construct all completions. We prove
that the canonical splittings over the residual radical groups
extend simultaneously to the group they generate. This gives
a finite projective representation problem, including in residue
characteristic two.

Conversely, using Weissman's recursion we attach to every smooth
irreducible complex representation of $G$ a canonical sequence
of cosheaves on the reduced Bruhat--Tits building. We recognize
their costalks locally and describe their behavior under duals,
twists and products. For a supercuspidal representation the
last support is a single discrete orbit. At each point of this orbit
the paths decompose the terminal costalk into inducing spaces. We recover each space
from a character and identify the refined inducing pair with
Yu's pair for generic cuspidal data in odd residue characteristic
and with the extended maximal simple type for the general linear group.

For a supercuspidal $\pi$ of $\GL_N(F)$ the levels and support
dimensions determine the degrees and restriction multiplicities at all positive jumps, even
in the wildly ramified case. They also give the slopes of the
Bushnell--Henniart structure function and the Swan exponent of
$\pi^\vee\times\pi$.

\vfill
\noindent\small M.~H.~Weissman~\cite[Theorem~1.1]{Wei} proved the compact induction
theorem for all irreducible cuspidal representations and constructed the canonical
orbit of pairs $(x,\tau)$. Here $x$ is a point of the building and
$\tau$ a representation of its stabilizer. In Chapter~\ref{ch:weiss}
we formulate his recursion in terms of cosheaves.\par
\normalsize

\clearpage
\tableofcontents

\introchapter
\section*{\phantomsection One construction for supercuspidal representations and types}\label{intro:common}
\addcontentsline{toc}{section}{One construction for supercuspidal representations and types}

In the tame theory the construction of types uses the same
successive Heisenberg representations as the construction of
supercuspidal representations. Compare \cite[\S4 and Remark~15.4]{Yu}
and \cite[\S7.4 and the proof of Theorem~7.5]{KY}.
Can we retain this feature in arbitrary residue characteristic?

We give the common construction in \S\ref{common}. Its
application to arbitrary Bernstein components is proved in
\cite{YYtypes}. We describe the rule here. Write $G=\bG(F)$ for the rational
points of a connected reductive group over a nonarchimedean
local field $F$ with residue field $k$. All representations are
smooth and complex. Take a point $x$ of the enlarged building
and write $G_{x,t}$ for its Moy--Prasad filtration groups. Use its
image $\bar x$ in the reduced building to measure directions. Put
\[
        K_x=\Stab_G(x),\qquad N=N_x=G_{x,0+}.
\]
Thus $K_x$ is the maximal compact subgroup of the stabilizer
of $\bar x$, and $N$ is the pro-unipotent radical of its
connected parahoric. Choose an irreducible representation $\tau$ of $N$.
A \emph{path} $\gamma$ begins with $\tau$ and chooses a constituent
on each successive distinct positive filtration subgroup, by
restriction to the next group. Stop at a group in the kernel of
$\tau$. Any deeper terms would be trivial.
One can also construct the paths in reverse, starting with the
trivial character (Theorem~\ref{back}).

A unit direction $b$ at $\bar x$ is the germ of a unit-speed
ray. Let $U_b$ be the unipotent radical of the parabolic defined
by a ray representing it. We use the sign for which the
filtration subgroups on $U_b$ increase along the ray
(\S\ref{filtration}). Call $b$ admitted at $t>0$ if
$\tau^{G_{x,t}\cap U_b}\ne0$. At every $t>0$ require each
admitted direction to have an admitted opposite, that is, its
negative in some common tangent apartment. We call this
condition \emph{opposition}. In the terminology of
\cite[\S1.2]{YYtypes}, such a class is \emph{selected}. At $0+$ use $N$ in
the same test and write $X_+$ for the set of admitted directions.
What should we do with a direction in $X_+$ having just one
opposite in $X_+$?

Even one such direction prevents $\tau$ from occurring in the
canonical inducing space of a supercuspidal representation at
$\bar x$ (Theorem~\ref{intro:completion}). To construct types we keep track of
\emph{all} of them. Together with their positive multiples and
zero they form a vector space $V$ in a tangent apartment.
Let $S=\Fix_{K_x}(V)$ be the pointwise fixer of these germs.
Choose an irreducible representation $\sigma$ of $S$ containing
$\tau$ and satisfying
\[
 \boxed{\quad \{b:\sigma^{S\cap U_b}\ne0\}
              =\{b\in V:\|b\|=1\} .\quad}
\]
The tests for $\tau$ and $\sigma$ depend only on the germ.
Indeed $N$ fixes every germ, hence lies in $S$, and any two
representing radicals are $N$-conjugate by the argument
following \eqref{germfact}. Such a $\sigma$ always exists. Put
\[
    J=\Stab_S(\gamma),\qquad L=\sigma[\gamma],\qquad
    \lambda(j)=\sigma(j)|_L\quad(j\in J),
\]
where $L$ is the intersection of the full isotypic spaces for
the classes in the path. Theorem~\ref{common:construction}
gives an equivalent finite test and constructs $\lambda$
directly from the Heisenberg representation of $\gamma$.

A type for a Bernstein component is a compact open subgroup
with an irreducible representation occurring in precisely
the irreducible representations of that component.
When $V=0$, we have $S=K_x$. The pairs $(J,\lambda)$ are exactly
the compact types obtained from our refined inducing pairs
(Corollary~\ref{common:sc}). If the center of $G$ is compact,
$(J,\lambda)$ itself is the refined inducing pair. In general
the compact type determines a supercuspidal representation up to
unramified twist. We explain how to recover all of them.

As the point, class and remaining choices vary, the pairs
$(J,\lambda)$ give types for all Bernstein components
\cite[Theorem~A]{YYtypes}. The space $V$
consists of the split central directions of the corresponding
Levi subgroup modulo those of $G$. Conversely, prescribe a compact
constituent of the refined pair in a Levi subgroup. Each chamber
on the flat above its canonical point gives a pair $(J,\lambda)$
covering that constituent for all parabolics with this Levi factor
\cite[Theorem~B and Lemma~3.4.1]{YYtypes}. At a wall we may have
to pass to $L^{J\cap U}$ and its stabilizer in $J$. Here $U$ must
represent a regular direction in $V$ and be chosen so that this
space is nonzero \cite[Theorem~A(iii)]{YYtypes}. For the comparison
with Kim--Yu and the criterion for using all of $L$ even at a
nongeneric embedding, see \cite[Theorem~C]{YYtypes}. Our construction
is independent of these results.

\section*{Recovering the inducing spaces}

Suppose an irreducible representation $\pi$ is compactly induced
from an open subgroup compact modulo the center. We can always
take the inducing subgroup maximal among such subgroups, simply
by inducing in stages (\S\ref{tests}). How should we choose it?
Even for $\SL_2(F)$ with residue field $\F_2$, the stabilizers of
the two endpoints of an edge can induce the same supercuspidal
representation. They are not conjugate (\S\ref{twovertices}).

Weissman~\cite[Theorem~1.1]{Wei} proves that every supercuspidal
representation is compactly induced. A remarkable feature of his
proof is that it singles out a point $x$ of the reduced building
and an inducing space $W(x)$ inside $\pi$, up to simultaneous
translation by $G$. The inducing group is the stabilizer of $x$.
In the example it is the Iwahori subgroup fixing the midpoint,
properly contained in both vertex stabilizers.

In the constructions of Bushnell--Kutzko and Yu one often induces
from a much smaller subgroup than the stabilizer of the point.
Can one recover this subgroup and its representation from $\pi$
alone? We give a uniform construction. The positive filtration at
$x$ distinguishes a direct sum decomposition of $W(x)$. The
stabilizer of one summand and its action on that summand give
our \emph{refined inducing pair}. We prove that it recovers the
original inducing pairs in both constructions.

One reason to prefer the refined inducing pair is its
compatibility with covers. For a supercuspidal representation
of a Levi subgroup, every compact constituent of the refined
pair admits a cover in the ambient group \cite[Theorem~B]{YYtypes}.
Compare Bushnell--Kutzko's semisimple types
\cite[\S\S1.3--1.5]{BKsemi} and Kim--Yu's tame types
\cite[\S7.4 and Theorem~7.5]{KY}. The distinction between
the two pairs is essential. For $k=\F_2$, take any two of the
three supercuspidal inertial classes of $\GL_2(F)$ constructed in
\cite[Proposition~4.5.1]{YYtypes}, allowing repetition. The
compact type obtained from the canonical inducing pair of the
product admits no cover in $\GL_4(F)$.

There are already precise uniqueness theorems in these settings.
See Bushnell--Kutzko~\cite[(6.2.2), (6.2.4)]{BK} for maximal
simple types and their extensions, and Hakim--Murnaghan's
equivalence theorem for generic cuspidal data under Hypothesis~C
\cite[Theorem~6.6]{HM}. Kaletha removes this hypothesis for reduced
data \cite[Corollary~3.5.5]{Kal}. Our construction starts with
the representation itself. It locates both inducing spaces inside
it without first choosing a type or a factorization of a datum.
The finer information in these constructions also enters the
character calculations of Adler--Spice~\cite[\S\S6--7]{ASc},
Kaletha's construction of regular supercuspidals~\cite[\S\S3.7--3.8]{Kal}
and the conductor formula of Bushnell--Henniart--Kutzko
\cite[Theorem~6.5]{BHK}.

We attach to every irreducible supercuspidal representation
two finite lists of numerical invariants (page~\pageref{intro:lists}).
Apart from the depth, these invariants appear to be new in this
generality. How much does one list tell us about the other?
For $\GL_N(F)$ we answer
this question even for wildly ramified parameter fields
(Theorem~\ref{intro:numbers}). We also consider the converse
problem of constructing all supercuspidals with a prescribed
constituent on the first positive filtration group at $x$
(Theorem~\ref{intro:completion}).

Our construction and completion criterion apply in arbitrary
residue characteristic, with no assumption on the splitting field.
The hypotheses for the comparisons with tame constructions are given
below and in \S\S\ref{cmp1:po:main}, \ref{he:yu}
and~\ref{cmp1:po:residual}.

\section*{The canonical sequence}
Put $q=|k|$ and $p=\operatorname{char}k$. Write $\cB$ for the reduced Bruhat--Tits
building of $\bG$. We now use notation suited to the full inducing
pairs. In particular $x$ will denote a reduced point, $V$ a
representation space and $\tau$ an action of the full point
stabilizer. In the supercuspidal case the compact path stabilizer
denoted above by $J$ will be written $K^{\mathrm b}$, and $J$ will
denote its intersection with $G_{x,0+}$. In \S\ref{common} we
return to the opening notation.
For $x\in\cB$, let $G_{[x]}=\Stab_G(x)$. The connected parahoric
$G_{x,0}$ has pro-unipotent radical $G_{x,0+}$. The inclusion
$G_{x,0}\subseteq G_{[x]}$ can be strict. For $t>0$ let $G_{x,t}$
be the Moy--Prasad filtration subgroup and for $s\ge0$ put
$G_{x,s+}=\bigcup_{t>s}G_{x,t}$. We write $\Irr(H)$ for the
set of isomorphism classes of irreducible smooth complex
representations of $H$.

Let $(\pi,V)$ be any irreducible representation of $G$. Its
depth $b_0=\depth(V)$ is the least $s\ge0$ for which
$V^{G_{x,s+}}\ne0$ at some $x$. Put
\[
                         E_x(b_0)=V^{G_{x,b_0+}} .
\]
These spaces form a $G$-equivariant cellular cosheaf $\cE_0$
on a subdivision of $\cB$. The costalk on a cell lies in that
on each face. Weissman's recursion \cite[\S\S1.4, 12.1]{Wei}
gives the canonical sequence
\[
 (b_0,\cE_0),\ldots,(b_n,\cE_n),\qquad
 b_0>\cdots>b_n\ge0,\qquad
 \cE_0\supseteq\cdots\supseteq\cE_n\ne0 .
\]
Each $\cE_i$ is \emph{adapted to level $b_i$} in the sense of
Definition~\ref{sel:stage}. The retained levels and the dimensions
of the supports give numerical invariants
\[
            (b_i,\ell_i)_{0\le i\le n},\qquad
            \ell_i=\dim\Supp\cE_i .
\]
We stop if $b_i=0$ or $\ell_i=0$. Otherwise we form the
\emph{purification} of $\cE_i$ at each $0\le s<b_i$
(Definition~\ref{sel:trial}). At $x$ we sum \eqref{sel:averages}
over all incident top cells and, for each cell, all apartments
containing it. Each summand involves averaging over
the intersections of $G_{x,s+}$ with opposite unipotent radicals.
The least $s$ giving a nonzero purification is $b_{i+1}$,
and that purification is $\cE_{i+1}$. If $b_{i+1}>0$, then
$\ell_{i+1}<\ell_i$ (Theorem~\ref{sel:sequence}).

By Theorem~\ref{sel:sequence}, $\pi$ is supercuspidal precisely
when $\ell_n=0$.
In this case $\cE_n$ is supported on a single discrete orbit
$\Omega(V)$. Its costalk $W_\pi(x)$ at $x$ is an inducing space
for $\pi$ if $x\in\Omega(V)$ and is zero otherwise.

For a supercuspidal $\pi$ we call $x$ \emph{canonical} if
$W_\pi(x)\ne0$.
At such a point let $\tau$ be the action of $G_{[x]}$ on
$W_\pi(x)$. We call $(G_{[x]},\tau)$ the \emph{canonical inducing
pair} at $x$. The notation $(x,\tau)$ records the point as well.
We say that $(x,\tau)$ is canonical for $\pi$ if $x$ is canonical
and $\tau$ is isomorphic to the action on $W_\pi(x)$.
In the opening example the midpoint is canonical, although
one can also induce from either endpoint.

\section*{The refined inducing pair}
Fix a canonical point $x$ and write $W=W(x)=W_\pi(x)$. The
group $G_{[x]}$ acts irreducibly on $W$, but its positive
filtration subgroups can distinguish proper subspaces of $W$.
For a nonzero subspace
$T\subseteq W$ and $t>0$ put
\[
 T(t)=\Span\{\pi(g)v:g\in G_{x,t},\ v\in T\}.
\]
To say that $T(t)$ is isotypic means that it is a direct sum of
copies of one irreducible $G_{x,t}$-module. The irreducible class may depend on $t$.

\begin{mainthm}[The canonical and refined inducing pairs]\label{intro:two}
Let $(\pi,V)$ be an irreducible supercuspidal representation of $G$.
\begin{enumerate}[label=\textup{(\roman*)}]
\item The canonical points of $\pi$ form a single $G$-orbit. At
each such point, the action $\tau$ of $G_{[x]}$ on $W_\pi(x)$ is irreducible and
finite dimensional, and inclusion induces an isomorphism
$\pi\simeq\cind_{G_{[x]}}^G\tau$.
\item Fix a canonical point $x$ and put $W=W_\pi(x)$. Among all nonzero subspaces
$T\subseteq W$ such that
\[
 T(t)\text{ is isotypic as a }G_{x,t}\text{-module for every }t>0,
\]
choose a subspace $L$ maximal with respect to inclusion. The same subspace must pass
all the tests. The maximal subspaces form a single $G_{[x]}$-orbit. The stabilizer
$K=\Stab_G(L)$ is an open subgroup of finite index in $G_{[x]}$, its action $\rho$
on $L$ is irreducible, and inclusion induces isomorphisms
\[
 \tau\simeq\Ind_K^{G_{[x]}}\rho,\qquad \pi\simeq\cind_K^G\rho.
\]
\end{enumerate}
In particular, $\pi$ determines a single $G$-orbit of triples $(x,W,L)$, including
the positions of both inducing spaces inside $V$.
\end{mainthm}

Part \textup{(i)} is Weissman's theorem (Theorem~\ref{orbit}).
We call $(K,\rho)$ in \textup{(ii)} the \emph{refined inducing pair}
(Theorem~\ref{pair:main}). Both pairs are canonical up to
$G$-conjugacy. The refinement is the decomposition
of $W$ into the translates of $L$. The two pairs coincide when
$L=W$, as happens at depth zero. Example~\ref{op:strictrefinement}
gives a strict refinement for $\SL_2(F)$.

The two inductions have a common description. Since $G_{[x]}$
acts irreducibly on $W(x)$, the terminal cosheaf has no nonzero
proper equivariant subcosheaf. To distinguish $L$ we replace
each $x$ in its support by the pairs $(x,L)$ of
Theorem~\ref{intro:two}\textup{(ii)}. This gives a map of
discrete orbits
\[
       G/K\longrightarrow G/G_{[x]},\qquad
       gK\longmapsto gG_{[x]},\qquad
       (gx,\pi(g)L)\longmapsto gx .
\]
The cosheaf on $G/K$ has costalk $L$ at $(x,L)$.
Its direct image is the terminal cosheaf on $G/G_{[x]}$
(\S\ref{pair:cosheaf}). Indeed,
\[
 W(x)=\bigoplus_{j\in G_{[x]}/K}\pi(j)L,\qquad
 V=\bigoplus_{y\in Gx}W(y)=\bigoplus_{g\in G/K}\pi(g)L .
\]
At a single depth $t$, the condition on $T(t)$ says exactly that
$T$ lies in one $G_{x,t}$-isotypic component. Imposing the
condition at every depth places $T\ne0$ in a unique summand
of $W(x)$, say $L$. If inclusion induces an isomorphism
$\Ind_{K'}^{G_{[x]}}T\simeq W(x)$ for an open subgroup $K'$
acting on $T$, then $K'\subset K$ and $\Ind_{K'}^K T\simeq L$
by \eqref{pair:factor}. The refinement also commutes with
contragredients, twists and products (Proposition~\ref{pair:products}).

\section*{The scalar character and the Heisenberg representation}

Set
\[
 J=K\cap G_{x,0+},\qquad
 J_+=\{j\in J:\rho(j)\text{ is scalar}\},\qquad
 \rho(j)=\phi(j)\operatorname{Id}_L\quad(j\in J_+).
\]
The character $\phi$ recovers both the space and the subgroup of
the refined inducing pair. Indeed \eqref{ambient} gives
\[
 L=V[\phi]:=\{v\in V:\pi(j)v=\phi(j)v\ \text{for every }j\in J_+\},
 \qquad K=\norm{G}(J_+,\phi).
\]
The normalizer preserves both the domain and the character.
An intertwiner need only give agreement on the intersection of
the two domains, so the intertwining set can be larger.
Conversely $J_+$ and $\phi$ are determined by the action of $J$
on $L$.

There is a unique irreducible representation $\eta$ of $J$
containing $\phi$, and $\rho|_J\simeq m\eta$ for some $m\ge1$.
The quotient $\sympV=J/J_+$ is an elementary abelian $p$-group
with symplectic pairing
\[
        (\bar g,\bar h)\longmapsto\phi([g,h])\in\mu_p,
                  \qquad \dim\eta=[J:J_+]^{1/2}.
\]
Here $[g,h]=ghg^{-1}h^{-1}$ and $\mu_p$ is the group of
complex $p$th roots of unity. Theorem~\ref{he:generalheis}
proves these assertions, including nondegeneracy for $p=2$.
We refer to $\eta$ as
the Heisenberg representation. At depth zero $K=G_{[x]}$,
$J=J_+=G_{x,0+}$, $\phi=1$ and $L=W$.

\section*{\phantomsection Two lists of numerical invariants}\label{intro:lists}
\addcontentsline{toc}{section}{Two lists of numerical invariants}

For a supercuspidal $\pi$, compare the retained levels
$b_0>\cdots>b_n$ with the positive filtration jumps
$t_1<\cdots<t_l$ at $x$ up to and including $b_0=\depth(\pi)$.
The first list records the support dimensions as the level
decreases. The second follows restriction to successively smaller
groups. At $t>0$ take any irreducible constituent $\nu$ of
$W|_{G_{x,t}}$. Write $a_\pi(t)$ for its degree and $o_\pi(t)$
for the number of distinct constituents of $\nu|_{G_{x,t+}}$,
each of multiplicity $e_\pi(t)$. Indeed $G_{x,t+}$ is normal in
$G_{x,t}$, and $G_{[x]}$ normalizes both groups and permutes
the choices of $\nu$ transitively. The two lists are
\[
 \boxed{\ (b_i,\ell_i)_{0\le i\le n}\ }\qquad
 \boxed{\ \bigl(t_i,a_\pi(t_i),o_\pi(t_i),e_\pi(t_i)\bigr)_{1\le i\le l}\ } .
\]
We include every $t_i$ with $G_{x,t_i}\ne G_{x,t_i+}$ in the
indicated range. At depth zero the lists are $((0,0))$ and
the empty list. Both lists are independent of choices
(Theorem~\ref{sel:sequence} and Proposition~\ref{he:canonical}).

Via supercuspidal support these lists give invariants of every
irreducible admissible representation $V$ of $G$. If the
supercuspidal support of $V$ is the $G$-conjugacy class of
$(M,\sigma)$, we take the two lists of $\sigma$ in the Levi
subgroup $M$. Conjugation transports the building, the filtrations
and both constructions, so the choice of representative is immaterial.
For nonsupercuspidal $V$ the first list obtained this way differs
from the one constructed directly in $G$. By
Theorem~\ref{sel:sequence}\textup{(iii)}, the terminal support has
dimension zero for $\sigma$ in $M$ and positive dimension for $V$ in $G$.

In fact one can pass from the first list for $\sigma$ to the
one for $V$ by a simple rule. Let $c$ be the difference between
the dimensions of the maximal split central tori of $M$ and $G$,
in that order. Add $c$ to each support dimension. If $c>0$ and
the last level for $\sigma$ is positive, append $(0,c)$.
See \cite[Corollary~4.3.2 and the following paragraph]{YYtypes}.
The equality of support dimensions up to this shift follows
by comparing admitted cones. The possible extra pair comes
from the stopping rule after \eqref{sel:drops}.

Theorems~\ref{cmp:yunumbers} and~\ref{gl:numbers} give both lists
from a Yu datum and from a maximal simple type, respectively.
The \hyperref[intro:formulas]{table on page~\pageref*{intro:formulas}}
collects the references to the numerical formulas.

The degree changes at precisely the indices with $o_\pi(t_i)e_\pi(t_i)>1$.
Indeed, with $a_\pi(t+)$ the degree just above $t$, we have
\[
 a_\pi(t)=o_\pi(t)e_\pi(t)a_\pi(t+),\qquad
 [G_{x,0+}:J]=\prod_i o_\pi(t_i),\qquad
 \dim\eta=\prod_i e_\pi(t_i).
\]
The products distinguish the number of summands over a fixed
$G_{x,0+}$-class from the Heisenberg degree of each
(\S\S\ref{he:invariant}--\ref{he:heis}).

For $t>0$ write $D_\pi(t)$ for the support dimension at level $t$.
It is $\dim\cB$ above $b_0$, equals $\ell_i$ on $(b_{i+1},b_i]$,
and is zero on $(0,b_n]$. Write $D_\pi(t+)$ for its right limit.

\begin{mainthm}[Numerical comparison for the general linear group]\label{intro:numbers}
Let $\pi$ be supercuspidal on $\GL_N(F)$. The first list determines
the period $e$ of the lattice chain at $x$ and the entire second
list. Its indices are $j/e$ for $1\le j\le e b_0$. At
$t=j/e$, $j\ge1$, one has
\[
\begin{aligned}
 2\log_q e_\pi(t)&=\frac Ne\bigl(D_\pi(2t+)-D_\pi(2t)\bigr),\\
 \log_q o_\pi(t)&=\frac Ne\bigl(N-1-D_\pi(2t+)\bigr).
\end{aligned}
\]
Conversely, at positive depth the second list determines $D_\pi(u)$
for $u>1/e$. With the $p$-part of $\dim\tau$ it determines the
entire first list.

Let $\Theta$ be the endo-class of $\pi$ and $\Phi_\Theta$ its
Bushnell--Henniart structure function. Then
\[
 D_\pi(t)+1=N\Phi_\Theta'(t-)\quad(t>0),\qquad
 \operatorname{sw}(\pi^\vee\times\pi)
     =N\sum_{i=0}^n b_i(\ell_{i-1}-\ell_i),
 \quad \ell_{-1}=N-1 .
\]
\end{mainthm}

A drop in dimension at $2t$ measures the multiplicity at $t$.
The codimension just above $2t$ determines the number of distinct
constituents. The proof in \S\S\ref{gl:directions}--\ref{gl:arithmetic}
identifies the admitted directions at each level with those for
a single approximation field. The fields need not form a tower.
Two wild supercuspidals of $\GL_6(F)$ show why the extra datum
in the converse is needed (Example~\ref{gl:six}). For $\Sp_6(F)$
even the forward implication can fail (Example~\ref{cmp:sp6}).

\section*{Comparison with the constructions of Yu and Bushnell--Kutzko}
In two familiar constructions the inducing copy is precisely
a summand $L$ of the terminal costalk. For tame data the comparison
must account for the full depth-zero representation, even if its
restriction to the connected parahoric is reducible.
\begin{mainthm}[Comparison with Yu]\label{intro:Yu}
Suppose $p$ is odd and $\pi$ is obtained from a generic cuspidal Yu
datum as in \S\ref{he:yu}, with tame twisted Levi sequence
$G^0\subsetneq\cdots\subsetneq G^d=G$, datum point $x$ and
positive depths $r_j$ at the strict steps. Put $s_j=r_j/2$ for
$j<d$ and use the image of $x$ in $\cB$.
One can take $L$ to be Yu's inducing copy. The refined
inducing pair and its positive subgroups are given by
\[
\begin{aligned}
 K&=K^d=G^0_{[x]}J, & \rho&\simeq\rho_{\rm Yu},\\
 J&=G^0_{x,0+}\prod_{j<d}G^{j+1}_{x,s_j},
 & J_+&=G^0_{x,0+}\prod_{j<d}G^{j+1}_{x,s_j+}.
\end{aligned}
\]
The character $\phi$ is the product on $J_+$ of the extended
generic characters, including the final twist when present.
The multiplicity $m$ is the dimension of the full depth-zero input
$\rho^0$.
\end{mainthm}

Here $G^0_{[x]}$ fixes the reduced datum point for $G^0$.
The products are empty when $d=0$. The groups $J$ and $J_+$
include the initial positive subgroup. We reserve $J^{j+1}$
and $J^{j+1}_+$ for a single mixed step.

For the converse we retain the sequence, the point and the generic
characters and omit the depth-zero representation. If a supercuspidal
contains the resulting scalar character, the proposed point is
canonical. We recover the summand $L$ as the full isotypic
space of this character. For $q>3$ its occurrence characterizes
the outputs of Fintzen--Schwein~\cite[Theorem~4.6.9]{FS}
for the strict steps, followed by the prescribed final twist.
To enter that twist as an equal-group step in their datum
requires an invariant covector realizing its leading character.
The example of $\PGL_p(\Q_p)$ on page~\pageref{cmp1:po:twist}
shows why we allow the twist to be applied separately. For odd
$p$ under both genericity conditions \GE\ and \GEt\ of
\S\ref{cmp1:po:main}, occurrence characterizes Yu's original
construction, including $q=3$
(Theorems~\ref{cmp1:po:recognition} and~\ref{cmp1:po:iff}).
For the prescribed tame data at $x$, the scalar pair $(J_+,\phi)$ determines the
strict twisted Levi sequence and the corresponding depths up to
simultaneous conjugation by an element of $J$
(Corollary~\ref{cmp:intrinsic}). The character is essential.
We give two nonconjugate tori with the same tower of stabilizers
in \S\ref{tower:tame}. These assertions leave open the choice of
a factorization of $\rho$.

For $\GL_n(F)$ take a Bushnell--Kutzko extended maximal simple type~\cite{BK} defining
$\pi$. Its hereditary order determines a facet in the building.
The barycenter of that facet is a canonical point for $\pi$. In positive depth one obtains
\[
 (K,\rho)=(E^\times J_{\rm BK},\Lambda_{\rm BK}),\qquad
 (J,J_+,\phi)=(J^1,H^1,\theta)
\]
up to conjugacy and equivalence. Here $E$ is the parameter field
and $\theta$ the simple character on $H^1$ contained in the type
(Theorems~\ref{glthm} and~\ref{he:wild}). The parameter field can
be wildly ramified. In both comparisons, writing $x$ for the canonical point,
we recover the canonical inducing pair by inducing $\rho$ from $K$ to $G_{[x]}$.

\section*{Local recognition}
The preceding comparisons require us to locate the terminal
costalk inside a given representation. Can we recognize it
without first constructing the canonical sequence on the
whole building? Fix $x\in\cB$ and $\lambda\in\Irr(G_{x,0+})$.

The local test uses directions at $x$. In an apartment through $x$,
a direction is a nonzero translation vector modulo multiplication
by a positive real number. We represent it by a unit vector. Across
apartments we identify two such vectors when the corresponding
unit-speed rays from $x$ agree on an initial interval of positive
length. We call the resulting set of germs the \emph{link} of $x$.

There is a useful description of this link in the language of
Curtis--Lehrer--Tits~\cite{CLT}. For a semisimple group
$\bG$ it is the spherical building of the connected reductive
quotient at $x$ over $k$, with the split central directions of
that quotient retained. In general we may use the quotient at $x$
for the adjoint group, which has the same reduced building.
We explain this description and the subdivision used here in
\S\ref{directions:clt}. In the tree of $\SL_2$, for example, the
link of a vertex is $\mathbf P^1(k)$, while the link of an interior
point of an edge consists of two points. The latter are the two
directions of the split torus in the reductive quotient.

Extend a unit germ $v$ to a ray in an apartment and let $U_v$ be
its forward unipotent radical. We choose the sign for which the
filtration groups on $U_v$ increase along the ray. For each real $t>0$ put
\[
     X_t=\{v:\lambda^{G_{x,t}\cap U_v}\ne0\},\qquad
     X_+=\{v:\lambda^{G_{x,0+}\cap U_v}\ne0\}.
\]
By \eqref{germfact}, the radicals of any two extensions
of the germ are $G_{x,0+}$-conjugate. Thus membership is independent of the ray.
We call the members of $X_t$ the directions admitted at $t$ and
$X_+$ the \emph{residual link}. As $t$ decreases the sets $X_t$ decrease,
and $X_t=X_+$ for all sufficiently small $t>0$.

Two germs are \emph{opposite} if they are negatives in a common
tangent apartment. We say that $\lambda$ satisfies \emph{opposition}
if for every $t>0$ each member of $X_t$ has an opposite in $X_t$.
By definition $X_t$ is a subset of the spherical building at $x$.
Under opposition, local recognition will show that each nonempty
$X_t$ is itself a spherical building with the induced metric
(Corollary~\ref{op:building}). There is a finite test for
opposition. At the positive filtration jumps through the local
depth of $\lambda$ it suffices to test the admitted vertices in
the fine root subdivision of the link (see the argument following
that corollary).

At the midpoint $x$ in the opening example, $\SL_2(F)$ preserves
vertex types, so $G_{[x]}$ is the Iwahori subgroup. Its reductive
quotient has group of points $k^\times=1$. Thus $G_{[x]}=G_{x,0+}$. The inducing
character $\lambda$ is nontrivial
on both root groups at depth $1/2$ and trivial on $G_{x,1/2+}$
(\S\ref{twovertices}). Hence $X_t$ is empty for $0<t\le1/2$
and consists of both directions for $t>1/2$. Opposition holds,
and the residual link is empty.

For a supercuspidal $(\pi,V)$ let $V[\lambda]$ be the sum of all
$G_{x,0+}$-submodules of $V$ isomorphic to $\lambda$.
By Theorem~\ref{op:recognition}, the canonical inducing space
at $x$ is given by
\[
 W_\pi(x)=
 \bigoplus_{\substack{\lambda\in\Irr(G_{x,0+})\\
                       \lambda\ \mathrm{satisfies\ opposition}}}
 V[\lambda].
\]
More generally, for any smooth irreducible $V$, testing opposition
only at $t>s$ gives the costalk at $s$ of the family
$\cE_V(s)$ defined in \S\ref{sel:alllevels}. This recovers every
retained cosheaf. For a constituent $\lambda$ in the last costalk,
the dimension of the cone on $X_t$ equals the dimension of
the support at $t$ for every $t>0$ (Corollary~\ref{op:invariants}). For external tensor
products the cosheaves at the same $s$ are external products,
even when the two lists of retained levels differ
(Proposition~\ref{op:twists}).

\section*{The completion problem}
Now fix $(x,\lambda)$ without specifying a representation of $G$.
A \emph{completion} of $(x,\lambda)$ is an irreducible
supercuspidal $(\pi,V)$ for which $W_\pi(x)$ contains $\lambda$
on restriction to $G_{x,0+}$. Occurrence elsewhere in $V$
does not suffice. Local recognition imposes opposition at
every positive depth. To decide existence we need one more
condition, on the residual link $X_+$.

\begin{mainthm}[Completion]\label{intro:completion}
Let $\tau$ range over $\Irr(G_{[x]})$ with
$\Hom_{G_{x,0+}}(\lambda,\tau)\ne0$.
\begin{enumerate}[label=\textup{(\roman*)}]
\item If opposition fails, or some direction in $X_+$ has exactly one
opposite in $X_+$, no pair $(x,\tau)$ is canonical for a supercuspidal.
\item If opposition holds and $X_+$ is empty, every such pair is
canonical for a supercuspidal.
\item If opposition holds, $X_+$ is nonempty and each of its members
has at least two opposites in $X_+$, some but not all such pairs
are canonical for supercuspidals.
\end{enumerate}
For each canonical $(x,\tau)$ the supercuspidal is $\cind_{G_{[x]}}^G\tau$,
and inequivalent $\tau$ at this $x$ give inequivalent supercuspidals.
\end{mainthm}

There is no restriction on the residue characteristic or the splitting
field. At depth zero the two conditions have a familiar interpretation.
For $\lambda=1$ every direction is admitted. A nonzero direction along
the open facet containing $x$ has only one opposite. Thus $x$ must
be a vertex, and at a vertex the remaining choice involves ordinary
cuspidality in the connected reductive quotient. At positive depth
the admitted link can have thin panels even at a vertex. A panel
is a face of codimension one in a chamber. It is thin if it belongs
to exactly two chambers and thick if it belongs to at least three.

Two different assertions enter the proof. The first recognizes the
canonical space when the supercuspidal is given
(Theorem~\ref{op:recognition}). The second constructs a
representation of the fixer satisfying the radical tests
(Theorems~\ref{res:canonical} and~\ref{split:main}).

\section*{The residual group}
Fix $\lambda$ satisfying opposition. Starting with $\lambda$,
choose an irreducible constituent at each restriction to the
next distinct positive filtration subgroup, stopping when the
class is trivial. Such a \emph{path} determines $J,J_+,\phi$
and $\eta$ before $\tau$ is chosen (Theorem~\ref{back}).
Here $K$ denotes the stabilizer of the path in $G_{[x]}$ and
$J=K\cap G_{x,0+}$. Write $I=\Stab_{G_{[x]}}(\lambda)$ and let $\bA_{\bG}$ be the
maximal $F$-split torus in the center of
$\bG$. Evaluating its cocharacters at a uniformizer gives a central
lattice $\Lambda$ in $G$. An unramified twist allows us to require $\Lambda$
to act trivially (\S\ref{tests}).

It remains to choose a projective representation of the finite group
$\Delta=I/(\Lambda G_{x,0+})\simeq K/(\Lambda J)$.
The operators implementing the action of $I$ on $\lambda$
are determined up to scalars. They give a central extension
of $\Delta$ by $\C^\times$ whose class
$\alpha_\lambda\in H^2(\Delta,\C^\times)$ obstructs extension
of $\lambda$ to $I/\Lambda$ (\S\S\ref{extension}--\ref{res:split}).
For $v\in X_+$ the image $A_v$ of $I\cap U_v$ acts simply
transitively on the admitted opposites of $v$ and has a
distinguished lift to the central extension. An irreducible
module of the extension on which $z\in\C^\times$ acts by
$z^{-1}$ gives a completion precisely when its fixed space
under each lifted $A_v$ is zero (Theorem~\ref{res:canonical}).

Thus $v$ has a unique opposite in $X_+$ precisely when $A_v=1$. For a supercuspidal completion the fixed space test
would then force the multiplicity space to be zero. In the
common construction we keep this direction and impose the
vanishing test only when $A_v\ne1$ (\S\ref{common}).

The difficulty in
proving sufficiency is to construct a single module satisfying all the
tests. We prove that the distinguished sections extend simultaneously
to $D=\langle A_v\rangle$. This requires checking the relations between
different walls even when the action on the link has a kernel.
After joining chambers across thin panels, in case \textup{(iii)} of
Theorem~\ref{intro:completion} we obtain a split BN-pair on $D$.
Cuspidality for this BN-pair supplies the desired modules.

The simultaneous section has normal image by equivariance.
Quotienting by this image shows that $\alpha_\lambda$ is inflated
from $\Delta/D$ (Theorem~\ref{split:extend}).

\section*{Organization}
Chapter~\ref{ch:weiss} constructs the canonical sequence and
deduces compact induction from its last support.
Chapter~\ref{ch:path} refines the inducing pair, recovers a
summand from its scalar character and proves local recognition.
We also treat contragredients, twists and products.
Chapter~\ref{ch:comparison} compares both pairs with tame
constructions and maximal simple types. For the general linear
group we compute both lists and determine to what extent each
determines the other. The comparison with Yu in \S\ref{he:yu}
uses the stabilizer calculation of \S\ref{tower:tame} and the
multiplicity test of Theorem~\ref{res:canonical} with the
splitting calculation on page~\pageref{cmp1:po:weil}. These
results are proved independently of the comparison.

Chapter~\ref{ch:op} tests whether a representation of a point
stabilizer gives the canonical inducing pair. In
Chapter~\ref{ch:complete} we prescribe only one constituent on
$G_{x,0+}$, prove Theorem~\ref{intro:completion}, enumerate
completions at bounded depth and recover the cuspidal depth-zero
factor in the tame case. Finally \S\ref{common} gives the common
construction in the compact fixer, yielding the compact types of
this paper and the pairs used in \cite{YYtypes}.

\section*{Conventions and notation}
Let $F$ be a nonarchimedean local field of arbitrary characteristic.
Write $v_F$ for its normalized valuation, $\varpi_F$ for a uniformizer,
$\cO_F$ for its ring of integers, $\mathfrak p_F$ for the maximal
ideal and $\bk$ for the residue field of order $q$ and characteristic
$p$. Valuations extend $v_F$ unless indicated. Bold letters denote
algebraic groups and plain letters their groups of $F$-points. In
tame comparisons we also write $G^i$ for a twisted Levi subgroup,
$G^i(F)$ for its group of points and $G^i_{x,t}$ for a filtration subgroup.

Representations are smooth and complex. Sums are algebraic.
We write $\Ind$ and $\cind$ for smooth and compact induction
(\S\ref{tests}). An isotypic space includes every copy of the
class. For $C$ compact, $e_C$ is averaging with mass one.
Write $[A,B]$ for the group generated by $[a,b]=aba^{-1}b^{-1}$
with $a\in A$, $b\in B$. In a matrix Lie algebra $[X,Y]=XY-YX$.

For a representation $\xi$ of $B\subseteq H$ put
\({}^gB=gBg^{-1}\) and \({}^g\xi(b)=\xi(g^{-1}bg)\) for $b\in{}^gB$.
We distinguish the intertwining set from the normalizer of the pair,
\[
 \begin{aligned}
 I_H(\xi)&=\{g\in H:\Hom_{B\cap{}^gB}({}^g\xi,\xi)\ne0\},\\
 \norm{H}(B,\xi)&=\{g\in H:{}^gB=B,\ {}^g\xi\simeq\xi\}.
 \end{aligned}
\]
For $B$ normal in $H$ and $\xi$ irreducible both sets equal
the stabilizer of its isomorphism class.

A trial at $s\ge0$ uses $G_{x,s+}=\bigcup_{u>s}G_{x,u}$, whereas
admission at $s>0$ uses $G_{x,s}$. The table uses the full inducing
pairs at points in the reduced building. For their compact variants
we lift the point to the enlarged building (\S\ref{common}), where
we also compare split centers.
\begin{center}
\small
\renewcommand{\arraystretch}{1.0}
\begin{tabular*}{\linewidth}{@{\extracolsep{\fill}}p{.26\linewidth}p{.70\linewidth}@{}}
\toprule
Notation & Meaning\\ \midrule
$\cB$, $\cB_M$ & Reduced Bruhat--Tits buildings of $\bG$ and of a Levi subgroup $\bM$\\
$G_{[x]}$, $G_{[x]}^{\mathrm b}$ & Point stabilizer $\Stab_G(x)$ and its maximal compact subgroup\\
$G_{x,0}$, $G_{x,0+}$, $G_{x,s+}$ & Connected parahoric, its pro-unipotent radical and filtration group at $s+$\\
$(b_i,\cE_i)$, $\ell_i$ & Retained level, adapted cosheaf and dimension of its support\\
$\cE_V(s)$, $E_{V,x}(s)$, $p_{V,x}(s)$ & Cosheaf at level $s$, costalk at $x$ and its projector
(we often omit $V$)\\
$S_V(s)$, $D_V(s)$ & Support of $\cE_V(s)$ and its dimension\\
$\Endsp_x(V)$, $S_G(V)$ & Terminal costalk at $x$ and terminal support for an irreducible $V$\\
$(G_{[x]},\tau)$, $W_\pi(x)$ & Canonical inducing pair at $x$ and its space $W=W_\pi(x)$\\
$\Omega(V)$, $(x,\tau)$ & Canonical orbit and a point with its stabilizer representation\\
$\Cdir_t(x,\lambda)$, $X_t$, $X_+$ & Admitted cone at $t$, its unit link, and residual link $X_{0+}$\\
$d_t$, $f_t$, $w_x(v)$ & Dimensions of the cone and a largest admitted plane, facet threshold \eqref{w}\\
$t_i$, $a_\pi(t)$, $o_\pi(t)$ & Filtration jumps, constituent degree and orbit size on restriction\\
$e_\pi(t)$, $\Mult(\pi)$ & Multiplicity on restriction and product over the positive jumps\\
$K^{\mathrm b}$, $\rho_{\mathrm b}$ & Maximal compact subgroup of $K$ and a constituent of $\rho|_{K^{\mathrm b}}$\\
$e$, $E_i$, $d_i$, $R_i$ & Chain period, approximation field, its degree and critical integer (\S\ref{gl:directions})\\
$\Phi_\Theta$, $\operatorname{sw}$ & Structure function of the endo-class and Swan exponent of a pair (\S\ref{gl:arithmetic})\\
$\widetilde\Omega(V)$, $\cL$ & Orbit of pairs $(x,L)$ and cosheaf with costalk $L$ there\\
$(K,\rho)$, $L=L_\gamma$ & Refined inducing pair and simultaneous isotypic space in $W$\\
$J=J_\gamma$, $J_+$, $\phi$, $\eta$ & Positive stabilizer, scalar subgroup and character, Heisenberg representation\\
$\sympV$, $m$, $\mathcal{M}$ & Symplectic quotient $J/J_+$, multiplicity $[\rho|_J:\eta]$ and space $\Hom_J(\eta,\rho)$\\
$I$ & Stabilizer of $\lambda$ in $G_{[x]}$\\
$\Lambda$, $\Delta$ & Central lattice and residual group $I/(\Lambda G_{x,0+})\simeq K/(\Lambda J)$\\
\bottomrule
\end{tabular*}
\end{center}

\clearpage
\section*{\phantomsection Guide to the numerical formulas}\label{intro:formulas}
\addcontentsline{toc}{section}{Guide to the numerical formulas}
\noindent
The two lists are defined on page~\pageref{intro:lists}.
In each theorem, part~\textup{(i)} gives the retained levels and
support dimensions. Part~\textup{(ii)} gives the filtration jumps
through the depth and the three entries at each jump.

\begin{center}
\small
\renewcommand{\arraystretch}{1.24}
\begin{tabular*}{\linewidth}{@{\extracolsep{\fill}}lll@{}}
\toprule
Quantity & Yu & Bushnell--Kutzko \\
\midrule
Both lists & Theorem~\ref{cmp:yunumbers} (p.~\pageref{cmp:yunumbers})
           & Theorem~\ref{gl:numbers} (p.~\pageref{gl:numbers})\\
$D_\pi(u)$ & \eqref{cmp:yusupport} & \eqref{gl:dimension}\\
Grades of $J_+$ and $J$ & \eqref{cmp:yugrades} & Lemma~\ref{gl:grades}\\
$e_\pi(t)$ & \eqref{cmp:yumult}, \eqref{he:eYu} & \eqref{gl:multiplicity}, \eqref{he:glformula}\\
$o_\pi(t)$ & \eqref{cmp:yuorbits} & \eqref{gl:orbits}\\
$a_\pi(t)$ & \eqref{cmp:yudegree} & \eqref{gl:degree}, \eqref{gl:phidegree}\\
$\dim\eta=\Mult(\pi)$ & \eqref{he:introYu} & \eqref{he:introBK}\\
$m$, $\dim\rho$, $\dim\tau$ & \eqref{cmp:yudims} & \eqref{gl:typedim}\\
Examples & Example~\ref{cmp:sp6} & Example~\ref{gl:six}\\
\bottomrule
\end{tabular*}
\end{center}
\noindent
For general $G$, see \eqref{sel:dimensions}--\eqref{sel:drops}
for the first list, \eqref{he:list}--\eqref{he:degrees} and
\eqref{counts} for the second, Theorem~\ref{he:path} and
\eqref{he:branches} for the inducing spaces, and
\S\ref{op:examples} for twists, duals and products.

For $\GL_N(F)$, see Propositions~\ref{gl:period} and~\ref{gl:inverse}
for the relation between the lists, \eqref{gl:structure} for
$\Phi_\Theta$, and \eqref{gl:conductor} and
Corollary~\ref{gl:taudegree} for the Swan exponent.

\bigskip
\noindent\textbf{Acknowledgments.}\enspace
Jun Yu's research is supported by NSFC Grants 12431001 and 11971036.
We used AI to assist with parts of the research and writing.

At the final stage of preparing this article, we learned of
S.~Nie's work on supercuspidal representations and types
\cite{N}. His balance condition is our opposition condition.
Hence the inducing space for the full point stabilizer in
\cite[Theorem~1.1]{N} lies in $W(x)$ by \eqref{op:terminal}
and equals it by irreducibility. This gives our canonical
inducing pair. Nie also gives an inducing pair on the stabilizer
$I$ of the initial $G_{x,0+}$-class. Our refined pair uses the
stabilizer $K$ of the whole path. By Theorem~\ref{intro:Yu}
this refined pair specializes to Yu's inducing pair \cite{Yu}
in the tame case. In general neither of Nie's pairs does.

For example, let $p$ be odd and embed an unramified quadratic
extension $E/F$ in $\Mat_2(F)$ by multiplication in an integral
basis. Take $\beta\in k_E\setminus k$, where $k_E$ is the residue
field of $E$, and a nontrivial additive character $\psi$ of $k$.
Choose a character $\chi$ of $E^\times$ with
$\chi(1+\varpi_F^3z)=\psi(\Tr_{k_E/k}(\beta\bar z))$ for
$z\in\cO_E$. It exists by extension modulo $1+\fp_E^4$ and a
choice of value at $\varpi_F$. The two conjugates of $\beta$
are distinct, so $\chi$ is generic of depth three for the
toral datum $E^\times\subset\GL_2(F)$ with trivial depth-zero
and final characters. Compare \cite[\S6.6.1]{YYtypes}.

At the vertex of $\cO_E$ put $U^j=1+\fp_F^j\Mat_2(\cO_F)$ for
$j\ge1$. By Theorem~\ref{intro:Yu} and \eqref{delta} we have
$K=E^\times U^2$ and $I=U^1K$. Thus $[I:K]=q^2$, since
$K\cap U^1=(1+\fp_E)U^2$ has image $k_E$ in
$U^1/U^2\simeq\Mat_2(k)$. For the initial class $\lambda_1$
of the path of $L$, Theorem~\ref{he:path} gives
\[
             W(x)[\lambda_1]=\bigoplus_{gK\in I/K}\pi(g)L .
\]
Indeed, the translates with this initial class are precisely
those with $g\in I$. Hence even the smaller of Nie's two
inducing spaces has dimension $q^2\dim L$.

\chapter{Canonical cosheaves and compact induction}\label{ch:weiss}

Weissman's proof of compact induction proceeds by recursion
on systems of projections on the reduced building $\cB$
\cite[\S\S1.4, 12.1]{Wei}. We take the images of the projections
as the costalks of cosheaves. Starting at the depth of $V$, we
carry out the recursion for every smooth irreducible representation
$V$ of $G$. The terminal support is discrete exactly when $V$ is
supercuspidal. In that case the nonzero costalks give the
decomposition of $V$ as a compactly induced representation.

\section{The canonical sequence and Weissman's theorem}\label{st}

Let $\bG$ be connected reductive over $F$. Put $G=\bG(F)$ and
$Z=Z(G)$, and let $\cB$ be the reduced building of $\bG$.
The point stabilizer $G_{[x]}=\Stab_G(x)$ is open and compact
modulo $Z$. It contains the connected parahoric $G_{x,0}$.
For an irreducible smooth representation $V$ of $G$, its
\emph{depth} $r=\depth(V)$ is the smallest $s\ge0$ for which
$V^{G_{x,s+}}\ne0$ for some $x\in\cB$.

The cosheaves $\cE$ used here are families
of finite-dimensional subspaces $E_x$ of $V$, constant on the
open cells of a subdivision of $\cB$. On passing to a face
the space can only increase. The support of $\cE$ is the union
of the cells on which the space is nonzero. Definition~\ref{sel:stage}
specifies when a nonzero $G$-equivariant cosheaf $\cE$ is
\emph{adapted to level $b$}. It requires each $E_x$ to be a sum
of full $G_{x,b+}$-isotypic subspaces of $V$ and imposes two
geometric conditions, convexity along segments and propagation
along flats.

\begin{thm}[The canonical sequence]\label{sel:sequence}
To every smooth irreducible $V$ the construction of
\S\S\ref{selection}--\ref{minimum} attaches a finite sequence of
pairs $(b_i,\cE_i)$, $0\le i\le n$. Each $\cE_i$ is adapted to
level $b_i$, and
\[
 \depth(V)=b_0>b_1>\cdots>b_n\ge0,\qquad
 \cE_0\supseteq\cE_1\supseteq\cdots\supseteq\cE_n\ne0 .
\]
The costalk of $\cE_0$ at $x$ is $V^{G_{x,b_0+}}$. We call the
$b_i$ the \emph{retained levels} and the $\cE_i$ the corresponding
\emph{retained cosheaves}. Write $S_i=\Supp\cE_i$ and
$\ell_i=\dim S_i$.
\begin{enumerate}[label=\textup{(\roman*)}]
\item Every isomorphism of representations carries each cosheaf
onto the corresponding cosheaf. The ordered list
$\bigl((b_0,\ell_0),\ldots,(b_n,\ell_n)\bigr)$ is a numerical
invariant of $V$.
\item The construction stops at the first $i$ with $b_i=0$ or
$\ell_i=0$. For $i<n$ we have $\ell_{i+1}\le\ell_i$, with strict
inequality if $b_{i+1}>0$.
\item $V$ is supercuspidal if and only if $\ell_n=0$.
In this case all the dimension inequalities are strict.
\end{enumerate}
\end{thm}

Here $\ell_i$ is the largest dimension of a cell of $S_i$.
The dimensions of the individual costalks can vary
even on a connected support. To pass from $\cE_i$ to $\cE_{i+1}$
we use the cells of dimension $\ell_i$. For each $0\le s<b_i$
we test the summands of their costalks by averaging over opposite
unipotent radicals. We call this operation \emph{purification}
at $s$. At a boundary point we test the old summands using the
filtration group at that point (Definition~\ref{sel:trial}).
We retain the least $s$ for which some summand survives anywhere
in the building.

There are two difficulties. First, we must show that whenever
the purification is nonzero, it is a cosheaf adapted to level $s$.
The main point is to prove the convexity identity for projections
along a segment (\S\ref{segment}). Second, at level zero the
argument that forces a dimension drop no longer applies.
In \S\ref{panel} we show that a positive-dimensional support
at zero allows us to carry vectors across successive panels
and obtain a nonzero Jacquet module for a proper parabolic.

We call $\cE_n$ the \emph{terminal cosheaf}. Write $\Endsp_x(V)$
for its costalk at $x$ and $S_G(V)=S_n$. In the supercuspidal
case we also write $W(x)=\Endsp_x(V)$ and $\Omega(V)=S_G(V)$.
Weissman's compact induction theorem describes the terminal
cosheaf in this case.

\begin{thm}[Weissman's theorem]\label{orbit}
Every irreducible smooth supercuspidal representation $V$ of $G$ is compactly
induced from a finite-dimensional irreducible representation of an open subgroup
compact modulo the center. More precisely, the nonzero costalks
of the terminal cosheaf determine a single $G$-orbit of pairs
$(x,\tau)$, with $\tau\in\Irr(G_{[x]})$ acting on a subspace $W=W(x)\subset V$, such
that
\begin{equation}\label{omega}
 \Omega(V)=Gx,\qquad V=\bigoplus_{y\in Gx}W(y),\qquad
 0\ne W\subset V^{G_{x,r+}},\qquad V\simeq\cind_{G_{[x]}}^G \tau.
\end{equation}
Here $W$ is irreducible and finite dimensional under $G_{[x]}$, and the isomorphism
$V\simeq\cind_{G_{[x]}}^G\tau$ is induced by the inclusion $W\hookrightarrow V$. The
construction commutes with isomorphisms and with twisting by unramified characters,
and requires no restriction on the splitting field or the residue characteristic.
\end{thm}

Weissman~\cite[Theorem~1.1]{Wei} established compact induction—including the
canonical orbit of inducing pairs—for irreducible cuspidal representations over any
coefficient field of characteristic different from $p$. Over $\C$, cuspidality and
supercuspidality coincide, and our exposition allows $F$ to have either zero or
positive characteristic. The uniqueness in \eqref{omega} concerns the orbit
determined by the terminal cosheaf. For two pairs giving irreducible
compact inductions, intertwining detects isomorphism of the induced
representations (Proposition~\ref{testsprop}).

For $x\in\Omega(V)$ we call $(G_{[x]},\tau)$ the
\emph{canonical inducing pair} at $x$. We write $(x,\tau)$ when
we wish to record the point itself. Chapter~\ref{ch:path} refines
\eqref{omega} by decomposing each $W(x)$ into simultaneous
isotypic subspaces for the positive filtration. It also gives
a local test for membership in each costalk and describes the
effect of contragredients, twists and external tensor products.

\subsection{Central normalization, finite candidates, and intertwining}\label{tests}

Before turning to the building, we record the central normalization and the standard
criteria for compact induction. For any connected reductive $F$-group $\bM$, let
$\bA_{\bM}$ denote its maximal $F$-split central torus and
$X_F^*(\bM)$ the group of $F$-rational characters of $\bM$. Write
$\avec_M=X_*(\bA_{\bM})\otimes_\Z\R$ for the real vector space of central
translations of its enlarged building. For $\bG$ itself, define the central lattice,
the valuation homomorphism, and the group of unramified characters by
\[
 \Lambda=X_*(\bA_{\bG})(\varpi_F),\qquad
 \nu(g)(\alpha)=v_F(\alpha(g))\quad(\alpha\in X_F^*(\bG)),\qquad
 X_{\nr}(G)=\Hom(\nu(G),\C^\times),
\]
where unramified characters act on representations of $G$ by inflation through
$\nu:G\to\Hom(X_F^*(\bG),\Z)$. The maximal central torus maps isogenously onto
$\bG/\bG_{\rm der}$. Averaging over a finite splitting group for this torus
shows that restriction $X_F^*(\bG)\to X_F^*(\bA_{\bG})$ becomes an
isomorphism after tensoring with $\Q$. Consequently, $\nu$ embeds
$\Lambda$ as a subgroup of finite index in $\nu(G)$. The kernel of
$\nu$ in $G_{[x]}$ fixes a lift of $x$ in the enlarged building and
is therefore compact. Thus $G_{[x]}/\Lambda$ and its closed subgroup
$Z/\Lambda$ are compact, even when the scheme-theoretic center is
not smooth.
Writing $y$ for a lift of $x$ to the enlarged building, we have
$\Stab_G(y)=G_{[x]}\cap\ker\nu$, since the action on the central
factor is by translation by $-\nu(g)$. This is the unique maximal
compact subgroup of $G_{[x]}$, because every compact subgroup
has trivial image in the lattice $\nu(G)$. In particular the
choice of lift has no effect on the compact groups used in
\S\ref{common}.

Every smooth irreducible representation of $G$ admits a central character, and by
divisibility of $\C^\times$ we may twist it by an unramified character so that
$\Lambda$ acts trivially, without altering its restriction to any compact subgroup.
For a fixed depth bound $R\ge0$, only finitely many distinct group pairs
$(G_{[x]},G_{x,R+})$ arise as $x$ varies over a closed alcove
$\mathcal{Q}\subset\cB$. Indeed, the filtration $G_{x,R+}$ is constant on the
finitely many cells introduced in \S\ref{filtration}, while on each open facet of
$\mathcal{Q}$ the setwise stabilizer permutes the vertices through a finite group,
so the individual point stabilizers are preimages of subgroups of this finite
permutation group. For each such pair, the quotient $G_{[x]}/(\Lambda G_{x,R+})$ is
a finite group and therefore has finitely many irreducible representations.

More generally, consider a pair $D=(B,\tau)$ where $B\subset G$ is an open subgroup
containing $Z$ that is compact modulo $Z$, and $\tau$ is an irreducible smooth
representation of $B$ on a space $W$. Since $B$ is second countable and $\tau$ is
generated by any nonzero vector, $W$ has at most countable dimension. Schur's lemma
applies in countable dimension over $\C$. Indeed any nonscalar endomorphism
$A\in\End_B(W)$ would render $A-z$ invertible for every $z\in\C$, producing an
uncountable linearly independent family $\{(A-z)^{-1}w : z\in\C\}$ for any nonzero
$w\in W$ (as clearing denominators in a linear relation yields a nonzero polynomial
in $A$ killing $w$, which is impossible since every linear factor is invertible).
Thus $Z$ acts on $W$ by a central character. After twisting so that $\Lambda$ acts
trivially, $B$ acts through the compact group $B/\Lambda$, so every smooth vector
has a finite orbit and $W$ is finite dimensional. Note also that if an open subgroup
$B$ compact modulo $Z$ compactly induces an irreducible representation of $G$, then
necessarily $Z\subset B$, for any central element outside $B$ would translate the
inducing copy to a disjoint coset.

There is a simple way to enlarge an inducing subgroup. Every
open subgroup containing $Z$ and compact modulo $Z$ fixes a
point of the reduced building by the fixed point theorem for
bounded groups of isometries of a complete $\mathrm{CAT}(0)$
space. Thus it lies in a point stabilizer. Among the point
stabilizers containing $B$, choose one of largest volume modulo
$Z$. Such a choice exists by the finiteness just proved and
unimodularity of $G/Z$. It is maximal among subgroups compact
modulo $Z$, since a strict enlargement would have larger volume
and would itself lie in a point stabilizer. Inducing first to
this larger group preserves irreducibility if the final compact
induction is irreducible. Indeed, induction from an open subgroup
is exact and carries nonzero representations to nonzero
representations. The choice need not be unique, as we shall
see in \S\ref{twovertices}.

We adopt the convention
\[
 \I(D)=\cind_B^G\tau,\qquad f(gb)=\tau(b)^{-1}f(g),\qquad (hf)(g)=f(h^{-1}g),
\]
for functions $f:G\to W$ supported on finitely many cosets in $G/B$. Given a second
pair $D'=(B',\tau')$ and $g\in G$, write ${}^gB'=gB'g^{-1}$ and
${}^g\tau'(h)=\tau'(g^{-1}hg)$, and define the intertwining space
\[
 I_g(D,D')=\Hom_{B\cap{}^gB'}({}^g\tau',\tau).
\]

\begin{prop}\label{testsprop}
Let $D=(B,\tau)$ be as above. All proper Jacquet modules of $\I(D)$ vanish if and only if
\textup{(C)} holds. The representation $\I(D)$ is irreducible if
and only if \textup{(I)} holds.
\begin{enumerate}[label=\textup{(\Roman*)}]
\item[\textup{(C)}] $W^{B\cap U}=0$ for the unipotent radical $U$ of every maximal
proper $F$-parabolic subgroup of $G$.
\item[\textup{(I)}] $I_g(D,D)=0$ for every $g\in G\setminus B$.
\end{enumerate}
If $\I(D)$ and $\I(D')$ are both irreducible, then $\I(D)\simeq\I(D')$ if and only
if $I_g(D,D')\ne0$ for some $g\in G$, in which case exactly one double coset $BgB'$
contributes, with multiplicity one.
\end{prop}

\begin{proof}
To analyze the Jacquet module $\I(D)_U$ for a parabolic unipotent radical $U$,
decompose $G/B$ into $U$-orbits. On each orbit $UgB$, values of functions may be
transported to the fiber at $g$, leaving only the coinvariant relations of the
stabilizer $B\cap g^{-1}Ug$. Hence
\[
 \I(D)_U \simeq \bigoplus_{g\in U\backslash G/B} W_{B\cap g^{-1}Ug}.
\]
The group $B\cap\ker\nu$ is compact. Indeed it maps
homeomorphically onto the kernel of $B/\Lambda\to\nu(B)/\nu(\Lambda)$,
a closed subgroup of the compact group $B/\Lambda$. This follows
since $\ker\nu$ is open and $\nu$ is injective on $\Lambda$.
Thus $B\cap g^{-1}Ug$ is compact, since $g^{-1}Ug$ is closed
and lies in $\ker\nu$. Haar averaging over this intersection
identifies coinvariants with invariants. Because every proper $F$-parabolic subgroup
is contained in a maximal one (whose unipotent radical is smaller), $\I(D)_U$
vanishes for all proper parabolics if and only if \textup{(C)} holds.

For the intertwining criterion, Frobenius reciprocity together with Mackey's orbit
decomposition on restricting $\I(D)$ to $B'$ gives
\begin{equation}\label{mackey}
 \Hom_G(\I(D'),\I(D)) \simeq \bigoplus_{g\in B\backslash G/B'} I_g(D,D').
\end{equation}
Here every orbit stabilizer has finite index in $B'$ (being open and containing
$Z$), and any map out of the finite-dimensional space of $\tau'$ meets only finitely
many double-coset summands. Inverting representatives yields the convention in
\eqref{mackey}. Schur's lemma immediately gives the necessity of \textup{(I)} as
well as the final uniqueness assertion.

For sufficiency of \textup{(I)}, twist so that $\Lambda$ acts trivially. By
Frobenius reciprocity and \eqref{mackey}, condition~\textup{(I)} implies that the
$\tau$-isotypic subspace of $\I(D)|_B$ is precisely the inducing copy $W_{\rm ind}$
supported on $B$. Given any nonzero $G$-submodule $V_0\subset\I(D)$, translate a
nonzero function in $V_0$ so that its value at $1$ is nonzero. Since evaluation at
$1$ is $B$-equivariant, projecting onto the $\tau$-isotypic component via the
character idempotent of the compact group $B/\Lambda$ preserves this nonzero value
and lands in $V_0\cap W_{\rm ind}$. By irreducibility of $\tau$, $V_0$ contains all
of $W_{\rm ind}$ and therefore all of $\I(D)$.
\end{proof}

Finally, \textup{(I)} implies \textup{(C)}. Choose $f$ supported
on $B$ and $\ell\in W^*$ with $\ell(f(1))\ne0$. The functional
$f'\mapsto\ell(f'(1))$ is fixed by the open kernel
of $\tau$ and hence smooth. The coefficient
$g\mapsto\ell(f(g^{-1}))$ is supported on $B$.
By \textup{(I)}, $\I(D)$ is irreducible, and so is its smooth
dual by admissibility. Thus $f$ and the functional each generate
their respective representations. It follows by bilinearity that
the left and right translates of this coefficient span all
matrix coefficients.
They are therefore compactly supported modulo $Z$, proving
supercuspidality.

\section{Buildings, filtrations, and directions}\label{filtration}

We recall the facts about the building and its filtrations
used in the recursion, following \cite[\S\S2--3]{Pra},
\cite[Proposition~3 and Remarks~4, 9, 16]{HR}, \cite[\S\S3--4]{MP}, and
\cite[\S\S2.3--2.4]{FMP}. At depth zero we take $G_{x,0}$ to be the connected
parahoric subgroup. At positive depth we use the original Moy--Prasad filtration,
in units of $v_F$. We recall the definition to make explicit
the torus convention and the role of multipliable roots
\cite[\S3.2]{MP}, \cite[\S2.4]{FMP}, \cite[Definition~2.4]{Wei}.

Let $F'$ be the maximal unramified extension of $F$ and write
$G'=\bG(F')$. For the given apartment of a maximal $F$-split
torus $\bS$, choose a Frobenius-stable apartment over $F'$ whose
torus contains $\bS$ and whose fixed apartment is the given one
\cite[Propositions~2.3,
2.10 and \S2.13]{Pra}. The centralizer of the corresponding
maximal $F'$-split torus is a torus $\bT$, since $\bG$ is
quasi-split over $F'$. Let $T'_0$ be its connected parahoric and,
for $t>0$, set
\[
 T'_t=\{h\in T'_0:v_F(\chi(h)-1)\ge t
                         \ \text{for all }\chi\in X^*(\bT)\}.
\]
Here the characters are absolute, evaluated over a splitting
field. For $x$ in the fixed apartment and $t\ge0$ put
\[
 G'_{x,t}=\langle T'_t,U_\psi:\psi(x)\ge t\rangle,\qquad
 G_{x,t}=G\cap G'_{x,t},
\]
where $U_\psi$ is the affine root subgroup over $F'$.
For $t+$ use $T'_{t+}=\bigcup_{u>t}T'_u$ and the strict
inequality $\psi(x)>t$. In particular the torus test at $0+$
still requires membership in $T'_0$.
If $a$ and $2a$ are roots, the affine roots with both gradients
enter the test at the same $t$. This convention also applies in
the wildly ramified case.

The groups $G'_{x,t}$ form a neighborhood basis of $1$.
Indeed, each contains an open neighborhood given by the open
cell for a pair of opposite minimal parabolics, taking open
subgroups in the torus and in the indivisible root groups.
Conversely, any open subgroup contains all the generators for
$t$ sufficiently large, by the valuation inequalities and
finiteness of the set of gradients. Thus the intersections
$G_{x,t}$ form a basis of compact open subgroups of $G$.

The reduced building $\cB$ is a locally finite Euclidean building equipped with its
$\mathrm{CAT}(0)$ metric, and every $G$-orbit meets a fixed closed alcove. Two
apartments meeting at $x$ can always be carried onto one another by an element of
the connected parahoric $G_{x,0}$ fixing their intersection pointwise. Indeed,
replacing $\bG$ by the simply connected cover of its derived group preserves the
reduced building, and applying the apartment conjugacy theorem of
\cite[Theorem~3.1]{Pra} to a finite subset of the intersection containing $x$ and
affinely spanning the intersection produces an element of the simply connected point
stabilizer—whose image lies in $G_{x,0}$—that acts affinely on the first apartment
and thus fixes the entire intersection. The stabilizer of an
apartment in $G$ is the normalizer of the corresponding maximal
$F$-split torus \cite[Lemma~2.2]{Wei}.

We also use the inclusion $G_{x,0}\cap G_{[y]}\subset G_{y,0}$, which follows over
the maximal unramified extension from the characterization of a connected parahoric
as the intersection of the point stabilizer with the kernel of the Kottwitz
homomorphism, and descends by intersecting with $G$. In particular, parahoric
subgroups act trivially on the vertices of any facet they stabilize.

\subsection{Local changes of level}

To track how $G_{x,s+}$ varies with $x\in\cB$ for a finite set of levels $s$, we
refine the standard affine wall arrangement in an $F$-apartment by adjoining the
cuts $\psi(z)=s$, where $\psi$ ranges over the nonconstant restrictions of affine
roots from the unramified description (retaining both gradients for multipliable
roots). Constant restrictions and torus jumps affect only the level parameter.
By unramified descent the nonconstant restrictions are exactly
the affine roots of the $F$-apartment \cite[\S2.3]{Wei}.
Thus the cuts are independent of the apartment upstairs.
They agree on overlaps by apartment conjugacy and are locally
finite by discreteness of the levels for each of the finitely many gradients.
Throughout this chapter, a \emph{cell} is a nonempty relatively open
face of such a subdivision or of a further subdivision by locally
finite affine hyperplane arrangements compatible on overlaps.
A point is incident to a cell if it belongs to its closure.
For the actual iteration a single subdivision suffices
(Proposition~\ref{sel:uniform}).

On each open cell at a specified level, the strict filtration subgroup is constant.
Moreover, for $(y,t)$ sufficiently close to $(x,s)$ with $s,t\ge0$, we have the
sandwich inclusions
\begin{equation}\label{sandwich}
 G_{x,s+}\subset G_{y,t+}\subset G_{x,s}\subset G_{x,0}.
\end{equation}
This holds because strict filtration inequalities persist in a neighborhood of
$(x,s)$ while a strict inequality at $(y,t)$ implies a weak inequality at $(x,s)$.
Verifying this on root subgroups and torus jumps over the maximal unramified
extension and descending to $G$, uniformity around $x$ follows from parahoric
apartment conjugacy.

At $s=0$, \eqref{sandwich} yields $G_{x,0+}\subset G_{y,0}$, showing that $G_{x,0+}$
fixes a neighborhood of $x$ pointwise. At $s>0$, we have $G_{x,s}=G_{x,t+}$ for all
$t<s$ sufficiently close to $s$. Finally \eqref{sandwich} implies that the set of
pairs $(y,t)$ with $V^{G_{y,t+}}\ne0$ is closed, and by $G$-equivariance we may
restrict $y$ to a compact closed alcove before projecting onto the level coordinate.
This projection is therefore closed, so the minimum defining $\depth(V)$ is attained.

\subsection{Directions and the first step along a ray}\label{purity}

Write $\vec\cA$ for the real translation space of an apartment $\cA\subset\cB$. A
ray emanating from $x$ with velocity $v\in\vec\cA\setminus\{0\}$ is the path
$u\mapsto x+uv$ ($u\ge0$). Two rays define the same \emph{germ} at $x$ if they agree
for all sufficiently small $u\ge0$, and the unit germs form the \emph{link} of $x$
in $\cB$.

A nonzero direction $v\in\vec\cA$ determines a pair of opposite proper $F$-parabolic
subgroups $MU$ and $MB$ with common Levi subgroup $M$, according to whether a
relative root takes positive, zero, or negative values on $v$ (so that $U$, $M$, and
$B$ correspond to positive, zero, and negative roots, respectively). Any rational
cocharacter with the same sign pattern determines the same parabolics. For any
subgroup $Q\subset G$, write $U_Q=U\cap Q$, $M_Q=M\cap Q$, and $B_Q=B\cap Q$. When
$Q=G_{x,s+}$ ($s\ge0$) or $Q=G_{x,s}$ ($s>0$), multiplication induces unique Iwahori
factorizations
\begin{equation}\label{iw}
 Q = U_Q M_Q B_Q = B_Q M_Q U_Q,
\end{equation}
in which the Levi factor $M_Q$ normalizes both radical factors $U_Q$ and $B_Q$. The
same holds by intersection for all deeper strict filtration subgroups
\cite[Theorem~4.2]{MP}. As a point moves along the line in the forward direction
$v$, the forward factor $U\cap G_{x+uv,s+}$ increases to exhaust $U$, the backward
factor $B\cap G_{x+uv,s+}$ shrinks through a neighborhood basis of $1$, and the
stationary Levi factor $M\cap G_{x+uv,s+}$ remains constant. In particular, for
$y=x+\epsilon v$ with $0<\epsilon\ll1$, the first step along the ray satisfies
\begin{equation}\label{first}
 G_{y,s+} = (U\cap G_{x,s})(M\cap G_{x,s+})(B\cap G_{x,s+}).
\end{equation}
For $s>0$ the three factors of $G'_{x,s}$ over $F'$ are
topologically generated by the affine root groups of the
corresponding signs with $\psi(x)\ge s$, including $T'_s$
in the middle factor
\cite[Proposition~2.8]{Wei}. Indeed one can order the generators
by sign modulo $G'_{x,2s}$ using the commutator inclusion of
\cite[\S3.2]{MP},
\[
       [G'_{x,t},G'_{x,u}]\subseteq G'_{x,t+u}\qquad(t,u>0).
\]
An error at depth $ms$ can then be moved into the three
factors modulo depth $(m+1)s$. Thus any element $g$ of
$G'_{x,s}$ is a limit of ordered products $u_m l_m b_m$,
congruent to $g$ modulo $G'_{x,ms}$. By normality,
$u_m^{-1}g b_m^{-1}l_m^{-1}$ tends to $1$, so lies in the
open cell for $m$ large. The cell is stable under $U$ on the
left and $MB$ on the right over $F'$. Thus $g$ itself lies
in it, and continuity of its coordinates proves the assertion.

By discreteness the same description holds for $G'_{x,s+}$
for every $s\ge0$, with strict inequalities.
Of the inequalities holding with equality at
$(x,s)$, precisely those with positive gradient on $v$ become
strict at $y$. The factors for $U,M,B$ descend by uniqueness,
which proves \eqref{first} at positive depth. At any $s\ge0$,
every forward root element eventually belongs to $G'_{x+uv,s+}$
as $u$ increases, proving exhaustion. For contraction, choose
$c>0$ with $a(v)\le -c$ for all backward gradients $a$ upstairs.
Then $\psi(x+uv)>s$ implies $\psi(x)>s+cu$ for such a gradient,
so $B\cap G_{x+uv,s+}\subseteq G_{x,(s+cu)+}$. Here and below
we use the fact that the strict subgroups, being open, are closed.

At depth zero the stabilizer in $G_{x,0}$ of the forward germ
is $G_{y,0}$ for $y=x+\epsilon v$, $0<\epsilon\ll1$. Indeed the
nearby points on the open ray belong to one facet with $x$ in
its closure. Its parahoric fixes the germ, and a member of $G_{x,0}$
fixing the germ belongs to that parahoric by the point-stabilizer
inclusion in \S\ref{filtration}. We have
\begin{equation}\label{germfact}
 G_{y,0} = (U\cap G_{x,0})(M\cap G_{x,0})(B\cap G_{x,0+})
     = (B\cap G_{x,0+})(M\cap G_{x,0})(U\cap G_{x,0}).
\end{equation}
Work first over $F'$, writing $U',M',B'$ for the corresponding
groups of $F'$-points. Every element of $U'\cap G'_{x,0}$ eventually
lies in the strict depth-zero subgroups along the ray, hence fixes
the entire ray by convexity. The group $M'\cap G'_{x,0}$ fixes
the entire line. Indeed it commutes with the cocharacters
of the split center of $M$ evaluated at $\varpi_F$. Thus it fixes
the translates of $x$ by their lattice and hence their convex
hull, which contains the line through $x$ in direction $v$.
Both groups therefore lie in $G'_{y,0}$.
Every affine root vanishing at $y$ is stationary on $v$ and
vanishes at $x$. Thus the generators give
\[
           G'_{y,0}=(M'\cap G'_{x,0})G'_{y,0+}.
\]
Factor the last group by \eqref{iw}. Its middle factor is
$M'\cap G'_{x,0+}$ and its backward factor is $B'\cap G'_{x,0+}$
by the strict inequalities. The group $M'\cap G'_{x,0}$
normalizes all three factors. Uniqueness in the open cell now gives
$U'\cap G'_{y,0}=U'\cap G'_{y,0+}$. By the inclusion above and
$G'_{y,0}\subset G'_{x,0}$, this is $U'\cap G'_{x,0}$.
This proves \eqref{first} at $s=0$ and \eqref{germfact} over
$F'$, and uniqueness of the three factors gives descent to $F$.

This factorization has an important geometric consequence. If two apartments share a
full ray from $x$, choose a transporter in $G_{x,0}$ fixing the ray pointwise. In
the first factorization of \eqref{germfact}, its $B\cap G_{x,0+}$ factor must also
fix the entire ray and is therefore trivial. Indeed, it belongs
to $G_{z,0}$ at each point $z$ of the ray. By \eqref{first}
at $s=0$ in direction $-v$ it belongs to $G_{z-\epsilon v,0+}$
for arbitrarily distant $z$ and sufficiently small $\epsilon>0$,
so contraction applies. Hence the forward
unipotent radical $U$ depends only on the ray, not on the containing apartment. By
contrast, if two rays merely share the same germ at $x$, the reversed factorization
in \eqref{germfact} shows that their forward unipotent radicals are conjugate by an
element of $B\cap G_{x,0+}$ (for the first ray). Keeping track of this distinction
between a germ and a full ray will be essential in the arguments that follow.

\subsection{The spherical building at a point}\label{directions:clt}

The link is an instance of the spherical building introduced by
Curtis--Lehrer--Tits~\cite{CLT}. We recall the description by rays
in cocharacter spaces \cite[(3.2)--(3.3)]{PY}. It is important here
to retain the directions of the split center.

For a connected reductive group $\mathsf H$
over $k$, take one apartment
\[
       \bigl((X_*(\mathsf S)\otimes_\Z\R)\setminus\{0\}\bigr)/\R_{>0}
\]
for each maximal $k$-split torus $\mathsf S$ of $\mathsf H$.
For a ray $b$ in this apartment, let $\mathsf P(b)$ be the parabolic
generated by the centralizer of $\mathsf S$ and the relative root
groups with roots nonnegative on $b$. Identify $(\mathsf S,b)$
with $(\mathsf S',b')$ if some $h\in\mathsf P(b)(k)$ carries
$\mathsf S$ to $\mathsf S'$ and $b$ to $b'$ by conjugation.
The resulting space is the \emph{spherical building} of $\mathsf H$
in our convention. The \emph{vector building} is obtained by using
vectors in place of rays, including the zero vector, for which the
parabolic is $\mathsf H$.

In the equivalent description using the unipotent radical of
$\mathsf P(b)$ \cite[\S3A, p.~72, and Definition~3.1]{BHbuild},
one first identifies vectors in the cocharacter space of a common
split subtorus. Indeed write $h=um$, with $u$ in the unipotent
radical and $m$ in the Levi containing $\mathsf S$. The ray $b$
lies in the cocharacter space of the split center of this Levi,
so $m$ fixes $b$. Thus $u$ alone carries the ray to $b'$, though
it need not carry $\mathsf S$ to $\mathsf S'$. Conversely, if
two maximal split tori contain a common split subtorus supporting
the ray, they are conjugate over $k$ in the centralizer of that
subtorus. This centralizer lies in $\mathsf P(b)$ and fixes $b$.
Hence the preliminary identification is allowed in our description.

For example, the spherical building of a split torus of rank $d$
is a sphere of dimension $d-1$, empty for $d=0$. The complex of
proper parabolics alone would lose all these directions.

Suppose first that $\bG$ is semisimple. Write $\mathsf G_x$ for
the connected reductive quotient at $x$, so that
$\mathsf G_x(k)=G_{x,0}/G_{x,0+}$. There is a natural identification
\[
   \{\text{unit germs at }x\}
       \ \simeq\ \text{the spherical building of }\mathsf G_x
                    \text{ over }k .
\]
To construct the map, choose an apartment through $x$ with
maximal $F$-split torus $\bS$. Its translation space is
$X_*(\bS)\otimes_\Z\R$. The closure of $\bS$ in the connected
parahoric model is a split torus. Its special fiber maps
isomorphically onto a maximal $k$-split torus $\mathsf S$ of
$\mathsf G_x$ \cite[\S1.14 and the proof of Theorem~3.1]{Pra}.
Thus a unit vector $v$ in the apartment gives a ray $b$ in the
real cocharacter space of $\mathsf S$. We use the apartment
metric from $\cB$.

Write $\operatorname{red}_x:G_{x,0}\to\mathsf G_x(k)$ for reduction.
For $y=x+\epsilon v$ with $0<\epsilon\ll1$ we have
\[
 \Stab_{G_{x,0}}(\text{germ of }v)
     =G_{y,0}=\operatorname{red}_x^{-1}\bigl(\mathsf P(b)(k)\bigr).
\]
The first equality is \eqref{germfact}. For the second, the facet
of $x$ is a face of the facet of $y$. Over the maximal unramified
extension the parahoric of the latter facet is the inverse image
of the corresponding parabolic. Its Levi has the roots vanishing
on $v$, and the positive roots on $v$ give its unipotent radical.
Intersecting with $G$ gives the displayed equality
\cite[\S1.10(2)--(5), \S1.18 and \S3.2]{Pra}. In particular
the walls through $x$ cut out the root hyperplanes of $\mathsf G_x$.

Suppose two apartments give the same germ. Apply
\cite[Theorem~3.1 and Proposition~3.4]{Pra} to a short common
segment starting at $x$. The resulting element of $G_{x,0}$
fixes the segment and conjugates the two split tori. It therefore
conjugates their closures, with the same map on cocharacters in
both fibers. Its reduction belongs to $\mathsf P(b)(k)$, so the
two representatives define the same point of the spherical building.

Conversely, suppose $h\in\mathsf P(b)(k)$ takes
$(\mathsf S,b)$ to $(\mathsf S',b')$ for two such representatives.
We explain why $h$ has a lift in $G_{x,0}$ conjugating the two
split torus models. First lift $h$ to a $k$-point of the connected
special fiber. This is possible by Lang's theorem for its unipotent
radical. The image of the first special-fiber torus under this lift
and the second special-fiber torus are maximal split tori in the
inverse image of $\mathsf S'$. This inverse image is connected
and solvable. Conjugate the two tori there over $k$. The conjugator
can be taken in the unipotent radical, since the second torus maps
isomorphically onto $\mathsf S'$. Thus the adjusted lift still
maps to $h$. Now \cite[Proposition~2.1(ii)]{Pra} lifts this
transporter to the parahoric. It fixes the first germ by the
stabilizer formula and takes it to the second. The germs coincide.

Finally $\operatorname{red}_x$ is onto by smooth lifting and
Lang's theorem. All maximal $k$-split tori occur by conjugacy,
so the map is surjective. It preserves angles, since any two
germs lie in a common apartment. Allowing arbitrary speeds gives
the corresponding identification of the tangent cone with the
vector building.

For general $\bG$ apply this description to $\bG_{\rm ad}$,
whose reduced building is $\cB$. This removes the split central
directions of $\bG$ while retaining the central directions of
the reductive quotient of the adjoint parahoric. The latter
directions are tangent to the facet containing $x$. We will
subdivide the link further in \S\ref{op:refined}, using all
relative roots of $\bG$, including those for which there is no
wall through $x$.

\section{Opposite averages and labels}\label{labels}

To transport an isotypic space along an affine subspace of an
apartment, we need to identify the fixed vectors for the two
opposite radicals. We first do this for a compact group. Let $Q$ be a compact
topological group with closed subgroups $A,D,B$ such that multiplication induces
unique factorizations $Q=ADB=BDA$, where $D$ normalizes both $A$ and $B$. Assume
further that $Q$ admits a neighborhood basis of $1$ consisting of open normal
subgroups $Q_0\triangleleft Q$ that factor by intersection as
$Q_0=(A\cap Q_0)(D\cap Q_0)(B\cap Q_0)=(B\cap Q_0)(D\cap Q_0)(A\cap Q_0)$.

Following Weissman~\cite[Corollary~4.4 and Definition~4.5]{Wei}, we call an
irreducible smooth representation $T$ of $Q$ \emph{pure} (with respect to this
factorization) if both fixed spaces $T^A$ and $T^B$ are nonzero. Note that $T^A$ and
$T^B$ need not intersect nontrivially. Passing to a finite quotient of $Q$, the Haar
averaging operator $e_A$ is simply $|A|^{-1}\sum_{a\in A}a$, where we denote the
image of $A$ by the same letter.

\begin{lem}[The label of a pure representation]\label{pure}
If $T\in\Irr(Q)$ is pure, then $T^A$ and $T^B$ are isomorphic irreducible
$D$-modules, and the averaging operators $e_A:T^B\to T^A$ and $e_B:T^A\to T^B$ are
$D$-equivariant isomorphisms. The common isomorphism class of $T^A$ and $T^B$ as a
$D$-module—called the \emph{label} of $T$—determines $T$ uniquely up to isomorphism,
and every irreducible smooth representation of $D$ occurs as the label of a pure
representation of $Q$.
\end{lem}

\begin{proof}
Choose a factorized open normal subgroup $Q_0\triangleleft Q$ acting trivially on
$T$. To check uniqueness of factorization by the images of $A,D,B$ in $Q/Q_0$,
suppose $adb$ and $a'd'b'$ have the same image modulo $Q_0$. Then
\[
 (a'^{-1}a)(dd'^{-1})(d'bb'^{-1}d'^{-1}) \in Q_0,
\]
and uniqueness in $Q$ together with the factorization of $Q_0$ forces each of the
three parenthesized factors into $Q_0$, giving equality of the images separately.
The same holds for $BDA$.

In the finite quotient $Q/Q_0$, equipping the second factor with the inverse right
action, we have bimodule isomorphisms
\begin{equation}\label{bimodule}
 \bigoplus_{T\in\Irr(Q/Q_0)} T^A \otimes (T^B)^*
 \;\simeq\; e_A \C[Q/Q_0] e_B \;\simeq\; \C[D/(D\cap Q_0)]
 \;\simeq\; \bigoplus_{N\in\Irr(D/(D\cap Q_0))} N \otimes N^*,
\end{equation}
where $A,D,B$ in the group algebra stand for their images.
Indeed, as $d$ runs over representatives of $D/(D\cap Q_0)$,
the double cosets $AdB$ in $Q/Q_0$ are disjoint and exhaust
the quotient. Thus $e_A d e_B$ form a basis of $e_A\C[Q/Q_0]e_B$,
with the left and right actions of the regular bimodule.

For pure $T$, every constituent of $T^A$ must match every
constituent of $T^B$, since only diagonal pairs $N\otimes N^*$
occur in \eqref{bimodule}. Each such pair occurs once. Hence
$T^A$ and $T^B$ are irreducible and isomorphic, and each $N$
comes from exactly one pure $T$. Since $D$ preserves $T^B$ and
$Q=ADB$, irreducibility gives $\Span(A\cdot T^B)=T$.
Applying $e_A$ yields $e_A(T^B)=T^A$, so $e_A$ is an isomorphism
on $T^B$. Interchanging $A$ and $B$ gives the assertion for $e_B$.

Finally, any smooth irreducible representation of $D$ factors
through $D/(D\cap Q_0)$ for sufficiently small $Q_0$. Inflation
preserves the fixed spaces, and comparing two candidates in a
common finite quotient proves uniqueness for $Q$.
\end{proof}

Thus the label is the isomorphism class of the parahoric
restriction $e_Ae_BT$ as a $D$-module.

\begin{ex}[Opposite fixed lines with zero intersection]\label{first:op:twoaverages}
Let $K_i$ be the principal congruence subgroup of level $i$ in
$\SL_2(\cO_F)$, with $p$ odd. In $Q=K_1/K_3$ let $A,D,B$ be
the images of the upper unipotent, diagonal and lower unipotent
subgroups of $K_1$. Elimination in either order gives the two
factorizations of $Q$. Choose a character $N$ of $D$ nontrivial on
$D\cap(K_2/K_3)$, and let $T$ be the pure representation with
label $N$ given by Lemma~\ref{pure}. Both $T^A$ and $T^B$ are lines.

For $a\in\cO_F$ the commutator in $Q$ is
\[
 [1+\varpi_F aE_{12},1+\varpi_F E_{21}]
 \equiv 1+\varpi_F^2a(E_{11}-E_{22})\pmod{K_3}.
\]
As $a$ varies, these elements exhaust $D\cap(K_2/K_3)$.
They are central in $Q$ and act on $T^A$ by $N$, hence on
all of $T$ by the same scalars. A common fixed vector would
be fixed by every such commutator. Therefore $T^A\cap T^B=0$,
although averaging identifies the two lines.
\end{ex}

We next record two properties of labels under restriction.

\begin{lem}[Restriction of a label]\label{restr}
Let $Q'\subset Q$ be a closed subgroup satisfying the same hypotheses with factors
$A'=A\cap Q'$, $D'=D\cap Q'$, and $B'=B\cap Q'$. If $T\in\Irr(Q)$ is pure with label
$N$, then every irreducible constituent of $N|_{D'}$ occurs as the label of some
pure constituent of $T|_{Q'}$.
\end{lem}

\begin{proof}
The $D'$-equivariant map $e_{A'}:T^B\to e_{A'}e_{B'}T$ is injective because its
composite with $e_A$ is the isomorphism $e_A:T^B\xrightarrow{\sim}T^A$ of
Lemma~\ref{pure}. Decomposing $T$ into irreducible $Q'$-summands, only pure summands
contribute to $e_{A'}e_{B'}T$, and each contributes its own $D'$-label.
\end{proof}

\begin{lem}[Labels on a normal subgroup]\label{labels:normal}
Let $P=U_0 D_0 B_0$ be a compact group satisfying the hypotheses of
Lemma~\ref{pure}, and let $Q\triangleleft P$ be a closed normal subgroup satisfying
the same hypotheses with factors $U_Q,D_Q,B_Q$ obtained by intersection. For any
irreducible smooth $P$-module, the pure $Q$-classes occurring in its restriction (if
any) form a single $D_0$-orbit. If the $P$-module itself is pure with label $N$,
then the labels of these pure $Q$-constituents are precisely the irreducible
constituents of $N|_{D_Q}$.
\end{lem}

\begin{proof}
By Clifford theory, any two pure constituents of the restriction to $Q$ are of the
form $T$ and ${}^{udb}T$ for some $u\in U_0$, $d\in D_0$, and $b\in B_0$. Consider
the intermediate conjugate $T_1={}^{db}T={}^{u^{-1}}({}^{udb}T)$. Because $b$
normalizes $B_Q$ and $[b,D_Q]\subset B_Q$, the fixed space $T_1^{B_Q}$ carries the
label of ${}^dT$. Symmetrically, because $u$ normalizes $U_Q$ and
$[u,D_Q]\subset U_Q$, the fixed space $T_1^{U_Q}$ carries the label of ${}^{udb}T$.
Lemma~\ref{pure} forces these two labels to agree, so ${}^{udb}T\simeq {}^dT$.
Conjugation by $D_0$ preserves purity and transports labels. When the ambient
$P$-module is pure with label $N$, Lemma~\ref{restr} shows that every constituent of
$N|_{D_Q}$ occurs among the labels of pure $Q$-constituents. Since this set of
constituents is nonempty and $D_0$-invariant inside a single $D_0$-orbit, it
exhausts all pure labels.
\end{proof}

We will use the following test in \S\ref{op:local}. With
$Q\triangleleft P$ as in Lemma~\ref{labels:normal}, let $R$ be
an irreducible smooth $P$-module. Then
\[
 R^{U_Q}\ne0\ \text{and}\ R^{B_Q}\ne0
       \quad\Longleftrightarrow\quad e_{U_Q}e_{B_Q}R\ne0
       \quad\Longleftrightarrow\quad
       R|_Q\text{ has a pure constituent}.
\]
Indeed, $B_0$ preserves $R^{B_Q}$ and $U_0D_0$ normalizes
$U_Q$. If $e_{U_Q}$ killed $R^{B_Q}\ne0$, it would kill the
whole $P$-span of this space by the factorization $P=U_0D_0B_0$.
This proves the first equivalence. The second follows by applying
Lemma~\ref{pure} to each irreducible $Q$-summand. We may also
reverse the order of the averages.

\subsection{Purity along a flat and restriction to a subflat}\label{line:average}

A \emph{flat} in an apartment $\cA$ is a nonempty affine subspace $\Pi\subset\cA$ of
any dimension. A \emph{subflat} of $\Pi$ is a nonempty affine subspace of $\Pi$. We
write $\vec\Pi\subset\vec\cA$ for the translation space of $\Pi$, and
$\aff_{\cA}(\mathfrak{c})$ (or simply $\aff(\mathfrak{c})$ when $\cA$ is clear) for
the smallest flat in $\cA$ containing a cell $\mathfrak{c}$. Note that a flat need
not be a union of cells of a given subdivision.

Fix an apartment $\cA$ and a flat $\Pi\subset\cA$ with $\dim\Pi>0$. A direction
$v\in\vec\Pi$ is called \emph{generic} if $\alpha(v)\ne0$ for every relative root
$\alpha$ whose restriction to $\Pi$ is nonconstant. The roots that are constant on
$\Pi$ define the stationary Levi subgroup $M_\Pi$ attached to $\Pi$, and the
filtration subgroup $D_\Pi(s)=M_\Pi\cap G_{y,s+}$ is independent of the choice of
$y\in\Pi$.

Following \cite[Definition~6.1]{Wei}, for $y\in\Pi$ we say that an irreducible
$G_{y,s+}$-module is \emph{pure along $\Pi$} if it is pure with respect to the
factorization \eqref{iw} attached to a generic direction $v\in\vec\Pi$, and we call
the resulting irreducible $D_\Pi(s)$-module its \emph{label} (Lemma~\ref{pure}). Let
us verify that neither purity nor the label depends on the choice of generic
direction $v\in\vec\Pi$, so that for any irreducible $D_\Pi(s)$-module $N$ the full
isotypic space
\[
 V_y^s(\Pi,N) = \text{the full isotypic subspace in }V\text{ of the pure }G_{y,s+}\text{-module with label }N
\]
is well defined (taking $V_y^s(\Pi,N)=0$ if this class does not occur in $V$).

Given two generic directions in $\vec\Pi$, let $A$ and $B$ be the radical factors of
$G_{y,s+}$ for the first direction, and let $C$ be either radical factor for the
second. In the unipotent radical defining $C$, order the
indivisible relative root subgroups with roots negative on the
first direction preceding those positive on it. None is stationary.
This writes each element of $C$ as a product of an element of the
backward radical and an element of the forward radical for the first direction.
Comparing with the reversed factorization \eqref{iw} and using
uniqueness in the ambient open cell forces both factors into
$G_{y,s+}$, giving $C\subset BA$. Consequently,
if $T$ is pure for $(A,B)$ and $0\ne a\in T^A$, then $e_B c a = e_B a$ for every
$c\in C$, whence $e_B e_C a = e_B a\ne0$. Thus $e_C a\ne0$ for both radical factors
$C$ of the second direction, proving that $T$ is also pure for the second direction.
Moreover, $e_C:T^A\to T^C$ is nonzero and $D_\Pi(s)$-equivariant, so
Lemma~\ref{pure} shows that the label is unchanged as well.

Next, suppose $\Pi'\subset\Pi$ is a positive-dimensional subflat.
The label $N$ determines a label $N'\in\Irr(D_{\Pi'}(s))$ by
the inner factorization below. It satisfies
\begin{equation}\label{subflat}
 V_y^s(\Pi,N) = V_y^s(\Pi',N') \qquad (y\in\Pi').
\end{equation}
Indeed, perturb a generic direction for $\Pi'$ to a generic
direction for $\Pi$ without changing any strict root sign.
Then the new forward radical is the product of the
old forward radical with a forward radical inside $M_{\Pi'}$ (and similarly for the
opposite radical). As above, uniqueness in the open cell for
$\Pi'$ ensures that intersection with $G_{y,s+}$ respects these
products. Intersecting \eqref{iw} for the perturbed
direction with $M_{\Pi'}$ gives the inner factorization of
$D_{\Pi'}(s)$ with middle group $D_\Pi(s)$, and likewise at
each deeper level. We can therefore take invariants in two
stages. The outer fixed spaces, when both nonzero, are isomorphic
as $D_{\Pi'}(s)$-modules by Lemma~\ref{pure}, so we may test
both inner radicals on this same module. Thus an irreducible
$G_{y,s+}$-module is pure along $\Pi$ with label $N$ if and only if it is pure along
$\Pi'$ with a label $N'\in\Irr(D_{\Pi'}(s))$ that is itself pure for the inner
factorization in $D_{\Pi'}(s)$ with label $N$. Lemma~\ref{pure} inside the constant
group $D_{\Pi'}(s)$ supplies this $N'$ uniquely and proves \eqref{subflat}. In
particular, purity for a single direction $v$ automatically implies purity along the
entire linear span of the relatively open root face containing $v$.
These assertions also apply to $G_{y,t}$ for $t>0$. At each $y$
take $s<t$ sufficiently close to $t$ that $G_{y,t}=G_{y,s+}$.
The choice of $s$ may depend on $y$. The stationary groups
$M_\Pi\cap G_{y,t}$ and $M_{\Pi'}\cap G_{y,t}$, however, are
constant on $\Pi'$ by the root inequalities, so the same inner
factorization and the same correspondence of labels work throughout
$\Pi'$.

For later use, let $\mathcal{L}\subset\cA$ be a geodesic line with forward and
backward radicals $U$ and $B$. If a subspace of $V$ is $B\cap G_{y,s+}$-fixed and
is $N$-isotypic under $D_{\mathcal{L}}(s)$, then averaging it over
$U\cap G_{y,s+}$ lands inside $V_y^s(\mathcal{L},N)$. Indeed, projecting onto each
irreducible $G_{y,s+}$-summand of $V$ before applying $e_{U\cap G_{y,s+}}$ produces
a nonzero image only on pure summands of label $N$.

\section{Adapted cosheaves and purification}\label{selection}

Let $V$ be a smooth irreducible representation of $G$. We want to
pass from the fixed spaces $V^{G_{x,r+}}$ to smaller subspaces
without losing control of how they fit together over $\cB$.
There are two operations. At a fixed level we compare the space
on a cell with the space on a face. To lower the level we keep
certain irreducible summands of the spaces on the cells of
maximal dimension in the support. We first describe the data
that make this second operation possible.

\subsection{The cosheaf at one level}

We use the convention of Meyer--Solleveld
\cite[pp.~6--7, 10]{MS} on a subdivision $\Sigma$ of $\cB$.
As in \S\ref{filtration}, we use locally finite $G$-invariant
subdivisions given in each apartment by affine hyperplanes.
Write $\sigma\le\tau$ if $\sigma\subseteq\overline\tau$.
A \emph{$G$-equivariant cellular cosheaf $\cE$ of subspaces of $V$}
assigns to each cell $\sigma$ a subspace $E_\sigma\subseteq V$ with
\[
 E_\tau\subseteq E_\sigma\quad(\sigma\le\tau),
 \qquad E_{g\sigma}=gE_\sigma\quad(g\in G).
\]
The incidence maps are the inclusions $E_\tau\hookrightarrow E_\sigma$,
and transport is given by the action on $V$. Thus $\cE$ is a
subcosheaf of the constant cosheaf with value $V$. We write $E_x=E_\sigma$
for $x\in\sigma$ and call this space the \emph{costalk} at $x$.

For a family constant on cells, the incidence condition is equivalent
to $E_y\subseteq E_x$ for all $y$ sufficiently close to $x$.
Indeed, by local finiteness only cofaces of the cell of $x$ meet
a sufficiently small ball about $x$, and each meets every such ball.
Thus the support $S=\{x:E_x\ne0\}$ is a closed subcomplex.
When $S\ne\varnothing$, put $\ell=\dim S$. Its cells of dimension
$\ell$ will be called its \emph{top cells}.

\begin{defn}[Adapted cosheaf]\label{sel:stage}
Let $b\ge0$. A nonzero $G$-equivariant cellular cosheaf $\cE$
of subspaces of $V$ on a subdivision including the cuts at $0$
and $b$ is \emph{adapted to level $b$} if it satisfies the
following three conditions.
\begin{enumerate}[label=\textup{(\roman*)}]
\item \emph{Isotypicity.} Each $E_x$ is finite dimensional.
In the isotypic decomposition of $V$ for $G_{x,b+}$ we have
\[
 V=\bigoplus_{\rho\in\Irr(G_{x,b+})}V[\rho],
 \qquad E_x=\bigoplus_{\rho\in I_x} V[\rho]
\]
for a finite set $I_x$ of occurring classes. Here $V[\rho]$
is the sum of \emph{all} copies of $\rho$ in $V$. Let $p_x$ act
as the identity on the indicated summands and as zero on the rest.
\item \emph{Convexity.} For $x,z\in\cB$ and $y\in[x,z]$ we have
\begin{equation}\label{sel:convex}
                  p_zp_yp_x=p_zp_x.
\end{equation}
\item \emph{Propagation.} Suppose $\ell>0$. For every top cell
$\mathfrak c$, every $x\in\mathfrak c$ and every irreducible
$G_{x,b+}$-submodule $T\subseteq E_x$, there are an apartment
$\cA$ containing $\mathfrak c$ and a label $N$ along
$\Pi=\aff_{\cA}(\mathfrak c)$ such that
\begin{equation}\label{along}
 T\subseteq V_x^b(\Pi,N),\qquad
 V_w^b(\Pi,N)\subseteq E_w\quad(w\in\Pi).
\end{equation}
\end{enumerate}
\end{defn}

In \eqref{along} the label tells us which isotypic space to take
at every point of the flat. That space may be zero. In particular
we do not require the flat to lie in $S$.

We identify a cosheaf with its pullback to a finer subdivision,
assigning to each new cell the value on the old cell containing it.
This leaves the pointwise spaces and projectors unchanged. A new
top cell is contained in an old top cell of the same dimension,
and they have the same affine span in any apartment containing
the new cell. Indeed, such an apartment contains the whole original
Bruhat--Tits facet in which the old cell lies. Conversely, every
old top cell contains a new top cell of the same dimension.
Since $E_x$ and $G_{x,b+}$ are constant on the old cell, the
same apartment and label that give \eqref{along} for a given
$T$ at one point work throughout that cell. Thus whether $\cE$
is adapted to level $b$ is unchanged by refinement.

\subsection{Projections and restrictions}

Let $\cE$ be adapted to level $b$. The projections $p_x$ are
determined by $b$ and $\cE$. The following observation will be
useful when we change the level.

\begin{lem}\label{sel:central}
If $G_{y,b+}\subseteq K\subseteq G_{[y]}$ for a compact subgroup
$K$, then $p_y$ is central in $\End_K(V)$. In particular, $E_y$
is a sum of full $K$-isotypic spaces.
\end{lem}

\begin{proof}
Equivariance of the filtration and of $\cE$ gives
$p_{gy}=gp_yg^{-1}$, so $p_y$ commutes with $K$. Every
$K$-endomorphism preserves each $G_{y,b+}$-isotypic space,
hence commutes with $p_y$. A central idempotent acts by zero or
one on each full $K$-isotypic space, since it commutes with the
projections onto individual copies and the maps between them.
\end{proof}

In particular $E_x$ is a sum of full $G_{x,0+}$-isotypic spaces.
Write $p_\sigma=p_x$ for $x\in\sigma$. For $\sigma\le\tau$ we have
\begin{equation}\label{sel:faces}
              p_\sigma p_\tau=p_\tau p_\sigma=p_\tau.
\end{equation}
Indeed, choose $x\in\sigma$ and $y\in\tau$ near $x$. By
\eqref{sandwich}, $G_{x,b+}\subseteq G_{y,b+}$, so $p_\tau$
is a $G_{x,b+}$-endomorphism and commutes with $p_\sigma$.
The inclusion $E_\tau\subseteq E_\sigma$ gives the result.

Consequently the same spaces also give a cellular \emph{sheaf}.
For $\sigma\le\tau$ the two maps are
\[
 \underbrace{E_\tau\lhook\joinrel\longrightarrow E_\sigma}_{\text{cosheaf inclusion}}
 \qquad\text{and}\qquad
 \underbrace{E_\sigma\xrightarrow{\ p_\tau\ } E_\tau}_{\text{sheaf restriction}}.
\]
By \eqref{sel:faces} the restriction splits the inclusion and the
restrictions compose along chains of faces. This is the sheaf of
Weissman \cite[Definitions~3.4--3.5]{Wei}. His consistency relations
are \eqref{sel:faces} and \eqref{sel:convex}. With the cosheaf
inclusions, each purification is a subcosheaf on a common
subdivision (Theorem~\ref{sel:preserve}).

A useful geometric consequence of \eqref{sel:convex} is
\begin{equation}\label{sel:support}
             p_zp_x\ne0\quad\Longrightarrow\quad [x,z]\subseteq S .
\end{equation}
Indeed, a point outside $S$ has zero projector. Near an interior
point of a top cell $\mathfrak c$, the support agrees with
$\mathfrak c$. Thus a segment in $S$ starting there must start
in $\mathfrak c$. In any apartment $\cA$ containing $\mathfrak c$
and $z$ this gives
\begin{equation}\label{topspan}
 p_zp_{\mathfrak c}\ne0\ \text{ or }\ p_{\mathfrak c}p_z\ne0
 \quad\Longrightarrow\quad z\in\aff_{\cA}(\mathfrak c).
\end{equation}

\subsection{The initial cosheaf}

Put $b_0=r=\depth(V)$. We claim that the cosheaf $\cE_0$ of
fixed spaces is adapted to level $r$. Its costalks and projectors are
\[
              E_x(r)=V^{G_{x,r+}},\qquad p_x(r)=e_{G_{x,r+}} .
\]
The cosheaf inclusions follow from \eqref{sandwich}. The cosheaf is
nonzero by the definition of depth and its costalks are finite
dimensional by admissibility. Isotypicity and propagation hold
with the trivial representation and the trivial label. For
$x\ne z$ and $y\in[x,z]$, orient the segment from $x$ to $z$ in an apartment.
By \eqref{iw} the forward factor at $y$ is contained in the one
at $z$, the backward factor in the one at $x$, and the Levi factor
is constant. Thus $G_{y,r+}\subseteq G_{z,r+}G_{x,r+}$. For each
$g\in G_{y,r+}$ we have $p_z(r)g p_x(r)=p_z(r)p_x(r)$.
Averaging over $g$ gives \eqref{sel:convex}.

\subsection{Purification at a trial level}\label{sel:purification}

Let $\cE$ be adapted to level $b>0$ with $\ell=\dim S>0$. Write
$\cE(b)=\cE$, $E_x(b)=E_x$, $p_x(b)=p_x$ and $S(b)=S$. We call the cells
of this subdivision \emph{old}. For $0\le s<b$ we shall form
a new space $E_x(s)$ inside $E_x(b)$ by testing the costalks on
the old top cells incident to $x$. The group used in the test
is $G_{x,s+}$, even when $x$ is on the boundary of the cell.

Indeed, if $x\in\overline{\mathfrak c}$ and
$y\in\mathfrak c$ is sufficiently close to $x$, then
\begin{equation}\label{incident}
 G_{y,b+}\subseteq G_{x,b}\subseteq G_{x,s+}
             \subseteq G_{x,0+}\subseteq G_{y,0}
\end{equation}
by \eqref{sandwich} at $b$ and at $0$. By Lemma~\ref{sel:central},
$E_{\mathfrak c}(b)$ is a sum of full $G_{x,s+}$-isotypic spaces.

\begin{defn}[Purification {\cite[Definitions~6.3--6.4]{Wei}}]\label{sel:trial}
For $0\le s<b$ let $E_x(s)$ be the sum of the irreducible
$G_{x,s+}$-submodules $T$ of $V$ satisfying the following test.
There exist an old top cell $\mathfrak c$ with
$x\in\overline{\mathfrak c}$ and an apartment $\cA$ containing
$\mathfrak c$ such that
\begin{equation}\label{sel:test}
      T\subseteq E_{\mathfrak c}(b)
      \qquad\text{and}\qquad
      T\text{ is pure along }\aff_{\cA}(\mathfrak c).
\end{equation}
We say that $T$ \emph{contributes} via $\mathfrak c$ and $\cA$.
An empty sum is zero. Write $\cE(s)$ for the resulting family,
$S(s)$ for its support and $p_x(s)$ for its isotypic projector.
We call this operation \emph{purification} at $s$, or a \emph{trial}
at level $s$.
\end{defn}

The test depends only on the isomorphism class of $T$, by
\eqref{incident}. Hence $E_x(s)$ is a sum of full isotypic
spaces and \emph{every} irreducible submodule of $E_x(s)$
satisfies \eqref{sel:test}. For fixed $\mathfrak c,\cA$, take
the radicals $U,B$ of a generic direction in the indicated flat.
By Lemma~\ref{pure} the contribution of this pair is
\begin{equation}\label{sel:averages}
 \Span\bigl(G_{x,s+}\,e_{U\cap G_{x,s+}}\,e_{B\cap G_{x,s+}}\,
                   E_{\mathfrak c}(b)\bigr).
\end{equation}
Indeed the product of averages is nonzero on exactly the pure
summands, and its image in each generates that summand.

Refining the old subdivision leaves the test unchanged.
For each incident old top cell there is a refined cell of the
same dimension inside it whose closure contains $x$. Conversely
every incident refined top cell arises this way. The costalk,
the available apartments and the affine span are the same in
either description. When comparing two trials below $b$, we apply
\eqref{sel:test} to the \emph{same} cosheaf $\cE$ at level $b$.

\begin{thm}[Preservation under purification]\label{sel:preserve}
Let $\cE$ be adapted to level $b>0$ and suppose that its support
has positive dimension. For $0\le s<b$ the purification $\cE(s)$
is a $G$-equivariant subcosheaf of $\cE$ on the common refinement
obtained by adjoining the cuts at $s$. If $\cE(s)$ is nonzero,
it is adapted to level $s$.
\end{thm}

We follow \cite[\S\S6--9]{Wei}. First we prove the
cosheaf assertion, then propagation (Proposition~\ref{propagationprop})
and finally convexity (Proposition~\ref{segprop}).

By the old cosheaf inclusions $E_x(s)\subseteq E_x(b)$, so the
new spaces are finite dimensional. Equivariance follows from
\eqref{sel:test}. On each refined cell both $G_{x,s+}$ and the
list of incident old top cells are constant. Thus the spaces
and projectors are constant there.

\begin{lem}[Variation in the point and the level]\label{monotone}
For $(y,t)$ sufficiently close to $(x,s)$ with $0\le t<b$, we have
$E_y(t)\subseteq E_x(s)$. At a fixed point $x$ we have
$E_x(s)\subseteq E_x(t)$ whenever $0\le s\le t<b$.
\end{lem}

\begin{proof}
For $y$ near $x$, every old top cell incident to $y$ is incident
to $x$. By \eqref{sandwich},
$G_{x,s+}\subseteq G_{y,t+}\subseteq G_{x,0}$. Let $T$ contribute
at $(y,t)$ via $\mathfrak c,\cA$. Since $x,y\in\overline{\mathfrak c}$,
the groups at both points factor with respect to the same
opposite parabolics. Lemma~\ref{restr} gives a pure
$G_{x,s+}$-summand of $T$ along the same flat. It belongs to
$E_x(s)$ and generates $T$ under $G_{y,t+}$. This group preserves
$E_x(s)$ by equivariance, so $T\subseteq E_x(s)$.

For $s\le t<b$ restrict a summand contributing at $(x,s)$
to $G_{x,t+}\subseteq G_{x,s+}$ instead. A pure constituent
belongs to $E_x(t)$, which is stable under $G_{x,s+}$, giving
the second assertion.
\end{proof}

Taking $t=s$ proves the cosheaf inclusions. In particular the
face identities \eqref{sel:faces} hold for the new projectors,
since their proof used only equivariance, isotypicity and these
inclusions.

\subsection{Propagation from an incident cell}\label{propagation}

At level $b$, \eqref{along} propagates a label along the
affine span of $\mathfrak c$ in one apartment. A trial at level $s$
can use any apartment containing $\mathfrak c$. We first show that
propagation holds in every such apartment in which the old
summand is pure along that span. We then pass from an interior
point of $\mathfrak c$ to an arbitrary point of its closure in
Proposition~\ref{propagationprop}.

\begin{lem}\label{change}
Suppose an irreducible $G_{x,b+}$-submodule $T\subset E_x(b)$ at an interior point
$x$ of an old top cell $\mathfrak{c}$ satisfies \eqref{along} in some apartment. If
$T$ is also pure along the affine span $\Pi=\aff_{\cA}(\mathfrak{c})$ in a second
apartment $\cA$ containing $\mathfrak{c}$, then \eqref{along} holds in $\cA$ as
well, with the label of $T$ along $\Pi$.
\end{lem}

\begin{proof}
Let $\cA_0$ be an apartment furnishing \eqref{along} for $T$, and choose
$g\in G_{x,0}$ fixing $\mathfrak{c}$ pointwise and carrying $\cA$ onto $\cA_0$.
Picking a generic direction in $\vec\Pi$, the element $g$ fixes its germ at $x$, so
by \eqref{germfact} we may factor $g=umv$ with $u\in U\cap G_{x,0}$,
$m\in M\cap G_{x,0}$, and $v\in B\cap G_{x,0+}$. Setting
\[
 h = gm^{-1} = uv',\qquad v' = mvm^{-1}\in B\cap G_{x,0+},
\]
we observe that $m$ fixes $\Pi$ pointwise and preserves the parabolic groups
attached to the generic direction, so $h$ transports $\Pi$ and its direction groups
to those in $\cA_0$ (even though $h\cA$ need not equal $\cA_0$). Consequently, the
conjugate module $T_0=h^{-1}T$ enjoys the transported propagation property along $\Pi$.

Now compare the two representations $T$ and $T_0$ via the intermediate module
$u^{-1}T=v'T_0$. Since $G_{x,b+}$ is normal in $G_{x,0}$, the element
$u\in U\cap G_{x,0}$ normalizes $U\cap G_{x,b+}$ and satisfies
$[u,M\cap G_{x,b+}]\subset U\cap G_{x,b+}$, so $(u^{-1}T)^{U\cap G_{x,b+}}$ carries
the label of $T$. Symmetrically, $v'\in B\cap G_{x,0+}$ ensures that
$(v'T_0)^{B\cap G_{x,b+}}$ carries the label of $T_0$. By Lemma~\ref{pure}, the two
labels agree, whence $T_0\simeq T$ as $G_{x,b+}$-modules. Since the conjugation
identifying the stationary Levi subgroups $D_\Pi(b)$ is uniform along $\Pi$, the
propagation property \eqref{along} transfers to $\cA$.
\end{proof}

\begin{prop}\label{propagationprop}
If an irreducible $G_{x,s+}$-summand contributes to the trial $E_x(s)$ via an old
top cell $\mathfrak{c}$, a flat $\Pi=\aff_{\cA}(\mathfrak{c})$, and a label $N$, then
\begin{equation}\label{propagate}
 V_z^s(\Pi,N)\subset E_z(s)\qquad\text{for all }z\in\Pi.
\end{equation}
In particular, the trial satisfies propagation whenever its support has positive dimension.
\end{prop}

\begin{proof}
Choose an irreducible constituent $N_0$ of $N|_{D_\Pi(b)}$ and take a point
$y\in\mathfrak{c}$ close enough to $x$ that \eqref{incident} holds. Applying
Lemma~\ref{restr} to the inclusion $G_{y,b+}\subset G_{x,s+}$ produces a pure
$G_{y,b+}$-summand of label $N_0$ inside $E_{\mathfrak{c}}$. By propagation at level $b$ and Lemma~\ref{change}, it follows that
$V_w^b(\Pi,N_0)\subset E_w(b)$ for every $w\in\Pi$.

Now let $z\in\Pi$ be arbitrary. Because $\Pi$ is cut out inside $\cA$ by a (possibly
empty) subset of the old hyperplanes, there exists an old cell
$\mathfrak{c}'\subset\Pi$ of dimension $\ell$ whose closure contains $z$. Take
$w\in\mathfrak{c}'$ near $z$ so that $G_{w,b+}\subset G_{z,s+}\subset G_{w,0}$. By
Lemma~\ref{restr}, any irreducible summand of $V_z^s(\Pi,N)$ contains an irreducible
$G_{w,b+}$-summand of label $N_0$, which must lie in $E_w(b)=E_{\mathfrak{c}'}(b)$.
Since $G_{z,s+}\subset G_{w,0}$ stabilizes $E_{\mathfrak{c}'}(b)$, the entire
$G_{z,s+}$-summand lies in $E_{\mathfrak{c}'}(b)$. Whenever $V_z^s(\Pi,N)\ne0$, this
forces $E_{\mathfrak{c}'}(b)\ne0$, making $\mathfrak{c}'$ an old top cell. The summand
therefore contributes to $E_z(s)$ via $\mathfrak{c}'$ and $\cA$,
proving \eqref{propagate}.

The new support may have smaller dimension than the old one.
Suppose $\mathfrak d$ is a top cell of $S(s)$ of
positive dimension and $x\in\mathfrak d$. Each irreducible
$G_{x,s+}$-submodule of $E_x(s)$ contributes via some
$\mathfrak c,\cA$ as above. Since $\mathfrak d$ is a cell of
the refinement and $x\in\overline{\mathfrak c}$, we have
$\mathfrak d\subseteq\overline{\mathfrak c}$. Apply \eqref{subflat}
to $\aff_{\cA}(\mathfrak d)\subseteq\Pi$ in \eqref{propagate}
to obtain \eqref{along} at level $s$.
\end{proof}

\section{Convexity of the purified cosheaf}\label{segment}

To prove \eqref{sel:convex} it suffices to compare the projections
at the two ends of a segment with the projection just after its
initial point. The part of the initial costalk killed by this
first projection must be killed at the other end as well.

\subsection{The first cell}

For $x\ne z$ write $\sigma(x,z)$ for the open cell containing
the points of $(x,z]$ sufficiently close to $x$.

\begin{lem}[{\cite[Lemma~3.7]{Wei}}]\label{sel:firstcell}
For a system of idempotents satisfying \eqref{sel:faces},
convexity is equivalent to
\begin{equation}\label{sel:firstidentity}
         p_zp_x=p_zp_{\sigma(x,z)}\qquad(x\ne z).
\end{equation}
\end{lem}

\begin{proof}
For $y$ just after $x$ the face identities give $p_yp_x=p_y$,
so convexity implies \eqref{sel:firstidentity}. Conversely let
$y\in(x,z]$. Subdivide $[x,y]$ at points
$x=x_0,\ldots,x_m=y$ so that each $(x_i,x_{i+1})$ lies in
a single cell $\sigma_i$. For both $w=y$ and $w=z$ we have
\[
 p_wp_{x_i}=p_wp_{\sigma_i}=p_wp_{x_{i+1}}p_{\sigma_i}.
\]
Here $\sigma_i$ is the first cell towards $w$ and $x_{i+1}$ is
in its closure. Putting $P=p_{\sigma_{m-1}}\cdots p_{\sigma_0}$
and iterating gives $p_yp_x=p_yP$ and
$p_zp_x=p_zp_yP=p_zp_yp_x$.
\end{proof}

\subsection{Continuing a segment along a contributing flat}

The difficulty is that a flat contributing at $x$ need not
contain the segment $[x,y]$ on which we wish to compare
projections. A nonzero product of the old projections allows us to
continue the segment \emph{backwards} into that flat. This
gives a label on a line whose forward ray we may prescribe.

\begin{lem}\label{op:move}
At a trial $0\le s<b$, let $T$ be an irreducible
$G_{x,s+}$-submodule contributing to $E_x(s)$ via an old top cell
$\mathfrak{c}$ and an apartment $\cA$. Put
$\Pi=\aff_{\cA}(\mathfrak{c})$. Suppose $y\ne x$ satisfies
\[
 p_y(b)p_{\mathfrak c}(b)\ne0\quad\text{or}\quad
 p_{\mathfrak c}(b)p_y(b)\ne0 ,
\]
and prescribe any geodesic ray extending $[x,y]$.
Then there exists a backward ray in $\Pi$ continuing this forward ray to a geodesic
line $\mathcal{L}$. Writing $U,M,B$ for the parabolic groups of this oriented line
and putting $H=G_{x,s+}$, there is an irreducible $M_H$-module $N$ such that
\[
 T^{B_H}\simeq N\qquad\text{and}\qquad V_z^s(\mathcal{L},N)\subset E_z(s)\quad\text{for all }z\in\mathcal{L}.
\]
If, moreover, $T^{U_H}\ne0$, then $T$ is pure along a flat $\Pi'$ of dimension
$\dim\Pi$ containing $\mathcal{L}$ in an apartment through $\mathcal{L}$.
\end{lem}

\begin{proof}
Choose an apartment $\cA_1$ containing $\mathfrak{c}$ and $y$. For any interior
point $w\in\mathfrak{c}$, the localization property \eqref{topspan} forces
$y\in\aff_{\cA_1}(\mathfrak{c})$. Identify $\cA_1$ with $\cA$ via an isometry fixing
$\mathfrak{c}$ pointwise, and let $y'\in\Pi$ denote the image of $y$. Define
$q=2x-y'\in\Pi$. For sufficiently small $\delta>0$, contracting $y$ and $y'$ toward
$w$ by the factor $\delta$ yields the same point inside $\mathfrak{c}$. Applying the
$\mathrm{CAT}(0)$ convexity inequality to the contractions of $q$ and $y$ toward $w$
gives
\[
 2\delta\,d(x,y) = \delta\,d(q,y') \le \delta\,d(q,y),
\]
and the reverse inequality holds by the triangle inequality. Thus
$d(q,y)=d(q,x)+d(x,y)$, so concatenating the backward ray from $x$ through $q$ with
the prescribed forward ray through $y$ produces a local geodesic, hence a geodesic
line $\mathcal{L}$ in the $\mathrm{CAT}(0)$ space $\cB$. Because the apartments
through $x$ are parametrized by the compact group $G_{x,0}$ acting on a fixed
apartment, and the condition of containing the centered segments of length $2n$
along $\mathcal{L}$ defines a nested sequence of nonempty closed subsets of
$G_{x,0}$, their intersection is nonempty, showing that $\mathcal{L}$ lies in an
apartment $\cA'$.

The apartments $\cA$ and $\cA'$ share the backward ray of $\mathcal{L}$.
By the last paragraph of \S\ref{purity} a transporter from $\cA'$
to $\cA$ fixing this ray has the form $hm$, with
$h\in B\cap G_{x,0}$ and $m\in M\cap G_{x,0}$. The element $m$
fixes the whole line and normalizes $U,M,B$. Replacing $\cA'$
by $m\cA'$ therefore leaves the three groups unchanged and gives
$\cA=h\cA'$. Since $h$ fixes the
backward ray pointwise, the flat $\Pi'=h^{-1}\Pi$ in $\cA'$
contains this ray and hence its affine span $\mathcal{L}$.
Now $T_0=h^{-1}T$ is pure along $\Pi'$, hence pure along
$\mathcal{L}$ by \eqref{subflat}. Letting $N$ denote the line label of $T_0$,
transporting \eqref{propagate} by $h^{-1}$ and restricting to
$\mathcal{L}\subset\Pi'$ via \eqref{subflat} yields
$V_z^s(\mathcal{L},N)\subset E_z(s)$ for all $z\in\mathcal{L}$.

Because $h\in B\cap G_{x,0}$ normalizes $B_H$ and satisfies $[h,M_H]\subset B_H$,
the map $a\mapsto h^{-1}a$ is an $M_H$-isomorphism from $T^{B_H}$ onto
$T_0^{B_H}\simeq N$. Finally, if $T^{U_H}\ne0$, then $T$ and $T_0$ are both pure for
$\mathcal{L}$ with the same label $N$, so Lemma~\ref{pure} gives $T\simeq T_0$ as
$H$-modules, showing that $T$ itself is pure along $\Pi'$.
\end{proof}

\subsection{Proof of convexity}

\begin{prop}\label{segprop}
For every trial $0\le s<b$ and all $x,z\in\cB$ we have
\[
             p_z(s)p_y(s)p_x(s)=p_z(s)p_x(s)
                       \qquad(y\in[x,z]).
\]
\end{prop}

\begin{proof}
Write $q_w=p_w(s)$. If convexity fails, Lemma~\ref{sel:firstcell}
gives distinct $x,z$ with $q_z(q_x-q_\sigma)\ne0$, where
$\sigma=\sigma(x,z)$ in the refined subdivision. By
\eqref{sel:faces}, $q_x-q_\sigma$ projects onto
$E_x(s)\cap\ker q_\sigma$. This space is stable under
$G_{x,s+}$, since $G_{x,s+}\subseteq G_{x,0+}$ fixes a neighborhood
of $x$ and hence commutes with $q_\sigma$ by equivariance.
Choose an irreducible $G_{x,s+}$-summand
\[
       T\subseteq E_x(s)\cap\ker q_\sigma,\qquad q_zT\ne0 .
\]
Decompose $E_z(s)$ into irreducible $G_{z,s+}$-summands.
Choose one, say $T'$, for which the composite
\[
      c:V\xrightarrow{q_z}E_z(s)\longrightarrow T'
\]
is nonzero on $T$. The second arrow is projection along the
other summands. Thus $c$ is $G_{z,s+}$-equivariant.

Let $\tau,\nu$ be old top cells contributing to $T,T'$,
respectively. Write $p_w=p_w(b)$. By \eqref{incident} and
Lemma~\ref{sel:central}, $p_\nu$ commutes with $c$, viewed as
an endomorphism of $V$. Since $T'\subseteq E_\nu(b)$, we have
$c p_\nu=p_\nu c=c$. Hence $p_\nu T\ne0$, and
$p_\nu p_\tau\ne0$ since $T\subseteq E_\tau(b)$. The face
identities give $p_\nu p_x\ne0$ and $p_zp_\tau\ne0$.
We can therefore continue the segment at both ends.

First apply Lemma~\ref{op:move} to $T'$ at $z$ towards $x$,
using any ray extending $[z,x]$. Keep the backward ray thus
obtained beyond $z$. Now apply the lemma to $T$ at $x$ with the
forward ray consisting of $[x,z]$ followed by this continuation.
Orient the resulting line $\cL$ from $x$ to $z$, and write
\[
 U_w=U\cap G_{w,s+},\qquad M_w=M\cap G_{w,s+},\qquad
 B_w=B\cap G_{w,s+}\quad(w\in\cL).
\]
The radical of the full ray beyond $z$ is independent of its
apartment (\S\ref{purity}). Thus the backward fixed space given
by the first application is $(T')^{U_z}\ne0$. The second gives
a label $N$ with
\[
 T^{B_x}\simeq N,\qquad V_w^s(\cL,N)\subseteq E_w(s)\quad(w\in\cL).
\]

By \eqref{iw}, $T=\Span(U_x T^{B_x})$. Since $c$ commutes
with $U_x\subseteq U_z$ and $cT\ne0$, some $a\in T^{B_x}$
satisfies $ca\ne0$. Now $B_z\subseteq B_x$, so $ca$ is a
nonzero vector of $(T')^{B_z}$. Together with $(T')^{U_z}\ne0$
this proves purity of $T'$ on the line. Lemma~\ref{pure} gives
\[
                         e_{U_z}ca\ne0 .
\]

Choose $y\in(x,z)$ in the first cell $\sigma$. The space
$T^{B_x}$ affords $N$ under $M_y=M_x$ and is fixed by
$B_y\subseteq B_x$. The averaging assertion of
\S\ref{line:average} gives
\[
 e_{U_y}a\in V_y^s(\cL,N)\subseteq E_y(s).
\]
But $q_y=q_\sigma$ kills $a$ and commutes with $e_{U_y}$, so
$e_{U_y}a=q_ye_{U_y}a=0$. Since $U_y\subseteq U_z$, we obtain
the contradiction
\[
                e_{U_z}ca=c\,e_{U_z}e_{U_y}a=0 .
\]
\end{proof}

This completes the proof of Theorem~\ref{sel:preserve}.

\section{The critical level and iteration}\label{minimum}

We can now decide which of the purifications to retain. By
Lemma~\ref{monotone} they increase with the trial level. The
next result singles out the smallest nonzero one and explains
why the procedure terminates.

\begin{prop}\label{minimumprop}
Let $\cE$ be adapted to level $b>0$ with $\ell=\dim S>0$. The
set of trial levels $s\in[0,b)$ with $S(s)\ne\varnothing$ has a
least element $s_*$.
For every $t$ with $s_*<t<b$, one has $\dim S(t)=\ell$, whereas if $s_*>0$, then
$\dim S(s_*)<\ell$.
\end{prop}

\begin{proof}
First consider $s\in(0,b]$ such that $S(s)$ contains an open
$\ell$-cell, with the convention $\cE(b)=\cE$. That cell lies in some old top cell
$\mathfrak{c}$. Choosing a point $x$ of this open $\ell$-cell, we find an
apartment and a generic direction along its span for which
\[
 e_{U\cap G_{x,s+}} e_{B\cap G_{x,s+}} E_{\mathfrak{c}} \ne 0;
\]
at $s=b$ this follows from \eqref{along}, while for $s<b$ the only old top cell
incident to $x$ is $\mathfrak{c}$, so it follows directly from the definition of the
trial. Moving slightly from $x$ in either direction stays in the same refined
cell. Thus $G_{x+\epsilon v,s+}=G_{x,s+}=G_{x-\epsilon v,s+}$ for
a generic vector $v$ as above and small $\epsilon>0$. Intersecting
the first equality with $U$ and the second with $B$, we obtain
from \eqref{first}
\[
 U\cap G_{x,s}=U\cap G_{x,s+},\qquad
 B\cap G_{x,s}=B\cap G_{x,s+}.
\]
For $t<s$ close to $s$ we have $G_{x,t+}=G_{x,s}$. Hence the same product of
averages is nonzero on $E_{\mathfrak c}$ at $t$, so
\eqref{sel:averages} gives $E_x(t)\ne0$. Applying this at $s=b$
proves that nonempty trials exist below $b$.

By Lemma~\ref{monotone}, the set of pairs $(y,t)$ in $\mathcal{Q}\times[0,b)$ with
$E_y(t)\ne0$ (for a closed alcove $\mathcal{Q}$) is relatively closed. By
compactness of $\mathcal{Q}$ and $G$-equivariance, its projection to $[0,b)$ is
closed and contains all nonempty trial levels, so it attains a minimum $s_*$. The
preceding paragraph shows that if $s_*>0$, the support $S(s_*)$ cannot contain an
$\ell$-cell, so $\dim S(s_*)<\ell$.

Finally, pick a point $x\in S(s_*)$ receiving a contribution from an old top cell
$\mathfrak{c}$. For any $t\in(s_*,b)$ and any $y\in\mathfrak{c}$ close to $x$, we
have $G_{y,t+}\subset G_{x,t}\subset G_{x,s_*+}$ by \eqref{sandwich}.
Lemma~\ref{restr} then yields a pure $G_{y,t+}$-summand inside $E_{\mathfrak{c}}$
along the same affine span, so a relatively open subset of $\mathfrak{c}$ lies in
$S(t)$. Since $S(t)\subset S(b)$, we conclude that $\dim S(t)=\ell$.
\end{proof}

\subsection{The numerical invariants of an irreducible representation}\label{sel:retained}

\begin{proof}[Proof of Theorem~\ref{sel:sequence}\textup{(i), (ii)}]
Start with $b_0=\depth(V)$ and the cosheaf $\cE_0$ of fixed
spaces at $b_0$. Given $(b_i,\cE_i)$, put $S_i=\Supp\cE_i$ and
$\ell_i=\dim S_i$. Stop if $b_i=0$ or $\ell_i=0$. Otherwise
write $\cE(s)$ for the purification of $\cE_i$ at $0\le s<b_i$
and put
\begin{equation}\label{sel:recursion}
 b_{i+1}=\min\{0\le s<b_i:\cE(s)\ne0\},\qquad
 \cE_{i+1}=\cE(b_{i+1}).
\end{equation}
The minimum exists by Proposition~\ref{minimumprop}. By
Theorem~\ref{sel:preserve}, $\cE_{i+1}$ is adapted to level
$b_{i+1}$ and is a subcosheaf of $\cE_i$ on a common refinement.
Every step to a positive level lowers the dimension.
A step to zero starts with positive dimension and is final.
Thus the last index $n$ satisfies $n\le\ell_0\le\dim\cB$.

An isomorphism $V\to V'$ identifies the initial fixed spaces.
At each trial it identifies all summands passing \eqref{sel:test},
since it respects the action of both radical factors. We take
the sum over all incident top cells and all apartments, and
refinement does not change the test. The nonempty trials therefore
occur at the same levels for $V$ and $V'$. Taking the minimum
proves the assertions by induction.
\end{proof}

The same proof applies to twisting by a character trivial on
compact subgroups. Under the identification of the underlying
vector spaces the costalks are unchanged, while transport by
$g$ is multiplied by the value of the character at $g$. In
particular the list $(b_i,\ell_i)_{0\le i\le n}$ is unchanged
by unramified twists and is independent of the normalization
in \S\ref{tests}.

\subsection{The cosheaf at an arbitrary level}\label{sel:alllevels}

Two irreducible representations need not have the same retained
levels. To compare their cosheaves, for example on taking an
external tensor product, we specify a cosheaf $\cE_V(s)$ for
every real $s\ge0$. Write $E_{V,x}(s)$ for its costalk at $x$.
\begin{enumerate}[label=\textup{(\roman*)}]
\item For $s\ge b_0$ take $E_{V,x}(s)=V^{G_{x,s+}}$.
\item For $b_{i+1}\le s<b_i$ take the trial at $s$ from
$(b_i,\cE_i)$.
\item For $0\le s<b_n$ keep $\cE_V(s)=\cE_n$.
\end{enumerate}
Thus $\cE_V(b_i)=\cE_i$ and $E_{V,x}(0)=\Endsp_x(V)$, even
when the construction stops at positive level. In \textup{(ii)}
the starting cosheaf matters. Below $b_{i+1}$ any trial from
$\cE_i$ would give zero. In \textup{(iii)} the support is discrete,
so there is no further test. These conventions add no retained levels.

The cosheaves increase with $s$ by Lemma~\ref{monotone} and
the inclusions at each step. For every $s\ge0$, $\cE_V(s)$ is
adapted to level $s$. In \textup{(i)} we use the argument for the
initial cosheaf and in \textup{(ii)} we apply
Theorem~\ref{sel:preserve}.

Case \textup{(iii)} illustrates how one cosheaf can be adapted to
several levels. If $b_n>0$, the terminal cosheaf $\cE_n$ is adapted
to every level $0\le s\le b_n$. Indeed, after adjoining the cuts
at $s$, Lemma~\ref{sel:central} with $K=G_{x,s+}$ gives isotypicity
with the same projector, since $G_{x,b_n+}\subseteq G_{x,s+}$.
Thus convexity is unchanged, and propagation is vacuous because
$\ell_n=0$.

We omit $V$ when it is understood and write $p_x(s)$ for the
projector. Each $E_x(s)$ is a sum of full $G_{x,0+}$-isotypic
spaces. In particular
$p_x(s)$ acts on each such space by zero or one.

Put $S_V(s)=\Supp\cE_V(s)$ and $D_V(s)=\dim S_V(s)$. Then
\begin{equation}\label{sel:dimensions}
 D_V(s)=
 \begin{cases}
  \dim\cB & s>b_0,\\
  \ell_i & b_{i+1}<s\le b_i\quad(0\le i<n),\\
  \ell_n & 0\le s\le b_n .
 \end{cases}
\end{equation}
Indeed, if $s>b_0$, choose $x\in S_0$. For $y$ near $x$ we have
$G_{y,s+}\subseteq G_{x,s}\subseteq G_{x,b_0+}$ by
\eqref{sandwich}, so $S_V(s)$ contains a neighborhood of $x$.
The middle line is Proposition~\ref{minimumprop} and the last
is the stopping convention.

Conversely, the depth and the function $D_V$ recover all the
pairs $(b_i,\ell_i)$. Start with $b_0=\depth(V)$. The retained
levels in $(0,b_0)$ are exactly the $s$ in this interval with
\begin{equation}\label{sel:drops}
                       D_V(s)<D_V(s+),
\end{equation}
where $D_V(s+)$ denotes the value just above $s$. Take these
levels in decreasing order. If the last level so obtained,
including $b_0$, is positive and has positive support dimension,
append zero, even if the dimension does not drop there.
At every retained level $b_i$ read off $\ell_i=D_V(b_i)$.
In particular, the initial depth has to be specified separately
when $\ell_0=\dim\cB$.

\subsection{One subdivision for the entire construction}\label{sel:grid}

The use of real trial levels makes it easy to locate the minimum
and to study intermediate spaces. For the construction itself
one can fix both the allowable levels and the subdivision in advance.

Recall the $e$-subdivision of Dat--Fintzen \cite[\S2.7.3]{DF}.
In each apartment one divides the interval between consecutive
parallel walls into $e$ equal parts by parallel hyperplanes,
in every wall direction. The resulting $e$-facets give a
$G$-invariant polysimplicial subdivision of $\cB$. We use only
this geometric construction. No tameness hypothesis is needed.

\begin{prop}\label{sel:uniform}
There are positive integers $m$ and $e_0$, depending only on
$\bG$ over $F$, with the following properties for every smooth
irreducible $V$.
\begin{enumerate}[label=\textup{(\roman*)}]
\item All retained levels, including $\depth(V)$, belong to
$m^{-1}\Z$. Restricting the search for each minimum to these
multiples of $1/m$ gives the same canonical sequence.
\item For every multiple $e$ of $e_0$, the initial cosheaf and
all purifications of the retained cosheaves at trial levels
$s\in m^{-1}\Z$ can be formed on the same $e$-subdivision of $\cB$.
\end{enumerate}
\end{prop}

\begin{proof}
Fix a closed alcove $\mathcal Q$ in an apartment $\cA$ and
put $d=\dim\cA$. We first record the rationality needed in
the proof. In suitable affine coordinates on $\cA$, the
restricted affine roots have the form
\[
             \psi(x)=a(x)+c,\qquad c\in h^{-1}\Z,
\]
where $a$ ranges over a finite set of integral linear forms
(possibly including zero) and $h$ is a fixed positive integer.
We may take the torus jumps in $h^{-1}\Z$ as well.

Indeed, choose a Frobenius-stable apartment over $F'$ with
fixed apartment $\cA$
\cite[Propositions~2.3, 2.10 and \S2.13]{Pra}. Relative to a
special origin upstairs, the constants of the affine roots
lie in a common rational lattice by
\cite[\S2.3, (2)--(4)]{FMP}. The torus assertion follows by
taking valuations in a finite splitting field. Frobenius is
rational affine since it permutes the affine roots and their
gradients span the dual of the reduced apartment. Its fixed
space therefore has a rational origin and basis. Restricting
the roots and clearing the finitely many denominators of their
gradients gives the assertion. By unramified descent the facets downstairs are obtained
by intersecting the facets upstairs with the fixed apartment
\cite[\S3.2 and Theorem~3.8]{Pra}. Thus the walls downstairs
are precisely the proper hyperplane intersections with walls
upstairs, as in \cite[\S2.7.3, proof of the lemma]{DF}.

\smallskip
\noindent\emph{Heights of vertices.}
First construct the canonical sequence using only the cuts
at zero and at the levels already retained. For an integer $R>r$, subdivide
$\mathcal Q\times[0,R]$, with coordinates $(x,t)$, by
\[
      t=\psi(x),\qquad t=u\quad(u\text{ a torus jump}).
\]
Include the boundary faces of the product. This is a finite
arrangement, and $G_{x,t+}$ is constant on each relatively
open cell. Thus the condition $V^{G_{x,t+}}\ne0$ is constant
there. By equivariance we can realize the minimum $r$ in this
product. The open cell containing a minimizing pair must have
constant height, since otherwise one could decrease $t$ within
that cell. Hence $r$ is the height of a vertex of its closure.

At step $i$ include also the vertical cuts $\psi(x)=0$ and
$\psi(x)=b_j$ for $0\le j\le i$ with nonzero gradient, and
the horizontal cut $t=b_i$.
On a relatively open cell with $t<b_i$, the old cell of $x$
is fixed, so the incident old top cells, their costalks and the
apartments in \eqref{sel:test} are fixed. Since $G_{x,t+}$ is
also fixed, and the radicals in \eqref{sel:averages} depend
only on the flat and a generic direction in it, the test is
constant. The same argument shows that
$b_{i+1}$ is a vertex height.

The coefficient rows of these equations in $(x,t)$ are
of the forms $(a,-1)$, $(a,0)$ and $(0,1)$, up to sign. They belong to a
finite set of integral rows independent of $R$, $V$ and the
preceding levels. Let $D$ be the least common
multiple of the absolute values of the nonzero determinants of
$d+1$ such rows. If the right hand sides belong to $L^{-1}\Z$,
Cramer's rule puts every vertex height in $(LD)^{-1}\Z$.
Starting with $L=h$ and including each new height among the
constants at the next step gives
\[
          b_i\in (hD^{i+1})^{-1}\Z .
\]
Since $i\le d$, we may take $m=hD^{d+1}$. The unrestricted
minima thus remain minima on the indicated discrete set.

\smallskip
\noindent\emph{The common subdivision.}
For each nonzero gradient $a$, let $\delta_a$ be the positive
difference between the values of $a$ on two consecutive walls
parallel to $\ker a$. It is rational by the preceding description
and independent of the pair of walls. Indeed, reflection in
any wall exchanges its two nearest parallel neighbors. For any restricted
affine root $\psi$ of gradient $a$, the hyperplane $\psi=0$ is
one of these walls. The parallel $e$-walls therefore have equations
$\psi=j\delta_a/e$ for $j\in\Z$. Choose $e_0$ so that
$e_0/(m\delta_a)\in\Z$ for every $a\ne0$. If $e_0\mid e$, every
cut $\psi=t$ with $t\in m^{-1}\Z$ is an $e$-wall. Apartment
conjugacy and invariance of \eqref{sel:test} under refinement
prove \textup{(ii)}.
\end{proof}

For a fixed $V$ the construction therefore uses only finitely
many trial levels in $[0,r]$. For the study of a trial at an
arbitrary real $s$, as in \S\ref{op:refined}, we still allow
the additional cuts at $s$. In positive rank these moving
cuts cannot all belong to a single locally finite subdivision.

\begin{rem}\label{sel:vertices}
For fixed $b$, a cosheaf adapted to level $b$ on the $e$-subdivision
is determined by its costalks at the $e$-vertices. In fact, if $x,z$ lie in the
closure of a common cell and $y\in(x,z)$, then the cell of $y$
has those of $x$ and $z$ as faces of its closure. Hence
\eqref{sel:faces} and \eqref{sel:convex} give
\[
                 p_zp_x=p_zp_yp_x=p_y=p_xp_z .
\]
Apply this identity successively to the barycenter of the first
$i$ vertices of $\overline\sigma$ and the next vertex. The final
barycenter lies in $\sigma$. Thus
\[
    p_\sigma=\prod_{v\text{ vertex of }\overline\sigma}p_v,
    \qquad E_\sigma=\bigcap_{v\text{ vertex of }\overline\sigma}E_v .
\]
The factors commute pairwise by the same identity.

The vertex projections also satisfy the consistency relation
of \cite[Definition~2.1]{MS} with the combinatorial hull of
the subdivision as in \cite[\S\S2.7.4--2.7.5]{DF}. Indeed, in
an apartment containing distinct $e$-vertices $x,z$, let $w$
be a vertex in all closed $e$-half-apartments containing $x,z$,
adjacent to $x$ in the sense that they lie in a common closed
$e$-facet. Then $w$ belongs to the closure of $\sigma(x,z)$.
For walls through $x$ this follows from the hull condition,
and for the other walls from adjacency. Hence
\[
 p_zp_wp_x=p_zp_xp_w=p_zp_{\sigma(x,z)}p_w
           =p_zp_{\sigma(x,z)}=p_zp_x
\]
by \eqref{sel:firstidentity} and \eqref{sel:faces}. For the
reversed identity use $p_xp_z=p_{\sigma(x,z)}p_z$, obtained
by applying \eqref{sel:convex} from $z$ to $x$ at a point just
before $x$. Indeed, writing $\sigma=\sigma(x,z)$, we get
$p_xp_wp_z=p_wp_xp_z=p_wp_\sigma p_z=p_\sigma p_z=p_xp_z$.
\end{rem}

In particular one can perform each trial of
Proposition~\ref{sel:uniform} at the $e$-vertices in a closed
alcove and recover all costalks by equivariance and intersection.
Even the sum over apartments in \eqref{sel:test} reduces to a
finite sum. For an incident top cell $\mathfrak c$, fix
$y\in\mathfrak c$. The compact group $G_{y,0}$ fixes
$\overline{\mathfrak c}$ pointwise and is transitive on the
apartments containing $\mathfrak c$. Hence all contributions for
this cell are translates of one inside $E_{\mathfrak c}(b)$.
The action on this finite-dimensional smooth space has finite
image.

\section{Crossing a panel at level zero and the terminal orbit}\label{panel}

If the terminal support has positive dimension, the last
level must be zero. We will use a ray in
a flat spanned by a top cell to produce a nonzero Jacquet module
for a proper parabolic. This is the remaining implication in
Theorem~\ref{sel:sequence} that uses the geometry of the building.

\subsection{The panel-crossing lemma}

Assume $b=0$ and $\ell>0$, and choose a top cell $\mathfrak{c}$, an apartment $\cA$,
and a label $N$ as in \eqref{along} for some irreducible summand at
a point of $\mathfrak c$. Put $\Pi=\aff_{\cA}(\mathfrak c)$ and
$V_y=V_y^0(\Pi,N)\subseteq E_y$ for $y\in\Pi$. Then
$V_y\ne0$ on $\mathfrak{c}$, and $V_y$ is constant on each open cell of the
subdivided flat $\Pi$. Within $\Pi$, we
call a cell of codimension one a \emph{panel}.

\begin{lem}\label{cross}
Let $x\in\Pi$ be an interior point of a panel and let $d\in\vec\Pi$ be a direction
transverse to the panel. For $y_\pm=x\pm\epsilon d$ ($0<\epsilon\ll1$), write
$V_\pm=V_{y_\pm}$ and $H_\pm=G_{y_\pm,0+}$. Let $U,M,B$ be the parabolic groups
attached to $d$, and set
\[
 U_0=U\cap G_{x,0},\quad U'=U\cap G_{x,0+},\quad
 B_0=B\cap G_{x,0},\quad B'=B\cap G_{x,0+},\quad
 D'=M\cap G_{x,0+}.
\]
Then the Haar averaging map
\begin{equation}\label{crossmap}
 e_{U_0}: V_-^{B_0}\longrightarrow V_+^{U_0}
\end{equation}
is well defined and injective.
\end{lem}

\begin{proof}
By \eqref{first} and \eqref{iw}, we have
\[
 H_- = U' D' B_0 = G_{x,0+} B_0,\qquad H_+ = U_0 D' B'.
\]
By \eqref{subflat}, the spaces $V_-$ and $V_+$ share a common line label along the
line through $x$ in direction $d$. By Lemma~\ref{pure},
$V_-^{B_0}$ is isotypic for this label under $D'$. It is fixed by
$B'\subset B_0$, so the line-averaging
observation of \S\ref{line:average} ensures that $e_{U_0}$ maps $V_-^{B_0}$ into
$V_+^{U_0}$. Moreover, within $V_-$, Lemma~\ref{pure} shows that
$e_{U'}:V_-^{B_0}\to V_-^{U'}$ is an isomorphism.

We first establish injectivity when $d$ is orthogonal to the panel in $\Pi$, and
then deduce the general transverse crossing.

\smallskip
\noindent\emph{Step 1. The normal crossing.}
Assume $d$ is perpendicular to the panel in $\Pi$, and suppose $a\in V_-^{B_0}$
satisfies $e_{U_0}a=0$. Write $p_-=p_{y_-}$ and consider
\[
 F(u)=p_-e_{B_0}ua=e_{B_0}p_-p_{uy_-}ua\qquad(u\in U_0).
\]
Indeed, $B_0\subseteq H_-$, so $p_-$ commutes with $e_{B_0}$,
and $p_{uy_-}ua=ua$ by equivariance. Denote by
$\xi$ the germ at $x$ pointing toward $y_-$. Applying \eqref{germfact} to the
opposite direction $-d$, uniqueness of the factors shows that the stabilizer of
$\xi$ in $U_0$ is $U'$. We partition $U_0$ according to the relative position of
$u\xi$ and $\xi$.

First, suppose $u\xi$ is neither equal to $\xi$ nor opposite to $\xi$. We claim that
$F(u)=0$. Otherwise $p_-p_{uy_-}\ne0$. Since $a\in V_-\subset E_{y_-}$, we have
$V_-\ne0$ and the cell of $y_-$ is a top cell of $S$ whose closure contains the
panel. By \eqref{topspan}, $uy_-$ lies in the $\ell$-dimensional
affine span of the cell of $y_-$ in a common apartment. Because $u\in G_{x,0}$ fixes
the panel pointwise (by incidence with the original facet of $x$), the points $uy_-$
and $y_-$ have equal distances to every point of the panel. Subtracting the two
squared-distance functions on the affine hull of the panel yields an affine function
vanishing on a relatively open subset, so $uy_-$ and $y_-$ have the same orthogonal
projection onto the panel and the same normal distance from it. Since the normal
space inside the $\ell$-dimensional affine span is one dimensional, $uy_-$ must
either equal $y_-$ or be its reflection across the panel. Because $x$ is the foot of
the perpendicular from $y_-$, these two cases correspond precisely to $u\xi=\xi$ and
$u\xi$ opposite to $\xi$, a contradiction.

Next, suppose $u\xi$ is opposite to $\xi$. Let $Q$ be the stabilizer of $\xi$ in
$G_{x,0}$. Choose an apartment containing both $\xi$ and $u\xi$, and pick $i_1\in Q$
carrying it to the original apartment $\cA$ while fixing $\xi$. Then $i_1 u\xi$ is
the unique opposite of $\xi$ in $\cA$. Next choose $i_2\in G_{x,0}$ fixing this
opposite germ and carrying $i_1 u\cA$ to $\cA$. The element $n=i_2 i_1 u\in G_{x,0}$
stabilizes $\cA$ and swaps the two directions $\pm d$, so it exchanges $U_0$ with
$B_0$ and $U'$ with $B'$ while normalizing $M_0=M\cap G_{x,0}$. Since
$n^{-1}i_2 n\in Q$, applying \eqref{germfact} to $Q$ gives
\[
 u \in Q n Q = (B_0 M_0 U')\,n\,(U' M_0 B_0) = B_0 M_0 n B_0,
\]
where the last equality absorbs the left $U'$ into $nQ$ and conjugates the right
$U'$ across $n$ into $B_0$. Writing $u=b_1 m n b_2$ with $b_1,b_2\in B_0$ and
$m\in M_0$, we get
\[
 e_{B_0}ua=e_{B_0}mna=mn e_{U_0}a=0
\]
since $b_2$ fixes $a$ and $(mn)^{-1}B_0mn=U_0$. Thus $F(u)=0$
in this case also.

Only $U'$ contributes to the average of $F$ over $U_0$.
For $u\in U'$ we have $ua\in V_-$ and $F(u)=e_{B_0}ua$,
since both $U'$ and $B_0$ act on $V_-$. Consequently
\[
 0=p_-e_{B_0}e_{U_0}a
   =\int_{U_0} F(u)\,du
   =[U_0:U']^{-1}e_{B_0}e_{U'}a .
\]
Lemma~\ref{pure} makes $e_{B_0}e_{U'}$ an automorphism of
$V_-^{B_0}$, whence $a=0$.

\smallskip
\noindent\emph{Step 2. General transverse crossing.}
Now let $d\in\vec\Pi$ be any direction transverse to the panel. Since every cutting
hyperplane in $\Pi$ passing through the interior point $x$ contains the panel, $d$
and the normal pointing to the same side enter the exact same two cells, so $H_\pm$
and $V_\pm$ are unchanged.

Use the radicals $U_0,U',B_0,B'$ associated with $d$, and let $C_+$ be the
$H_+$-isotypic projector onto $V_+$. For any $a\in V_-^{B_0}$, the fact that
$e_{U_0}a\in V_+$ and $U_0\subset H_+$ gives $e_{U_0}a=e_{U_0}C_+a$. Because
$B'\subset B_0$ fixes $a$ and lies in $H_+$, the vector $C_+a$ lies in $V_+^{B'}$,
on which $e_{U_0}$ is injective by Lemma~\ref{pure}. Hence
\[
 e_{U_0}a=0 \iff C_+a=0.
\]
In particular, the vanishing criterion on the right uses the
same projector for the transverse direction and the normal direction.

Suppose $e_{U_0}a=0$, so that $C_+a=0$. Since $G_{x,0+}\subset H_+$, the
$G_{x,0+}$-span of $a$ lies inside $\ker C_+$. On the other hand, $H_-=G_{x,0+} B_0$
and $B_0$ fixes $a$, so the $G_{x,0+}$-span of $a$ equals its $H_-$-span. If
$a\ne0$, this $H_-$-span contains an irreducible $H_-$-summand of $V_-$. By
\eqref{subflat} and Lemma~\ref{pure}, that summand contains a nonzero vector fixed
by the backward group for the normal direction. By the same projector identity
applied to the normal direction, its normal forward average vanishes as well,
contradicting Step~1. Thus $a=0$.
\end{proof}

Reversing the crossing gives an injection in the opposite direction.
The two spaces are finite dimensional, so their dimensions are
equal and \eqref{crossmap} is an isomorphism. We use only injectivity.

We can now rule out $\ell>0$ for supercuspidal representations. Pick a generic
direction in $\vec\Pi$ and a starting point inside $\mathfrak{c}$ avoiding the
countable union of proper affine subspaces swept out by faces of codimension at
least $2$. The resulting ray in $\Pi$ crosses only panels, transversely, and local
finiteness orders these crossings as a sequence. Write $A_i$ and $B_i$ for the
increasing forward and decreasing backward strict radical groups in the successive
cells along the ray, and $V_i$ for the corresponding label spaces. Lemma~\ref{pure}
and Lemma~\ref{cross} provide chains of maps
\[
 e_{A_i}: V_i^{B_i}\xrightarrow{\;\sim\;} V_i^{A_i},\qquad
 e_{A_{i+1}}: V_i^{B_i}\lhook\joinrel\longrightarrow V_{i+1}^{A_{i+1}}.
\]
Because $e_{A_{i+1}}e_{A_i}=e_{A_{i+1}}$, the averaging map
$e_{A_{i+1}}:V_i^{A_i}\to V_{i+1}^{A_{i+1}}$ is also injective for every $i$.
Consequently, any nonzero vector $w\in V_0^{A_0}$ satisfies $e_{A_i}w\ne0$ for all
$i$. On the other hand, every root in the forward unipotent radical $U$ has strictly
positive slope along the ray, so $\bigcup_i A_i=U$ by root factorization. If $w$
mapped to zero in the Jacquet module $V_U$, we could express $w=\sum_j(u_j v_j-v_j)$
with finitely many $u_j\in U$, and choosing $i$ large enough that $A_i$ contains all
$u_j$ would yield $e_{A_i}w=0$, a contradiction. Therefore $V_U\ne0$ for a proper
parabolic subgroup.

\subsection{Components of the support and the terminal orbit}\label{endproof}

The argument giving compact induction applies to the connected
components of the support of any adapted cosheaf. For the terminal
cosheaf of a supercuspidal representation each component is a
single point.

\begin{cor}\label{components}
Let $V$ be a smooth irreducible representation of $G$ and let
$\cE$ be a cosheaf of subspaces of $V$ adapted to level $b\ge0$.
For each connected component $C$ of $S=\Supp\cE$ put
$V_C=\sum_{x\in C}E_x$. Then $G$ acts transitively on the
components and
\[
 V=\bigoplus_C V_C,\qquad V\simeq\cind_{\Stab_G(C)}^G V_C .
\]
The action of the open subgroup $\Stab_G(C)$ on $V_C$ is irreducible.
\end{cor}

\begin{proof}
The sum of the $V_C$ is nonzero and $G$-stable, hence equals $V$.
By \eqref{sel:support}, $p_z$ kills $V_C$ whenever $z\notin C$.
Moreover $\bigcap_{z\in\cB}\ker p_z$ is a proper $G$-submodule,
hence zero. In a finite relation $\sum_C v_C=0$, $v_C\in V_C$,
applying $p_z$ for all $z\in C$ therefore shows that $v_C=0$.
This proves directness.

The sum over each orbit of components is $G$-stable, proving
transitivity. Put $H=\Stab_G(C)$. This group contains $G_{[x]}$
for $x\in C$ and is open. If $0\ne W\subseteq V_C$ is $H$-stable,
then $\sum_{gH\in G/H}gW$ is all of $V$ and meets $V_C$ in $W$
by directness. Thus $W=V_C$. Finally the map
\[
 \cind_H^G V_C\longrightarrow V,\qquad
 f\longmapsto\sum_{gH\in G/H}g f(g)
\]
is an isomorphism, since each term is independent of the
representative and can be prescribed independently in $V_{gC}$.
\end{proof}

\begin{proof}[Proof of Theorem~\ref{sel:sequence}\textup{(iii)} and Theorem~\ref{orbit}]
If $\ell_n>0$, the stopping rule gives $b_n=0$. The preceding
panel-crossing argument produces a nonzero proper Jacquet module,
so $V$ cannot be supercuspidal.

Suppose $\ell_n=0$. The support $S_G(V)$ is a nonempty locally
finite set of vertices of a subdivision. Applying
Corollary~\ref{components} to $\cE_n$ gives a single orbit $Gx$
and the decomposition \eqref{omega} with $W(x)=\Endsp_x(V)$.
The stabilizer of this subspace is exactly $G_{[x]}$ by
directness. Its action on $W(x)$ is irreducible and
$0\ne W(x)\subseteq V^{G_{x,r+}}$ is finite dimensional.
Since $G_{[x]}$ is compact modulo $Z$, the compact-coefficient
argument after Proposition~\ref{testsprop} shows that $V$ is
supercuspidal. Canonicity and compatibility with unramified twists
were proved in \S\ref{sel:retained}. Each step in this case
strictly lowers the dimension, since even a final step to zero
starts with positive support dimension and ends with dimension zero.
\end{proof}

Observe that the canonical orbit $\Omega(V)=Gx$ is finite if and only if $G/Z$ is
compact, in which case $\cB$ reduces to a single point and $G_{[x]}=G$ (for a torus,
the construction simply returns its characters). When $\bG_{\rm der}$ has positive
$F$-rank, $\Omega(V)$ is infinite and the construction does not single out a preferred
representative. Note also that $G_{[x]}$ need not be the product of $Z$ with a
compact subgroup. For example, in $\GL_2(F)$,
$\bigl(\begin{smallmatrix}0&1\\\varpi_F&0\end{smallmatrix}\bigr)$ fixes the midpoint
of an edge while swapping its endpoints, and its determinant has odd valuation.

\subsection{Canonical pointed data}\label{remove:repetitions}

Suppose we are given a point $x$ and an inducing pair
$(G_{[x]},\tau)$. How can we tell whether Weissman's construction
recovers this pair at the specified point?

\begin{defn}\label{canonical}
Let $D=(G_{[x]},\tau)$ be a pair satisfying conditions~\textup{(C)} and \textup{(I)}
of Proposition~\ref{testsprop}, and let $W_{\rm ind}$ be the inducing copy supported
on $G_{[x]}$ inside $\I(D)=\cind_{G_{[x]}}^G\tau$. We call the pointed datum
$(x,\tau)$ \emph{canonical} if $x\in\Omega(\I(D))$ and $W(x)=W_{\rm ind}$. By the
multiplicity-one statement in \eqref{mackey}, it suffices to check that the terminal
space $W(x)$ inside $\I(D)$ affords $\tau$.
\end{defn}

By transport of structure and \eqref{omega}, two canonical pointed data $(x,\tau)$
and $(y,\sigma)$ induce isomorphic supercuspidal representations if and only if they
are $G$-conjugate, meaning $y=gx$ and $\sigma\simeq{}^g\tau$ for some $g\in G$. In
Chapter~\ref{ch:op} we will show that canonicity can be tested already on the
restriction $\tau|_{G_{x,0+}}$.

Let $\mathcal{D}_\Lambda$ denote the set of $G$-conjugacy classes of canonical
pointed data $(x,\tau)$ on which $\Lambda$ acts trivially, and let
$X_{\nr}^\Lambda(G)=\{\xi\in X_{\nr}(G):\xi|_\Lambda=1\}$ be the finite group of
unramified characters trivial on $\Lambda$. Then $X_{\nr}^\Lambda(G)$ acts on
$\mathcal{D}_\Lambda\times X_{\nr}(G)$ by
$\eta\cdot([(x,\tau)],\xi)=([(x,\tau\otimes\eta|_{G_{[x]}})],\xi\eta^{-1})$, and
compact induction induces a bijection
\[
 (\mathcal{D}_\Lambda\times X_{\nr}(G))/X_{\nr}^\Lambda(G) \xrightarrow{\;\sim\;} \Irr_{\mathrm{sc}}(G),\qquad
 \bigl[[(x,\tau)],\xi\bigr] \longmapsto \cind_{G_{[x]}}^G\bigl(\tau\otimes\xi|_{G_{[x]}}\bigr).
\]
Indeed, two normalized pairs whose unramified twists induce isomorphic
representations have central characters agreeing on $\Lambda$, placing the ratio of
their twists in $X_{\nr}^\Lambda(G)$. After absorbing this ratio, pointed unicity
gives conjugacy (accounting automatically for unramified self-twists). To enumerate
supercuspidals with a fixed central character $\omega$, pick one unramified
character $\xi$ extending $\omega|_\Lambda$, take the canonical data with central
action $\omega\xi^{-1}$, and twist by $\xi$.

\subsection{A type for the inertial class}\label{ct}
Let $(G_{[x]},\tau)$ be the canonical inducing pair at $x$ for
$V=\I(G_{[x]},\tau)$. Write $G_{[x]}^{\mathrm b}=G_{[x]}\cap\ker\nu$
for the unique maximal compact subgroup of $G_{[x]}$. For any
irreducible constituent $\tau_{\mathrm b}$ of $\tau|_{G_{[x]}^{\mathrm b}}$
and any smooth irreducible representation $\sigma$ of $G$, we have
the type criterion of Weissman \cite[Corollary~1.2]{Wei},
\begin{equation}\label{typ}
 \Hom_{G_{[x]}^{\mathrm b}}(\tau_{\mathrm b},\sigma)\ne0
 \quad\Longleftrightarrow\quad
 \sigma\simeq V\otimes\xi\quad\text{for some }\xi\in X_{\nr}(G).
\end{equation}
To see the forward implication, complete reducibility gives
$\Hom_{G_{[x]}^{\mathrm b}}(\tau,\sigma)\ne0$, which is finite dimensional by
admissibility. The conjugation action $T\mapsto \sigma(j)T\tau(j)^{-1}$ factors
through the abelian group $G_{[x]}/G_{[x]}^{\mathrm b}$, so a simultaneous
eigenvector yields a nonzero $G_{[x]}$-map from a character twist of $\tau$ into
$\sigma$. Extending this character from $\nu(G_{[x]})$ to $\nu(G)$ by divisibility
of $\C^\times$ and applying Frobenius reciprocity yields $\sigma\simeq V\otimes\xi$.
The converse follows by restriction. The constituents $\tau_{\mathrm b}$ form a
single $G_{[x]}$-orbit, giving a compact type determined up to $G$-conjugacy by the
inertial equivalence class of $V$.

\section{Two examples in residue characteristic two}\label{twovertices}

In the first example the same supercuspidal representation is
induced from two nonconjugate vertex stabilizers. The initial
support is already the orbit of edge midpoints. In the second example,
a wild restriction of scalars, the initial support is the whole
tree and purification at level zero leaves just the vertices.

\subsection{Nonconjugate vertex stabilizers in \texorpdfstring{$\SL_2$}{SL2}}

Let $F$ be a local field with residue field $k=\F_2$ and uniformizer $\varpi$,
normalized so that $v_F(\varpi)=1$. In $G=\SL_2(F)$, consider the Iwahori subgroup
$I$ and the character $\chi:I\to\{\pm1\}$ defined by
\[
 I = \left\{\begin{pmatrix}a&b\\\varpi c&d\end{pmatrix}\in\SL_2(\cO_F)\right\},\qquad
 \chi\begin{pmatrix}a&b\\\varpi c&d\end{pmatrix} = (-1)^{\bar b+\bar c},
\]
where $\bar b,\bar c\in\F_2$ are the residues modulo $\varpi$. Since both diagonal
entries reduce to $1$ modulo $\varpi$, multiplication in $I$ adds the coordinates
$\bar b$ and $\bar c$, making $\chi$ a linear character of $I$. Note that $I$ fixes
an edge of the Bruhat--Tits tree pointwise and contains the center $Z=\{\pm1\}$.

Put $a_m=\diag(\varpi^m,\varpi^{-m})$,
$w=\bigl(\begin{smallmatrix}0&-1\\1&0\end{smallmatrix}\bigr)$, $u_+(z)=1+zE_{12}$,
and $u_-(z)=1+zE_{21}$. The Iwahori--Bruhat double coset representatives for
$I\backslash G/I$ are $a_m w^\epsilon$ ($m\in\Z$, $\epsilon\in\{0,1\}$). For every
nonidentity representative $g$, the table gives an element $h\in I\cap gIg^{-1}$
with $\chi(h)=-1$ and $\chi(g^{-1}hg)=1$.
\begin{center}
\begin{tabular}{cccc}
\toprule
$g$ & Range & $h$ & $g^{-1}hg$\\
\midrule
$a_m$ & $m\ge1$ & $u_-(\varpi)$ & $u_-(\varpi^{2m+1})$\\
$a_m$ & $m\le-1$ & $u_+(1)$ & $u_+(\varpi^{-2m})$\\
$a_m w$ & $m\ge0$ & $u_-(\varpi)$ & $u_+(-\varpi^{2m+1})$\\
$a_m w$ & $m\le-1$ & $u_+(1)$ & $u_-(-\varpi^{-2m})$\\
\bottomrule
\end{tabular}
\end{center}
By condition~\textup{(I)} of Proposition~\ref{testsprop}, $\pi=\cind_I^G\chi$ is
irreducible and supercuspidal.

Now let $K_0=\SL_2(\cO_F)$ and $K_1=DK_0D^{-1}$ (with $D=\diag(1,\varpi)$) be the
stabilizers of the two endpoints of the edge fixed by $I$. Then $I=K_0\cap K_1$ has
index $3$ in each $K_i$, and both induced representations $\rho_i=\Ind_I^{K_i}\chi$
are irreducible (any decomposition would persist upon compact induction to $G$). By
induction in stages,
\[
 \cind_{K_0}^G\rho_0 \simeq \pi \simeq \cind_{K_1}^G\rho_1,
\]
even though $K_0$ and $K_1$ are not conjugate in $\SL_2(F)$ (the two endpoints are
distinguished by the parity of determinant valuations, and each $K_i$ fixes only its
own vertex).

To find the canonical point for $\pi$, view $\pi$ in its compactly induced model
indexed by the edges of the tree. Given an edge $e$ and a point
$y$, translate both so that $e$ is the standard edge. By an
element of $I$, which preserves $\chi$, we may then arrange
that $y$ lies in the standard apartment with $e=[0,1]$.
At $y=a\in\R$ the elements $u_+(1)$ and $u_-(\varpi)$,
both carrying the sign $-1$ for $e$, have filtration levels
$a$ and $1-a$. Whenever either level exceeds $s$, one of these
elements lies in $G_{y,s+}$ and acts by $-1$ on the $e$-coordinate, forcing that
coordinate of any $G_{y,s+}$-fixed vector to vanish. For $s\le1/2$, both
inequalities $a\le s$ and $1-a\le s$ can hold simultaneously only when $s=1/2$ and
$a=1/2$, where $G_{y,1/2+}$ lies in $\ker\chi$. Thus $\pi$ has depth $1/2$, its
initial support at depth $1/2$ is already the discrete orbit of edge midpoints, and
its canonical inducing pair at the midpoint $x$ of the standard edge is
$(I,\chi)$, since $G_{[x]}=I$.

\subsection{A wild restriction of scalars}\label{wildexample}

Let $F$ be a local field with residue field $k=\F_2$, and let $E/F$ be a separable
totally ramified quadratic extension with uniformizer $\varpi_E$ (for instance,
$E=F(\varpi_E)$ where $\varpi_E^2-\varpi_F\varpi_E-\varpi_F=0$, which is separable
in either characteristic). Consider $\bG=\operatorname{Res}_{E/F}\GL_2$. Because the
Galois action permutes the two geometric simple factors, every splitting field of
$\bG$ contains the wildly ramified extension $E$. (The analogous construction for
$\operatorname{Res}_{E/F}\SL_2$ yields a wildly splitting variant of the preceding
example.)

At the standard vertex $o$, we have $G_{[o]}=E^\times\GL_2(\cO_E)$. Let $\sigma$ be
the sign character of $\GL_2(\F_2)\simeq S_3$ inflated to $\GL_2(\cO_E)$ and
extended trivially on $E^\times$, and define a character $\epsilon$ of $E^\times$
and a character $\tau$ of $G_{[o]}$ by
\[
 \epsilon(\varpi_E)=1,\qquad \epsilon(1+\varpi_E c)=(-1)^{\bar c}\quad(c\in\cO_E),\qquad
 \tau=\sigma\cdot(\epsilon\circ\det)|_{G_{[o]}},
\]
which is well defined because every unit in $\cO_E^\times$ has the form
$1+\varpi_E c$. By the Cartan decomposition, the nonidentity double cosets in
$G_{[o]}\backslash G/G_{[o]}$ are represented by $g=\diag(\varpi_E^m,1)$ ($m\ge1$).
For each such $g$, the element $u_-(1)\in G_{[o]}$ has $\tau(u_-(1))=-1$ whereas
$g^{-1}u_-(1)g=u_-(\varpi_E^m)$ satisfies $\tau(u_-(\varpi_E^m))=1$. Hence
$V=\cind_{G_{[o]}}^G\tau$ is irreducible and supercuspidal.

\needspace{26\baselineskip}
Write $W(v)$ for the line supported on the coset corresponding to a vertex $v$ of
the Bruhat--Tits tree of $G$. By the filtration comparison
for restriction of scalars \cite[Appendix, Proposition~A.12]{AP},
level $s$ for $G$ is level $2s$ for $\GL_2(E)$ in the normalized
valuation of $E$. Thus we use $v_F(c)=v_E(c)/2$ on $E$ and
give the edges length $\delta=v_F(\varpi_E)=1/2$. With origin at a vertex $v$, the root elements $u_\pm(c)$
have depth $v_F(c)\pm a$ at position $a$. For any $s<\delta$, the diagonal element
$\diag(1+\varpi_E,1)$ in an apartment through $v$ and $y$ belongs to $G_{y,s+}$ and
acts by $-1$ on $W(v)$, killing that coordinate. At $s=\delta$, if $d(v,y)>\delta$,
a root element of depth $0$ at $v$ moving toward $y$ lies in $G_{y,\delta+}$ and
acts by $-1$ on $W(v)$. On the other hand, if $d(v,y)\le\delta$, every generator of
$G_{y,\delta+}$ has strictly positive depth at $v$ and its determinant lies in
$\ker\epsilon$. Thus
\[
 \depth(V)=\delta=\tfrac12,\qquad V^{G_{y,\delta+}} = \bigoplus_{d(v,y)\le\delta} W(v).
\]
In particular, on an open edge joining two vertices $v_1$ and $v_2$, the initial
space is $W(v_1)\oplus W(v_2)$. To test at $0$, take any apartment through
the edge, with $v_1$ at $0$ and $v_2$ at $\delta$. The groups
$u_+(\cO_E)$ and $u_-(\varpi_E\cO_E)$ lie in the pro-unipotent
Iwahori $G_{y,0+}$. The first reduces to an upper unipotent
group at $v_1$, the second to a lower unipotent group at $v_2$.
They therefore act by nontrivial signs on $W(v_1)$ and $W(v_2)$,
respectively. Neither line is pure and nothing survives in the
open edge.

At $v_1$ itself we must test the same two lines under $G_{v_1,0+}$.
The second root group still lies in $G_{v_1,0+}$, excluding
$W(v_2)$. In contrast, the sign at $v_1$ is trivial on
$G_{v_1,0+}$ and the determinant is trivial on both radicals,
so $W(v_1)$ is pure. Applying this calculation to all edges
at a vertex $v$ gives $\Endsp_v(V)=W(v)$. The retained sequence
is $(1/2,1),(0,0)$ and the canonical inducing pair at $o$ is
$(G_{[o]},\tau)$. Wildly ramified parameter fields also arise
in split groups, as we will see in Chapter~\ref{ch:comparison}.
\chapter{The refined inducing pair and its Heisenberg representation}\label{ch:path}

Let $(\pi,V)$ be irreducible and supercuspidal. At a canonical
point $x$, the terminal costalk $W(x)$ affords the canonical
inducing pair $(G_{[x]},\tau)$. Can one distinguish a smaller
inducing space inside $W(x)$?

The terminal cosheaf has no proper nonzero equivariant
subcosheaf. Indeed, the costalk of such a subcosheaf at $x$
is $G_{[x]}$-stable, hence either zero or $W(x)$. Transitivity
gives the assertion. We use the positive filtration to
decompose each $W(x)$ and keep all its summands.
Replacing $x$ by the pairs $(x,L)$, one for each summand, gives
a new discrete $G$-set, again a single orbit. The action $\rho$
of $K=\Stab_G(L)$ on $L$ gives the \emph{refined inducing pair}
$(K,\rho)$. The map $(x,L)\mapsto x$ realizes induction in stages.

We describe $L$ by a path of constituents, compute the degree
of the associated Heisenberg representation, and show that its
scalar character determines the projector onto $L$. We can also
construct the paths before $\pi$ is given, starting with the
trivial character at a sufficiently deep level. In this direction
the same construction applies to the compact group of
\S\ref{common}. Only the choice of a representation above the
positive path remains. This raises a
local question. If the initial constituent of a path occurs in
$V$, how can one tell whether it occurs in $W(x)$?
In \S\S\ref{op:sec:local}--\ref{op:local} we answer the more
general question of membership in any costalk of the canonical
sequence. We conclude with the behavior of both inducing pairs
under duality, twists and products.

\section{Refining the terminal cosheaf}\label{pair:cosheaf}

For $x\in\Omega(V)$ let $\widetilde\Omega_x$ be the set of nonzero
subspaces $L\subseteq W(x)$ maximal under inclusion subject to
\begin{equation}\label{pair:hom}
 \Span\bigl(\pi(G_{x,t})L\bigr)
 \text{ is isotypic as a }G_{x,t}\text{-module for every }t>0 .
\end{equation}
The same $L$ must satisfy the condition at all depths. Put
\[
 \widetilde\Omega(V)=\{(x,L):x\in\Omega(V),\ L\in\widetilde\Omega_x\},
 \qquad \pr:\widetilde\Omega(V)\longrightarrow\Omega(V),\quad
 (x,L)\longmapsto x .
\]
Give the source the discrete topology. Equivariance of the
filtration gives the action $g(x,L)=(gx,\pi(g)L)$. On this
discrete set let $\cL$ denote the equivariant cosheaf with
costalk $L$ at $(x,L)$ and transport given by $\pi(g)$.
For a map of discrete sets we use the direct image of cosheaves
given by the direct sum over each fiber.

\begin{thm}[The refined inducing pair]\label{pair:main}
The map $\pr$ has finite nonempty fibers. Summing the inclusions
$L\hookrightarrow W(x)$ gives an isomorphism
\begin{equation}\label{pair:pushforward}
 \pr_*\cL\xrightarrow{\ \sim\ }\cE_n|_{\Omega(V)},\qquad
 \bigoplus_{L\in\widetilde\Omega_x}L\xrightarrow{\ \sim\ }W(x).
\end{equation}
The set $\widetilde\Omega(V)$ is a single $G$-orbit. Fix $(x,L)$
and put $K=\Stab_G(L)$. Then $K=\Stab_G(x,L)$ is open of
finite index in $G_{[x]}$. The action $\rho$ of $K$ on $L$
is irreducible. If $\tau$ denotes the action of $G_{[x]}$ on
$W(x)$, the inclusions induce isomorphisms
\[
             \Ind_K^{G_{[x]}}\rho\simeq\tau,\qquad
             \cind_K^G\rho\simeq\pi .
\]
The orbit of triples $(x,K,L)$ is preserved by isomorphisms
of representations.
\end{thm}

\begin{proof}
Fix $x$ and put $W=W(x)$. The distinct filtration groups
between $G_{x,0+}$ and $G_{x,r+}$ form a finite chain
\begin{equation}\label{pair:chain}
 G_{x,0+}=N_1\supsetneq\cdots\supsetneq N_{l+1}=G_{x,r+},
 \qquad r=\depth(\pi).
\end{equation}
Here $l=0$ when $r=0$. Each $N_i$ equals $G_{x,t}$ for
some $t>0$ by discreteness of the jumps. By \eqref{omega},
$G_{x,r+}$ and all deeper groups act trivially on $W$. For a fixed $N_i$, the span of $N_iL$
is isotypic exactly when $L$ lies in one full $N_i$-isotypic
component. The corresponding projectors belong to the centers
of the finite group algebras $\C[N_i/N_{l+1}]$. They commute
pairwise, since these algebras are nested.

Consequently $W$ is the direct sum of the nonzero intersections
obtained by taking one isotypic component for each $N_i$.
Each intersection satisfies \eqref{pair:hom}. Conversely every
nonzero subspace satisfying \eqref{pair:hom} lies in a unique
such intersection. This identifies the intersections with
$\widetilde\Omega_x$ and proves \eqref{pair:pushforward}. The
construction commutes with transport and with isomorphisms.

Combining \eqref{pair:pushforward} with \eqref{omega} gives
\begin{equation}\label{pair:globalsum}
 V=\bigoplus_{(y,L')\in\widetilde\Omega(V)}L',\qquad
 W(x)=\bigoplus_{L'\in\widetilde\Omega_x}L' .
\end{equation}
The sum over any orbit in the first decomposition is a nonzero
$G$-submodule, so there is only one orbit. In particular
$G_{[x]}$ is transitive on the fiber at $x$. Directness implies
that an element stabilizing $L$ fixes $x$. Hence $K$ is the
stabilizer of $(x,L)$ and has finite index in $G_{[x]}$. It
is open since it contains $G_{x,r+}$. The two direct sums now give
the asserted inductions by the map in the proof of
Corollary~\ref{components}. A nonzero proper $K$-submodule of
$L$ would give a nonzero proper $G$-submodule by summing its
translates, proving irreducibility.
\end{proof}

After choosing $(x,L)$ the map $\pr$ becomes
\[
                   G/K\longrightarrow G/G_{[x]},\qquad
                   gK\longmapsto gG_{[x]} .
\]
The fiber over $x$ identifies with $\widetilde\Omega_x$ by
$(x,L)\mapsto L$. It has cardinality $[G_{[x]}:K]$. In
particular, at depth zero $\pr$ is a bijection since $G_{x,0+}$
acts trivially on $W(x)$.

The decomposition \eqref{pair:pushforward} is the coarsest
direct sum decomposition whose summands satisfy \eqref{pair:hom}.
Indeed, every such summand lies in a unique member of
$\widetilde\Omega_x$, so grouping them gives exactly
\eqref{pair:pushforward}. In particular, suppose $K'\subseteq G_{[x]}$
is open and $0\ne T\subseteq W(x)$ is a $K'$-submodule satisfying
\eqref{pair:hom}, with $\Ind_{K'}^{G_{[x]}}T\simeq W(x)$ by
inclusion. The index $[G_{[x]}:K']$ is finite, since the
induced module contains a copy of $T$ supported on each coset
and $W(x)$ is finite dimensional. Let $L$ be the unique
summand containing $T$. Uniqueness implies that $K'$ preserves $L$. Grouping the
translates of $T$ gives
\begin{equation}\label{pair:factor}
 T\subseteq L,\qquad K'\subseteq K,\qquad
 L=\bigoplus_{gK'\in K/K'}\pi(g)T .
\end{equation}
Thus the map $G/K'\to G/G_{[x]}$ factors through $\pr$ by
$gK'\mapsto(gx,\pi(g)L)$. Example~\ref{op:strictrefinement}
will illustrate a strict refinement already for $\SL_2(F)$.

\subsection{The compact type of the refined pair}\label{pair:type}

Put $K^{\mathrm b}=K\cap G_{[x]}^{\mathrm b}=K\cap\ker\nu$,
the unique maximal compact subgroup of $K$. Recall from
\S\ref{ct} that a compact type for the inertial class of $\pi$
is an irreducible representation of a compact open subgroup
occurring in exactly the unramified twists of $\pi$ among
irreducible representations of $G$.

\begin{cor}\label{pair:compact}
For any irreducible constituent $\rho_{\mathrm b}$ of
$\rho|_{K^{\mathrm b}}$, the pair $(K^{\mathrm b},\rho_{\mathrm b})$
is a type for the inertial class of $\pi$. Its $G$-conjugacy class
depends only on that inertial class.
\end{cor}
\begin{proof}
Apply the proof of \eqref{typ} with $(K,\rho)$ in place of
$(G_{[x]},\tau)$. Indeed, $K/K^{\mathrm b}=\nu(K)$ is abelian
and each character of $\nu(K)$ extends to $\nu(G)$. The constituents
are conjugate under $K$. An unramified twist preserves the terminal
costalks and acts trivially on all positive filtration groups, hence
preserves the summands $L$ and their $K^{\mathrm b}$-actions.
\end{proof}

\section{Numerical invariants of the refinement}\label{he:invariant}

The list $(b_i,\ell_i)$ in Theorem~\ref{sel:sequence} records
successive changes in the support. We now attach to a supercuspidal
$\pi$ a second finite list. It records what happens to a single
irreducible constituent at each restriction in \eqref{pair:chain}.

\begin{defn}\label{he:def}
Fix $x\in\Omega(V)$ and put $W=W_\pi(x)$ and $r=\depth(\pi)$.
Let $t_1<\cdots<t_l$ be all the numbers in $(0,r]$ such that
$G_{x,t_i}\ne G_{x,t_i+}$. For $t>0$ choose a constituent
$\lambda_t$ of $W|_{G_{x,t}}$. Write $a_\pi(t)=\dim\lambda_t$.
Decompose its restriction as
\[
 \lambda_t|_{G_{x,t+}}\simeq
 e_\pi(t)\bigoplus_{\alpha=1}^{o_\pi(t)}\sigma_\alpha ,
\]
where the $\sigma_\alpha$ are pairwise inequivalent irreducibles.
Their common multiplicity is the \emph{jump multiplicity}.
We record the ordered list
\begin{equation}\label{he:list}
 \boxed{\ \bigl(t_i,a_\pi(t_i),o_\pi(t_i),e_\pi(t_i)\bigr)_{1\le i\le l}\ } .
\end{equation}
For any $\lambda_{t+}$ among the $\sigma_\alpha$ put
$a_\pi(t+)=\dim\lambda_{t+}$. We use the notation
\begin{equation}\label{he:main}
 e_\pi(t)=\dim\Hom_{G_{x,t+}}(\lambda_{t+},\lambda_t),\qquad
 \Mult(\pi)=\prod_{i=1}^l e_\pi(t_i),\qquad
 h_\pi(t)=\log_q e_\pi(t).
\end{equation}
We call $\Mult(\pi)$ the \emph{total Heisenberg multiplicity}.
\end{defn}

\begin{prop}\label{he:canonical}
The list \eqref{he:list} depends only on the isomorphism class of
$\pi$. It is empty at depth zero. Otherwise $t_l=r$. Its last three
entries at each jump are powers of $p$, and
\begin{equation}\label{he:degrees}
        a_\pi(t)=o_\pi(t)e_\pi(t)a_\pi(t+)\qquad(t>0).
\end{equation}
For $2t>r$ all three numbers are $1$.
\end{prop}
\begin{proof}
The group $G_{[x]}$ acts irreducibly on $W$ and normalizes
every filtration group. Thus the constituents on $G_{x,t}$ form a
single $G_{[x]}$-orbit. Those of a single $\lambda_t$ on $G_{x,t+}$
form a single $G_{x,t}$-orbit by Clifford theory. This proves
independence of the choices, equality of the multiplicities and
\eqref{he:degrees}. Conjugacy of the canonical points gives independence
of $x$. Degrees and orbit sizes in the finite $p$-group
$G_{x,0+}/G_{x,r+}$ are powers of $p$, and \eqref{he:degrees}
then gives the same assertion for the multiplicities.

By \eqref{omega}, $G_{x,r+}$ acts trivially on $W$. If $r>0$
and $G_{x,r}=G_{x,r+}$, then $G_{x,u+}$ would fix $W$ for
$u<r$ sufficiently close to $r$, contrary to the definition of
depth. Finally $[G_{x,t},G_{x,t}]\subseteq G_{x,2t}$, so for
$2t>r$ each $\lambda_t$ has degree one.
\end{proof}

With $t_0=0$, the value $a_\pi(t_i)$ applies throughout
$(t_{i-1},t_i]$, and $a_\pi(t)=1$ above $r$. Off the list,
$o_\pi(t)=e_\pi(t)=1$. Thus \eqref{he:degrees} recovers all
the degrees from the other columns, starting at the deep end.
We display them to distinguish a decrease due to several
constituents from one due to multiplicity. The indices at which
the degree drops are exactly the $t_i$ with $o_\pi(t_i)e_\pi(t_i)>1$.
Keeping even the other indices records the filtration up to the
depth, including the depth of a character twist.

In the two classical cases, Theorems~\ref{he:tame}
and~\ref{he:wild} of Chapter~\ref{ch:comparison} give
\begin{align}
 \Mult(\pi) &= \frac{\dim L_{\rm Yu}}{\dim\rho^0} &&\text{for generic cuspidal Yu data,}\label{he:introYu}\\
 \Mult(\pi) &= \dim\eta = [J^1:H^1]^{1/2} &&\text{for maximal simple types of }\GL_n(F),\label{he:introBK}
\end{align}
where $L_{\rm Yu}$ is Yu's inducing space on $K^d$, $\rho^0$ is the full depth-zero
input on $G^0_{[x]}$, and $\eta$ is the Heisenberg representation of
$J^1(\beta,\frA)$ containing the simple character $\theta$ on $H^1(\beta,\frA)$.

Theorem~\ref{he:path} below gives the dimension formula
\[
 \dim W = [G_{[x]}:K]\, m\, \Mult(\pi),
\]
where $[G_{[x]}:K]$ is the cardinality of the fiber over $x$,
$m$ is the multiplicity in $W$ of any one $G_{x,0+}$-constituent, and $\Mult(\pi)$ is the product of the internal restriction multiplicities
along a path. Only the last factor $\Mult(\pi)$ is the degree of the Heisenberg
representation $\eta$ on $J=K\cap G_{x,0+}$. In Yu's construction, for instance,
$K=K^d$ and $m=\dim\rho^0$ (including any extra factor arising if $\rho^0$
restricts reducibly to the connected parahoric $G^0_{x,0}$).

\section{Paths and the refined inducing pair}\label{he:chains}

Fix $x\in\Omega(V)$ and write $W=W(x)$. Return to the chain
\eqref{pair:chain}. For each $1\le i\le l$ let $t_i$ be the jump
with
\[
           (N_i,N_{i+1})=(G_{x,t_i},G_{x,t_i+}) .
\]
Every $N_i$ is normal in $G_{[x]}$, and each successive
quotient $N_i/N_{i+1}$ is a finite elementary abelian $p$-group.
We verify the exponent assertion since it is needed for the
symplectic spaces below. In general the group quotient need
not identify with the Lie algebra quotient \cite[\S2.4]{FMP}.

Work over $F'$ as in \S\ref{filtration}. The quotient
$G'_{x,t}/G'_{x,t+}$ for $t>0$ is abelian by the commutator
inclusion, and $G_{x,t}/G_{x,t+}$ embeds in it. The $p$th powers
of torus elements lie in the strict subgroup by the binomial
formula. For an additive root group multiplication by $p$
raises the valuation or kills the element. For a multipliable
root $a$ use the coordinates and the special origin $x_0$ of
\cite[\S\S2.2--2.3]{FMP}. Write $\iota$ for the involution of
the quadratic extension and $v$ for the extended valuation.
For $u=x_a(z,w)$ we have
$w+\iota(w)=z\iota(z)$ and
\[
 u^p=x_a(pz,p^2w)\,
       x_a\bigl(0,\tbinom p2(\iota(w)-w)\bigr).
\]
Indeed the second coordinate of the power is
$pw+\binom p2 z\iota(z)$. The root valuations on $x_a(z,w)$
and $x_a(0,w')$ for $a$ and $2a$ are respectively
$\tfrac12 v(w)$ and $v(w')$. If $u$ belongs to the group for
$\psi(y)=a(y-x_0)+c$ with $\psi(x)\ge t$, then $v(w)\ge 2c$.
The first factor is trivial in equal characteristic and
otherwise lies in the group for $\psi+v_F(p)$. The second
factor belongs to the root group for $2a$. Its parameter
has trace zero and valuation at least $2c$, so its depth is
at least $2\psi(x)>t$, also when $p=2$. This proves the
assertion for all generators.

The action of the positive filtration groups on $W$ factors
through the finite $p$-group $G_{x,0+}/G_{x,r+}$.
Set $e_i=e_\pi(t_i)$.

A \emph{path} in $W$ is a sequence $\gamma=(\lambda_1,\dots,\lambda_{l+1})$ of
isomorphism classes $\lambda_i\in\Irr(N_i)$ such that $\lambda_1$ occurs in
$W|_{N_1}$ and $\lambda_{i+1}$ occurs in $\lambda_i|_{N_{i+1}}$ for every
$1\le i\le l$ (so $\lambda_{l+1}=1$ is the trivial character of $N_{l+1}$). In a path the subscript
in $\lambda_i$ is the position in the chain. For $i\le l$ this
class is a choice of $\lambda_{t_i}$ in Definition~\ref{he:def}. The \emph{suffix at $i$} is the truncated
path $(\lambda_i,\dots,\lambda_{l+1})$ along the subchain
$N_i\supsetneq\cdots\supsetneq N_{l+1}$. For any compact subgroup $N\subseteq G_{[x]}$ and
$\lambda\in\Irr(N)$, recall that $W[\lambda]$ denotes the full $\lambda$-isotypic
subspace of $W$. Define the \emph{simultaneous isotypic subspace} and its
stabilizers by
\[
 L_\gamma = \bigcap_{i=1}^{l+1} W[\lambda_i],\qquad
 K_\gamma = \Stab_{G_{[x]}}(\gamma),\qquad
 J_\gamma = K_\gamma\cap G_{x,0+}.
\]
Let $\rho_\gamma$ denote the action of $K_\gamma$ on $L_\gamma$.
For each $\lambda_i$ let $e_{\lambda_i}$ be its isotypic
idempotent in $\C[N_i/N_{l+1}]$. In the proof of
Theorem~\ref{pair:main} we used the simultaneous projector
\begin{equation}\label{he:pathidempotent}
           P_\gamma=\prod_{i=1}^{l+1}e_{\lambda_i},
           \qquad P_\gamma W=L_\gamma .
\end{equation}
We now identify the nonzero intersections and compute their
dimensions.

\begin{thm}\label{he:path}
The map $\gamma\mapsto L_\gamma$ is a $G_{[x]}$-equivariant
bijection from the paths in $W$ onto $\widetilde\Omega_x$. In
particular $K_\gamma=\Stab_G(L_\gamma)$. Setting $m=[W|_{G_{x,0+}}:\lambda_1]$, we
have
\[
\begin{aligned}
 W &= \bigoplus_\gamma L_\gamma, & \tau &\simeq \Ind_{K_\gamma}^{G_{[x]}}\rho_\gamma, & \pi &\simeq \cind_{K_\gamma}^G\rho_\gamma,\\
 \rho_\gamma|_{J_\gamma} &\simeq m\,\eta_\gamma, & \dim\eta_\gamma &= \Mult(\pi), & \lambda_1 &\simeq \Ind_{J_\gamma}^{G_{x,0+}}\eta_\gamma,
\end{aligned}
\]
where $\rho_\gamma\in\Irr(K_\gamma)$ and $\eta_\gamma\in\Irr(J_\gamma)$. In particular,
\begin{equation}\label{he:separate}
 \dim\lambda_1 = [G_{x,0+}:J_\gamma]\,\Mult(\pi).
\end{equation}
\end{thm}

\begin{proof}
If an intersection in the proof of Theorem~\ref{pair:main}
is nonzero, each consecutive pair of classes has nonzero
intersection of its isotypic spaces. Thus the later class
occurs in the restriction of the earlier one, and the classes
form a path. Conversely, along any path the first projection
gives $m$ copies of $\lambda_1$. Each projection through step
$i$ commutes with $N_i$. On restricting the resulting sum of
copies of $\lambda_i$ to $N_{i+1}$, the next projection retains
$e_i$ copies of $\lambda_{i+1}$ per copy of $\lambda_i$. Since
$\lambda_{l+1}=1$, we get
\[
                \dim L_\gamma=m\prod_{i=1}^l e_i=m\Mult(\pi)>0 .
\]
Distinct paths give disjoint summands. This proves the bijection,
and Theorem~\ref{pair:main} gives the stabilizer and both
induction formulas in the first row.

Apply the same decomposition to a single model of $\lambda_1$.
The group $N_1$ permutes the summands indexed by paths starting
at $\lambda_1$. The sum over each orbit is a nonzero submodule,
so $N_1$ is transitive on these paths. The stabilizer of the
summand indexed by $\gamma$ is $J_\gamma$. It acts irreducibly
on the summand, since the sum of translates of a proper nonzero
submodule would be proper and nonzero in $\lambda_1$. Denote
this action by $\eta_\gamma$. We obtain
$\lambda_1\simeq\Ind_{J_\gamma}^{N_1}\eta_\gamma$, with
$\dim\eta_\gamma=\Mult(\pi)$ by the same calculation with $m=1$.
On $W[\lambda_1]\simeq\lambda_1\otimes\C^m$ the remaining
projectors act on the first factor. Thus
$\rho_\gamma|_{J_\gamma}\simeq m\,\eta_\gamma$, as claimed.
\end{proof}

Counting the paths starting at a fixed $\lambda_1$ in the proof gives
\begin{equation}\label{he:branches}
 [G_{x,0+}:J_\gamma]=\prod_{i=1}^l o_\pi(t_i),\qquad
 \dim L_\gamma=m\prod_{i=1}^l e_\pi(t_i).
\end{equation}
Thus the last two columns of \eqref{he:list} separately count
the summands inside one isotypic space and measure their dimensions
after removing the common multiplicity $m$.

\subsection{A symplectic space at every jump}

Before passing to the global Heisenberg group $J$, we record the local symplectic
space attached to a single step $(N_i,N_{i+1})$. Put $N=N_i$, $N'=N_{i+1}$,
$\lambda=\lambda_i$, $\sigma=\lambda_{i+1}$, and define the inertia quotient and
multiplicity space by
\[
 A_i = I_N(\sigma)/N',\qquad \mathcal{M}_i = \Hom_{N'}(\sigma,\lambda),
\]
where $I_N(\sigma)=\Stab_N(\sigma)$ and $\dim\mathcal{M}_i=e_i$. For each
$g\in I_N(\sigma)$, choose an operator $B_g$ implementing conjugation by $g$ on
$\sigma$, so $B_g\sigma(n)B_g^{-1}=\sigma(gng^{-1})$ for $n\in N'$.
The operator $T_g f=\lambda(g)fB_g^{-1}$ preserves $\mathcal M_i$.
By Schur's lemma $B_g B_h$ and $B_{gh}$ differ by a scalar, and
for $n\in N'$ we may take $B_n=\sigma(n)$, giving $T_n=1$.
Thus we get a projective representation of $A_i$ on $\mathcal M_i$.
This projective
representation is irreducible, because the $\sigma$-isotypic component of $\lambda$
is irreducible under $I_N(\sigma)$ and identifies with $\sigma\otimes\mathcal{M}_i$
via evaluation.

Since $A_i$ is abelian, the commutator $T_a T_b T_a^{-1} T_b^{-1}$ of projective
lifts is a scalar independent of the lifts, defining a bicharacter
$\beta_i:A_i\times A_i\to\mu_p$ with $\beta_i(a,a)=1$.
Here the values lie in $\mu_p$ since $A_i$ has exponent dividing $p$.
By a \emph{symplectic pairing} with values in $\mu_p$ we mean
a nondegenerate bicharacter trivial on the diagonal. Identifying
$\mu_p$ with the additive group of $\F_p$ gives the usual
symplectic form. The quotient
\begin{equation}\label{he:symp}
 \leg_\pi(t_i) = A_i/\Rad(\beta_i)
\end{equation}
is therefore a symplectic space whose cardinality satisfies
\[
 |\leg_\pi(t_i)| = e_i^2.
\]
Indeed, choosing unitary lifts $T_a$ (using invariant forms on the finite-group
modules), for $a\notin\Rad(\beta_i)$ conjugating $T_a$ by a partner with
$\beta_i(a,b)\ne1$ forces $\tr(T_a)=0$, whereas for $a\in\Rad(\beta_i)$
irreducibility makes $T_a$ scalar of absolute value $1$. Since the action on
$\End(\mathcal{M}_i)$ has a one-dimensional invariant subspace, averaging
$|\tr(T_a)|^2$ over $A_i$ gives $1=|\Rad(\beta_i)|/|A_i|\cdot e_i^2$, proving
$|\leg_\pi(t_i)|=e_i^2$. In arbitrary residue characteristic, the natural integral
invariant is therefore $\log_p e_i = \tfrac12\dim_{\F_p}\leg_\pi(t_i)$. In the tame
and $\GL_n$ settings of Chapter~\ref{ch:comparison}, $|\leg_\pi(t_i)|$ is an even
power of $q$, so $h_\pi(t_i)=\log_q e_i$ is also an integer.

\section{The Heisenberg representation of a path}\label{he:heis}

We now prove that all the local symplectic spaces $\leg_\pi(t_i)$ assemble into a
single global Heisenberg structure on the positive stabilizer $J=J_\gamma$. The key
structural input from the Moy--Prasad filtration is the central-series inclusion
(with $[u,v]=uvu^{-1}v^{-1}$)
\begin{equation}\label{he:central}
 [G_{x,0+},N_i] \subset N_{i+1} \qquad (1\le i\le l),
\end{equation}
which holds because $[G_{x,0+},G_{x,t_i}]\subset G_{x,t_i+}$. Every argument below
applies equally to any finite filtration of a $p$-group satisfying
\eqref{he:central} with elementary abelian successive quotients.

Fix a path $\gamma$, write $J=J_\gamma$ and $\eta=\eta_\gamma$, and define its
\emph{scalar subgroup} and \emph{scalar character} by
\[
 J_+ = \{u\in J : \eta(u)\text{ acts by a scalar}\},\qquad
 \eta(u) = \phi(u)\id \quad(u\in J_+).
\]
We refer to the actual subgroup $J_+\subset G_{x,0+}$ together with
$\phi:J_+\to\C^\times$ as the \emph{embedded scalar pair} of $\gamma$ (keeping track
of the embedding inside $G_{x,0+}$, as conjugacy may change the subgroup). By
Schur's lemma, $J_+/\ker\eta$ is the center of the faithful image $J/\ker\eta$, with
central character induced by $\phi$. Put $J_i=J\cap N_i$, $J_{i,+}=J_+\cap N_i$, and
$\sympV_i=J_i J_+/J_+\simeq J_i/J_{i,+}$. (While Theorem~\ref{he:generalheis}
computes intertwining inside $G_{[x]}$, we will also determine the full normalizer
in $G$ in \eqref{ambient}.)

\begin{thm}\label{he:generalheis}
The quotient $\sympV=J/J_+$ is a finite elementary abelian $p$-group, and the commutator map
\[
 \sympV\times\sympV\longrightarrow\mu_p,\qquad (\bar u,\bar v)\longmapsto \phi([u,v]),
\]
is a well-defined symplectic pairing. Each subgroup
$\sympV_i\subset\sympV$ is nondegenerate under the restricted pairing, giving an
orthogonal decomposition
\begin{equation}\label{he:whole}
 \sympV = \mathop{\perp}_{i=1}^{l}\bigl(\sympV_i\cap\sympV_{i+1}^\perp\bigr),\qquad
 |\sympV_i\cap\sympV_{i+1}^\perp| = e_i^2,\qquad
 \dim\eta = [J:J_+]^{1/2} = \Mult(\pi).
\end{equation}
The representation $\eta$ is the unique irreducible representation of $J$ containing
$\phi$. Furthermore,
\begin{equation}\label{he:entire}
 W[\phi]=L_\gamma,\qquad I_{G_{[x]}}(\phi)=K_\gamma,\qquad
 I_{N_i}(\phi|_{J_{i+1,+}})=J_i \quad (1\le i\le l).
\end{equation}
All of these objects are canonical up to simultaneous conjugacy.
\end{thm}

Note that we use the phrase ``of Heisenberg type'' to mean that $\sympV=J/J_+$
carries a nondegenerate commutator pairing into $\mu_p$. The center $J_+/\ker\eta$
of the faithful image need not have order $p$, as $\phi$ may take values in a larger
cyclic group of $p$-power roots of unity.

\begin{proof}
We first identify the isotypic spaces along the path. This will
let us read the commutators on the path space as scalars, compute
their pairing and determine the intertwiners.

\smallskip
\noindent\emph{Step 1. Isotypy along the chain.}
Applying the finite group argument of Theorem~\ref{he:path}
to a model of $\lambda_i$ on $N_i$ and the suffix
$(\lambda_i,\dots,\lambda_{l+1})$ produces an irreducible representation $\eta_i$ of
$J_i=\Stab_{N_i}(\lambda_i,\dots,\lambda_{l+1})$ (recall $N_i$ fixes all preceding
classes) such that
\begin{equation}\label{he:suffix}
 \lambda_i\simeq\Ind_{J_i}^{N_i}\eta_i,\qquad
 \dim\eta_i = \prod_{j\ge i} e_j,\qquad
 \eta|_{J_i}\simeq\Bigl(\prod_{j<i} e_j\Bigr)\eta_i,
\end{equation}
where the third relation holds because projecting a model of $\lambda_1$ down to
step $i$ yields $\prod_{j<i} e_j$ copies of $\lambda_i$, on each of which the suffix
projections cut out a copy of $\eta_i$.

\smallskip
\noindent\emph{Step 2. Scalar commutators.}
Pass to the finite faithful image $Q=\eta(J)$, write $Q_i=\eta(J_i)$, and let
$Z=Z(Q)$ be the scalar subgroup of $Q$. Because $\eta|_{J_i}$ is a sum of copies of
a single irreducible representation $\eta_i$, Schur's lemma implies that any central
element of $Q_i$ acts on every copy by the same scalar. Hence $Z(Q_i)=Q_i\cap Z$.

We prove $[Q,Q_i]\subset Z$ by descending induction on $i$, the base case $i=l+1$
being trivial since $Q_{l+1}=1$. Assuming $[Q,Q_{i+1}]\subset Z$, put $B=Q_{i+1}$.
Then $[B,B]\subset B\cap Z=Z(B)$, so the commutator pairing maps $B/Z(B)$
injectively into its complex character group $\Hom(B/Z(B),\C^\times)$ (an element in
the kernel commutes with all of $B$ and hence lies in $Z(B)$). Because the two
finite abelian groups have the same order, this pairing is perfect. For any
$g\in Q$, the map $b\mapsto[g,b]$ is a character of $B/Z(B)$ into the scalars $Z$,
so there exists $u\in B$ with $[g,b]=[u,b]$ for all $b\in B$, meaning
$u^{-1}g\in C_Q(B)$. This yields factorizations
\[
 Q = B\,C_Q(B),\qquad Q_i = B\,(Q_i\cap C_Q(B)).
\]
By \eqref{he:central}, $[J,J_i]\subseteq J\cap N_{i+1}=J_{i+1}$,
so $[Q,Q_i]\subseteq B$. In particular
\[
 [C_Q(B),Q_i\cap C_Q(B)]\subseteq B\cap C_Q(B)=Z(B)\subseteq Z.
\]
Since all commutators involving $B$ already lie in $Z$ by induction, we conclude
that $[Q,Q_i]\subset Z$. Setting $i=1$ yields $[Q,Q]\subset Z$.

\smallskip
\noindent\emph{Step 3. The symplectic pairing.}
Under the identification $\sympV=Q/Z$, each subgroup $\sympV_i$ identifies with
$Q_i/Z(Q_i)$ and is therefore nondegenerate. Because every character of
$\sympV_{i+1}$ is represented by pairing with an element of $\sympV_{i+1}$, the
inclusion $\sympV_{i+1}\subset\sympV_i$ splits orthogonally as
$\sympV_i=\sympV_{i+1}\perp(\sympV_i\cap\sympV_{i+1}^\perp)$. Each orthogonal
complement $\sympV_i\cap\sympV_{i+1}^\perp$ is isomorphic to
$\sympV_i/\sympV_{i+1}$, which is a quotient of
$J_i/J_{i+1}\subset N_i/N_{i+1}$ and hence elementary abelian of exponent dividing
$p$. It follows that $\sympV$ itself is elementary abelian and its commutator
pairing takes values in $\mu_p$.

For any $u\in J_i\setminus J_{i,+}$, choosing $v\in J_i$ with $\phi([u,v])\ne1$
shows that $\eta_i(u)$ is conjugate to a nontrivial scalar multiple of itself and
thus has trace zero. On $J_{i,+}$, $\tr\eta_i=(\dim\eta_i)\phi|_{J_{i,+}}$.
Character orthogonality therefore yields $(\dim\eta_i)^2=[J_i:J_{i,+}]=|\sympV_i|$,
giving \eqref{he:whole} via \eqref{he:suffix}. By Frobenius reciprocity, copies of
$\eta_i$ already account for the full dimension of
$\Ind_{J_{i,+}}^{J_i}(\phi|_{J_{i,+}})$, proving that $\eta_i$ is the unique
irreducible representation of $J_i$ containing $\phi|_{J_{i,+}}$.

\smallskip
\noindent\emph{Step 4. Intertwining.}
The character formula from Step~3 immediately implies that for every $g\in G_{[x]}$,
\[
 g\in I_{G_{[x]}}(\eta_i) \iff g\in I_{G_{[x]}}(\phi|_{J_{i,+}}),
\]
because the character inner product of $\eta_i$ and ${}^g\eta_i$ over
$J_i\cap{}^gJ_i$ is supported on $J_{i,+}\cap{}^gJ_{i,+}$, where the integrand is a
positive constant times the ratio of $\phi$ and ${}^g\phi$. In particular,
irreducibility of $\lambda_i=\Ind_{J_i}^{N_i}\eta_i$ and Mackey's formula give
$I_{N_i}(\phi|_{J_{i,+}})=J_i$.

Now let $g\in N_i$ intertwine $\phi|_{J_{i+1,+}}$. Then $g$
intertwines $\eta_{i+1}$. Since $g$ normalizes $N_{i+1}$, the
identity double coset in Mackey's formula gives
\[
 \Hom_{N_{i+1}}({}^g\lambda_{i+1},\lambda_{i+1})\ne0 .
\]
Thus $g$ fixes $\lambda_{i+1}$. The group $N_{i+1}$ acts
transitively on suffixes starting with this class by the proof
of Theorem~\ref{he:path}. So we can choose $n\in N_{i+1}$ such
that $ng$ fixes the suffix at $i+1$. Since $N_i$ fixes the
preceding classes, $ng\in J_i$. This group normalizes
$(J_{i+1,+},\phi|_{J_{i+1,+}})$, hence $n^{-1}=g(ng)^{-1}$
still intertwines that character. The preceding paragraph gives
$n^{-1}\in J_{i+1}$ and so $g\in J_i$.

For $g\in G_{[x]}$ intertwining $\phi$, the same argument gives
$ng\in K_\gamma$ for some $n\in N_1$. Since $K_\gamma$ preserves
$L_\gamma$ and normalizes $J$, it preserves the scalar pair.
Thus $n^{-1}\in I_{N_1}(\phi)=J$ and $g\in K_\gamma$.
In both equalities the reverse inclusion follows from normalization.

Finally, $\Ind_{J_+}^J\phi\simeq(\dim\eta)\eta$ by Step~3.
Inducing to $N_1$ and using Theorem~\ref{he:path} gives
\begin{equation}\label{he:scalarind}
                \Ind_{J_+}^{N_1}\phi\simeq(\dim\eta)\lambda_1 .
\end{equation}
By reciprocity, $\dim W[\phi]=m\dim\eta=\dim L_\gamma$.
Since $J_+$ acts on $L_\gamma$ by $\phi$, equality follows.
\end{proof}

\begin{cor}[The projectors of the two cosheaves]\label{he:projectors}
Write $\phi_\gamma$ for the scalar character attached to $\gamma$.
In $\C[N_1/N_{l+1}]$ one has
\begin{equation}\label{he:projector}
                 P_\gamma=e_{\phi_\gamma}.
\end{equation}
This is an identity for any path in the finite quotient, even
without a given supercuspidal representation. Here $e_{\phi_\gamma}$
is the idempotent
$|J_+/N_{l+1}|^{-1}\sum_{j\in J_+/N_{l+1}}\phi_\gamma(j)^{-1}j$.
Indeed $N_{l+1}$ acts trivially on $L_\gamma$, so it lies in
$J_+$ and in the kernel of $\phi_\gamma$.

At a canonical point $x$ of a supercuspidal $(\pi,V)$ this
gives identities on all of $V$,
\begin{equation}\label{he:sumprojectors}
             L_\gamma=V[\phi_\gamma],\qquad
             p_{V,x}(0)=\sum_{\gamma\ {\rm in}\ W(x)} e_{\phi_\gamma}.
\end{equation}
The operators on the right are pairwise orthogonal idempotents.
\end{cor}

\begin{proof}
By \eqref{he:scalarind} the idempotent $e_{\phi_\gamma}$
vanishes on every irreducible $N_1/N_{l+1}$-module other than
$\lambda_1$. So does $P_\gamma$ by its first factor. On a
model of $\lambda_1$ their images agree by the last paragraph
of the proof above with $m=1$. Choose an invariant Hermitian
form on this finite group module. Both idempotents are
self-adjoint, since $P_\gamma$ is a product of commuting
orthogonal projections. Hence the operators coincide. This
proves \eqref{he:projector} by semisimplicity.

On $V$ use the same idempotents by averaging over the original
compact groups. Each factors through the projection onto
$V^{N_{l+1}}$, since its class is trivial on $N_{l+1}$. Apply
Lemma~\ref{sel:central} to the terminal cosheaf $\cE_n$ at level
$b_n$ with $K=N_1=G_{x,0+}$. Thus $W(x)$ is a sum of full
$N_1$-isotypic spaces in $V$. For every path in $W(x)$ the
first factor of $P_\gamma$
already has image in $W(x)$. Splitting each of these full
isotypic spaces by \eqref{he:pathidempotent} proves
\eqref{he:sumprojectors}. For distinct paths the two products of commuting idempotents
have orthogonal factors at the first index where the classes
differ.
\end{proof}

Thus the decomposition over $x$ can be read either from the
positive filtration on $W(x)$ or from the character idempotents
acting on the ambient representation. The equality of
projectors is independent of the Hermitian form used in its
proof.

\section{Constructing paths from the deepest group}\label{reverse}

Theorem~\ref{he:generalheis} assigns a Heisenberg datum
$(J,J_+,\phi,\eta)$ to a path $\gamma$. We now construct all paths
by extending linear characters, one step at a time, starting with
the deepest group.

Let $Q$ be a finite $p$-group with a filtration
\[
 Q=N_1\supseteq N_2\supseteq\cdots\supseteq N_{l+1}=1,
 \qquad [Q,N_i]\subseteq N_{i+1},
 \qquad N_i/N_{i+1}\text{ elementary abelian}.
\]
In our application $Q=G_{x,0+}/G_{x,r+}$ and the $N_i$ here are
the images of the groups in \S\ref{he:chains}. We take inverse
images of the subgroups constructed in $Q$ and inflate their
representations. This recovers exactly the paths on $G_{x,0+}$
whose last class on $G_{x,r+}$ is trivial. We keep track of the
individual paths before taking conjugacy classes.

\begin{thm}[Reverse construction]\label{back}
Initialize $J_{l+1}=J_{l+1,+}=1$ and $\phi_{l+1}=1$. Given the data
$(J',J'_+,\phi')=(J_{i+1},J_{i+1,+},\phi_{i+1})$ at step $i+1$, form sequentially
\begin{align}
 J_i &= \norm{N_i}(J'_+,\phi'),\label{revD}\\
 J_{i,+} &= \{d\in J_i : [d,J_i]\subset\ker\phi'\},\label{revC}\\
 \phi_i &= \text{any linear character of }J_{i,+}\text{ extending }\phi'.\label{revtheta}
\end{align}
Then $\ker\phi'$ is normal in $J_i$, the center of $J_i/\ker\phi'$ is
$J_{i,+}/\ker\phi'$, and at least one extension $\phi_i$ exists. The resulting
sequences of choices are in bijection with all paths
$\gamma=(\lambda_1,\dots,\lambda_{l+1})$ of irreducible classes along the chain. At
each step, the unique Heisenberg representation $\eta_i$ of $J_i$ containing
$\phi_i$ recovers $\lambda_i$ via
\[
 \lambda_i = \Ind_{J_i}^{N_i}\eta_i,\qquad
 \Ind_{J_{i,+}}^{N_i}\phi_i = (\dim\eta_i)\,\lambda_i.
\]
Moreover, writing $o_i$ for the number of distinct irreducible constituents of
$\lambda_i|_{N_{i+1}}$ and $e_i$ for their common multiplicity, we have
\begin{equation}\label{counts}
 o_i = [N_i : N_{i+1}J_i],\qquad
 e_i^2 = \frac{[J_i:J']}{[J_{i,+}:J'_+]},\qquad
 \#\{\text{extensions }\phi_i\} = [J_{i,+}:J'_+].
\end{equation}
In particular, both the subgroup $J_{i,+}$ and the multiplicity $e_i$ are determined
before the new character $\phi_i$ is chosen.
\end{thm}

\begin{proof}
Because every suffix $(\lambda_i,\dots,\lambda_{l+1})$ extends upward to a full path
on $Q$ (by taking constituents of inductions), Theorem~\ref{he:generalheis} applies
to any suffix. Moreover, the stabilizer of the suffix inside $N_i$ is $J_i$, its
path space in a model of $\lambda_i$ affords $\eta_i$, and its scalar subgroup is
$J_{i,+}$—all intrinsic to the suffix and independent of any upward extension.

Fix a suffix beginning at $\lambda'=\lambda_{i+1}$ and temporarily pick a parent
$\lambda_i\in\Irr(N_i)$ above it. By \eqref{he:entire}, $I_{N_i}(\phi')=J_i$. Since
$J_i$ normalizes $(J'_+,\phi')$ and every normalizer intertwines the pair, we deduce
$J_i=\norm{N_i}(J'_+,\phi')$, proving \eqref{revD} without using knowledge of
$\lambda_i$. In particular, $\ker\phi'\triangleleft J_i$.

Next, Theorem~\ref{he:generalheis} gives $[J_i,J_i]\subset J_{i,+}$, and
$[N_i,N_i]\subset N_{i+1}$ forces $[J_i,J_i]\subset J_{i,+}\cap N_{i+1}=J'_+$. In
the representation $\eta_i$, every commutator $[d,g]$ ($d,g\in J_i$) therefore acts
by the scalar $\phi'([d,g])$. By Schur's lemma, $d\in J_i$ acts by a scalar on
$\eta_i$ if and only if $[d,J_i]\subset\ker\phi'$, proving \eqref{revC}
independently of the temporary parent. Thus $J_{i,+}$ and the nondegenerate
commutator pairing on $J_i/J_{i,+}$ are determined prior to choosing $\phi_i$.

The temporary parent $\lambda_i$ already supplies one extension $\phi_i$ of $\phi'$
to $J_{i,+}$. Any other extension differs from it by a character of $J_{i,+}/J'_+$.
Since $J_{i,+}\cap N_{i+1}=J'_+$, the group $J_{i,+}/J'_+$ embeds into the
elementary abelian group $N_i/N_{i+1}$, so every character of $J_{i,+}/J'_+$ extends
to $N_i/N_{i+1}$. Twisting $\lambda_i$ by the inflation of this character leaves the
suffix unchanged and shifts the scalar character on $J_{i,+}$ by the prescribed
character. Thus every extension in \eqref{revtheta} arises from a path. Conversely,
any extension $\phi_i$ determines $\eta_i$ uniquely (by nondegeneracy of the pairing
on $J_i/J_{i,+}$) and hence determines $\lambda_i=\Ind_{J_i}^{N_i}\eta_i$, with no
duplication because $\lambda_i$ and the suffix uniquely determine $\phi_i$. The
formula $\Ind_{J_{i,+}}^{N_i}\phi_i=(\dim\eta_i)\lambda_i$ follows from
$\Ind_{J_{i,+}}^{J_i}\phi_i=(\dim\eta_i)\eta_i$ by induction in stages.

Finally, suffix transitivity identifies the inertia group of $\lambda'$ in $N_i$
with $N_{i+1}J_i$, giving $o_i=[N_i:N_{i+1}J_i]$. From
$\dim\eta_i/\dim\eta_{i+1}=e_i$ and $(\dim\eta_i)^2=[J_i:J_{i,+}]$, squaring gives
the second formula in \eqref{counts}, and the number of extensions is
$|(J_{i,+}/J'_+)^\vee|=[J_{i,+}:J'_+]$.
\end{proof}

This construction gives a model of each $\eta_i$ in terms of linear characters,
including when $p=2$. To build a model of $\eta_i$, let $B_i\subset J_i$ be the
preimage of a maximal isotropic subspace of $J_i/J_{i,+}$. Then $\phi_i$ is trivial on
$[B_i,B_i]$, so it extends to a linear character of $B_i$, and inducing any
extension to $J_i$ produces an irreducible representation of dimension
$[J_i:B_i]=[J_i:J_{i,+}]^{1/2}$ lying above $\phi_i$, which must be $\eta_i$.

Put $(J,J_+,\phi,\eta)=(J_1,J_{1,+},\phi_1,\eta_1)$. For any subgroup
$H\subseteq Q$, Mackey's formula for
$\Ind_{J_+}^Q\phi=(\dim\eta)\lambda_1$ gives
\begin{equation}\label{char}
 \dim\lambda_1^H = \frac{1}{\sqrt{[J:J_+]}}\,
 \#\bigl\{g\in H\backslash Q/J_+ : \phi|_{J_+\cap g^{-1}Hg}=1\bigr\}.
\end{equation}
For a closed subgroup of $G_{x,0+}$ we apply this formula to its
image in $Q$. We now return to the notation for the groups and
representations before passage to $Q$. In particular, taking $H=U_v\cap G_{x,t}$ for $t>0$ in
\eqref{char} tests whether the direction $v$ is admitted in the
sense of \eqref{op:dir}. Thus the opposition test of
\S\ref{op:sec:local} requires only the scalar pair. We will
reduce it to the vertices of the subdivided link after
Corollary~\ref{op:building}.

For a normal subgroup $H\triangleleft G_{x,0+}$, triviality
on $J_+\cap H$
is independent of the double coset. Since $\lambda_1^H$ is then
$G_{x,0+}$-stable, $H$ acts trivially on $\lambda_1$ if and only
if $\phi|_{J_+\cap H}=1$. This gives the local depth.

The paths beginning with a given $\lambda_1$ form a single
$G_{x,0+}$-orbit. In particular their stabilizers in any
subgroup of $G_{[x]}$ containing $G_{x,0+}$ are conjugate by
$G_{x,0+}$. We will use this both for the full fixer
(\S\ref{extension}) and for the pointwise fixer of the
retained directions (\S\ref{common}). Thus, for fixed $r$, the orbits of sequences in
Theorem~\ref{back} parametrize the irreducible representations of
$G_{x,0+}$ trivial on $G_{x,r+}$. Every smooth irreducible
representation occurs for some $r$.

Among automorphisms preserving the filtration, the stabilizer of
$(J_+,\phi)$ equals the stabilizer of the path $\gamma$. Indeed the
path determines the pair functorially. Conversely the pair determines
$J_{i,+}=J_+\cap N_i$, $\phi_i=\phi|_{J_{i,+}}$, and hence every $\lambda_i$ via
Theorem~\ref{back}. For $G_{[x]}$, this gives $K_\gamma=\norm{G_{[x]}}(J_+,\phi)$.
Replacing $N_{l+1}$ by any deeper strict filtration subgroup on which $\lambda_1$ is
trivial appends only trivial classes and leaves $(J,J_+,\phi,K_\gamma)$ unchanged.

\subsection{Normalizers in the ambient group}

Suppose now that $\gamma$ is a path in the terminal costalk
$W(x)$ of a supercuspidal $(\pi,V)$. Write $K=K_\gamma$ and
$I=\Stab_{G_{[x]}}(\lambda_1)$. Then
\begin{equation}\label{ambient}
 V[\phi]=L_\gamma,\qquad
 \norm{G}(J_+,\phi)=K,\qquad
 \norm{G}(G_{x,0+},\lambda_1)=I .
\end{equation}
Indeed, the first equality is \eqref{he:sumprojectors}.
An element normalizing $(J_+,\phi)$ preserves $V[\phi]$,
so it belongs to $\Stab_G(L_\gamma)=K$. Conversely $K$
preserves the path, hence its scalar pair. For the last equality,
$0\ne V[\lambda_1]\subseteq W(x)$ by Lemma~\ref{sel:central}.
An element $g$ normalizing $(G_{x,0+},\lambda_1)$ carries this
subspace into $W(gx)$ while preserving it. Directness in
\eqref{omega} forces $gx=x$, so the element belongs to $I$.
Every element of $I$ normalizes the pair by definition.
At the specified point $x$ the refined inducing pair therefore
recovers the groups
\[
 J=\{g\in G_{x,0+}:\pi(g)L_\gamma=L_\gamma\},\qquad
 J_+=\{g\in J:\pi(g)|_{L_\gamma}\ \text{is scalar}\}.
\]

\section{Recognizing proposed Heisenberg data}\label{he:comparison}

In Chapter~\ref{ch:comparison} the subgroups $J_+\triangleleft J$ and the character $\phi$ are
given in advance. We need to recognize them as the data of a path
without first computing all its constituents.

At any $x\in\cB$ choose a cutoff $r\ge0$ and take the chain
$G_{x,0+}=N_1\supsetneq\cdots\supsetneq N_{l+1}=G_{x,r+}$
as in \S\ref{he:chains}. Here $t_1<\cdots<t_l$ are the positive
jumps at $x$ up to $r$, which need not itself be a jump.
We do not yet need an ambient representation. A path here is a sequence of classes satisfying
the restriction conditions of \S\ref{he:chains} and ending in
the trivial class of $N_{l+1}$.
Suppose $J_+\triangleleft J\subset G_{x,0+}$ with a
$J$-invariant linear character $\phi$ of $J_+$ trivial on $N_{l+1}\subset J_+$, such
that $\sympV=J/J_+$ is a finite abelian $p$-group with nondegenerate
commutator pairing $(\bar u,\bar v)\mapsto\phi([u,v])$. Set $J_i=J\cap N_i$,
$J_{i,+}=J_+\cap N_i$, and $\sympV_i=J_i J_+/J_+\simeq J_i/J_{i,+}$. Assume the
following two conditions.
\begin{enumerate}[label=\textup{(\alph*)}]
\item Each $\sympV_i$ ($1\le i\le l$) is nondegenerate under the restricted commutator pairing.
\item For every $1\le i\le l$,
\begin{equation}\label{he:int}
 I_{N_i}(\phi|_{J_{i+1,+}}) = J_i.
\end{equation}
\end{enumerate}
The intertwining test in $N_i$ is performed on the \emph{next}
scalar subgroup $J_{i+1,+}$. It will determine the inertia group
of $\lambda_{i+1}$ in $N_i$.

\begin{prop}\label{he:test}
Under hypotheses~\textup{(a)} and \textup{(b)}, let $\eta_i$ be the unique
irreducible representation of $J_i$ containing $\phi|_{J_{i,+}}$. Then the induced
representations $\lambda_i=\Ind_{J_i}^{N_i}\eta_i$ are irreducible and form a path
$\gamma=(\lambda_1,\dots,\lambda_{l+1})$ with positive stabilizer $J_\gamma=J$. In
the induced model of $\lambda_1$, the simultaneous isotypic space affords $\eta_1$,
with scalar subgroup $J_+$ and scalar character $\phi$. If
$x\in\Omega(V)$ for a supercuspidal $(\pi,V)$ and $\lambda_1$
occurs in $W(x)$, then $\eta_\gamma\simeq\eta_1$ and
\begin{equation}\label{he:degree}
 e_\pi(t_i) = \frac{\dim\eta_i}{\dim\eta_{i+1}}
 = \left(\frac{|\sympV_i|}{|\sympV_{i+1}|}\right)^{1/2},\qquad
 \Mult(\pi) = \dim\eta_1.
\end{equation}
\end{prop}

\begin{proof}
We check that the given subgroups and characters satisfy the
reverse construction of Theorem~\ref{back}. Work modulo $N_{l+1}$
and put $\phi_i=\phi|_{J_{i,+}}$. The last triple is trivial.
At each earlier step $J_i$ normalizes $(J_{i+1,+},\phi_{i+1})$
by normality of $N_{i+1}$ and $J$-invariance of $\phi$. Since
every normalizer intertwines, \eqref{he:int} gives
\[
 J_i\subseteq\norm{N_i}(J_{i+1,+},\phi_{i+1})
       \subseteq I_{N_i}(\phi_{i+1})=J_i .
\]
This is \eqref{revD}. The two abelian quotients $J/J_+$ and
$N_i/N_{i+1}$ give
\[
 [J_i,J_i]\subseteq J_+\cap N_{i+1}=J_{i+1,+}.
\]
For $d\in J_i$ the condition $[d,J_i]\subseteq\ker\phi_{i+1}$
therefore says exactly that the image of $d$ is in the radical
of the pairing on $\sympV_i$. By \textup{(a)} this is equivalent
to $d\in J_{i,+}$, proving \eqref{revC}. Finally $\phi_i$
extends $\phi_{i+1}$ by definition. Theorem~\ref{back} gives the
asserted path, its stabilizer and the unique representations
$\eta_i$.

In particular, $\eta_i|_{J_{i+1}}\simeq a_i\eta_{i+1}$ by
\eqref{he:suffix}, with
$a_i=\dim\eta_i/\dim\eta_{i+1}=(|\sympV_i|/|\sympV_{i+1}|)^{1/2}$.
Mackey restriction gives
\begin{equation}\label{he:mack}
 \lambda_i|_{N_{i+1}} \simeq a_i \bigoplus_{g\in N_i/(N_{i+1}J_i)} {}^g\lambda_{i+1}.
\end{equation}
These conjugates are pairwise inequivalent since the inertia
group of $\lambda_{i+1}$ in $N_i$ is $N_{i+1}J_i$, as in the
proof of \eqref{counts}.

In the induced model of $\lambda_1$ the copy of $\eta_1$
supported on $J$ restricts to a sum of copies of $\eta_i$ on
$J_i$. Hence its $N_i$-span is a quotient of a sum of copies
of $\Ind_{J_i}^{N_i}\eta_i=\lambda_i$. The inducing copy thus
lies in the path space and exhausts it by \eqref{he:suffix}.
Its scalar pair is $(J_+,\phi)$ by Theorem~\ref{back}.

If $\lambda_1$ occurs in $W(x)$, then $r\ge\depth(\pi)$ since
$G_{x,r+}$ fixes a nonzero vector. Jumps above $\depth(\pi)$
append only trivial classes, with multiplicity one. Now
Theorem~\ref{he:path} identifies $\eta_\gamma$ with $\eta_1$,
and \eqref{he:mack} gives $e_\pi(t_i)=a_i$, proving \eqref{he:degree}.
\end{proof}

The proof also shows that in \textup{(b)} it suffices to check
the normalizer equality at each step,
\[
 \norm{N_i}(J_{i+1,+},\phi|_{J_{i+1,+}})=J_i .
\]
Once the path is obtained,
\eqref{he:entire} gives the full intertwining equality.

The equality $I_{G_{x,0+}}(\phi)=J$ alone does not ensure that
the conjugates in \eqref{he:mack} are pairwise inequivalent,
even under \textup{(a)}.
Indeed, take the standard vertex of $\SL_2(F)$ and $r=2$,
with $p$ odd. In the notation of Example~\ref{first:op:twoaverages},
work modulo $K_3$ and put $N_i=K_i/K_3$ for $1\le i\le3$.
Take $J=J_+=A D N_2$, a normal subgroup of index $q$ in $N_1$.
Extend the character of $D$ in that example to $\phi$ on $J$
by making it trivial on $A$ and $B\cap N_2$. This gives a
character since $N_2$ is central and $[A,D]\subseteq A\cap N_2$.
Every nonidentity coset of $J$ is represented by a lower
unipotent with entry of valuation one. As the element of $A$
varies, its commutators with this representative exhaust
$D\cap N_2$ by the calculation in that example. Thus
$I_{N_1}(\phi)=J$ and $\Ind_J^{N_1}\phi$ is irreducible.
But $I_{N_1}(\phi|_{N_2})=N_1$, and the restriction of this
induction to $N_2$ is $q$ copies of $\phi|_{N_2}$. The actual
multiplicity is therefore $q$, whereas $a_1=1$ since
$\sympV_1=\sympV_2=0$.

\begin{rem}\label{he:spaceid}
This recognition identifies the local symplectic spaces
$\leg_\pi(t_i)$ of \eqref{he:symp} with the orthogonal summands
in Theorem~\ref{he:generalheis}. Indeed, by \eqref{he:mack}
the image of every $N_{i+1}$-map from $\lambda_{i+1}$ to
$\lambda_i$ lies in the summand supported on $N_{i+1}J_i$.
Restriction to the inducing copy of $\eta_{i+1}$ followed by
evaluation at $1$ gives an isomorphism
\[
 \mathcal M_i=\Hom_{N_{i+1}}(\lambda_{i+1},\lambda_i)
       \simeq\Hom_{J_{i+1}}(\eta_{i+1},\eta_i).
\]
Indeed the inverse is induction of a map on the values of
functions, using $\eta_i|_{J_{i+1}}\simeq a_i\eta_{i+1}$.
The inertia quotient in \eqref{he:symp} is $A_i=J_i/J_{i+1}$.
Each class in $A_i$ has a representative $d\in J_i$ with
$\bar d\in\sympV_i\cap\sympV_{i+1}^{\perp}$, by multiplying by
an element of $J_{i+1}$ and using nondegeneracy of $\sympV_{i+1}$.
Then $[d,J_{i+1}]\subseteq J_{i+1,+}\cap\ker\phi$. Thus
conjugation by $d$ on $\eta_{i+1}$ is implemented by the identity.
Transporting the inducing functions by conjugation gives an
intertwiner on $\lambda_{i+1}$ preserving the inducing copy
pointwise. On the right side of the display the corresponding
projective lift is therefore $f\mapsto\eta_i(d)f$. For two such
representatives $d,e$ the scalar commutator is $\phi([d,e])$.
It follows that $\beta_i$ is the pullback of the commutator
pairing by the surjection
\[
 J_i/J_{i+1}\simeq A_i
     \longrightarrow \sympV_i\cap\sympV_{i+1}^\perp
\]
induced by orthogonal projection. Its kernel is $\Rad(\beta_i)$,
giving a canonical isometry
$\leg_\pi(t_i)\simeq\sympV_i\cap\sympV_{i+1}^\perp$.
This applies in particular to the intrinsic Heisenberg datum
of Theorem~\ref{he:generalheis}.
\end{rem}

\begin{cor}\label{he:recover}
In the setting of Proposition~\ref{he:test}, suppose
$\tau\simeq\Ind_K^{G_{[x]}}\rho$ for an irreducible representation $\rho$ of $K$ on
$L$, where $J\subset K\subset G_{[x]}$, $\rho|_{J_+}$ is $\phi$-isotypic, $K$
normalizes $(J,J_+,\phi)$, and $I_{G_{[x]}}(\phi)\subset K$.
Use the notation of \S\ref{he:chains} with $W$ the induced model
of $\tau$, identifying $L$ with the copy supported on $K$.
Then for the path $\gamma$ of Proposition~\ref{he:test} we have
$K_\gamma=K$, $\rho_\gamma\simeq\rho$, and $L_\gamma=L$.
\end{cor}

\begin{proof}
The group $K$ contains $Z$ by the intertwining hypothesis and
is open since it contains $N_{l+1}$. Thus it has finite index in
$G_{[x]}$. An element of $G_{[x]}$ intertwining $\rho$ also
intertwines its scalar character on $J_+$, so belongs to $K$.
Thus $\tau$ is irreducible by Mackey's formula and semisimplicity
after a central normalization as in \S\ref{tests}.

Since $N_{l+1}$ is normal in $G_{[x]}$ and acts trivially on
$L$, it acts trivially on $W$. Thus the identity of idempotents
\eqref{he:projector} gives $L_\gamma=P_\gamma W=W[\phi]$.
To compute this last space, take $f\in W[\phi]$. For
$g\in G_{[x]}$ and $j\in J_+\cap{}^gJ_+$ we have
\[
       \phi(j) f(g)=f(j^{-1}g)=\rho(g^{-1}jg)f(g)
                   ={}^g\phi(j)f(g).
\]
Hence $f(g)\ne0$ forces $g\in I_{G_{[x]}}(\phi)\subset K$.
As $J_+$ acts on $L$ through $\phi$, this proves $L_\gamma=L$.
The stabilizer of $\gamma$ is the normalizer of its scalar
pair by \S\ref{reverse}, hence is $K$ by the hypotheses.
Its action on $L$ is $\rho$.
\end{proof}

\section{A local test at a single point}\label{op:sec:local}

The levels $b_i$ of Theorem~\ref{sel:sequence} are obtained by
minimizing over the whole building. We shall recover the costalk
$E_{V,x}(s)$ at any specified $s\ge0$ from the restriction of
$V$ to $G_{x,0+}$, without first finding the $b_i$. The test
for a given constituent involves just the directions at $x$
admitted at levels $t>s$. In particular, at $s=0$ it recognizes
the terminal cosheaf.

The key is to follow a single irreducible $G_{x,0+}$-submodule
$R\subseteq E_x(t)$ as the point moves away from $x$. For $t>0$
the first step formula \eqref{first} suggests testing for a vector
of $R$ fixed by $U_v\cap G_{x,t}$. We prove that this test
remains exact after successive purifications. In fact, the
directions in which $R$ persists already detect the dimension of
the \emph{whole} support at $t$ (Proposition~\ref{op:germs}).

We now allow $V$ to be any smooth irreducible representation of
$G$. For a point $x\in\cB$ and an irreducible class $\lambda_1\in\Irr(G_{x,0+})$,
write $V[\lambda_1]$ for the full $\lambda_1$-isotypic subspace of $V$. We call an
occurring class $\lambda_1$ \emph{terminal at $x$} if
$V[\lambda_1]\subseteq\Endsp_x(V)$. Since every retained space $E_x(b)$ is a sum of
full $G_{x,0+}$-isotypic spaces, this is equivalent to saying that at least one copy
of $\lambda_1$ occurs in the terminal costalk at $x$.

Recall that the \emph{tangent cone} $\Tan_x\cB$ consists of germs of geodesic
segments emanating from $x$ together with their speeds, including the zero vector.
The germs represented inside an apartment $\cA$ through $x$ form its \emph{tangent
apartment}, identified with the real translation space $\vec\cA$ by taking initial
velocities. Two nonzero tangent vectors of equal length are \emph{opposite} if they
are negatives of one another in some common tangent apartment.

Fix $\lambda_1\in\Irr(G_{x,0+})$. Given a nonzero tangent vector $v\in\Tan_x\cB$,
extend its germ to a geodesic ray in an apartment through $x$ and let $U_v$ be the
unipotent radical of the parabolic subgroup associated with that ray, oriented so
that the Moy--Prasad filtration on $U_v$ increases along the ray. For each real
number $t>0$, define the cone of admitted directions at level $t$ by
\begin{equation}\label{op:dir}
 \Cdir_t(x,\lambda_1) = \{0\}\cup\bigl\{v\in\Tan_x\cB\setminus\{0\} : \lambda_1^{U_v\cap G_{x,t}}\ne0\bigr\},
 \qquad d_t(x,\lambda_1)=\dim\Cdir_t(x,\lambda_1).
\end{equation}
By \eqref{germfact} the forward radicals of two extensions of
the same germ are conjugate under $G_{x,0+}$. Since this group
normalizes $G_{x,t}$ and acts on $\lambda_1$, the fixed spaces
have the same dimension. We call the nonzero vectors of
$\Cdir_t(x,\lambda_1)$ \emph{admitted at $t$}. Their unit vectors
form the set $X_t$ of the introduction.

For $s\ge0$, the subscripts $s+$ on $\Cdir$, $d$, and $X$
mean that the test uses $G_{x,s+}$, or equivalently $G_{x,t}$
for $t>s$ sufficiently close to $s$. In particular $X_+=X_{0+}$.

By a \emph{plane} at $x$ we mean a linear subspace of some tangent apartment (of any
dimension, including $\{0\}$). A plane is \emph{admitted at $t$} if it is contained
in $\Cdir_t(x,\lambda_1)$. Correspondingly, a flat $\Pi$ in an apartment through $x$
is admitted at $t$ if its tangent plane $\vec\Pi$ at $x$ is admitted at $t$. The
cone dimension $d_t(x,\lambda_1)$ is the largest cone dimension of an admitted face
in the fine root subdivision of \S\ref{op:refined} below. For comparison put
\[
 f_t(x,\lambda_1) = \max\bigl\{\dim P : P\subseteq\Cdir_t(x,\lambda_1)\text{ is a plane at }x\bigr\}.
\]
Clearly $0\le f_t\le d_t$, with $f_t=d_t=0$ when $\Cdir_t=\{0\}$. For a single
closed ray, $d_t=1$ whereas $f_t=0$.

\begin{thm}[Local recognition]\label{op:recognition}
Let $V$ be smooth and irreducible, let $x\in\cB$, and suppose
$\lambda_1\in\Irr(G_{x,0+})$ occurs in $V$. Fix $s\ge0$ and
use the cosheaves of \S\ref{sel:alllevels}. The following are
equivalent.
\begin{enumerate}[label=\textup{(\roman*)}]
\item $V[\lambda_1]\subseteq E_{V,x}(s)$.
\item For every $t>s$, every nonzero vector of
$\Cdir_t(x,\lambda_1)$ has an opposite in $\Cdir_t(x,\lambda_1)$.
\item For every $t>s$, the cone $\Cdir_t(x,\lambda_1)$ contains
a plane of dimension $d_t(x,\lambda_1)$.
\end{enumerate}
When these conditions hold, $d_t(x,\lambda_1)=D_V(t)$ for
every $t>s$.

For $s=0$, condition \textup{(ii)} is opposition as defined
in the introduction. In particular,
\begin{equation}\label{op:terminal}
 \Endsp_x(V)=
 \bigoplus_{\substack{\lambda_1\in\Irr(G_{x,0+})\\
                       \lambda_1\ \mathrm{satisfies\ opposition}}}
 V[\lambda_1],\qquad
 x\in S_G(V)\iff\Endsp_x(V)\ne0 .
\end{equation}
\end{thm}

The strict inequality $t>s$ is essential. The first group
tested as $t$ increases from $s$ is $G_{x,s+}$. The group
$G_{x,s}$ for $s>0$ enters when one asks whether a constituent
survives \emph{below} $s$. For example, at the midpoint $y$ in
Example~\ref{op:midpoint}, the indicated class survives at $1/2$
and fails opposition at $t=1/2$.

In \textup{(ii)} the opposite of $v$ can depend on both $v$ and
$t$. The fixed spaces for the two radicals can have zero
intersection (Example~\ref{first:op:twoaverages}). To verify
\textup{(iii)} at a level with $d_t>0$, it suffices to find one
admitted opposite pair in faces of cone dimension $d_t$, as we
will see in the proof.

Even at level zero we test only subgroups of
$G_{x,0+}$. The larger group $G_{x,0}$ need not act on $\lambda_1$.
In particular one can recognize the canonical points of a
supercuspidal representation without knowing its depth in advance.

\section{The geometry of an isotypic space}\label{op:refined}

To connect the local cones $\Cdir_t(x,\lambda_1)$ with the global supports $S(t)$ of
Chapter~\ref{ch:weiss}, we first examine the fine simplicial structure on the unit
link of $x$ and then show that $\Cdir_t(x,\lambda_1)$ is precisely the germ at $x$
of the locus where an irreducible $G_{x,0+}$-submodule of class $\lambda_1$ belongs
to $E_y(t)$.

In each tangent apartment at $x$, subdivide the unit sphere by all relative root
hyperplanes passing through the origin—including the linear hyperplanes of relative
roots for which no affine wall passes through $x$. We call the resulting faces on
the unit link (and, by abuse of language, their cones in $\Tan_x\cB$) \emph{fine
faces}. A nonempty face of dimension $j$ on the unit link spans a cone of dimension
$j+1$, while $\{0\}$ has cone dimension $0$. For two apartments at $x$ use a transporter in
$G_{x,0}$ fixing their intersection pointwise, as in
\S\ref{filtration}. It identifies the relative root systems of
the corresponding split tori and fixes each common germ.
Thus the cuts agree on overlaps. With charts obtained by
$G$-transport from a fixed apartment, the linear changes of
charts are in the relative Weyl group, since the stabilizer
of the model apartment normalizes its split torus. Moreover,
any two closed fine chambers have small representatives in the
closures of original facets incident to $x$, so they lie in a
common apartment. This makes the finely subdivided unit link a
finite spherical building (possibly with thin panels). Since passing to a boundary
face of a fine face shrinks the associated unipotent radical, the unit directions in
$\Cdir_t(x,\lambda_1)$ form a subcomplex of this spherical link. A fine face with
associated Levi subgroup $M$ has linear span $\avec_M/\avec_G$ in its tangent
apartment.

Fix $t>0$ and use $\cE(t)=\cE_V(t)$, $E_y(t)=E_{V,y}(t)$ and
$S(t)=S_V(t)$ as in \S\ref{sel:alllevels}.

\begin{prop}\label{op:germs}
Let $R\subset E_x(t)$ be an irreducible $G_{x,0+}$-submodule of class $\lambda_1$. Then
\begin{align}
 \Cdir_t(x,\lambda_1) &= \text{the cone of germs at $x$ of }\{y\in\cB : R\subset E_y(t)\},\label{op:germ}\\
 d_t(x,\lambda_1) &= \dim S(t).\label{op:dim}
\end{align}
Moreover, within a sufficiently small ball centered at $x$, the set
$\{y : R\subset E_y(t)\}$ is convex in $\cB$. In particular, $\Cdir_t(x,\lambda_1)$
is a convex cone in $\Tan_x\cB$.
\end{prop}

\begin{proof}
It suffices to prove the proposition for positive $t\ge b_n$.
Indeed, if $0<t<b_n$, then $\ell_n=0$ and $\cE(t)=\cE(b_n)$.
The locus in \eqref{op:germ} consists locally of $x$ alone, and
$\Cdir_t\subseteq\Cdir_{b_n}=\{0\}$ by the result at $b_n$.

Choose a ball about $x$ small enough that for every $y$ in it
\[
 G_{y,t+}\subseteq G_{x,t}\subseteq G_{x,0+}\subseteq G_{y,0},
\]
using $t>0$ and \eqref{sandwich}. By Lemma~\ref{sel:central}
$p_y(t)$ acts on $R$ by zero or one. Thus $E_y(t)$ contains
either all of $R$ or no nonzero vector of $R$. The same applies
to $E_y(b)$ when $t$ is a trial below $b$.

\smallskip
\noindent\emph{Step 1. Short forward steps.}
We prove by induction on the number of purifications that for
any nonzero direction $v\in\Tan_x\cB$ with forward unipotent
radical $U=U_v$ and any point $y=x+\epsilon v$ ($0<\epsilon\ll1$),
\begin{equation}\label{op:transport}
 E_x(t)^{U\cap G_{x,t}} \subset E_y(t).
\end{equation}
For $t\ge r=\depth(V)$ this is immediate from \eqref{first},
since $G_{y,t+}$ is generated by $U\cap G_{x,t}$ together with
subgroups of $G_{x,t+}$. Suppose now that $\cE(t)$ is obtained
by purifying $\cE_i$ at $t$, where $b_{i+1}\le t<b_i$. Put
$b=b_i$. Applying
\eqref{op:transport} at level $b$ first (using $U\cap G_{x,b}\subset U\cap G_{x,t}$)
shows that any vector $a\in E_x(t)^{U\cap G_{x,t}}$ belongs to the old space
$E_y(b)$. Since $G_{y,b+}\subset G_{x,t+}\subset G_{y,0}$, the space $E_y(b)$ is a
sum of full $G_{x,t+}$-isotypic subspaces. Decompose $a=\sum_T a_T$ into its
$G_{x,t+}$-isotypic components. The projections commute with
$U\cap G_{x,t+}$, so this subgroup fixes each $a_T$. For
$a_T\ne0$ the full $T$-isotypic space lies in $E_y(b)$.

For each class $T$ with $a_T\ne0$, every copy of $T$ in $V$
passes \eqref{sel:test} at $x$ via the same incident old top cell
$\mathfrak c$ and apartment. Since $E_{\mathfrak c}(b)$ and
$E_y(b)$ both contain the full $T$-isotypic space,
$p_y(b)p_{\mathfrak c}(b)$ acts as the identity on it.
Apply Lemma~\ref{op:move} to a copy of $T$ using this cell and
the prescribed forward ray from $x$ through $y$. For the resulting line with backward radical $B$, the lemma provides
the backward fixed space and a propagating label. Projecting
$a_T$ onto an irreducible copy on which its component is nonzero
gives a forward fixed vector in the class $T$.
Thus $T$ is pure on this line. Applying Lemma~\ref{pure} on
the full isotypic space gives a $B\cap G_{x,t+}$-fixed vector
$b_T$ in it with $e_{U\cap G_{x,t+}}b_T=a_T$.
By \eqref{first}, $B\cap G_{y,t+}=B\cap G_{x,t+}$ and
$U\cap G_{y,t+}=U\cap G_{x,t}$. Averaging along the line
(\S\ref{line:average}) and using the label of Lemma~\ref{op:move} gives
\[
 e_{U\cap G_{x,t}} a_T = e_{U\cap G_{x,t}} b_T \in E_y(t).
\]
Here we used $U\cap G_{x,t+}\subseteq U\cap G_{x,t}$ to absorb
the first average. The larger group permutes the isotypic spaces.
Summing over $T$ before using $e_{U\cap G_{x,t}}a=a$
proves \eqref{op:transport}.

Now if $v\in\Cdir_t(x,\lambda_1)$ is nonzero, then $R^{U_v\cap G_{x,t}}\ne0$, so
\eqref{op:transport} places a nonzero vector of $R$ inside $E_y(t)$ for
$y=x+\epsilon v$, hence all of $R\subset E_y(t)$ by $G_{x,0+}$-stability.
Shrink the ball so that every cell meeting it has $x$ in its
closure. On each radial segment in this ball the cell is then
constant away from $x$. Hence the forward inclusion in
\eqref{op:germ} holds on one ball for all directions.

\smallskip
\noindent\emph{Step 2. Detecting a direction from a distant costalk.}
Let $p$ be the $G_{x,0+}$-isotypic projector onto $V[\lambda_1]$.
Suppose $z\ne x$ and $pE_z(t)\ne0$. Choose an irreducible
$G_{z,t+}$-summand $T\subseteq E_z(t)$ with $pT\ne0$.
If $t$ is a trial from $b$, let $\mathfrak c$ contribute to
$T$. Since $V[\lambda_1]\subseteq E_x(b)$, we have
$p\,p_x(b)=p$ by Lemma~\ref{sel:central}. Thus
$p_x(b)p_{\mathfrak c}(b)\ne0$. Apply Lemma~\ref{op:move}
at $z$ towards $x$ and orient the resulting line from $x$ to
$z$. The backward fixed space given by the lemma is now
$T^{U\cap G_{z,t+}}\ne0$. For $t\ge r$ we can use any line
through $x,z$, since $G_{z,t+}$ acts trivially on $T$.

The stationary factor normalizes $U\cap G_{z,t+}$ and thus
preserves its fixed space. By \eqref{iw} and the variation of
the root groups on the line,
\[
 T=\Span\bigl((B\cap G_{z,t+})\,T^{U\cap G_{z,t+}}\bigr),\qquad
 B\cap G_{z,t+}\subseteq G_{x,0+},\qquad
 U\cap G_{x,t}\subseteq U\cap G_{z,t+}.
\]
The last inclusion uses the strictly positive slopes on $U$.
Since $p$ commutes with $B\cap G_{z,t+}$, some vector of
$T^{U\cap G_{z,t+}}$ has nonzero image under $p$. The group
$U\cap G_{x,t}$ also commutes with $p$ because $t>0$.
It therefore fixes this image in $V[\lambda_1]$, so the
direction from $x$ to $z$ is admitted.

This applies in particular when $R\subseteq E_z(t)$, proving
the reverse inclusion in \eqref{op:germ}. For \eqref{op:dim}
take a top cell of $S(t)$. The translates of its costalk span
$V$ by irreducibility. Thus some translate $\mathfrak c'$ has
$pE_{\mathfrak c'}(t)\ne0$. In an apartment containing $x$ and
$\mathfrak c'$, all vectors from $x$ to points of $\mathfrak c'$
are admitted, including zero by convention. They form a set of
dimension $\dim S(t)$. The opposite inequality follows from
\eqref{op:germ}, since the locus there lies in $S(t)$.

\smallskip
\noindent\emph{Step 3. Convexity.}
Let $y,z$ lie in the chosen ball with $R\subseteq E_y(t)\cap E_z(t)$,
and take $w\in[y,z]$. The ball is convex, so $p_w(t)$ acts on
$R$ by zero or one. By \eqref{sel:convex},
\[
 \left.p_z(t)p_w(t)p_y(t)\right|_R
       =\left.p_z(t)p_y(t)\right|_R=\id_R .
\]
Thus $p_w(t)$ acts by one and $R\subseteq E_w(t)$.
Passing to the conical germ at $x$ proves convexity of
$\Cdir_t(x,\lambda_1)$ in $\Tan_x\cB$.
\end{proof}

\section{Opposition along the positive filtration}\label{op:local}

We first explain how to enter the initial cosheaf using only
local information. We then characterize survival in a single
trial. To reach a prescribed $s$ we will apply these tests down
to $s$, stopping before any test at $t=s$.

\subsection{Reading the depth locally}

For $\lambda_1\in\Irr(G_{x,0+})$, define its \emph{local depth} at $x$ to be
\[
 a = a(x,\lambda_1) = \min\{s\ge0 : \lambda_1(G_{x,s+})=1\},
\]
which exists by smoothness and discreteness of the Moy--Prasad jumps. Whenever
$a>0$, the commutator inclusion $[G_{x,0+},G_{x,a}]\subset G_{x,a+}$ implies that
$G_{x,a}$ acts on $\lambda_1$ through a single scalar character $\chi$, which is
nontrivial by minimality of $a$.

\begin{lem}\label{op:depthlemma}
Suppose $\lambda_1\in\Irr(G_{x,0+})$ occurs in $V|_{G_{x,0+}}$, with local depth
$a=a(x,\lambda_1)$. If either $a=0$, or $a>0$ and $\Cdir_a(x,\lambda_1)$ contains a
plane of full dimension $d_a(x,\lambda_1)$ in some tangent apartment, then
$\depth(V)=a$.
\end{lem}

\begin{proof}
We have $r=\depth(V)\le a$ since $V[\lambda_1]\subseteq V^{G_{x,a+}}$.
Suppose $r<a$. Then $a>0$ and $E_x(a)=V^{G_{x,a+}}$. By
Proposition~\ref{op:germs} and \eqref{sel:dimensions},
\[
             d_a(x,\lambda_1)=D_V(a)=\dim\cB .
\]
Thus the plane in the hypothesis is an entire tangent apartment.
We will use just a generic direction in this apartment and its
opposite.

Put $H=G_{x,a}$ and let $p$ be the $G_{x,0+}$-isotypic
projector onto $V[\lambda_1]$. The translates of a nonzero
initial costalk span $V$, so there is a point $y$ with
$pV^{G_{y,r+}}\ne0$. Since $p$ commutes with $H$, the scalar
character $\chi$ of $H$ is trivial on $H\cap G_{y,r+}$.
In particular $y\ne x$, as $\chi\ne1$, so $\dim\cB>0$.

Choose an apartment $\cA$ realizing the admitted plane and a
direction $f$ in it off all relative root hyperplanes. Take
an apartment $\cA_1$ containing $y$ and the germ of $f$ at $x$.
Indeed it suffices to take an apartment containing $y$ and a
point of the facet entered by that germ. The fine subdivisions
agree on overlaps, so $f$ is generic also in $\cA_1$.
Write $P=MU$ for its forward parabolic in $\cA_1$.
Then $M$ is the centralizer of the split torus of $\cA_1$.
Its filtration is constant on the whole apartment, so
\[
        M\cap H=M\cap G_{y,a}\subseteq G_{y,r+}.
\]
Thus $\chi$ is trivial on $M\cap H$. Admission of $f$ gives
triviality on $U\cap H$, hence on $P\cap H$ by \eqref{iw}.

To return to $\cA$, choose a transporter $g\in G_{x,0}$ fixing
the germ of $f$. The reversed factorization in \eqref{germfact}
writes $g=bh$ with $b\in G_{x,0+}$ and $h\in P\cap G_{x,0}$.
Thus $g(P\cap H)g^{-1}=b(P\cap H)b^{-1}$. Since $G_{x,0+}$
preserves $\chi$, this character is trivial on the forward
parabolic in $H$ computed in $\cA$. Here $-f$ is admitted as well,
so $\chi$ is trivial on the opposite radical in $H$. By \eqref{iw}
this contradicts $\chi\ne1$.
\end{proof}

\subsection{Survival at the next trial}

Suppose $b>0$ is a retained level with $\ell=\dim S(b)>0$, and let $R\subset E_x(b)$
be an irreducible $G_{x,0+}$-submodule of class $\lambda_1$. Fix a trial level
$0\le s<b$. In this lemma $E_x(s)$ denotes the trial from $b$,
as in Definition~\ref{sel:trial}. It agrees with $E_{V,x}(s)$
down to and including the next retained level. Below that
level the trial from $b$ is zero.

\begin{lem}\label{op:trial}
In the situation above, we have
\begin{equation}\label{op:trialformula}
 R\subset E_x(s)
 \quad\Longleftrightarrow\quad
 \Cdir_{s+}(x,\lambda_1)\text{ contains an $\ell$-dimensional plane in some tangent apartment}.
\end{equation}
When these equivalent conditions hold, every irreducible $G_{x,s+}$-submodule
$T\subset R$ is pure along some $\ell$-flat through $x$. Moreover, if
$T^{U\cap G_{x,s+}}\ne0$ for a prescribed ray from $x$ with forward radical $U$,
then this $\ell$-flat can be chosen to contain that ray in an apartment through the
ray.
\end{lem}

\begin{proof}
Suppose first that $R\subset E_x(s)$, and let $T\subset R$ be an irreducible
$G_{x,s+}$-submodule. By \eqref{sel:test}, $T$ contributes via an incident
old top cell $\mathfrak c$ and a flat $\Pi=\aff_{\cA}(\mathfrak c)$.
Purity along $\Pi$ and \eqref{subflat} give
$\vec\Pi\subseteq\Cdir_{s+}(x,\lambda_1)$, with $\dim\Pi=\ell$.
If in addition
$T^{U\cap G_{x,s+}}\ne0$ for a prescribed ray, then by nesting the direction of that
ray lies in $\Cdir_b(x,\lambda_1)$, so Proposition~\ref{op:germs} gives
$R\subset E_y(b)$ for points $y$ along the ray near $x$. Both $E_{\mathfrak c}(b)$ and $E_y(b)$ contain $T$, so
$p_y(b)p_{\mathfrak c}(b)\ne0$. The final assertion of
Lemma~\ref{op:move} produces an $\ell$-flat $\Pi'$ containing the ray along which
$T$ is pure.

Conversely, suppose $\Cdir_{s+}(x,\lambda_1)$ contains an $\ell$-plane, and let
$\Pi$ be the corresponding affine $\ell$-flat through $x$ in its apartment. By
nesting, $\vec\Pi\subset\Cdir_b(x,\lambda_1)$, so by \eqref{op:germ} a neighborhood
of $x$ in $\Pi$ is covered by the closures of finitely many
incident cells of $S(b)$ in this apartment on which $R\subset E_y(b)$.
Their intersections with $\Pi$ cannot all have dimension less
than $\ell$. Since each cell has dimension at most $\ell$, at
least one is an old top cell $\mathfrak{c}$ with $\aff(\mathfrak{c})=\Pi$.
Choose a generic direction in $\vec\Pi$ with groups $U,M,B$,
and set $H=G_{x,s+}$, $A=U\cap H$, and
$B'=B\cap H$. Both $R^A$ and $R^{B'}$ are nonzero by hypothesis.
Apply the test following Lemma~\ref{labels:normal} to
$H\triangleleft G_{x,0+}$ with the factorizations \eqref{iw}.
Some irreducible $H$-summand of $R$ is pure along $\Pi$, so
it contributes to $E_x(s)$ via $\mathfrak{c}$ and the given
apartment. Since $E_x(s)$ is $G_{x,0+}$-stable and $R$ is
irreducible, $R\subseteq E_x(s)$.
\end{proof}

\subsection{Proof of Theorem~\ref{op:recognition}}

Fix a copy $R$ of $\lambda_1$ in $V$. At each level the costalk
contains $R$ if and only if it contains the full isotypic space.
For brevity write $\Cdir_t=\Cdir_t(x,\lambda_1)$ and
$d_t=d_t(x,\lambda_1)$.

\begin{proof}[Proof of Theorem~\ref{op:recognition}]
Suppose first that $R\subseteq E_x(s)$. For every $t>s$ we have
$R\subseteq E_x(t)$ by monotonicity. Proposition~\ref{op:germs}
gives $d_t=D_V(t)$. Write $r=\depth(V)$.
For $t>\max\{s,r\}$ the group $G_{x,t}$ acts trivially on $R$,
since $R\subseteq E_x(\max\{s,r\})$. Thus the entire tangent
cone is admitted. If $s<t\le b_n$, we have $d_t=0$
and both conditions hold.

It remains to consider $t>s$ with $b_{i+1}<t\le b_i$. Choose
$u$ with $\max\{s,b_{i+1}\}\le u<t$ so close to $t$ that
$G_{x,u+}=G_{x,t}$. Then $R\subseteq E_x(u)$, a trial from
$b_i$. Lemma~\ref{op:trial} gives an admitted plane of dimension
$\ell_i=D_V(t)$. Moreover, for any admitted ray, some irreducible
$G_{x,t}$-summand of $R$ has a nonzero vector fixed by the
forward radical in $G_{x,t}$. The last assertion of the lemma
gives a flat containing the ray on which this summand is pure.
The opposite ray in this flat is admitted. This proves
\textup{(ii)} and \textup{(iii)}.

For \textup{(ii)} $\Rightarrow$ \textup{(iii)}, fix $t>s$
with $d_t>0$. Choose $v$ in the interior of an admitted fine
face of cone dimension $d_t$ and choose an admitted opposite
in a common apartment. Apply the test following
Lemma~\ref{labels:normal} to $H=G_{x,t}\triangleleft G_{x,0+}$.
It gives a summand of $R|_H$ pure for the line through $v$.
The vector $v$ is generic in the span of its fine face, so the summand is pure
along this span by \S\ref{line:average}. Restricting to every
line in the span by \eqref{subflat} shows that the whole plane
is admitted. For $d_t=0$ take the zero plane.

Finally assume \textup{(iii)}. Put $a=a(x,\lambda_1)$. If
$a\le s$, then $r\le a\le s$ and $R\subseteq V^{G_{x,s+}}=E_x(s)$.
This settles that case. Suppose now that $a>s$.
The plane at $a$ gives $a=r$ by
Lemma~\ref{op:depthlemma}. Thus $R\subseteq E_x(r)$.

We descend from $r$ to $s$. Suppose we have reached $b_i>s$
with $i<n$. Set $c=\max\{s,b_{i+1}\}$. Subdivide $(c,b_i]$
into finitely many intervals $(u,t]$ on each of which the
filtration group is constant, so $G_{x,u+}=G_{x,t}$. Work
from the largest interval endpoint downwards. If
$R\subseteq E_x(t)$, then
\[
 d_t=D_V(t)=\ell_i
\]
by Proposition~\ref{op:germs} and \eqref{sel:dimensions}.
The plane supplied by \textup{(iii)} is therefore an
$\ell_i$-plane in $\Cdir_{u+}$. Since $R\subseteq E_x(b_i)$,
Lemma~\ref{op:trial} applied to the trial from $b_i$ places
$R$ in $E_x(u)$. This proves membership at $c$. Repeat until
we reach $s$ or $b_n$. In the latter case, if $s<b_n$ the
cosheaf is constant down to $s$. This proves \textup{(i)}.

Taking $s=0$ and summing the full isotypic spaces gives
\eqref{op:terminal}. Only finitely many tests are needed.
Above $a$ all directions are admitted. On $(0,a]$ there are
only finitely many subgroups $G_{x,t}$ and fine faces to test,
and the averages can be computed in $G_{x,0+}/G_{x,a+}$.
\end{proof}

\begin{cor}[Reading the numerical invariants at one point]\label{op:invariants}
Let $\lambda_1$ be terminal at $x$. Then $a(x,\lambda_1)=\depth(V)$
and $d_t(x,\lambda_1)=D_V(t)$ for all $t>0$. In particular,
\begin{equation}\label{op:profile}
 d_t(x,\lambda_1)=\ell_i\qquad(b_{i+1}<t\le b_i).
\end{equation}
A single terminal constituent therefore determines every
positive retained level and its support dimension. If $V$ is
supercuspidal it determines the whole list.
\end{cor}

\begin{proof}
The local depth is at least $\depth(V)$ by occurrence and at
most $\depth(V)$ by inclusion in the initial costalk. Apply
Theorem~\ref{op:recognition} at $s=0$ and use
\eqref{sel:dimensions} and \eqref{sel:drops}. For a supercuspidal
the final dimension is zero, including when $b_n=0$.
\end{proof}

In general the dimension at zero requires more information.
For instance, suppose $\dim\cB>0$ and take a depth-zero
supercuspidal with canonical point $x$. It and the trivial
representation both have terminal constituent $1$ at $x$.
Their terminal supports have dimensions $0$ and $\dim\cB$,
respectively.

We can now describe the geometry of the subset $X_t$ introduced
before Theorem~\ref{intro:completion}. The ambient link is the
spherical building described in \S\ref{directions:clt}. Local
recognition gives a further assertion about the admitted subset.

\begin{cor}[Geometry of the admitted link]\label{op:building}
Fix $\lambda_1\in\Irr(G_{x,0+})$ and $t>0$. Suppose that
for every $u\ge t$ each direction in $X_u$ has an opposite
in $X_u$. This holds at every $t>0$ for a terminal class.
Then either $\Cdir_t(x,\lambda_1)=\{0\}$ and $X_t$ is
empty, or $X_t$ is a convex completely reducible subcomplex of
the finely subdivided link. In the latter case any two simplices
of $X_t$ lie on a common round sphere of dimension $d_t-1$
contained in $X_t$ and lying in an ambient tangent apartment.
Metrically, $X_t$ is a spherical building, possibly with a round
sphere factor.
\end{cor}

\begin{proof}
Suppose $X_t$ is nonempty. Realize $\lambda_1$ in a smooth
irreducible $V$, for example a simple quotient of
$\cind_{G_{x,0+}}^G\lambda_1$. The finite-dimensional inducing
copy generates, so a chain of proper submodules has proper union.
A maximal proper submodule therefore exists, and the irreducible
inducing copy embeds in the resulting quotient. By
Theorem~\ref{op:recognition}, the hypothesis at $u>t$ puts
$V[\lambda_1]$ in $E_{V,x}(t)$. Proposition~\ref{op:germs}
therefore gives convexity. On the link this means that the
geodesic between points at distance less than $\pi$ lies in
$X_t$. The hypothesis at $u=t$ gives complete reducibility,
since an opposite of an interior point of a simplex lies in
the interior of an opposite simplex. The spherical building
conclusions then follow from Kramer's structure theorem for completely reducible
subcomplexes of spherical buildings \cite[Corollary~3.2 and Theorem~3.8]{Kra} (where
in dimension $0$ on the unit link, complete reducibility simply means a set of at
least two mutually opposite points).

For the apartment assertion, take the common sphere $S$
given by Kramer's theorem, a \emph{Levi sphere} in his terminology.
Choose two opposite fine chambers (maximal simplices) in $S$
and an ambient tangent apartment containing them. If $\dim S=0$, these are
the two points of $S$. Otherwise the short arcs joining points
of the two chambers fill $S$. Indeed, in the Euclidean cone
over $S$, write a nonzero vector $w$ as $(w+a)-a$, where $a$
is sufficiently far along an interior ray of the first chamber
not parallel to $w$. Then $w+a$ lies in the same open chamber
cone as $a$. The direction of $w$ lies on the unique short arc
from the direction of $w+a$ to that of $-a$.
Thus $S$ lies in this tangent apartment, where it is the unit sphere
of the span of either chamber.
\end{proof}

Corollary~\ref{op:building} describes the link attached to a
single constituent $\lambda_1$. At an intermediate level the
support $S(t)$ can combine branches arising from different
constituents.

\smallskip
\noindent\emph{Testing only vertices.}
In Theorem~\ref{op:recognition}\textup{(ii)} it suffices to test
the vertices of $X_t$ in the fine subdivision at the filtration
jumps $t$ with $s<t\le a(x,\lambda_1)$. Indeed, above the local
depth the whole link is admitted. Up to the local depth the
test at each level agrees with the test at the least jump
greater than or equal to that level. If opposition fails, take
the largest failing jump $t$. Opposition for all $u>t$ gives
convexity of $X_t$ as in the preceding proof. For a convex
subcomplex of a spherical building, an opposite in the
subcomplex for each vertex implies complete reducibility
\cite[Proposition~2.4]{Kra}. Each point of a simplex then has
its antipode in an opposite simplex, contrary to failure at $t$.

\subsection{Testing a pair of opposite directions by translation}\label{op:translation}

There is a useful way to test two opposite directions at once.
It will allow us to apply the intertwining theorem for simple
characters in \S\ref{gl:directions}. We work here with arbitrary
$G$. Fix $\lambda\in\Irr(G_{x,0+})$ and $t>0$. Let $MU,MB$
correspond to a pair of opposite directions in an apartment
through $x$. Choose a cocharacter of its split torus with the
same root signs as the first direction and evaluate it at
$\varpi_F$ to obtain $z$. Such a cocharacter exists since the
root face is rational. Thus $z$ centralizes $M$ and contracts
$U$, and $z^{-1}$ contracts $B$.

\begin{lem}\label{op:translate}
Both directions are admitted by $\lambda$ at $t$ if and only if
\[
            z^h\in I_G(\lambda|_{G_{x,t}})
            \quad\text{for all sufficiently large integers }h.
\]
It suffices that this hold for arbitrarily large $h$.
\end{lem}
\begin{proof}
Write $P=G_{x,0+}$, $Q=G_{x,t}$ and $A=U_Q$, $D=M_Q$,
$C=B_Q$ as in \eqref{iw}. For $h>0$ we have
$z^hAz^{-h}\subseteq A$ and $z^{-h}Cz^h\subseteq C$.
Uniqueness of the factors in the open cell gives
\[
 Q\cap{}^{z^h}Q=(z^hAz^{-h})DC .
\]
For all sufficiently large $h$ the two contracted groups act
trivially on $\lambda$, by compactness and smoothness.
An intertwiner $T$ from \({}^{z^h}(\lambda|_Q)\) to $\lambda|_Q$
on the intersection must then satisfy $T=Te_A=e_CT$ and
commute with $D$. Conversely these conditions suffice, by the
displayed factorization. Thus $T\ne0$ requires both fixed spaces.

If both are nonzero, $T=e_Ce_A$ satisfies the conditions
and is nonzero by the test following Lemma~\ref{labels:normal}
applied to $Q\triangleleft P$.
\end{proof}

\begin{cor}[Recognizing the refined inducing pair]\label{pair:recognition}
Let $(\pi,V)$ be irreducible supercuspidal and fix $x\in\cB$. Take a path
$\gamma$ in the positive filtration at $x$ as in Theorem~\ref{back},
with initial class $\lambda_1$ and scalar pair $(J_+,\phi)$.
Suppose $V[\phi]\ne0$. Then
\[
 V[\phi]\cap W_\pi(x)\ne0
 \quad\Longleftrightarrow\quad
 \lambda_1\text{ satisfies opposition at }x .
\]
In this case $x$ is canonical and the refined inducing pair
attached to $\gamma$ is the normalizer $\norm{G}(J_+,\phi)$
with its action on all of $V[\phi]$.
\end{cor}

\begin{proof}
By Theorem~\ref{back},
$\Ind_{J_+}^{G_{x,0+}}\phi=(\dim\eta)\lambda_1$.
Thus $V[\phi]\subseteq V[\lambda_1]$ by Frobenius reciprocity.
The terminal costalk is a sum of full $G_{x,0+}$-isotypic spaces
by Lemma~\ref{sel:central}. Hence it meets $V[\phi]$ nontrivially
exactly when it contains $V[\lambda_1]$. Apply
Theorem~\ref{op:recognition} at $s=0$. In this case $\gamma$
is a path in $W_\pi(x)$, up to appending or deleting trailing
trivial classes, so \eqref{ambient} gives the assertion.
\end{proof}

\section{Contragredients, twists and external tensor products}\label{op:examples}

Local recognition lets us compare two constructions at the
same real level $s$, even when their retained levels differ.
We use the notation of \S\ref{sel:alllevels} and write $p_{V,x}(s)$
for the projector onto $E_{V,x}(s)$.

\subsection{The contragredient}

\begin{prop}\label{op:contragredient}
The smooth contragredient $V^\vee$ has the same retained levels
and supports as $V$. At every $s\ge0$ evaluation induces perfect
pairings
\[
 E_{V,x}(s)\times E_{V^\vee,x}(s)\longrightarrow\C,\qquad
 p_{V^\vee,x}(s)=p_{V,x}(s)^{\rm t}.
\]
For a face $\sigma\le\tau$, the cosheaf inclusion from $\tau$
to $\sigma$ for $V^\vee$ is dual to the sheaf restriction from
$\sigma$ to $\tau$ for $V$.
\end{prop}

\begin{proof}
By admissibility $V^\vee$ is irreducible and the fixed spaces
for each compact open subgroup in $V$ and $V^\vee$ are in perfect
duality, by averaging. In particular the depths agree.

Fix $x$. The transpose of the isotypic projector for a class
$\lambda_1$ of $G_{x,0+}$ is the projector for $\lambda_1^\vee$,
by inversion in the character integral. For any closed subgroup
$A$ of $G_{x,0+}$, averaging identifies
$(\lambda_1^\vee)^A$ with $(\lambda_1^A)^*$. Thus
$\lambda_1^\vee$ and $\lambda_1$ have the same admitted cones.
By Theorem~\ref{op:recognition}, the two isotypic spaces
therefore occur at exactly the same levels in the respective
cosheaves. This proves the transpose formula.
Restriction to $E_{V,x}(s)$ has inverse
\[
 E_{V,x}(s)^*\longrightarrow E_{V^\vee,x}(s),\qquad
 f\longmapsto f\circ p_{V,x}(s).
\]
The functional on the right is smooth since the projector is
$G_{x,0+}$-equivariant and its image is finite dimensional.
The pairings give equal supports, hence equal retained levels
by \eqref{sel:drops} and the stopping rule.

Finally let $v\in E_{V,\sigma}(s)$ and
$f\in E_{V^\vee,\tau}(s)$. Then $f(v)=f(p_{V,\tau}(s)v)$.
This is precisely the asserted adjointness for the two maps
following \eqref{sel:faces}.
\end{proof}

In particular, for a supercuspidal $\pi$ the canonical points
of $\pi^\vee$ are those of $\pi$, and its inducing representation
at $x$ is $\tau^\vee$. On this discrete support there are no
incidences between distinct cells.

\subsection{Character twists and products}

For a product $G_1\times G_2$ write $\cB_1\times\cB_2$ for the
reduced building. The external product of two cellular cosheaves
has costalk $E_{1,x_1}\otimes E_{2,x_2}$ at $(x_1,x_2)$, with
the tensor products of the two incidence maps on product cells.

\begin{prop}[Character twists and products]\label{op:twists}
Let $V$ be a smooth irreducible representation of $G$ and $\chi$
a smooth character of $G$. For every $s\ge0$ we have
\[
 \cE_{V\otimes\chi}(s)=\cE_V(s)\otimes\chi .
\]
Thus the underlying subspaces, projectors and supports are
unchanged, with transport by $g$ multiplied by $\chi(g)$.

Let $V_j$ be smooth irreducible representations of $G_j$ for
$j=1,2$, and put $V=V_1\boxtimes V_2$. Then
$\depth(V)=\max\{\depth(V_1),\depth(V_2)\}$ and, for every
$s\ge0$,
\begin{equation}\label{op:product}
 \begin{aligned}
 \cE_V(s)&=\cE_{V_1}(s)\boxtimes\cE_{V_2}(s),\\
 S_V(s)&=S_{V_1}(s)\times S_{V_2}(s),\\
 D_V(s)&=D_{V_1}(s)+D_{V_2}(s).
 \end{aligned}
\end{equation}
In particular the terminal costalks are tensor products and
the terminal supports are Cartesian products.
\end{prop}

\begin{proof}
A smooth character is trivial on each parabolic unipotent radical.
Indeed a split central element of the Levi contracts the radical
under successive conjugations, and the character is constant on
conjugacy classes and trivial near $1$. Thus twisting does not
change the admitted cones. Apply Theorem~\ref{op:recognition}
to the corresponding isotypic spaces.

For clarity, $V_1\boxtimes V_2$ is irreducible. Write a nonzero
vector as $\sum_{j=1}^m v_j\otimes w_j$ with both families
linearly independent. The $G_1$-span of $(v_1,\dots,v_m)$
is $V_1^m$. Otherwise this semisimple module would have a
nonzero map to $V_1$ killing the tuple, contrary to Schur's
lemma and independence. Hence the $G_1$-span of the given
vector contains $V_1\otimes w_1$, whose $G_2$-span is $V$.

In product apartments the roots come from the separate factors
and the torus filtrations are products. Thus the filtration
groups at $x=(x_1,x_2)$ are products at the same level. In
particular
\[
 V^{G_{x,s+}}=
 V_1^{(G_1)_{x_1,s+}}\otimes V_2^{(G_2)_{x_2,s+}},
\]
which proves the depth formula. The irreducibles of $G_{x,0+}$
are external products $\lambda\boxtimes\mu$ by passage to
finite quotients. Their full isotypic spaces are
$V_1[\lambda]\otimes V_2[\mu]$, by the character projectors.

The tangent cone of the product is the product of the tangent
cones. The radical for $(v_1,v_2)$ is the product of the radicals
for $v_1,v_2$, with the trivial radical for a zero component.
Taking fixed vectors therefore gives
\[
 \Cdir_t(x,\lambda\boxtimes\mu)=
 \Cdir_t(x_1,\lambda)\times\Cdir_t(x_2,\mu).
\]
In particular the cone dimensions add. Opposites in a product
apartment are obtained by taking opposites in both factors,
leaving zero components fixed. Conversely testing $(v_1,0)$
and $(0,v_2)$ recovers opposition in each factor. Applying
Theorem~\ref{op:recognition} for $t>s$ gives the first equality
of \eqref{op:product} on costalks. The incidence maps agree
because they are inclusions. The other two equalities follow
by taking supports and dimensions of product cells.
\end{proof}

\begin{cor}\label{op:productlevels}
To obtain the retained list for a product, start at the larger
depth $r$. Below $r$ retain, in decreasing order, each positive
level at which at least one of the two support dimensions drops.
At every such level, including $r$, add the two dimensions at
that level. Append $(0,D_{V_1}(0)+D_{V_2}(0))$ if the last
level is positive and its dimension is positive.
\end{cor}

\begin{proof}
Both functions $D_{V_j}$ are nondecreasing, so a strict
inequality in \eqref{sel:drops} for their sum is equivalent
to a strict inequality for at least one summand. Apply the
stopping rule in \S\ref{sel:alllevels}.
\end{proof}

\begin{ex}\label{op:productexamples}
Take the depth-$1/2$ midpoint representation of $\SL_2(F)$ in
\S\ref{twovertices} and the trivial representation of a second
copy of $\SL_2(F)$. The first factor has discrete terminal
support and the second has the whole tree as support at every
level. The product has list
\[
                         (1/2,1),\quad (0,1).
\]
Its terminal support is a disjoint union of trees, one over
each midpoint. This exhibits the possible equality of dimensions
at the final step in Theorem~\ref{sel:sequence}.

For a different phenomenon take the representation of
\S\ref{wildexample}, with list $(1/2,1),(0,0)$, and a character
of $F^\times$ of depth $1$. The reduced building of the second
factor is a point. The list for the product is
\[
                         (1,1),\quad (0,0).
\]
The smaller initial depth $1/2$ disappears because the support of
the first factor already has full dimension there.
\end{ex}

A character twist can also change the initial depth, although
it preserves $D_V(s)$ for every $s$.

\begin{ex}[Depth zero and a positive-depth twist]\label{op:midpoint}
For a depth-zero supercuspidal $V$ the terminal spaces are
$V^{G_{x,0+}}$. A twist by a character $\chi$ of depth $a>0$
has the same canonical points. At each of them $G_{x,0+}$ acts
on the new inducing space by $\chi|_{G_{x,0+}}$. All directions
are admitted at every $t>0$. The local depth of this character
is $a$ by Lemma~\ref{op:depthlemma} applied to $\chi$.
Corollary~\ref{op:invariants} therefore gives the list
$(a,\dim\cB),(0,0)$ when $\dim\cB>0$.

Even for $\GL_2(F)$, the local depth and the dimensions $d_t$ together do not
determine whether opposition holds. Start with a depth-zero supercuspidal $V$
containing an inflated cuspidal representation of $\GL_2(k)$ at the standard vertex
$x$, and twist it by $\chi=\xi\circ\det$ where $\xi:F^\times\to\C^\times$ has depth
$1$. Let $y$ be the midpoint of the standard edge (whose Iwahori reduces to the
upper triangular Borel). Before twisting, $G_{y,0+}$ acts through
the upper unipotent group over $k$ on the inflated cuspidal subspace.
By cuspidality every eigenline in that subspace carries a nontrivial
character there. Choose one such line and let $\lambda_{1,y}\in\Irr(G_{y,0+})$
be its class after twisting. Its local depth is $1$ (since $\xi\circ\det$ has depth $1$ on
the diagonal while the unipotent character is trivial above $1/2$). At $y$, the
upper and lower radical intersections with $G_{y,t}$ have entry ideals
$\fp_F^{\lceil t-1/2\rceil}$ and $\fp_F^{\lceil t+1/2\rceil}$, respectively. Hence
for $0<t\le1/2$ only the lower direction is admitted, whereas for $t>1/2$ both
directions are admitted. Thus both $(x,\chi|_{G_{x,0+}})$ and $(y,\lambda_{1,y})$
have local depth $a=1$ and $d_t=1$ for every $t>0$. Yet at $y$ the single admitted
ray for $t\le1/2$ has no admitted opposite, so $\lambda_{1,y}$
is not terminal. The canonical orbit remains $Gx$ by
Proposition~\ref{op:twists}.
\end{ex}

\subsection{Compatibility of the refined inducing pair}

For supercuspidal representations these formulas pass from
the terminal cosheaf to its refinement.

\begin{prop}\label{pair:products}
The refinement commutes with contragredients, smooth character
twists and external tensor products of supercuspidal representations.
More precisely, the summand over $x$ corresponding to $L$ for
$\pi^\vee$ is the annihilator in $W_{\pi^\vee}(x)$ of the sum
of the other summands of $W_\pi(x)$. Its refined inducing pair is
$(K,\rho^\vee)$. A twist by $\chi$ preserves the subspaces
and gives $(K,\rho\otimes\chi|_K)$.

For $\pi=\pi_1\boxtimes\pi_2$ on $V_1\otimes V_2$ the map
\[
 \widetilde\Omega(V_1)\times\widetilde\Omega(V_2)
 \longrightarrow\widetilde\Omega(V_1\otimes V_2),\qquad
 ((x_1,L_1),(x_2,L_2))\longmapsto
 ((x_1,x_2),L_1\otimes L_2)
\]
is an equivariant bijection over $\Omega(V_1)\times\Omega(V_2)$.
The refined inducing pair there is
$(K_1\times K_2,\rho_1\boxtimes\rho_2)$.

For each $t>0$ the numbers $a_\pi(t),o_\pi(t),e_\pi(t)$
are unchanged by contragredients and smooth character twists.
For $f=a,o,e$ one has
\[
 f_{\pi_1\boxtimes\pi_2}(t)=f_{\pi_1}(t)f_{\pi_2}(t),\qquad
 \Mult(\pi_1\boxtimes\pi_2)=\Mult(\pi_1)\Mult(\pi_2).
\]
For the product use the union of the jumps of the two filtrations
up to the larger depth. A twist can change the upper bound in
\eqref{he:list}, but preserves the sublist at which the degree drops.
\end{prop}

\needspace{23\baselineskip}
\begin{proof}
Use Propositions~\ref{op:contragredient} and~\ref{op:twists}
for the terminal cosheaves. The transpose of each isotypic
projector on $W(x)$ is the projector for the contragredient
class. Transposing their commuting products gives exactly the
annihilators in the statement, with the dual actions. A character
twist merely relabels the isotypes at each $t>0$.

For a product the terminal support is discrete, so the product
is supercuspidal by Theorem~\ref{sel:sequence}. At each $t>0$
the isotypic decomposition of $W_{\pi_1}(x_1)\otimes W_{\pi_2}(x_2)$ is
the tensor product of the two decompositions at $t$. List all
jumps of either filtration up to the larger depth, including
those beyond a factor's own depth, and add one level above the
larger depth. Whenever the same group
occurs twice in a factor, two different choices of isotype give
zero product, and repeating the same projector changes nothing.
Beyond the depth of that factor the only occurring projector
is the identity. Thus the nonzero simultaneous projectors are
exactly $P_1\otimes P_2$ for simultaneous projectors $P_j$ in
the two factors. Their
images are the stated summands. Equivariance identifies the
stabilizers and their actions.

In Definition~\ref{he:def}, dualizing or twisting replaces both
classes in the restriction by their duals or their twists and
preserves their dimensions, the number of classes and their
multiplicities. For a product the constituents are the external
products of the constituents in the two factors, with dimensions
and multiplicities given by multiplication.
Taking the product over $t>0$ gives the formula for $\Mult$.
\end{proof}
\addtocontents{toc}{\protect\newpage}
\chapter{Comparison with existing constructions}\label{ch:comparison}

When a supercuspidal representation is given by an explicit
compact induction, which of the two inducing pairs does the
construction supply? For Yu's construction and for the extended
maximal simple types of Bushnell--Kutzko we recover the refined
inducing pair. Inducing in stages to the point stabilizer gives
the canonical inducing pair.

We begin with the positive part of a tame datum. Its scalar
character is defined before the depth-zero representation is
chosen. Containment of this character by a supercuspidal
representation suffices to recover the canonical point, a path
and all its admitted cones, even for $q=2,3$. We identify
the refined inducing pair in Yu's construction in \S\ref{he:yu}
and recover the strict Levi steps up to simultaneous conjugation
in \S\ref{tower:last}. For $\GL_n(F)$, a different argument using
lattice chains applies even to wildly ramified parameter fields
(\S\S\ref{gl}--\ref{he:gl}). We then use intertwining
to compute all the admitted cones, compare the two numerical
lists and express the Swan exponent of the self-pair in terms
of the first list (\S\S\ref{gl:directions}--\ref{gl:arithmetic}).

The converse question for tame data requires the completion
theory. In \S\ref{cmp1:po:residual} we determine, under separate
hypotheses for Fintzen--Schwein and for Yu, when the occurrence
of the scalar character suffices to recover a cuspidal depth-zero
input.

\section{Recognizing the positive datum}\label{cmp1:po:main}

Recall that $K$ is the stabilizer of the whole path in $G_{[x]}$.
The two groups in the Clifford theory of \cite[\S4.2]{FS} will
be denoted separately.

Fix the positive part of a tame supercuspidal datum,
with indices in increasing order. Take a tame twisted Levi sequence
\[
 G^0\subsetneq G^1\subsetneq\cdots\subsetneq G^d=G,
 \qquad 0<r_0<\cdots<r_{d-1}\quad(d>0).
\]
Thus over a common finite tame splitting field each $G^i$ is
a Levi subgroup of $G^{i+1}$ for $i<d$. We require $G^0$ to be
elliptic modulo the center of $G$, that is, the maximal split
central tori of $G^0$ and $G$ coincide.
Choose compatible embeddings of the enlarged buildings, a point
$x$ projecting to a vertex of the reduced building of $G^0$, and
characters $\chi_i$ of $G^i(F)$ for $i<d$. We use the natural
embeddings of \cite[\S\S1--2]{Yu}. Over a common tame splitting
field the maps on apartments of a common maximal torus are
compatible with the valuations of its root groups in the
successive subgroups. We use $x$ also for the successive images.
Fix an additive character $\psi$ of $F$ trivial on
$\mathfrak p_F$ and nontrivial on $\cO_F$,
and extend the normalized valuation $v$ of $F$ to a splitting
field. At every strict step impose the following conditions
\cite[Definition~4.1.1]{FS}. The character $\chi_i$ is trivial
on $G^i_{x,r_i+}$. On $G^i_{x,r_i}/G^i_{x,r_i+}$ it is given,
under the Moy--Prasad identification, by $\psi\circ X_i^*$ for
a $G^i(F)$-invariant covector of dual depth $-r_i$. Over a
finite tame splitting field $E$ take a common split maximal torus
$T$ whose apartment contains $x$. We require \GE,
\[
 v\bigl(X_i^*(d\alpha^\vee(1))\bigr)=-r_i
 \qquad\bigl(\alpha\in\Phi(G^{i+1},T)\setminus\Phi(G^i,T)\bigr).
\]
We specify separately when we use \GEt\ of \cite[\S8]{Yu}.
Choose $c_i\in E^\times$ of valuation $r_i$, possible by \GE.
The reduced toral covector is the $k_E$-linear form on
$X_*(T)\otimes_\Z k_E$ given on cocharacters by
\[
 \lambda\longmapsto\overline{c_i X_i^*(d\lambda(1))},
 \qquad k_E=\cO_E/\mathfrak p_E .
\]
The depth bound makes these values integral before reduction.
Condition \GEt\ says that its stabilizer in $W(G^{i+1},T)$
equals $W(G^i,T)$. Changing $c_i$ merely rescales the form
by a nonzero residue scalar.

Throughout this chapter we use invariant covectors on the Lie
algebra of the smaller group itself. The invariance is algebraic,
by Zariski density of its rational points. We need no identification
by restriction with the dual of the Lie algebra of its center.
For instance in characteristic $p$ the invariant trace functional
on $\Lie\GL_p$ vanishes on the scalar matrices.

We leave the depth-zero representation unspecified. For $d>0$
a final character $\chi_d$ of $G(F)$ has depth $r_d>r_{d-1}$
if the step is present. We write $r_d=r_{d-1}$ and $\chi_d=1$
when it is omitted. For $d=0$ there are no strict steps. We take
$r_0=0$ and $\chi_0=1$ for the depth-zero datum or include a positive-depth
character of $G(F)$ as the sole twist. We treat $\chi_d$ as
an external twist. To include it as an initial equality in the
decreasing indexing of \cite{FS}, one must still impose
\cite[\S4.1, condition~(iv) and Definition~4.1.1]{FS}. Even
though there are no outside roots at that step, the character
on $G_{x,r_d}/G_{x,r_d+}$ must be realized by an invariant
covector of dual depth $-r_d$. We require no such realization
for an external twist. Write
$s_i=r_i/2$ for $i<d$ and omit $F$ from filtration subscripts.
Put
\begin{equation}\label{cmp1:po:products}
\begin{aligned}
 D&=G^0_{x,0+}\prod_{i<d}G^{i+1}_{x,s_i},&
 D_+&=G^0_{x,0+}\prod_{i<d}G^{i+1}_{x,s_i+},\\
 \theta&=\left.\left(\chi_d\prod_{i<d}\widehat\chi_i\right)\right|_{D_+},&
 B&=G^0_{[x]}D .
\end{aligned}
\end{equation}
At the strict steps use the extensions of
\cite[Lemma~4.2.1]{FS}. Thus $B$ is their $K$. For the empty sequence of strict steps we take
$D=D_+=G_{x,0+}$. We will also use their subgroup $K^-$, written
\[
 B^-=G^0_{[x]}{}^-D,\qquad G^0_{x,0}D\subseteq B^- \subseteq B.
\]
For odd $p$ take $G^0_{[x]}{}^-=G^0_{[x]}$. For $p=2$ take
the kernel of the projection of $G^0_{[x]}$ onto the $2$-primary
quotient of $G^0_{[x]}/(Z(G(F))G^0_{x,0})$
\cite[(4.2.2)--(4.2.3)]{FS}. Choose the stepwise Heisenberg--Weil
extensions of \cite[Proposition~4.5.3]{FS} and form their tensor
product on $B^-$ with the actions of \cite[Lemma~4.5.8]{FS}.
Write $\kappa^-$ for this product tensored with $\chi_d|_{B^-}$.
When $\chi_d$ is included in the datum of \cite{FS} this gives
the same action. The equal step adds only $G_{x,r_d}$ in the
mixed product, already in $D_+$, and its symplectic space is zero.
Its factor acts by $\chi_d$ by \cite[\S4.2]{FS}.
Uniqueness of the individual extensions in
\cite[Proposition~4.5.6]{FS} assumes $q>2$. The recognition theorem
below uses only $(D_+,\theta)$ and makes no such choice. On $B$ one chooses
an irreducible $\kappa$ above $\kappa^-$. The multiplicity on
restriction to $B^-$ need not be one.

Let $\cB_i$ be the image of the enlarged building of $G^i$ modulo
the split central directions of $G$. Write
$i(u)=\min(\{i<d:r_i\ge u\}\cup\{d\})$ for $u>0$.

\begin{thm}\label{cmp1:po:recognition}
For any $q$, if an irreducible supercuspidal $\pi$ contains
$(D_+,\theta)$, then the image of $x$ is canonical for $\pi$.
There is a path at $x$ with
\[
 (J,J_+,\phi)=(D,D_+,\theta),\qquad
 K=N_{G(F)}(D_+,\theta),\qquad L_\gamma=\pi[\theta].
\]
For its initial $G_{x,0+}$-class $R$, the cone of admitted directions
at every $u>0$ is the tangent cone at $x$ to $\cB_{i(u)}$.
In particular for $q>3$ these statements hold for every output of
\cite[Theorem 4.6.9]{FS} with the indicated data, including
the case where we apply $\chi_d$ externally to the output for
the strict steps.
\end{thm}

We isolate the part of the argument that will also apply to types.
Here $x$ is a point in the enlarged building of $G^0$ and we use
its image in each of the chosen embeddings. For a character on
$G^i(F)$ trivial on $G^i_{x,r_i+}$ we define its contribution to
$\theta$ by the projection described in \S\ref{yu:germ}.
This definition needs only the indicated bound on its depth.
In particular, when working with a nonelliptic subgroup we need
no action of its entire reduced point stabilizer on the ambient
filtration. We prove the following proposition and then
Theorem~\ref{cmp1:po:recognition} in \S\ref{cmp:proof}.

\needspace{18\baselineskip}
\begin{prop}[Local comparison]\label{cmp1:po:local}
Consider only the positive products $D,D_+$ and the character
$\theta$ in \eqref{cmp1:po:products}. Drop ellipticity and
the vertex condition. Retain the tame splitting and compatible
embeddings.
Allow $G^i=G^{i+1}$, requiring at such a step only
that $\chi_i$ be trivial on $G^i_{x,r_i+}$. Keep the strictly
increasing positive depths for $i<d$ and the hypotheses
on the characters at strict steps, including \GE. Allow any smooth character $\chi_d$
of $G(F)$, also if $d=0$. Put $P=G_{x,0+}$. We work modulo
the split central directions of $G$ throughout.
\begin{enumerate}[label=\textup{(\roman*)}]
\item The triple $(D,D_+,\theta)$ gives a path in the positive
filtration with positive stabilizer $D$ and scalar pair
$(D_+,\theta)$. At every cut $Q=G_{x,t}$, $t>0$,
\[
           \Ind_{D_+\cap Q}^{Q}(\theta|_{D_+\cap Q})
\]
is isotypic of the class of this path at $Q$. The symplectic
space $D/D_+$ and its filtration are given by
\eqref{cmp1:po:orth} and the calculation following it.
\item The initial class $R$ on $P$ has admitted cone at $u>0$
equal to the tangent cone to $\cB_{i(u)}$ at $x$.
\end{enumerate}
\end{prop}

\section{A generic character and a direction}\label{yu:germ}

To prove Proposition~\ref{cmp1:po:local}\textup{(ii)} we have to pass from a
direction in the ambient building to a direction in a smaller
twisted Levi. The leading character first places the germ in
the smaller building. An adjustment of the ray will then allow
us to test the earlier characters there.

Keep $v$ and $\psi$ as above. For a single strict step write $H=G^j$, $L=G^{j+1}$,
$a=r_j>0$ and $h=a/2$. In this section $x$ is the datum point in the enlarged
buildings. Write $L_t=L_{x,t}$, $\bl_t=\Lie(L)_{x,t}$, with analogous conventions
for $H$, and use $\gr_t$ for quotient by depth $t+$. Write
\[
 \bl=\bh\oplus\mathfrak n
\]
where over a splitting field the second summand is the sum of the root spaces
outside $H$ for a maximal torus $T$ of $H$. The complement is $H$-stable and defined
over $F$. The decomposition respects the filtration at $x$, as is seen in a
splitting apartment and by tame descent. Let $X^*$ be the generic covector of depth
$-a$ defining $\chi_j$ at $a$, extended by zero on $\mathfrak n$. Use $\chi$ for the
resulting character of $L_a/L_{a+}$. The genericity condition used below is
\begin{equation}\label{yu:ge}
 v(X^*(d\alpha^\vee(1)))=-a\qquad(\alpha\in\Phi(L,T)\setminus\Phi(H,T)).
\end{equation}
On coroots of $H$ the value is zero, since differentiating
invariance shows that $X^*$ kills brackets in $\bh$. These
conditions are independent of the maximal torus used to test
them, by conjugacy over an algebraic closure and $H$-invariance.
See \cite[\S\S8--9]{Yu}.

We use the mixed groups $(H,L)_{x,(a,h)}$ of \cite[\S2]{Yu}.
Over a tame splitting field, in a splitting apartment through
$x$, take the group generated by the depth-$a$ subgroup of
$H$ and the root groups outside $H$ at depth $h$. Intersect
with $L(F)$. In $(H,L)_{x,(a,h+)}$ only the outside cutoff
is strict, and in $(H,L)_{x,(a+,h+)}$ both are strict.

\begin{lem}\label{yu:bracket}
The bracket pairing induced by $X^*$ on
$\gr_t\mathfrak n\times\gr_{a-t}\mathfrak n$ with values in the residue field is
perfect. For a direction in an apartment of $H$ through $x$, decompose
both spaces according to the signs of the split weights on the
direction. The negative part of the first space pairs perfectly
with the positive part of the second.
\end{lem}
\begin{proof}
Fix an apartment of $H$ through $x$ over $F$, containing the
given direction if one is prescribed. Extend its split torus
to a torus maximally split over the maximal unramified extension.
The centralizer in $H$ of the latter is a maximal torus splitting
tamely \cite[observation after Lemma~2.1]{Yu}. Take a tame
Galois extension $E$ splitting the pair and this maximal torus.
We work in its apartment over $E$. All graded spaces in this argument are
formed with the extended valuation. Write $\gr_t\mathfrak n$ for the quotient of
$\mathfrak n\cap\bl_t$ by $\mathfrak n\cap\bl_{t+}$. Over $E$, opposite root
coordinates have complementary jumps, since $a\in v(E^\times)$ by \eqref{yu:ge}.
Their bracket is the coroot vector times the product of the coordinates. Condition
\eqref{yu:ge} gives a perfect pairing in each pair of graded coordinates. All other
pairs give zero. The positive and negative parts are defined over $F$ by the split
directions in $H$. To test a nonzero $F$-class, view it over $E$ and choose a
partner there. Multiply that partner by a unit so that the residue of the pairing
has nonzero trace down to the residue field of $F$, and take the field trace of the
partner. This works because the ramification index is prime to $p$ and the residue
extension is separable. It leaves the partner in the required lattice and weight
subspace. The same argument applies in the opposite variable. We use here the usual
tame filtration intersections, cf.\ \cite[\S1.4]{Ad}, \cite[Lemmas 3.7--3.8]{AS}.
\end{proof}

\begin{lem}\label{yu:good}
Take a ray from $x$ in an apartment of $L$, with forward
radical $U$ and Levi $D$ given by the zero weights of the
direction in that apartment. If $\chi$ is trivial on
$U\cap L_a$, the germ of the ray is in the image of the
building of $H$. Moreover $\chi$ cannot be trivial on both
$U\cap L_a$ and $D\cap L_a$.
\end{lem}
\begin{proof}
Let $y$ be a sufficiently short forward step. The first-step formula on Lie lattices gives
\[
 \bl_{y,a+}=\bl_{x,a+}+(\Lie U\cap\bl_{x,a}).
\]
Under the Moy--Prasad isomorphism $U\cap L_a$ maps onto
the image of $\Lie U\cap\bl_{x,a}$ in the grade, by the
root group factorization in an apartment of the ray. The same
holds for $D$ and its Lie algebra. Thus triviality on the
radical implies that the residue-field functional annihilates
its graded subspace, since this subspace is closed under
multiplication by residue scalars. Hence $X^*$ takes
$\bl_{y,a+}$ into $\mathfrak p_F$, that is,
$X^*\in\bl^*_{y,-a}$. If the character is also trivial on the
Levi factor, the same argument with $\bl_{y,a}$ gives
$X^*\in\bl^*_{y,(-a)+}$. Under
the hypotheses of \cite[Corollary 3.7 and Lemma 3.11]{Fin},
the two assertions now follow, taking the perturbation in the
latter lemma to be zero.

Here is a verification for the general tame datum. Both lattice
assertions pass to the tame Galois splitting field $E$ of
Lemma~\ref{yu:bracket}. In either assertion the required values on
the test lattice lie in the maximal ideal. If a test vector over $E$ gives a nonzero
value of valuation $\le0$, multiply the vector by an integral
scalar to make the value a unit. A further unit makes its residue
have nonzero trace. The sum of the Galois conjugates of this
vector belongs to the corresponding $F$-lattice by filtration
intersection. Its value has residue equal to that trace times
the ramification index, which is prime to $p$. This contradicts
the assertion over $F$. Multiply $X^*$ by an element of $E$ of valuation $a$. Its
reduction at $x$ is a toral covector $\lambda$ of the reductive quotient
$\overline L_x$ over the residue field of $E$. For the apartment of a split maximal
torus $T$ of $H_E$ through $x$, it vanishes on root spaces and is nonzero on exactly
the coroots outside $H$ among the roots of $\overline L_x$. Here we have used the
root description of the parahoric quotient. Its roots are the gradients
of affine roots vanishing at $x$. In particular $\lambda\ne0$ on the toral
Lie algebra. To see this use any outside coroot in $L$, even if the corresponding
root does not occur in the reductive quotient. Its differential is integral
in the split torus lattice and the scaled value is a unit.

Move the germ by an element of the parahoric at $x$ into this apartment. In the
residue group write the original germ as the flag $kQ$ of the resulting standard
direction, where $Q$ has positive radical $N$ and Levi $D_0$. This is the
description of germs by the parahoric quotient, with the vector in the standard
apartment kept fixed. To read the two lattice conditions, let $c\in E^\times$ be the
scalar of valuation $a$ used above. Multiplication by $c$ carries
the test lattices at $0+$ and $0$ at $y$ to those at $a+$ and
$a$, respectively. By the first-step formula at zero the images
of the former two lattices in $\Lie\overline L_x$ are
$\Ad(k)\Lie N$ and $\Ad(k)\Lie Q$. Thus the first condition
says that $k^{-1}\lambda$ annihilates $\Lie N$. The stronger
one adds $\Lie D_0$. The groups here are split, so
by Bruhat decomposition write
\[
 k=\dot w v q,\qquad v\in N^-,\qquad q\in Q .
\]
Indeed one can factor the Borel on the left of $\dot w$ using its intersections with
$\dot w N^-\dot w^{-1}$ and $\dot w Q\dot w^{-1}$. As $Q$ preserves $\Lie N$ and
$\Lie Q$, we can omit $q$ in
either annihilation test. The toral covector $\dot w^{-1}\lambda$
has weight zero for a cocharacter defining $Q$ and $D_0$. Such a
cocharacter exists because the sign conditions on the roots define a
rational face. Acting by $v^{-1}$ adds only
strictly negative weights, each dual to a positive weight of
$\Lie N$. Annihilation of $\Lie N$ kills all these components. Thus $v$ fixes $\dot w^{-1}\lambda$.

For precision, the root coordinates of $v$ can involve only roots carried into $H$
by $w$. Order the negative radical roots by increasing positive height for the
opposite Borel. At the least height present, evaluation of the
change on each opposite root vector gives, up to sign, its root
coordinate times the corresponding coroot value. Terms of degree
at least two have greater height by their torus weights. By
\eqref{yu:ge} the coordinates at this height vanish unless $w$
carries the root into $H$. Each surviving factor fixes
$\dot w^{-1}\lambda$ individually by $H$-invariance. Remove
the entire initial block of factors at this height and repeat. Hence $\dot w v\dot w^{-1}$ lifts, by
its root factors, to $H(E)_{x,0}$. The flag is obtained by this element from a
direction in the torus apartment. The short segment therefore lies in the building
of $H$ over $E$. Taking tame Galois fixed points gives the result over $F$
\cite{Pr}. The stronger condition would force the nonzero toral covector
$\dot w^{-1}\lambda$ to vanish on the torus, an impossibility.
\end{proof}

\subsection{The character on an adapted ray}
For this calculation write $J,J_+,\phi$ for $D,D_+,\theta$ of
\eqref{cmp1:po:products} and drop the final twist, which is trivial
on all parabolic radicals. Write $\avec_G=X_*(A_G)\otimes_\Z\R$
for the translation space of the split center of $G$.
For a prefix ending in $H=G^j$ let $J_{H,+},J_H$ be the analogous products, and let
$\phi_H$ include the factors of indices strictly less than $j$. For the step into
$L$ use the notation of \S\ref{yu:germ}. Then
\[
 J_{L,+}=J_{H,+} L_{h+},\qquad J_L=J_H L_h,\qquad
 \phi_L|_{J_{H,+}}=\phi_H\chi_j .
\]
The group $J_{H,+}$ contains $H_h$ since the preceding half-depths are strictly
smaller. The projection used next is the one for the splitting
$\bl=\bh\oplus\mathfrak n$. On $L_{h+}/L_{a+}$ the new character $\phi_L$ is
obtained by projection to $\bh$ followed by $\phi_H\chi_j$ on $H_{h+}/H_{a+}$. In
particular it equals $\chi$ on $L_a$. To see the projection assertion, use the
Moy--Prasad additive identification at depths $(h+,a+)$, where twice the lower depth
exceeds $a$ \cite[Corollary~2.4]{Yu}. The complementary part belongs
to the perpendicular subgroup in
$(H,L)_{x,(a,h+)}$, on which the preceding factors extend trivially and the new
generic factor is trivial. Equivalently use the character construction of
\cite[\S4]{Yu} and \cite[\S\S5.2, 6.1]{KY}. All projections respect split weights of
$H$. To make the use of the additive quotient explicit, multiply two elements
represented by coordinates of depths $>h$. Any mixed term has depth $>2h=a$, so the
coordinates add modulo depth $a+$. The same calculation shows that changing the
order of the root factors contributes only terms of depth $>a$. The perpendicular
part and the projection can therefore be tested in these coordinates. This argument
only uses the additive identification on the specified interval.

Conversely, this prescription defines the character needed in
Proposition~\ref{cmp1:po:local}. The character $\phi_H\chi_j$ on
$J_{H,+}$ kills $H_{a+}$ by the depth bounds. Its pullback under
the projection on $L_{h+}/L_{a+}$ agrees with it on
$J_{H,+}\cap L_{h+}=H_{h+}$. Moreover the pullback is
$J_{H,+}$-invariant by equivariance of the projection. Thus the
two characters glue uniquely on $J_{H,+}L_{h+}$, since $J_{H,+}$
normalizes $L_{h+}$. This works at a repetition as well, when
the projection is the identity.

Call a ray adapted to $H$ if it is taken in an apartment of $H$ through $x$,
extended to an ambient apartment. Its radicals and Levi are given by positive,
negative and zero weights of a split direction of $H$. In particular $U_H=U\cap H$
is the forward radical in $H$. For a central direction of $H$ use $U_H=1$. We keep
all central directions until taking the common quotient by $\avec_G$.

\begin{lem}\label{yu:adapt}
For an adapted ray and $s>0$ one has
\[
 \phi_L|_{J_{L,+}\cap U\cap L_s}=1
 \quad\Longleftrightarrow\quad
 \phi_H|_{J_{H,+}\cap U_H\cap H_s}=1 .
\]
\end{lem}
\begin{proof}
Restriction proves necessity since $\chi_j$ is trivial on $U_H$. For sufficiency
take $u$ in the intersection on the left. If $s\le h$, write $u=k v$,
$k\in J_{H,+}$, $v\in L_{h+}$. Factor $k$ in $H_{0+}$ into forward, Levi and
backward factors for the chosen direction. Since $k\equiv u\bmod L_{h+}$, the latter
two factors belong to $H_{h+}$ and the forward factor belongs to $H_s$. This uses
uniqueness of the factorization modulo $L_{h+}$, obtained by the same factorization
on that normal subgroup. As $H_{h+}\subset J_{H,+}$, the forward factor belongs to
$J_{H,+}$, and we can remove it. If $s>h$ no removal is needed.

We are left with an element of $U\cap L_{h+}\cap L_s$. The additive projection to
$\bh$ modulo depth $a+$ is represented by an element of $U_H\cap H_{h+}\cap H_s$,
since it respects positive weights and filtrations. The character formula at the
start of this section proves the required triviality. If $s>a$ both characters are
already trivial on the indicated groups.
\end{proof}

\section{Proof of positive recognition}\label{cmp:proof}

We first prove Proposition~\ref{cmp1:po:local}. Repetitions may be
removed. At an equality $G^i=G^{i+1}$ the factors at $s_i,s_i+$
are already in the preceding positive products. Combine the
characters on each string of equal groups, including the character
at the next strict step, or the final twist if the string ends in $G$.
This leaves $\theta$ unchanged. At an equality the projection
is the identity, so the character on the preceding strict product
is simply multiplied by the character of the repeated group.
The projection formula of \S\ref{yu:germ} then gives the same
character at the next strict step and at each subsequent step. At a
strict step of depth $r_j$ the absorbed characters are trivial
on $G^j_{x,r_j}$. Thus genericity is unchanged, and the
omitted steps contribute zero to \eqref{cmp1:po:orth} and leave
$\cB_{i(u)}$ unchanged.

We may also suppress the final twist. Truncate at a filtration
group on which both the twist and the positive character are trivial.
Tensoring each class by the restriction of the twist commutes
with induction, preserves the intertwining tests and leaves
the commutator pairings unchanged. It preserves admission since
global characters are trivial on parabolic radicals by contraction.
With no strict steps left, the untwisted path consists of trivial
classes on the whole filtration, proving all assertions in this case.

\subsection{The positive intertwining calculation}

To avoid imposing \GEt, we calculate intertwining inside the
positive subgroup. At a single step
write $H=G^i$, $L=G^{i+1}$, $a=r_i=2s$, and omit $x$ from
filtration subscripts. Let $\mathfrak n$ be the sum of the
complementary root spaces in $\Lie L$, defined by descent from a
tame splitting apartment. Thus $\Lie L=\Lie H\oplus\mathfrak n$
compatibly with the filtrations.
Write $Q=(H,L)_{x,(a,s+)}$ for the strict mixed group.

\begin{lem}\label{cmp1:po:inter}
For $0<t\le s$ one has
\[
         I_{L_t}(\widehat\chi_i|_Q)\subset H_t L_s .
\]
\end{lem}
\begin{proof}
The pair being tested is normalized by $H_t$. If an intertwiner
$g\in L_t$ has depth $c<s$, consider its image in $\gr_c\Lie L$.
If the complementary component is nonzero, choose a partner
in $\gr_{a-c}\mathfrak n$ with nontrivial value of the bracket
character. Indeed opposite roots pair by a coroot value of
valuation $-a$ by \GE. The trace argument in
Lemma~\ref{yu:bracket} descends the perfect pairing, also when
$p=2$, since the ramification index is prime to $p$. We can
scale by a residue scalar before applying the additive character.
Lift the partner to $z\in Q\cap L_{a-c}$. Indeed $a-c>s$,
so in the additive quotient $L_{s+}/L_{a+}$ we may take a lift
in depth $a-c$ and subtract its $H$-projection. This leaves
its leading grade unchanged and puts the lift in the image of
$Q$. Then $[g,z]\in L_a\subset Q$, so both $z$
and $gzg^{-1}$ belong to $Q$. Intertwining would give
$\widehat\chi_i(gzg^{-1})=\widehat\chi_i(z)$, whereas the bracket
calculation gives $\widehat\chi_i([g,z])\ne1$. Thus the entire grade of
$g$ can be removed by left multiplication by an element of $H_c$.
Repeating at the finitely many jumps below $s$ gives the assertion.
\end{proof}

Apply the projection calculation of \S\ref{yu:germ} to each
initial segment ending in $L$, without a final twist. The new
factors of $D,D_+$ are $L_s,L_{s+}$ respectively. On
$L_{s+}/L_{a+}$ the scalar character is the product of the
preceding character and $\chi_i$ on the $H$-projection
\cite[Lemma 4.2.1]{FS}. In particular the earlier factors
are trivial on $Q$, whose $H$-projection has depth at least $a$.

The group $D$ normalizes $(D_+,\theta)$ and
\begin{equation}\label{cmp1:po:orth}
 D/D_+=\mathop{\bigoplus}_{i<d}
       \gr_{s_i}\bigl(\Lie G^{i+1}/\Lie G^i\bigr)
\end{equation}
orthogonally for the symplectic pairing defined by $\theta$.
Here and below the grades are at $x$. To check these assertions
successively, the new quotient is $L_s/H_sL_{s+}$, represented
by $(H,L)_{x,(a,s)}$. Indeed the map of mixed quotients for
$(a,s)$ and $(a,s+)$ onto the complementary grade is an
isomorphism by \cite[Corollary~2.4]{Yu}, taking a sufficiently
small increase for $s+$. Moreover $L_{s+}=H_{s+}Q$ by the
additive projection modulo $L_{a+}\subset Q$. Consequently
$L_s=H_s(H,L)_{x,(a,s)}$. The commutator form on the new
quotient is the perfect bracket form just used, at $c=s$.

Write $D_H,D_{H,+}$ for the preceding products. We have
\[
 [D_H,(H,L)_{x,(a,s)}]\subset (H,L)_{x,(a+,s+)}
                         \subset\ker\theta .
\]
Indeed $D_H\subset H_{0+}$. In split coordinates the terms
involving a complementary root factor just once stay complementary
and gain positive depth. Those involving at least two such factors
also have a positive-depth factor from $H$, hence have depth $>a$.
The terms coming from $H_a$ gain positive depth as well. This
proves the first inclusion by tame filtration intersection, and
the second follows by projection to $H_{a+}$. In particular the
mixed representatives commute with $D_H$ modulo the kernel,
giving orthogonality. They preserve the scalar character on
$D_{H,+}L_{s+}$ since also $[L_s,L_{s+}]\subset L_{a+}$.
The group $D_H$ preserves it by induction on $D_{H,+}$ and by
equivariance of the projection on $L_{s+}$. This proves the
assertions inductively, starting with a character on $G^0_{x,0+}$.
These arguments use the symplectic form, with no choice of a
splitting of a Heisenberg group. They apply in residue characteristic
two as well. For comparison see \cite[Lemma 4.4.1]{FS}.

The image of $D\cap G_{x,t}$ in \eqref{cmp1:po:orth} is the sum
over $s_i\ge t$. At the last step, for $t\le s$, intersection
of the product with $L_t$ amounts to intersecting the preceding
factor with $H_t$, since $L_s\subset L_t$. For $t>s$ the
intersection is in $L_{s+}$. The same argument with strict
cutoffs replaces $\ge$ by $>$. In particular every such image
is nondegenerate.

For $t>0$ we now have
\begin{equation}\label{cmp1:po:next}
 I_{G_{x,t}}\bigl(\theta|_{D_+\cap G_{x,t+}}\bigr)
                         =D\cap G_{x,t}.
\end{equation}
Descend from the last step, keeping the remaining element in
$L_t$ at each step. If $t>s$ we can stop, since $L_t\subset D$.
Otherwise $Q\subset D_+\cap G_{x,t+}$, including at $t=s$.
For the remaining intertwiner $g\in L_t$ restrict the test to
$Q\cap{}^gQ$. The earlier factors are trivial on $Q$ and
the later ones restrict to characters of $L(F)$, so cancel.
By Lemma~\ref{cmp1:po:inter}, remove a right factor
in $L_s\subset D\cap G_{x,t}$, which preserves the original test.
The remaining element is in $H_t$. Continuing proves the inclusion
from left to right, and normalization gives the other inclusion.

\subsection{Recovering the point}

By Proposition~\ref{he:test} applied after truncating below the
kernel, \eqref{cmp1:po:orth} and \eqref{cmp1:po:next} give a path of classes
in the positive filtration. Its first class is
$R=\Ind_D^{G_{x,0+}}\eta$, where $\eta$ is the unique irreducible
representation of $D$ above $\theta$. In fact
$\Ind_{D_+}^{G_{x,0+}}\theta=(\dim\eta)R$ by the nondegenerate
pairing. Apply the same argument to each suffix of the path,
using nondegeneracy of the corresponding image in $D/D_+$.
This proves part \textup{(i)}, with trivial classes appended
beyond the truncation. In particular, for $Q=G_{x,t}$ the
multiplicity in the induction of part \textup{(i)} is
$[D\cap Q:D_+\cap Q]^{1/2}$, the degree of the corresponding
Heisenberg representation.

For any closed $C\subset G_{x,0+}$
we have
\[
 R^C\ne0\quad\Longleftrightarrow\quad
 \theta|_{D_+\cap gCg^{-1}}=1\quad\text{for some }g\in G_{x,0+} .
\]
This follows directly by Mackey restriction of the last induction.

Take $C=U_v\cap G_{x,u}$, where $U_v$ is the forward radical
of a ray representing the germ $v$. By \eqref{germfact} the
radicals of all rays with this germ are exactly the $G_{x,0+}$-conjugates
of $U_v$. Thus we may choose the ray, but must keep its germ.

We prove the assertion by induction on the number of strict steps.
At a step $H\subset L$ of depth $a=2s$ use the prefix
$(J_{L,+},\phi_L)$ of \S\ref{yu:germ}. If $u>a$ the character
is trivial on $L_u$ and all germs in $L$ pass. The same conclusion
holds for the empty prefix, and a central direction has trivial
radical. Suppose now that $u\le a$ and that a ray with forward
radical $U'$ passes the test
\[
            \phi_L|_{J_{L,+}\cap U'\cap L_u}=1.
\]
Since $L_a\subset J_{L,+}$, its leading character is trivial on
$U'\cap L_a$. Lemma~\ref{yu:good} puts the germ in the building
of $H$. We still have to find an adapted ray passing the test.

Choose an adapted ray with this germ and radicals $U,B$, forward
and backward respectively. By \eqref{germfact} write
$U'=bUb^{-1}$ with $b\in B\cap L_{0+}$. If $b=1$ the chosen ray passes.
Otherwise let $c$ be its depth. If $c\ge s$, then
$b\in L_s\subset J_L$ normalizes the pair. If $c>a-u$, then
$[b,L_u]\subset L_{a+}\subset\ker\phi_L$. In either case
conjugation by $b$ takes $J_{L,+}\cap U\cap L_u$ into
$J_{L,+}\cap U'\cap L_u$ without changing the character, so
the adapted ray passes.

It remains to treat $0<c<s$ and $c\le a-u$. If the grade of $b$
has a nonzero complementary component, Lemma~\ref{yu:bracket}
pairs it nontrivially with a forward complementary class at
$a-c>s$. Scale that class over the residue field so that the
bracket value has nontrivial additive character. Lift the class to $z\in U\cap L_{a-c}$ with zero
$H$-projection modulo $L_{a+}$. Indeed the additive coordinates
on $L_{s+}/L_{a+}$ respect the weight decomposition and the
projection, so one may subtract the $H$-projection within the
forward part. Thus $z\in J_{L,+}$ and $\phi_L(z)=1$. But
\[
 bzb^{-1}=[b,z]z\in J_{L,+}\cap U'\cap L_u,\qquad
 \phi_L(bzb^{-1})=\phi_L([b,z])\ne1 ,
\]
since $a-c\ge u$ and the commutator at depth $a$ is the
bracket just chosen. This contradicts the test.

The grade of $b$ therefore lifts to $b_H\in B\cap H_c$ by the
backward weight decomposition. Translate the adapted ray by
$b_H$ and replace $b$ by $bb_H^{-1}$. The new ray has the same
germ, the new conjugator has greater depth and belongs to the
new backward radical $b_H B b_H^{-1}$. The radical being tested
is still $U'$, since
\[
  (bb_H^{-1})(b_H U b_H^{-1})(bb_H^{-1})^{-1}=U'.
\]
This procedure ends after finitely many jumps below $s$.

For an adapted ray Lemma~\ref{yu:adapt} identifies the test
with that for the preceding pair in $H$ at the same $u$.
Conversely a ray passing in $H$ gives an adapted ray passing
in $L$ by the same lemma. The induction therefore removes
exactly the steps with $r_j\ge u$, leaving the tangent cone
to $\cB_{i(u)}$. This proves part \textup{(ii)}
and completes the proof of Proposition~\ref{cmp1:po:local}.\hfill$\square$

\smallskip
\noindent\emph{Proof of Theorem~\ref{cmp1:po:recognition}.}
Each admitted germ has an opposite in an apartment of the
corresponding $\cB_{i(u)}$. Thus $R$ satisfies opposition at
every $u>0$. Since $\pi[\theta]\ne0$, Corollary~\ref{pair:recognition}
applied to the path just constructed gives
\[
 x\in\Omega(\pi),\qquad L_\gamma=\pi[\theta],\qquad
 K=\norm{G}(D_+,\theta).
\]

The argument so far applies also for $q=2,3$. It has only used
positive filtrations and the mixed extensions of characters.
For the last assertion take $q>3$. In the case of an external
twist apply \cite{FS} before twisting. Tensoring by $\chi_d$
commutes with restriction, compact induction and projection to
a summand, so the resulting statements below hold also after
twisting. To identify the group $B^-$
above with $K^-$ of \cite[(4.2.2)]{FS}, use the mixed groups in
place of the half-depth factors, since $H_s$ at each step
is already in the preceding positive product.
By \cite[\S4.2 and Lemmas 4.5.8--4.5.9]{FS}, $\kappa^-$
restricts on $D$ to $\eta$, and on $D_+$ to a multiple of
$\theta$, restoring the final twist if present.
The first assertion also follows from the scalar action and
the product of the Heisenberg dimensions in \eqref{cmp1:po:orth}.
The representation $\kappa$ of $B$ is $\kappa^-$-isotypic on
$B^-$, and the inflated initial representation is trivial on
$D$. Let $\rho^0$ denote this initial representation.
By \cite[Theorem~4.6.9(a),(b)]{FS}, every output $\pi$ for
these choices occurs as an irreducible summand of
$\cind_B^{G(F)}(\rho^0\otimes\kappa)$. Projection to this
summand and compact Frobenius reciprocity give a nonzero map
\[
          \rho^0\otimes\kappa\longrightarrow\pi|_B .
\]
Its image is contained in $\pi[\theta]$ since $D_+$ acts on
the source through $\theta$. This proves the required occurrence
without an irreducibility assumption on the induction from $B$,
and completes the proof of Theorem~\ref{cmp1:po:recognition}.\hfill$\square$

\begin{cor}\label{cmp:ranks}
Under the hypotheses of Theorem~\ref{cmp1:po:recognition},
\[
 D_\pi(u)=\rk_F\bG^{i(u)}-\dim\bA_{\bG}\qquad (u>0).
\]
In particular a step at $r_j$ changes the support dimension by
$\rk_F\bG^{j+1}-\rk_F\bG^j$.
\end{cor}
\begin{proof}
Apply Corollary~\ref{op:invariants} to $R$. An apartment in
$\cB_{i(u)}$ has the indicated dimension, since we removed
only the split central directions of $G$.
\end{proof}

\section{The refined inducing pair in Yu's construction}\label{he:yu}
We distinguish the positive groups $J,J_+$ of the whole datum
from the mixed groups $J^{j+1},J^{j+1}_+$ for a single step.
In the notation of \cite[(4.1.3) and the paragraph preceding
Lemma~4.1.9]{AFMO}, our $J,J_+,\phi$ correspond to
$K_{x,0+},K_{x,+},\theta_x$. The latter convention includes the
final character. The $J_x$ of \cite[\S3.6]{AFMO} is the product
of the mixed groups alone. We use $K$ for the full inducing
subgroup, compact modulo the center.

Suppose $p$ is odd and we are given a generic cuspidal datum in the sense of
\cite{Yu}. We work in the standard setting of tame twisted Levi subgroups with
\[
 G^0\subsetneq\cdots\subsetneq G^d=G,\qquad
 0<r_0<\cdots<r_{d-1}\le r_d
\]
when $d>0$. The point $x$ is the image of the datum point in the
reduced building of $G$. Write $\rho^0$ for the untwisted depth-zero
representation of $G^0_{[x]}$ in \cite[\S3, D4]{Yu}. We use the
invariant covector convention of \S\ref{cmp1:po:main} and impose
both \GE\ and \GEt. For $d=0$ we take $r_0=0$ in the depth-zero case of
\cite[Remark~3.6]{Yu}. We also allow its twist by a character
of $G(F)$ of depth $r_0>0$. Put $s_j=r_j/2$ for
$0\le j<d$, and
\[
 \begin{split}
 J_+&=G^0_{x,0+}\prod_{j<d}G^{j+1}_{x,s_j+},\\
 J&=G^0_{x,0+}\prod_{j<d}G^{j+1}_{x,s_j},\\
 K=K^d&=G^0_{[x]}J .
 \end{split}
\]
Here $G^0_{[x]}$ stabilizes the reduced point of $G^0$. The condition on the split
center in the cuspidal datum puts $K$ in $G_{[x]}$. Let $\phi$ be Yu's character on
$J_+$, the product of the extended generic characters, including the final character
if present. Write $\rho_{\rm Yu}$ for the full inducing representation on $K$ and
$L_{\rm Yu}$ for its space. The construction gives
$\rho_{\rm Yu}|_{J_+}=\phi\operatorname{Id}$, and $K$ normalizes $J_+,J,\phi$.
The compact induction
$\pi=\cind_K^G\rho_{\rm Yu}$ is irreducible supercuspidal.
See also \cite[Remarks~2.3--2.4 and Theorem~3.1]{FC}. A final twist
can equivalently be applied to the compact induction.

We give a verification using our invariant covector convention.
It also determines the stabilizer needed below. This argument
uses the local normalizer calculation of \S\ref{tower:tame}
and the test on the multiplicity space of Chapter~\ref{ch:complete}.
Neither uses this comparison. The facts about the covector needed in
\cite[Proposition~11.4 and Theorem~11.5]{Yu} are its
invariance and the perfect pairing
of Lemma~\ref{yu:bracket}. For the special isomorphism of
\cite[pp.~603--604]{Yu} use $H\subset L$, $a$ and $h$ as in
\S\ref{yu:germ}. Over a tame Galois splitting field $E$ write
$J_E,J_{E,+}$ for the mixed groups at $(a,h),(a,h+)$.
Extend the residue character induced by $\psi$ to the residue
field of $E$ as in \cite[Remark~9.2]{Yu}. On $J_{E,+}$ apply
this character to $X^*$ evaluated on the depth-$a$ class
of the $\bh$-projection of \S\ref{yu:germ}. The resulting
character is invariant under the point stabilizer in $H(E)$
by equivariance of the projection.

Choose opposite parabolics over $E$ with Levi $H$. In $J_E$
modulo the kernel of this character, the intersections with
the two radicals lift a complete polarization. Indeed the
complementary roots of the two signs pair perfectly, and
each radical meets $J_{E,+}$ in the kernel of the character.
The two lifts are
preserved by $H(E)\cap L(E)_{[x]}$, since it normalizes
both radicals and the mixed groups.

The special isomorphism of \cite[Lemmas~10.1--10.2]{Yu}
sends each complementary root element $u$ at half-depth to
$(\bar u,0)$, where $\bar u$ is its image in the symplectic
quotient. Together with the center these elements generate,
so this description is independent of the ordering. For a
change of torus through $x$ keep the same opposite parabolics.
The two lifts, given by intersection with the same radicals,
are unchanged. Since $J_{E,+}\cap L(F)=(H,L)_{x,(a,h+)}$ and the
character restricts to the given one, the rational mixed group
modulo the corresponding kernel embeds in this quotient.
Its image contains the entire center, since the character
on $H_{x,a}$ is nontrivial with values in
$\mu_p$. Its image in the symplectic quotient is nondegenerate
by Lemma~\ref{yu:bracket}. Thus the special isomorphism restricts
to the required one by \cite[Lemma~10.3]{Yu}.

By Proposition~\ref{cmp1:po:local} the path $\gamma$ determined by
$(J_+,\phi)$ satisfies opposition, since its cones are tangent
cones of buildings. Its stabilizer in $G_{[x]}$ is exactly the
normalizer of $(J_+,\phi)$ there. Indeed the scalar pair is
intrinsic to the path, and conversely each class of the path
is determined by isotypic induction at that cut. By
\eqref{tower:full} at $t=0$ this normalizer is $K$ under \GEt.
A final twist changes neither normalizer nor stabilizer.
We suppress it for the rest of this verification.

Write $\rho_{\rm Yu}=\rho^0\otimes\kappa$ with $\rho^0$
inflated and $\kappa$ the product of the positive factors.
The restriction $\kappa|_J$ is the unique irreducible $\eta$
over $\phi$, since it is $\phi$-isotypic on $J_+$ and its
degree is $[J:J_+]^{1/2}$ by the mixed Heisenberg dimensions
in \eqref{cmp1:po:orth}. It follows that $\rho_{\rm Yu}$ is
irreducible on $K$, since the action on the multiplicity space
through this extension of $\eta$ is $\rho^0$.

Use an unramified twist to make the central lattice act
trivially on $\rho_{\rm Yu}$ as in \S\ref{res:split}. We may
absorb this twist in $\rho^0$ since it is trivial on $J$.
Apply Theorem~\ref{res:canonical} to this path and
$\rho_{\rm Yu}$. For an admitted residual direction
$v$ take a ray in the building of $G^0$. The local comparison in
\S\ref{cmp1:po:residual}, beginning on page~\pageref{cmp1:po:weil},
identifies $\widehat A_v$ with the
lift through $\kappa$ of the corresponding finite unipotent
radical, including for $q=3$. These local calculations use
only the cone of Proposition~\ref{cmp1:po:local}, the action of
the parahoric and the finite Weil representation. Thus on
$\Hom_J(\eta,\rho_{\rm Yu})$ the test is precisely vanishing
of the invariants of $\rho^0$ under these radicals. This follows
from the depth-zero hypothesis \cite[Remark~2.3]{FC}. All
nonzero directions here give proper parabolics since the point
is a reduced vertex of $G^0$ and its split center is that of $G$.
Undo the central normalization and restore the final character.
Both twists preserve irreducibility and supercuspidality.

We can now locate the canonical inducing pair.
Theorem~\ref{cmp1:po:recognition} places the whole $\phi$-isotypic
space in $W(x)$, so in particular $L_{\rm Yu}\subset W(x)$.
The translates of $L_{\rm Yu}$, indexed by $G/K$, form a
direct sum equal to $V$. For $g\notin G_{[x]}$ the translate lies in $W(gx)$, a
different direct summand of \eqref{omega}. Thus
\begin{equation}\label{yu:Ycopy}
 W(x)=\Span G_{[x]}L_{\rm Yu},\qquad
 \tau\simeq\Ind_K^{G_{[x]}}\rho_{\rm Yu}.
\end{equation}

\begin{thm}[Comparison with Yu]\label{he:tame}
The refined inducing pair can be taken to be $(K^d,\rho_{\rm Yu})$.
For every positive $t$ one has
\begin{equation}\label{he:eYu}
 e_\pi(t)=
 \begin{cases}
 [J^{j+1}:J^{j+1}_+]^{1/2},&t=s_j,\quad 0\le j<d,\\
 1,&\text{otherwise}.
 \end{cases}
\end{equation}
Here $J^{j+1},J^{j+1}_+$ are Yu's mixed groups at depths $(r_j,s_j)$ and
$(r_j,s_j+)$ for $G^j\subset G^{j+1}$. More explicitly,
\[
 h_\pi(s_j)=\frac12\bigl(\dim_{\bk}\gr_{s_j}\mathfrak g^{j+1}_x
                             -\dim_{\bk}\gr_{s_j}\mathfrak g^j_x\bigr).
\]
The spaces \eqref{he:symp} at these depths are the mixed Heisenberg spaces with
their commutator pairings. For the inducing copy in the compact induction there is a
path
$\gamma$ with $L_\gamma=L_{\rm Yu}$ and
\[
\begin{aligned}
 (K_\gamma,J_\gamma,J_{\gamma,+})&=(K^d,J,J_+),&
       \rho_\gamma&\simeq\rho_{\rm Yu},\\
 \phi_\gamma&=\phi,& \eta_\gamma&\simeq\eta ,
\end{aligned}
\]
where $\eta$ is the unique irreducible representation of $J$
containing $\phi$. In particular $m=\dim\rho^0$ and
\eqref{he:introYu} holds. All paths occurring in $W$ at this point give simultaneous
$G_{[x]}$-conjugates of these data.

\end{thm}

\begin{proof}
Proposition~\ref{cmp1:po:local} determines the positive pair
without the full intertwining theorem. We first identify the
summands there in Yu's notation, then use the stabilizer
calculated above to identify the inducing copy.

\smallskip
\noindent\emph{The symplectic filtration.}
In \eqref{cmp1:po:orth} the $j$th summand is
$\sympV(j)=J^{j+1}/J^{j+1}_+$. Indeed at the step
$H=G^j\subset L=G^{j+1}$ of depth $a=r_j=2s$ the product
$J_{H,+}$ of \S\ref{yu:germ} contains $H_{x,s}$. Thus the mixed group maps
onto the new quotient
\[
              \gr_s\mathfrak l_x/\gr_s\mathfrak h_x
\]
with kernel $J^{j+1}_+$. Its pairing is the bracket pairing of
Lemma~\ref{yu:bracket} at $s$, as in \cite[Lemma 11.1]{Yu}.
For the vanishing of cross terms see the proof of
\eqref{cmp1:po:orth} and \cite[proof of Lemma 7.7]{Fin}.

More precisely the image of $J\cap G_{x,t}$ in $\sympV$ is
\begin{equation}\label{he:fil}
 \bigoplus_{s_j\ge t}\sympV(j),\qquad
 \text{and the image of } J\cap G_{x,t+}\text{ is }
 \bigoplus_{s_j> t}\sympV(j).
\end{equation}
These are the two filtration assertions following
\eqref{cmp1:po:orth}. In particular both images are nondegenerate.

\smallskip
\noindent\emph{Intertwining at the next subgroup.}
Equation~\eqref{cmp1:po:next} reads
\begin{equation}\label{he:Yint}
 I_{G_{x,t}}\bigl(\phi|_{J_+\cap G_{x,t+}}\bigr)=J\cap G_{x,t}.
\end{equation}
This includes $t=s_j$ because the strict mixed group
$(G^j,G^{j+1})_{x,(r_j,s_j+)}$ lies in $J_+\cap G_{x,t+}$
at that endpoint.

The group $G_{x,r_d+}$ is contained in $J_+$ and killed by $\phi$. Apply
Proposition~\ref{he:test} and Remark~\ref{he:spaceid} to \eqref{he:fil} and
\eqref{he:Yint}. A half-depth which is not a filtration jump contributes the zero
space. This gives \eqref{he:eYu}. The product of the mixed Heisenberg degrees is
exactly $\dim {L_{\rm Yu}}/\dim{\rho^0}$ by the tensor product construction
\cite[\S3.7, preceding (41)]{Sch}.

Finally, by Theorem~\ref{cmp1:po:recognition} the path space
$L_\gamma=\pi[\phi]$ contains $L_{\rm Yu}$. We have shown
above that its stabilizer is $K$. Thus both spaces have
dimension $\dim W(x)/[G_{[x]}:K]$, by Theorem~\ref{pair:main}
and \eqref{yu:Ycopy}. This proves equality and identifies
the $K$-action. The scalar pair and $\eta_\gamma$ were
identified by Proposition~\ref{cmp1:po:local}. For the
intertwining approach to the stabilizer calculation compare
\cite[Theorem~9.4]{Yu} and \cite[Lemma~3.4]{FC}.
Dividing $\dim L_{\rm Yu}$ by $\dim\eta$ gives $m=\dim\rho^0$,
and Theorem~\ref{he:path} gives the conjugacy assertion.
\end{proof}

The first list depends on the split ranks in the twisted Levi
sequence and the depths. To compute the second we use the
filtration quotients at $x$. The distinction between $s_j$ and
$s_j+$ in the definitions of $J$ and $J_+$ accounts for the
two indices in the following formulas.

\needspace{26\baselineskip}
\begin{thm}[Numerical invariants in Yu's construction]\label{cmp:yunumbers}
Under the hypotheses of Theorem~\ref{he:tame}, the twisted Levi
sequence, the point $x$ and the depths determine both lists.
For $u,t>0$ put
\[
 \begin{aligned}
 i(u)&=\min\bigl(\{0\le j<d:r_j\ge u\}\cup\{d\}\bigr),&
 i^+(u)&=\min\bigl(\{0\le j<d:r_j>u\}\cup\{d\}\bigr),\\
 g_j(t)&=\dim_{\bk}\gr_t\fg^j_x
        =\log_q [G^j_{x,t}:G^j_{x,t+}] &&(0\le j\le d).
 \end{aligned}
\]
At $u=r_j$ with $j<d$ we have $i(u)=j$ and $i^+(u)=j+1$.
Elsewhere the two indices agree.
\begin{enumerate}[label=\textup{(\roman*)}]
\item The first list starts at $b_0=\depth(\pi)=r_d$, and
\begin{equation}\label{cmp:yusupport}
 D_\pi(u)=\rk_F\bG^{i(u)}-\dim\bA_{\bG}\qquad(u>0).
\end{equation}
Below $b_0$ retain in decreasing order precisely the $r_j<b_0$
with $\rk_F\bG^{j+1}>\rk_F\bG^j$. At every positive retained
level set $\ell_i=D_\pi(b_i)$. Append $(0,0)$ if the last
positive level has positive support dimension.
\item The indices $t_1<\cdots<t_l$ of the second list are all
$t\in(0,r_d]$ with $g_d(t)>0$. At $t=t_h$ its entries are
\begin{align}
 2\log_q e_\pi(t)&=g_{i^+(2t)}(t)-g_{i(2t)}(t),\label{cmp:yumult}\\
 \log_q o_\pi(t)&=g_d(t)-g_{i^+(2t)}(t),\label{cmp:yuorbits}\\
 a_\pi(t_h)&=\prod_{v=h}^{l}o_\pi(t_v)e_\pi(t_v).\label{cmp:yudegree}
\end{align}
\end{enumerate}
At depth zero the lists are $((0,0))$ and the empty list.
The depth-zero representation enters the dimensions through $m$.
In all cases
\begin{equation}\label{cmp:yudims}
 m=\dim\rho^0,\qquad
 \dim\rho_{\rm Yu}=m\prod_{h=1}^l e_\pi(t_h),\qquad
 \dim\tau=[G_{[x]}:K^d]\dim\rho_{\rm Yu}.
\end{equation}
\end{thm}
\begin{proof}
The group $G_{x,r_d+}$ fixes $L_{\rm Yu}$, hence also its
$G_{[x]}$-span $W(x)$ by normality. Thus $\depth(\pi)\le r_d$,
with equality if $r_d=0$. Suppose $r_d>0$. If a final twist
is present, its restriction to $G_{x,r_d}$ is nontrivial.
Indeed, all directions are admitted for a character of $G(F)$,
so its local depth at $x$ equals its depth by
Lemma~\ref{op:depthlemma}. All earlier factors are trivial there. Otherwise
$d>0$, $r_d=r_{d-1}$ and $G^{d-1}_{x,r_d}$ acts on $L_{\rm Yu}$
through the nontrivial restriction of $\chi_{d-1}$.
In either case $\depth(\pi)<r_d$ would force $G_{x,r_d}$ to
fix $W(x)$ pointwise by \eqref{omega}, a contradiction.
This proves the depth formula of \cite[Theorem~15.1]{Yu}.
Now apply Corollary~\ref{cmp:ranks} and \eqref{sel:drops}.

For $C=J_+,J$ write $\gr_t C$ for the image of $C\cap G_{x,t}$
in $G_{x,t}/G_{x,t+}$. Under the Moy--Prasad identification,
\begin{equation}\label{cmp:yugrades}
 \gr_t J_+=\gr_t\fg^{i(2t)}_x,\qquad
 \gr_t J=\gr_t\fg^{i^+(2t)}_x .
\end{equation}
Indeed, in the product defining $J$ discard the factors with
$s_j>t$, which lie in $G_{x,t+}$. If $G^{j+1}_{x,s_j}$ is the
last remaining factor, the remaining product lies in $G^{j+1}$
and contains $G^{j+1}_{x,t}$. Its intersection with $G_{x,t}$
is therefore $G^{j+1}_{x,t}$ by the filtration intersection
property. If only $G^0_{x,0+}$ remains, its intersection is
$G^0_{x,t}$. For $J_+$ the same argument discards the factors
with $s_j\ge t$, accounting for the different indices.

By \eqref{counts}, $e_\pi(t)^2$ is the index of $\gr_t J_+$
in $\gr_t J$, and $o_\pi(t)$ is the index of $\gr_t J$ in
$\gr_t\fg_x$. This gives \eqref{cmp:yumult} and \eqref{cmp:yuorbits}.
Iterating \eqref{he:degrees} from $a_\pi(r_d+)=1$ gives
\eqref{cmp:yudegree}. Finally, \eqref{cmp:yudims} follows from
Theorem~\ref{he:tame}, \eqref{he:branches} and \eqref{yu:Ycopy}.
\end{proof}

Even if the split rank is unchanged at a strict step, we have
$e_\pi(s_j)>1$ whenever $g_{j+1}(s_j)>g_j(s_j)$. A final twist
adds only indices with entries $(1,1,1)$ to the second list.

\begin{ex}[Equal support dimensions in $\Sp_6$]\label{cmp:sp6}
Let $p\ge5$ and let $E/F$ be unramified quadratic. Write $U_j$
for the unitary group of the standard Hermitian form on $E^j$.
For a trace-zero unit $\delta\in\cO_E^\times$ and the standard
form $h$ on $E^3$, the symplectic form
$\operatorname{Tr}_{E/F}(\delta h)$ embeds $U_3$ in $\Sp_6$.
Take the point of the self-dual lattice $\cO_E^3$ and the
diagonal torus $T=U_1^3$. Consider the two sequences
\[
 T\subset U_3\subset\Sp_6,\qquad
 T\subset U_2\times U_1\subset\Sp_6
\]
with depths $r_0=1$, $r_1=r_2=2$, trivial depth-zero input
and no final twist.

Here are generic characters for these data. In diagonal coordinates
using the trace pairing, take $\varpi_F^{-1}\delta(0,1,2)$
at the first step and respectively
$\varpi_F^{-2}\delta(1,1,1)$ and $\varpi_F^{-2}\delta(1,1,2)$
at the second. Prescribe the indicated characters on the last
graded quotient of each norm-one torus, extend to the torus
and use the determinant on each unitary block. At the first step
the differences within each block are units after rescaling.
At the second the complementary roots test differences between
blocks, sums of two entries and the individual entries. All are
units since $p\ge5$. The signed permutations stabilizing the
second vector modulo the maximal ideal after rescaling are
exactly the permutations within blocks. At the first step the
stabilizer among block permutations is trivial. This verifies
both genericity conditions.

The torus is anisotropic and both intermediate groups have split
rank one. Thus Corollary~\ref{cmp:ranks} gives the first list
$((2,1),(1,0))$ in both cases. The point is hyperspecial for
all the groups, so the jumps up to depth two are $1,2$.
At $t=1$, \eqref{cmp:yuorbits} gives $o_\pi(1)=1$, while
\eqref{cmp:yumult} gives $q^{(21-9)/2}$ and $q^{(21-5)/2}$,
respectively, since the depth-one grades have the dimensions
of the groups. The second lists are therefore
\[
 ((1,q^6,1,q^6),(2,1,1,1)),\qquad
 ((1,q^8,1,q^8),(2,1,1,1)).
\]
\end{ex}

\section{Stabilizers of the successive scalar restrictions}\label{tower:tame}

Use a sequence $G^0\subsetneq\cdots\subsetneq G^d=G$ as in
\S\ref{cmp1:po:main}. All groups split tamely, $G^0$ is elliptic modulo
$Z(G)$, and we use compatible buildings through $x$.
The characters $\chi_i$ of $G^i(F)$ are generic relative to
$G^{i+1}$ at depths $0<r_0<\cdots<r_{d-1}$, in the sense of
\GE\ of \cite[\S8]{Yu}. Use the positive datum
\[
 J=G^0_{x,0+}\prod_{j<d}G^{j+1}_{x,s_j},\qquad
 J_+=G^0_{x,0+}\prod_{j<d}G^{j+1}_{x,s_j+},\qquad
 \phi=\prod_{j<d}\widehat\chi_j|_{J_+},\qquad s_j=r_j/2 .
\]
A final global twist has been suppressed. We may simply take these
formulas as input. Their identification for a supercuspidal
containing the scalar pair is Theorem~\ref{cmp1:po:recognition}.

To see what remains when the lower depths are discarded, put, for $t\ge0$,
\[
 K_{>t}=\norm{G_{[x]}}(J_+\cap G_{x,t+},\phi|_{J_+\cap G_{x,t+}}).
\]
For $c>0$ write $\gr_c D$ for the image of $D\cap G_{x,c}$
in $G_{x,c}/G_{x,c+}\simeq\gr_c\g$. We express the grades of
both $K_{>t}$ and $J_+$ by one increasing family of graded
Lie subalgebras $\mathfrak L(u)$ of $\gr\g$ at $x$,
\begin{equation}\label{tower:common}
 \gr_c K_{>t}=\mathfrak L(\max(2c,t+c))_c,\qquad
 \gr_c J_+=\mathfrak L(2c-)_c .
\end{equation}
The subscript denotes the homogeneous component and the minus
sign denotes the left limit.

\begin{thm}\label{tower:yu}
Use $i^+(u)$ of Theorem~\ref{cmp:yunumbers}, with $i^+(0)=0$.
The strict inequality reflects the use of $G_{x,t+}$ in $K_{>t}$.
Then \eqref{tower:common}
holds with $\mathfrak L(u)=\gr\Lie G^{i^+(u)}$. More precisely, for
$i=i^+(t)$ and $b_j=\min(s_j,r_j-t)$ for $i\le j<d$, we have
\begin{align}
 K_{>t}\cap G_{x,0+}&=G^i_{x,0+}\prod_{j=i}^{d-1}G^{j+1}_{x,b_j}.
 \label{tower:pos}\\
 \intertext{If all steps satisfy \GEt\ as well, then}
 K_{>t}&=G^i_{[x]}\prod_{j=i}^{d-1}G^{j+1}_{x,b_j}.
 \label{tower:full}
\end{align}
\end{thm}

We give a leading-term argument which will also prove uniqueness
of a last step. Write $H\subsetneq L$ for one tame twisted Levi
inclusion with $H$ elliptic modulo $Z(L)$. Write $a=2s$ for the depth and $X\in(\Lie H)^*(F)^H$ for
a generic covector representing the character at depth $a$.
All filtrations are at $x$, with $L_u=L_{x,u}$. Write $k=\bk$ for the residue field. Fix an additive
character of $F$ trivial on $\mathfrak p_F$ and nontrivial on $\OO_F$.
Use the decomposition $\frl=\h\oplus\n$ given by the roots outside
$H$ over a tame splitting field. It is $H$-stable and respects the
filtration. Extend $X$ by zero on $\n$. Its value on $d\alpha^\vee(1)$
has valuation $-a$ for every outside root, and is zero on the coroots
of $H$.

\begin{lem}\label{tower:align}
Suppose that $H'$ is a second such subgroup through $x$, with
covector $X'$ of the same depth satisfying \GE. If $X$ and $X'$
give the same character of $L_a/L_{a+}$, there is $v\in L_{0+}$
with $vH'v^{-1}=H$.
If $H,X$ satisfy \GEt, the stabilizer in $L_{[x]}$ of their
character of $L_a/L_{a+}$ is $H_{[x]}L_{0+}$.
\end{lem}

\begin{proof}
Use the dual filtration for which $\gr_{-u}\frl^*$ pairs perfectly
with $\gr_u\frl$ into $k$. Thus $X'-X$ has depth $>-a$.
Here equality of characters implies equality of the $k$-linear
functionals, by testing all residue scalar multiples. For every
real $b$ we have an isomorphism
\[
 \gr_b\n\longrightarrow\gr_{b-a}\n^*,\qquad
 Z\longmapsto\bigl(W\longmapsto-X([Z,W])\bigr).
\]
Indeed opposite roots pair by the coroot value, and the perfect
pairing descends as in Lemma~\ref{yu:bracket}. Over a tame Galois
splitting field a partner can be scaled by a unit before taking
its trace, since the residue trace is onto and the ramification
index is prime to $p$. The same test gives the dual filtration
assertion above.

If the complementary component of $X'$ has first nonzero grade
$b-a$, then $b>0$. Lift a vector cancelling that grade under the
displayed map to $L_b$ by the Moy--Prasad isomorphism, and act on
$X'$ by it. The change in grade $b-a$ is precisely the displayed
differential. In split root and torus coordinates at $x$ all terms
of degree at least two in the change have depth at least $2b-a$,
and the linear term on $X'-X$ has depth $>b-a$. These bounds follow
by multiplying root coordinates with their apartment weights, which
add under a root sum. They descend by tame filtration intersections.
Iteration converges in $L_{0+}$ since the jumps are locally finite
and the successive correction depths tend to infinity unless the
process stops. The resulting covector $Y=vX'$ lies in $\h^*$ and
still has the leading grade of $X$.

We check group containment, since Lie algebra containment alone
would be insufficient in positive characteristic. Over an algebraic
closure consider the map
\[
 L\longrightarrow\n^*,\qquad z\longmapsto
             \operatorname{pr}_{\n^*}(\Ad^*(z)Y).
\]
Its differential at $1$ is onto. Indeed on $\n$ the graded
isomorphisms above are unchanged for $Y$, so the linear map over
$F$ is invertible, and remains so after extension. The zero fibre
is smooth at $1$ of dimension $\dim H$ and contains $H$ by
$H$-stability of the splitting. Consequently it agrees with $H$
in a neighborhood of $1$. The connected group $vH'v^{-1}$ fixes
$Y$. Its intersection with $H$ contains an open neighborhood of
$1$ in it, hence $vH'v^{-1}\subset H$. Reversing the roles gives
equal dimensions and therefore equality.

Now let $g\in L_{[x]}$ fix the character. Apply what we just
proved to $gH g^{-1},gX$. Replacing $g$ by $vg$ we may assume
that it normalizes $H$ and still fixes the leading grade.
Equality of the rational leading covectors passes to a finite
tame Galois splitting extension by the trace test above.
Over that extension take a split maximal
torus $T$ of $H$ whose apartment contains $x$. Both its apartment
and that of $gTg^{-1}$ contain $x$ in the enlarged building of
$H$ modulo the split center of $L$. Indeed over the splitting
field the building of the Levi is the union of these apartments.
By transitivity on apartments through a point we can multiply
on the left by an element of the $H$-parahoric there and arrange
that $g$ normalizes $T$. This operation preserves the leading
covector since $H$ fixes $X$. Restricting to the torus
and scaling by an element of valuation $a$ now says that the
absolute Weyl element fixes the reduced toral covector.
By \GEt\ it belongs to the Weyl group of $H$. Since $T\subset H$,
the corrected element lies in $H$ over the splitting field.
Undoing the $H$-multiplication shows that the rational element
$vg$ before that multiplication lies in $H(F)$. The reverse
inclusion follows from invariance of $X$ and triviality of the
positive action on the grade.
\end{proof}

\begin{proof}[Proof of Theorem~\ref{tower:yu}]
The assertion for $J_+$ follows at once by taking successive
grades of its product. If $d=0$, the scalar pair is the trivial
character of $G_{x,0+}$ and $K_{>t}=G_{[x]}$ for all $t\ge0$, as required.
For $d>0$ we compute the normalizer from the last step inward. For this step put
$H=G^{d-1}$, $L=G^d$, $a=r_{d-1}$, $s=a/2$.
At this and every preceding step the two split central tori
coincide, since they lie between $\bA_{\bG}$ and $\bA_{\bG^0}=\bA_{\bG}$.
Thus $H(F)\cap L_{[x]}=H_{[x]}$.
Write $(C,\theta)$ for the strict group and character of the
preceding sequence in $H$, without the character $\chi$ of this
last step. Then $H_s\subset C$ and
\[
 J_+=C L_{s+},\qquad
 N_+=(H,L)_{x,(a,s+)},\qquad \phi|_{N_+}=\widehat\chi|_{N_+}.
\]
The mixed group has $H$-coordinates of depth $a$ and complementary
coordinates of depth $s+$. On $L_{s+}/L_{a+}$ the character is the
product $\theta\chi$ on the $H$-projection. Indeed this quotient
is additive, all earlier half-depths are $<s$, and every earlier
factor kills the complementary coordinates and $H_a$.
See \cite[Lemma 4.2.1]{FS} and \S\ref{cmp:proof}.

If $t\ge a$ the answer is $L_{[x]}$. Otherwise let
$b=\min(s,a-t)$. The group $L_b$ is in the normalizer. For $t\le s$
this follows from $L_s\subset J$, and for $t>s$ the tested group is
$L_{t+}$ and $[L_b,L_{t+}]\subset L_{a+}$.
A normalizer preserves the character at $a$. Under \GEt,
Lemma~\ref{tower:align} puts it in $H_{[x]}L_{0+}$.
For \eqref{tower:pos} we already start in $L_{0+}$.

We claim that a normalizer in $H_{[x]}L_{0+}$ lies in
$H_{[x]}L_b$. Write it as $hv$ with $h\in H_{[x]}$ and
$v\in L_c$, $0<c<b$. If the grade of $v$ has a nonzero
complementary component, choose a partner of depth $a-c$ with
nontrivial bracket character as in Lemma~\ref{tower:align}. Lift it
to $z\in N_+\cap L_{a-c}$, possible since $a-c>s,t$.
Both $z$ and $hzh^{-1}$ have the same character value by
$H_{[x]}$-invariance on $N_+$. But $h[v,z]h^{-1}$ has nontrivial
value in grade $a$, a contradiction. Absorb the $H$-grade of $v$
into $h$ and repeat through the finitely many jumps below $b$.

For $t\le s$ the tested group is $(C\cap H_{t+})L_{s+}$.
An element of $H_{[x]}$ preserves the pair on it exactly when
it preserves the preceding pair above $t$. Necessity follows by
intersection with $H$, cancelling $\chi$. Sufficiency on $L_{s+}$
follows from equivariance of the projection and $H_{s+}\subset
C\cap H_{t+}$. For $s<t<a$ the same argument uses the projection
on $L_{t+}$, with $H_{t+}\subset C$. This proves the recursion
for both formulas, with the positive version using
$H(F)\cap L_{0+}=H_{0+}$.

Finally $b_j$ increases with $j$. In a product of a group in $H$
with $L_b$, a grade below $b$ is the grade of the first factor
and a grade at or above $b$ is the full grade of $L$. All steps with $r_j\le t$ are
included. For the remaining
steps $b_j$ is defined, and the condition $b_j\le c$ says
$r_j\le 2c$ or $r_j\le t+c$. Since $c>0$, the single inequality
$r_j\le\max(2c,t+c)$ covers both cases. This calculation
uses only \GE. The extra hypothesis \GEt\ entered in passing
from the stabilizer of the top character in the full fixer to
$H_{[x]}L_{0+}$.
\end{proof}

\begin{rem}
The groups alone can lose the rational conjugacy class of a torus.
For example let $G=\SL_2$, $p$ odd, and embed the norm-one tori of
$F(\sqrt{\epsilon\varpi_F})$ by multiplication in the bases
$(1,\sqrt{\epsilon\varpi_F})$, with $\epsilon=1$ or a nonsquare unit.
They have the same alcove midpoint $x$, as is seen from their
two-step ideal chains. Their positive groups lie in $G_{x,0+}$ and
their reductions modulo $G_{x,0+}$ are $\{\pm1\}$, by the norm
equation. Take a depth-$1/2$ character nontrivial on the first
torus grade. It is generic since the coroot parametrizes the
split torus over the quadratic field and $2$ is a unit.
Now $G_{x,1/4}=G_{x,1/4+}=G_{x,0+}$, so the whole tower consists
of $\{\pm1\}G_{x,0+}$ up to $t<1/2$ and $G_{[x]}$ thereafter. The tori have
different splitting fields. The scalar \emph{character} will
matter in Theorem~\ref{tower:unique}.
\end{rem}

\section{Uniqueness of the generic steps that can be removed}\label{tower:last}

The preceding tori show that the groups $K_{>t}$ alone do not
determine the sequence. We now retain the character and ask whether
two different last generic steps can be removed from the same pair.
This question makes sense even when the remaining pair has no
generic presentation.

Let $L$ be tamely split and $x$ a building point. Take a compact
open subgroup $D\subset L_{0+}$ and a smooth character $\theta$
of $D$. Regard $\theta$ up to multiplication by restrictions of
smooth characters of $L(F)$. Write
\[
                 J(D,\theta)=N_{L_{0+}}(D,\theta).
\]
For the scalar pair $(D,\theta)=(J_+,\phi)$ of a path
this normalizer is $J$. Indeed, by Theorem~\ref{back}, induction
of the restricted scalar character at each cut determines the
class there. Thus every normalizer of the pair in $L_{0+}$
preserves the path. The reverse inclusion holds by the definition
of its scalar pair.

\begin{defn}\label{tower:step}
A \emph{removable generic step} consists of a proper tame twisted
Levi $H$ elliptic modulo $Z(L)$, with $x$ in its building, a
depth $a>0$, a character $\chi$ of $H(F)$ generic at $x$
relative to $L$ at depth $a$ in the sense of
\S\ref{cmp1:po:main} (only \GE\ is required), and a smooth character $\psi$
of $L(F)$, subject to the following conditions. Put
\[
 s=a/2,\quad N=(H,L)_{x,(a,s)},\quad
 N_+=(H,L)_{x,(a,s+)},\quad C=D\cap H(F).
\]
Require
\begin{equation}\label{tower:remove}
          D=C N_+,\qquad
          \theta|_{N_+}=(\psi\widehat\chi)|_{N_+}.
\end{equation}
The remaining pair in $H$ is
\[
     (C,\theta_H),\qquad
     \theta_H=\theta|_C\,(\psi|_C\,\chi|_C)^{-1}.
\]
\end{defn}

The definition allows arbitrary twists because they reappear
when a choice of $\chi$ is changed. It gives $L_a\subset D$,
$H_a\subset C$ and $\theta_H|_{H_a}=1$. No vertex or depth-zero
hypothesis is made on the remaining pair.

\begin{thm}\label{tower:unique}
If a step exists, $a$ is determined by the pair up to twisting.
For two choices the subgroups $H$ are conjugate under $J(D,\theta)$.
After this conjugation their remaining pairs agree up to a
character of $H(F)$. Consequently repeated removal until no
step exists gives a unique sequence of subgroups and depths up
to simultaneous $J(D,\theta)$-conjugation. The residual scalar
pair is unique up to this conjugation and a character of the final
group.
\end{thm}

\begin{proof}
We record two normalization facts, writing $J_D=J(D,\theta)$.
\begin{equation}\label{tower:embed}
 N\subset J_D,\qquad N_{H_{0+}}(C,\theta_H)\subset J_D .
\end{equation}
For the first, $N$ preserves $N_+$ and its character since
$[N,N_+]\subset L_{a+}$. Also $[H_{0+},N]\subset N_+$ with trivial
$\widehat\chi$-value. In split coordinates the terms containing
one complementary factor stay complementary and gain positive
depth, and terms with at least two such factors have depth
$>2s$. The terms from $H_a$ also gain positive depth.
Thus $H_{0+}$ acts trivially on
$N/\ker(\widehat\chi|_{N_+})$, as in the proof of
\eqref{cmp1:po:orth}.
A global twist is trivial on commutators. For the second inclusion
use $H_{0+}$-invariance of the pair on $N_+$ and cancel the
characters on $C$.

\smallskip
\noindent\emph{Detecting the depth.}
Let $q:L_{\scov}\to L$ be the simply connected covering of the
derived group and let $\widetilde H=q^{-1}(H)$, the corresponding
twisted Levi of $L_{\scov}$. Use the point under the identification
of reduced buildings. Every smooth character of $L(F)$ is trivial
on $q((L_{\scov})_{0+})$ by \cite[Lemma 4.6.4]{FS}.
Over a splitting field $\widetilde H$ is generated by a
maximal torus and the root groups for the roots of $H$.
It is elliptic modulo the center of $L_{\scov}$ since the
central directions modulo those of $L$ are unchanged by
passage to the simply connected cover of the derived group.
On pulling back the top character of \eqref{tower:remove} to the
cover, its covector is $X\circ dq$, with $X$ as in
Lemma~\ref{tower:align}. This follows from compatibility of the
Moy--Prasad map with the covering, including on the mixed
groups \cite[proof of Lemma 4.6.3]{FS}. It still satisfies
\GE, since the coroot vectors map to the corresponding coroot
vectors. In particular it has nonzero grade $-a$. One can
test on a scaled outside coroot over a tame splitting extension
and take a trace as in Lemma~\ref{tower:align}.
The pullback of $\theta$ is therefore nontrivial on
$(L_{\scov})_a$ and trivial on $(L_{\scov})_{a+}$. Thus
\[
 a=\max\{u>0:\theta\text{ is nontrivial on }
                         D\cap q((L_{\scov})_u)\}.
\]
This formula is independent of the twist.

\smallskip
\noindent\emph{Aligning the Levis.}
Denote the two choices by $H,H'$ with their corresponding
characters. On the cover their top characters agree. Apply
Lemma~\ref{tower:align} there to obtain $g\in q((L_{\scov})_{0+})$
such that $gH'g^{-1}=H$. Indeed the equality on the cover
descends because the images of the two Levis together with
the connected central torus generate the respective Levis.

We must improve the conjugator. Write $g$ as the image of
$\widetilde g\in(L_{\scov})_c$ and suppose $0<c<s$.
If the grade of $\widetilde g$ has a nonzero complementary
component for $\widetilde H$, choose a partner of depth $a-c$
on the cover with nontrivial bracket character. Lift it to a
purely complementary element $\widetilde z$ at that depth
modulo $(L_{\scov})_{a+}$. Such a lift exists by the additive
mixed-group coordinates above $s$ used in Theorem~\ref{tower:yu}.
Put $z=q(\widetilde z)$. Then
\[
 z\in N_+,\qquad g^{-1}zg\in N'_+,\qquad
 \theta(z)=\theta(g^{-1}zg)=1 .
\]
Indeed conjugation transports the complementary summand for
$H$ to that for $H'$, and both global twists disappear on
the cover. By the two presentations of \eqref{tower:remove},
$z$ and $g^{-1}zg$ belong to the same scalar subgroup $D$.
Their quotient $g^{-1}zg z^{-1}$ must therefore have trivial
$\theta$-value. This contradicts the choice of the partner,
which gives a nontrivial value in grade $a$.

The grade of $\widetilde g$ therefore belongs to
$\Lie\widetilde H$. Remove it by left multiplication in
$\widetilde H_c$ and repeat. This preserves the equality of
subgroups throughout. We obtain a conjugator in $L_s=H_s N$.
Discarding the left $H_s$-factor gives a conjugator in $N$,
which is in $J_D$ by \eqref{tower:embed}.

\smallskip
\noindent\emph{Iteration.}
After alignment, $C=D\cap H(F)$ is fixed, and the quotient of
the two characters on $C$ is the restriction of a character of
$H(F)$ by Definition~\ref{tower:step}. The next removal problem is
unchanged by such a twist. The next depth, if present, is
strictly less than $a$, by the depth test and triviality on $H_a$.
All subsequent conjugations are available in $J_D$ by
\eqref{tower:embed} and preserve the already aligned larger subgroups.
Induction on the dimension of $L$ proves the assertion.
\end{proof}

\begin{cor}\label{cmp:intrinsic}
For a complete Yu positive datum as in Theorem~\ref{tower:yu}, the
scalar pair at $x$ determines the whole twisted Levi sequence
and its strict-step depths up to simultaneous $J$-conjugation.
This assertion includes \GE\ without \GEt.
\end{cor}
\begin{proof}
The last step satisfies \eqref{tower:remove}, by the projection formula
in the proof of Theorem~\ref{tower:yu}. The remaining pair is the
preceding one up to twist. At the initial group the character
is a global twist of the trivial character on $G^0_{x,0+}$.
The depth test precludes another removal.
\end{proof}

\section{The hereditary order for the general linear group}\label{gl}

Let $G=\GL_F(D)$ with $\dim_F D=n$ and let $\pi$ be supercuspidal. We use the
following data from Bushnell--Kutzko theory \cite[Chs.~5--6]{BK}, in the formulation
of \cite[\S\S2--3]{Pas}. Take a maximal simple type $(J_{\rm BK},\lambda)$ and its
extension $(\widetilde J_{\rm BK},\Lambda_{\rm BK})$ giving $\pi$. In positive depth
write $E=F[\beta]$, and let $\frA$ be the hereditary order. In depth zero take $E=F$
and a maximal order. Then
\begin{equation}\label{bk}
 \widetilde J_{\rm BK}=E^\times J_{\rm BK},\qquad
 \pi=\cind_{\widetilde J_{\rm BK}}^G\Lambda_{\rm BK},\qquad
 I_G(\lambda)=E^\times J_{\rm BK}.
\end{equation}
Here $I_G$ denotes the intertwining set, and the extension is chosen for the actual $\pi$.

The intersection of $\frA$ with $\End_E(D)$ is a maximal $\cO_E$-order. Indeed the
associated simple type is maximal. The $\cO_E$-lattice chain defining that
intersection thus has period one over $E$. Equivalently, after numbering the
distinct lattices defining $\frA$, they are
\[
 L_j=\varpi_E^j L_0,\qquad L_{j+e}=\varpi_F L_j,\qquad
 e=e(E/F).
\]
Each quotient has dimension $n/e$ over the residue field of $F$. Write $\mathcal F$
for the open facet of this chain and $c$ for the barycenter of its $e$ vertices
$[L_j]$, $0\le j<e$. The group $\frA^\times$ fixes the chain term by term, and
$\varpi_E$ moves it by one step. Consequently
\begin{equation}\label{normalizer}
 G_{c,0}=\frA^\times,\qquad
 G_{[c]}=\mathfrak K(\frA)=E^\times\frA^\times.
\end{equation}
Indeed an element fixing $c$ permutes the vertices of its unique open facet. It must
shift the ordered periodic chain, and a power of $\varpi_E$ cancels that shift. The
converse follows by preservation of the barycenter.

\begin{thm}\label{glthm}
In all residue characteristics and without a tameness assumption,
\[
 \Omega(\pi)=Gc,\qquad
 \tau\simeq\Ind_{\widetilde J_{\rm BK}}^{\mathfrak K(\frA)}\Lambda_{\rm BK},
 \qquad \tau|_{G_{c,0}}\simeq\Ind_{J_{\rm BK}}^{\frA^\times}\lambda .
\]
With the realization \eqref{bk}, $W(c)$ is the subspace of functions supported on
$G_{[c]}$. In particular $c$ is a barycenter in the original building.
\end{thm}

\begin{proof}
Induce in stages via $G_{[c]}$. Write $D_c$ for the inducing subspace so obtained
and $D_z=gD_c$ for $z=gc$. Then
\begin{equation}\label{ddec}
 \pi=\bigoplus_{z\in Gc}D_z,\qquad
 D_c|_{G_{c,0}}=\Ind_{J_{\rm BK}}^{G_{c,0}}\lambda .
\end{equation}
The restriction formula follows from $G_{[c]}=G_{c,0}\widetilde J_{\rm BK}$ and
$G_{c,0}\cap\widetilde J_{\rm BK}=J_{\rm BK}$. This last intersection follows by
determinant valuation. The restriction is irreducible by \eqref{bk} and the
intertwining formula. Write $\mathcal F_z=g\mathcal F$.

For a vertex $v$ let $K_v=\GL(L)$ for a lattice $L$ representing $v$. A type on
$K_v$ for this supercuspidal inertial class means an irreducible $K_v$-module
occurring in precisely the irreducibles unramified-equivalent to $\pi$. There is a
unique irreducible type for the inertial class of $\pi$ on $K_v$, and it occurs in
$\pi$ with multiplicity one, by \cite[Proposition~3.1 and Theorem~8.1]{Pas}. Its
actual subspace $T_v$ satisfies
\begin{equation}\label{vertex}
 T_v=\bigoplus_{z:\ v\in\overline{\mathcal F_z}}D_z .
\end{equation}
To see this, translate the original chain to one through $v$. The $K_v$-span of its
$D_z$ is the direct sum over its $K_v$-orbit in \eqref{ddec}. The group $K_v$ is
transitive on flags in $L/\varpi_F L$ with the prescribed successive dimensions
$n/e$, so this orbit is exactly the indexing set in \eqref{vertex}. The stabilizer
of $z$ in $K_v$ is $G_{z,0}$, since a shift of determinant valuation zero is
trivial. The sum is the induction of $\lambda$ from the corresponding conjugate of
$J_{\rm BK}$ to $K_v$, which is precisely the type of the cited proposition.

For precision, Theorem~8.1 of \cite{Pas} formulates the test using
infinite-dimensional irreducibles. For $n\ge2$ any finite-dimensional smooth
irreducible is a determinant character. Its open normal kernel contains the
elementary unipotents by diagonal conjugation, hence contains $\SL_n(F)$. Such a
character cannot occur on $K_v$ in $\pi$. Otherwise twist to obtain a $K_v$-fixed
vector. The depth is then zero, so the entire pro-unipotent fixed space there is
canonical. Since $G_{[v]}=F^\times K_v$, the fixed vector spans a $G_{[v]}$-stable
line, necessarily the whole canonical space by irreducibility. This contradicts
\textup{(C)}, since every unipotent in $G_{[v]}$ belongs to $K_v$ by determinant
valuation. When $n=1$ the compact character assertion is immediate.

Choose $x\in\Omega(\pi)$, put $W=W(x)$ and write $\sigma$ for its open facet.
For $\GL_n$ one has
$G_{[x]}^{\mathrm b}=G_{x,0}$, again by determinant valuation on shifts of the
chain. If $v\in\overline\sigma$ is a vertex then $G_{x,0}\subset K_v$. Each
irreducible constituent of $W|_{G_{x,0}}$ satisfies \eqref{typ}. Every irreducible
$K_v$-constituent of its $K_v$-span contains that $G_{x,0}$-type and is therefore a
type for the same inertial class. To see the occurrence assertion, project the span
onto any one of its irreducible $K_v$-summands. The projection cannot vanish on the
generating $G_{x,0}$-module, and a representation containing the summand must then
contain that module. Conversely an unramified twist of $\pi$ has the same compact
restriction. By unicity and multiplicity one,
\begin{equation}\label{meet}
 W\subset\bigcap_{v\text{ vertex of }\overline\sigma}T_v.
\end{equation}

Let $q_z$ be a coordinate projection in \eqref{ddec} which is nonzero on $W$. By
\eqref{vertex} and \eqref{meet}, $\sigma$ is a face of $\overline{\mathcal F_z}$. Thus
\[
 G_{x,0+}\subset G_{z,0}\subset G_{x,0} .
\]
These inclusions also follow by refining a lattice flag. Since $G_{z,0}$ preserves
the decomposition and fixes its $z$-index, $q_z$ commutes with $G_{z,0}$. In
particular it commutes with $G_{x,b+}$ at the last level $b$. Since $W$ is a sum of
full $G_{x,b+}$-isotypic spaces, $q_zW\subset W$. The nonzero intersection
$D_z\cap W$ is $G_{z,0}$-stable. By \eqref{ddec} it equals $D_z$.

Every $j\in G_{[z]}$ now gives $0\ne D_z\subset W(x)\cap W(jx)$. Hence $G_{[z]}$
fixes $x$ by \eqref{omega}. The cyclic shift in $G_{[z]}$ is transitive on the
vertices of $\overline{\mathcal F_z}$ and fixes only its barycenter there. It
follows that $x=z$. The inclusion $D_z\subset W(z)$ is equality by
$G_{[z]}$-irreducibility. Translate back to $c$.
\end{proof}

\begin{rem}
The point is a vertex for $e=1$, an edge midpoint for $e=2$, and an alcove
barycenter for $e=n$. The orbit of the point depends only on $e$, by conjugacy of
chains of the same period and equal successive dimensions. This proves independence
of the chosen realization of the simple type at the level of the orbit. In
particular wild ramification supplies no exception to the barycenter assertion. The
argument uses both multiplicity one at the vertices and fullness at the last level.
Unicity up to conjugacy of a compact inducing subgroup alone would not locate the
point.
\end{rem}

When $(n,p)=1$, the parameter field is tame since $[E:F]\mid n$. In the range of the
comparison of tame simple types and Yu data
\cite[Theorem~1.4, \S11 and Corollary~11.9]{MY}, the vertex of the initial general
linear group over the parameter field is represented by $L_0$. Its image is given by
the periodic lattice function with the $e$ equal time intervals between the lattices
above. This is $c$. Theorem~\ref{glthm} also applies when the odd residual
characteristic hypotheses of a particular version of Yu's construction are unavailable.

\section{Maximal simple types in arbitrary residue characteristic}\label{he:gl}
We retain the symbols $J^m,H^m,\theta$ of Bushnell--Kutzko for the filtration groups
and the simple character. We use $J_{\rm BK}$ for their compact type subgroup and
$\Lambda_{\rm BK}$ for the representation of the extended subgroup.

Let $G=\GL_n(F)$. In depth zero the product is empty and we put $\dim\eta=1$.
In that case $E^\times J_{\rm BK}=G_{[x]}$ by \eqref{normalizer},
and $L=W(x)$ since $G_{x,0+}$ acts trivially. Thus the extended
maximal simple type already gives both inducing pairs.
Suppose henceforth that $\pi$ has positive depth. Choose an extended maximal simple
type $(E^\times J_{\rm BK},\Lambda_{\rm BK})$ with simple stratum
$[\frA,k,0,\beta]$. Here $k$ is a positive integer. We write
$k_F$ for the residue field in the rest of this chapter.
Put $E=F[\beta]$, $B=\End_E(F^n)$, $\frB=B\cap\frA$, and let
$\frP$ be the radical of $\frA$. Denote the period of the chain by $e$. Fix an
additive character $\psi_F$ of $F$ of conductor $\mathfrak p_F$.
For $\delta\in\frP^{-r}$ with $r$ a positive integer write
\[
 \psi_\delta(1+X)=\psi_F\bigl(\operatorname{tr}(\delta X)\bigr)
 \qquad(X\in\frP^j,\quad j\ge1,\quad 2j>r).
\]
This is a character since $\operatorname{tr}(\frP)\subseteq
\mathfrak p_F$ by reduction along the lattice flag. For a
maximal simple type $\frB$ is maximal, the chain has the form $\varpi_E^i L_0$, and
$e=e(E/F)$. At its barycenter $x$ the Moy--Prasad groups are
\begin{equation}\label{he:mpgl}
 G_{x,0+}=U^1,\qquad G_{x,m/e}=U^m=1+\frP^m,\qquad
 G_{x,(m/e)+}=U^{m+1}\qquad(m\ge1).
\end{equation}
Indeed the lattice function has equal steps of length $1/e$, and an endomorphism at
depth $m/e$ shifts all members of the chain by at least $m$. We use
Theorem~\ref{glthm} for $\tau=\Ind_{E^\times J_{\rm BK}}^{\mathfrak K(\frA)}\Lambda_{\rm BK}$
and $G_{[x]}=\mathfrak K(\frA)$.
For this stratum and any approximation $\delta$ in a defining
sequence put
\[
 \frB_\delta=\End_{F[\delta]}(F^n)\cap\frA,\qquad
 U^m(\frB_\delta)=1+(\frB_\delta\cap\frP^m)\quad(m\ge1).
\]
Thus $\frB_\beta=\frB$. The filtration is indexed by steps
of the original chain throughout.

Take a simple character $\theta\in\mathcal C(\frA,0,\beta)$ contained in
$\Lambda_{\rm BK}$, on $H^1$, and the corresponding Heisenberg representation $\eta$
of $J^1$. Write
\[
 H^m=H^1\cap U^m,\qquad J^m=J^1\cap U^m,\qquad
 \sympV_m=J^m H^1/H^1\simeq J^m/H^m .
\]
We use the defining sequence and the simple character results of
\cite[\S\S3.1--3.4 and 5.1]{BK}. In particular $H^1\triangleleft J^1$, the character
$\theta$ is $J^1$-invariant, the quotient $J^1/H^1$ is abelian with nondegenerate
commutator pairing from $\theta$, and $\dim\eta=[J^1:H^1]^{1/2}$. These assertions
also hold for the simple strata used in the defining sequence before imposing
maximality. Convenient summaries of the inputs are \cite[\S2.4]{Pas} and
\cite[Definitions 2.12 and 2.16, Proposition 2.19 and \S2.3]{May}. No tame
approximation by a chain of twisted Levi subgroups is required.

\begin{lem}\label{he:wildlemma}
For every $m\ge1$ the space $\sympV_m$ is nondegenerate and
\begin{equation}\label{he:wildint}
 I_{U^m}(\theta|_{H^{m+1}})=J^m .
\end{equation}
\end{lem}
\begin{proof}
We argue by induction along a defining sequence, proving the assertion also at the
approximating simple strata. For a scalar stratum $H^m=J^m=U^m$ and the character
comes from the determinant, so both assertions hold. For a nonscalar stratum put
$r=-k_0(\beta,\frA)$, the positive critical integer. Here $r$ is in lattice steps.
Put $a=\lceil r/2\rceil$ and $b=\lfloor r/2\rfloor+1$.

For $m\le a$ one has $J^1=U^1(\frB)J^a$ by \cite[(3.1.15)]{BK} and
$U^1(\frB)\subset H^1$. Thus $\sympV_m=\sympV_1$. For $m\le\lfloor r/2\rfloor$,
restriction gives a simple character at level $m$ by \cite[(3.3.21)]{BK}, and
\cite[(3.3.2)]{BK} gives
\[
 I_G(\theta|_{H^{m+1}})=J^a B^\times J^a=J^1 B^\times J^1 .
\]
For the first expression see the remark following
\cite[(3.3.2)]{BK}, or \cite[Proposition~2.19]{May}. The
equality of the two products follows from $J^1=U^1(\frB)J^a=J^a U^1(\frB)$, since
$U^1(\frB)\subset B^\times$. Intersect with $U^m$. If $j_1 b_0 j_2\in U^m$, where
$j_i\in J^1$ and $b_0\in B^\times$, then
$b_0\in B^\times\cap U^1=U^1(\frB)\subset J^1$. This gives the inclusion in $J^m$,
and the reverse inclusion follows by normalization. If $\beta$ is minimal over $F$,
then $r=k$, $J^m=U^m$ for $m\ge a$, and $H^m=U^m$ for $m\ge b$. These observations
finish the minimal case.

Otherwise let $\gamma$ be the next approximation. The critical integer for $\gamma$
is strictly larger than $r$ if it is nonscalar. Use a subscript to indicate the
stratum when needed. The recursive definitions
\cite[(3.1.9)(ii), (3.1.10)(ii), (3.1.14), (3.2.3)]{BK} give
\begin{align}
 J^m_\beta&=J^m_\gamma &&(m\ge a),\label{he:jrec}\\
 H^m_\beta&=H^m_\gamma &&(m\ge b),\label{he:hrec}\\
 \theta|_{H^b_\beta}&=\theta_\gamma|_{H^b_\gamma}\,\psi_{\beta-\gamma}|_{H^b_\gamma} .\label{he:charrec}
\end{align}
In \eqref{he:charrec} we have chosen a simple character of index zero
$\theta_\gamma\in\mathcal C(\frA,0,\gamma)$ in the notation of simple characters.
The character first given at index $b-1$ extends to this one by the restriction
surjectivity in \cite[(3.3.21)]{BK}, since $b-1\le\lfloor -k_0(\gamma,\frA)/2\rfloor$
in the nonscalar case. For a scalar approximation extend the
character of $\det U^b$ to $\det U^1$ and compose with the
determinant. The prescribed restriction on
$U^{\lfloor k/2\rfloor+1}$ is unchanged since $b\le\lfloor k/2\rfloor+1$,
so this gives a simple character by \cite[(3.2.1)]{BK}.
Since $\beta-\gamma\in\frP^{-r}$ and $2b>r$, the factor
$\psi_{\beta-\gamma}$ is a character on $U^b$ trivial on $U^{r+1}$.

For $2m>r$ the two groups at $m$ in \eqref{he:jrec}--\eqref{he:hrec} agree with
those for $\gamma$. The commutators of $J^m_\gamma$ lie in $H^m_\gamma\cap U^{2m}$.
The twist in \eqref{he:charrec} is therefore trivial on them. The pairing on
$\sympV_m$ is the pairing for $\gamma$, nondegenerate by induction. Likewise
$[U^m,U^{m+1}]\subset U^{2m+1}\subset U^{r+1}$, so the twist cancels in the
intertwining test on $H^{m+1}_\gamma$ by $U^m$. By induction this leaves
$J^m_\gamma=J^m_\beta$. The preceding cases cover every $m$, including $2m=r$, where
we used the simple character intertwining theorem directly.
\end{proof}

\begin{thm}\label{he:wild}
The extended maximal simple type above is a refined inducing pair.
For every such type and every integer $m\ge1$, with no restriction
on the ramification of $E/F$ or on $p$,
\begin{equation}\label{he:glformula}
 \boxed{\quad e_\pi(m/e)^2=
 \frac{[J^m:H^m]}{[J^{m+1}:H^{m+1}]}
 =[J^m:H^mJ^{m+1}],\qquad
 \Mult(\pi)=\dim\eta .\quad}
\end{equation}
Other positive depths contribute $1$. For a suitable path the groups and spaces are
\[
 (J_\gamma,\eta_\gamma)=(J^1,\eta),\qquad
 (K_\gamma,\rho_\gamma)=(E^\times J_{\rm BK},\Lambda_{\rm BK}),
\]
and $(J_{\gamma,+},\phi_\gamma)=(H^1,\theta)$ gives the scalar subgroup and character on $\eta_\gamma$.
\end{thm}
\begin{proof}
Use $J=J^1$, $J_+=H^1$, $\phi=\theta$, and $N_m=U^m$ up to and including $U^{k+1}$,
which is contained in $H^1$ and killed by $\theta$. Since the inducing copy contains
$\theta$, it has a nonzero $U^{k+1}$-fixed vector.
By Theorem~\ref{glthm} the fixer $\mathfrak K(\frA)=G_{[x]}$
acts irreducibly on $W(x)$, and $U^{k+1}$ is normal in that fixer.
Hence $U^{k+1}$ acts trivially on all of $W(x)$. Lemma~\ref{he:wildlemma} verifies
the two conditions in \S\ref{he:comparison}. Proposition~\ref{he:test} gives the
ratio of orders in \eqref{he:glformula}. The index equality is the second
isomorphism theorem, and the product telescopes.

For the stabilizer assertion, $E^\times J_{\rm BK}$ normalizes
$J^1,H^1$ and $\theta$ \cite[\S\S3.1--3.3]{BK}. Thus the inducing copy, which contains
$\theta$, is $\theta$-isotypic on $H^1$ by irreducibility. Moreover
\[
 I_{G_{[x]}}(\theta)=J^1\bigl(B^\times\cap\mathfrak K(\frA)\bigr)J^1
 =J^1 E^\times\frB^\times J^1=E^\times J_{\rm BK}.
\]
The middle equality holds because an $E$-linear map shifting the chain
$\varpi_E^i L_0$ becomes a lattice automorphism after multiplication by a power of
$\varpi_E$. Now apply Corollary~\ref{he:recover}.
\end{proof}

The last index at each jump in \eqref{he:glformula} is the order of a quotient of
$k_F$-vector spaces. Indeed one takes the images of $J^m,H^m$ in $\frP^m/\frP^{m+1}$
using $1+X\mapsto X$. The induced pairing on the successive orthogonal summand is
obtained by applying the residue additive character to the commutator form. For the
multiplicity formula only its nondegeneracy as a finite bicharacter is needed.

\begin{cor}\label{he:even}
A nontrivial factor $e_\pi(m/e)$ occurs only if $2m$ is a critical integer in the
defining sequence, including the final nonscalar minimal step when applicable. Each
factor is an integral power of $q$.
\end{cor}
\begin{proof}
Use the notation of Lemma~\ref{he:wildlemma}, omitting scalar steps, which
contribute nothing. If $2m<r$, $\sympV_m=\sympV_{m+1}=\sympV_1$ by the proof of the
lemma. If $2m>r$ we can pass to the approximation without changing the two spaces or
pairings, or the quotient is zero at a minimal step. It suffices to treat $2m=r$.

For a minimal step put $\gamma=0$, $H^j_\gamma=J^j_\gamma=U^j$
and $\theta_\gamma=1$. At $2m=r$ we have
\[
 J^m_\beta=J^m_\gamma=U^m(\frB_\gamma)J^{m+1}_\gamma .
\]
Indeed, for a nonscalar approximation $\gamma$ its critical
integer is $>2m$, so the second factor in the decomposition
of $J^1_\gamma$ in \cite[(3.1.15)]{BK} lies in $U^{m+1}$.
Intersect with $U^m$ and apply \eqref{he:jrec}. For scalar
$\gamma$, including the formal zero parameter, the assertion
follows directly. The image of $U^m(\frB_\gamma)$ is orthogonal
to $\sympV_{m+1}$ for $\theta$. Indeed this group is in $H^1_\gamma$, so the
commutator with $J^{m+1}_\gamma$ has trivial $\theta_\gamma$-value. The factor
$\psi_{\beta-\gamma}$ in \eqref{he:charrec} (or $\psi_\beta$ in the minimal case) is
trivial on commutators at depth $2m+1$. Thus its image in $\sympV_m$ identifies with
the orthogonal summand representing $\sympV_m/\sympV_{m+1}$.

For $1+X,1+Y$ in this group the pairing is
\[
 \psi_F\!\left(\operatorname{tr}((\beta-\gamma)(XY-YX))\right).
\]
Indeed the $\theta_\gamma$-factor is trivial and higher commutator terms have depth
at least $2m+1$. This is the residue character applied to a $k_F$-bilinear
form on the image of $\frB_\gamma\cap\frP^m$ modulo $\frP^{m+1}$
which vanishes on the diagonal. Its radical is the radical of
the bicharacter, as one sees by testing all residue scalar multiples.
The quotient by this radical is symplectic over $k_F$ and hence
has even dimension, also when $p=2$.
\end{proof}

\section{The admitted directions for the general linear group}\label{gl:directions}

Write $N$ for the dimension denoted by $n$ in the preceding
two sections. We work with $G=\GL_N(F)$ acting on $F^N$ and
prove Theorem~\ref{intro:numbers}.
The key is to identify the entire cone of admitted directions at a
single positive level. For a tame datum we passed through a sequence
of nested twisted Levi subgroups. Here we shall use just the field
which occurs at the specified level of approximation.

\subsection{Truncation and intertwining}

Retain the order $\frA$, chain $(L_u)_{u\in\Z}$, period $e$,
barycenter $x$ and simple character $\theta$ of \S\ref{he:gl}.
For positive depth choose a defining sequence for
$[\frA,k,0,\beta]$ as in \cite[(2.4.1)--(2.4.2)]{BK}.
Start with $R_0=0$ and $\beta_0=\beta$. For each nonscalar
$\beta_i$ put $R_{i+1}=-k_0(\beta_i,\frA)$. If $R_{i+1}<k$,
choose $\beta_{i+1}$ such that $[\frA,k,R_{i+1},\beta_{i+1}]$
is simple and equivalent to $[\frA,k,R_{i+1},\beta_i]$.
If $R_{i+1}=k$, put $\beta_{i+1}=0$ by convention. In either
case $\beta_i-\beta_{i+1}\in\frP^{-R_{i+1}}$.
The zero parameter records the passage from a nonscalar
minimal stratum to the whole matrix algebra. Put
\[
 E_i=F[\beta_i],\qquad d_i=[E_i:F],\qquad B_i=\End_{E_i}(F^N).
\]
Stop at the first scalar parameter $\beta_s$. Then
\[
 0=R_0<\cdots<R_s\le k,\qquad
 d_0>\cdots>d_s=1,\qquad R_{s+1}=\infty .
\]
The strict degree inequalities follow from the least-degree
assertion of \cite[(2.4.1)(i)]{BK} at each nonsimple truncation.
For a scalar stratum we have $s=0$. The fields here are
subfields of $\End_F(F^N)$. No inclusions among them are
assumed.

At depth zero take $k=0$, $e=1$, $\theta=1$ on $U^1$,
$H^j=J^j=U^j$ and just the zero parameter, so $s=0$,
$R_0=0$, $R_1=\infty$ and $d_0=1$. In all cases
$\depth(\pi)=k/e$. To see this for $k>0$, the path of
Theorem~\ref{he:wild} ends with the trivial character on $U^{k+1}$.
On $U^k=H^k$ the simple character equals $\psi_\beta$ by
\cite[(3.2.4), (3.3.21)]{BK}, passing to the next approximation
by \eqref{he:charrec} whenever $R_{i+1}<k$. Since
$\beta\in\frP^{-k}\setminus\frP^{1-k}$, this character is
nontrivial by \cite[(1.5.3)]{BK}.
Apply Corollary~\ref{op:invariants}.

Put $P=G_{x,0+}=U^1$. Let $\lambda$ be the initial $P$-class of
the path with scalar pair $(H^1,\theta)$. At $t>0$ set
\[
 j=\lceil et\rceil,\qquad Q=G_{x,t}=U^j,\qquad
 i=i(t)\ \text{ given by }\ R_i<et\le R_{i+1}.
\]
In particular $R_i\le j-1<R_{i+1}$. At a critical depth we
still use the field on the interval to its left.

\begin{lem}\label{gl:intertwine}
For the restriction of the whole $P$-module $\lambda$ one has
\begin{equation}\label{gl:double}
                  I_G(\lambda|_Q)=P B_i^\times P .
\end{equation}
\end{lem}
\begin{proof}
Write $\theta_j=\theta|_{H^j}$. At a step of critical integer
$R\le j-1$ the two $H^j$ agree and the correcting character
in \eqref{he:charrec} is trivial on $U^j$. Iterating, and using
\cite[(3.2.1)--(3.2.4), (3.3.21)]{BK}, gives a simple character of level
$j-1$ for $\beta_i$ if $i<s$. Thus \cite[(3.3.2)]{BK} gives
\[
 B_i^\times\ \subseteq\ I_G(\theta_j)\
                   \subseteq\ P B_i^\times P .
\]
Here one needs the full range of \cite[(3.3.2)]{BK}, since
$j-1$ can exceed $\lfloor R_{i+1}/2\rfloor$. Both correction
factors still lie in $U^1$, since $R_{i+1}-(j-1)\ge1$ and
$\lceil R_{i+1}/2\rceil\ge1$.
For $i=s$, $H^j=Q$ and the character factors through the
determinant, so its intertwining set is $G$. At the formal
zero parameter $j>k$ and the character is trivial.

Write $\lambda_t$ for the class on $Q$ along the chosen path,
extended by trivial classes beyond its last step. By
Theorem~\ref{back} applied to its suffix we have
$\Ind_{H^j}^Q\theta_j\simeq(\dim\eta_j)\lambda_t$,
where $\eta_j$ is the corresponding representation of $J^j$.
It follows that
\[
               I_G(\lambda_t)=Q I_G(\theta_j)Q .
\]
Here is the double coset argument. For $g\in G$, restrict the
induced module and its $g$-conjugate to $Q\cap{}^g Q$.
Their summands are indexed by $Q/H^j$ and $gQ/H^j$,
respectively, with a line over each coset. An equivariant map
is a matrix whose entries on each orbit of pairs of cosets are
determined by one entry. A nonzero entry at $(uH^j,gvH^j)$
is possible precisely when the stabilizer of that pair acts by
the same character on both lines, that is, when
$u^{-1}gv\in I_G(\theta_j)$. This proves the equality.
Finally the constituents of $\lambda|_Q$ are the $P$-conjugates
of $\lambda_t$. Allowing separate conjugations on the two sides
gives $I_G(\lambda|_Q)=P I_G(\lambda_t)P$, proving \eqref{gl:double}.
\end{proof}

\subsection{The field seen by a direction}

For a field $E_i$ in the sequence, the chain is an
$\cO_{E_i}$-lattice chain. For $E_i=F$ this is clear.
Otherwise $E_i^\times$ normalizes the order by purity of the
stratum. Thus it acts on the chain
by shifts. Its units fix every lattice by compactness, and
a uniformizer shifts the chain by $e/e(E_i/F)$, since its
$e(E_i/F)$th power is $\varpi_F$ times a unit. A decomposition $F^N=\bigoplus_b V_b$
\emph{splits the chain} if $L_u=\bigoplus_b(L_u\cap V_b)$
for every $u$. Assigning real weights to the summands gives a
tangent vector at $x$ by translating the summands at those speeds
in a splitting apartment. A common additive constant in the
weights disappears in the reduced building. We call the resulting
germ an $E_i$-linear direction if it has such a representative
with $E_i$-subspaces $V_b$. Equivalently these are the directions
given by the apartments of $\GL_{N/d_i}(E_i)$ through the chain.
Indeed a basis splitting the chain over $E_i$ can be refined
to one over $F$ by splitting the ideal chain in each $E_i$-line.

\begin{thm}\label{gl:cone}
For $R_i/e<t\le R_{i+1}/e$ the admitted unit germs
$X_t(x,\lambda)$ are exactly the $E_i$-linear unit directions.
In particular
\begin{equation}\label{gl:dimension}
                 \boxed{\quad D_\pi(t)=N/d_i-1 .\quad}
\end{equation}
\end{thm}
\begin{proof}
Take an $E_i$-linear direction and combine summands with equal
weights. Let $z$ act by distinct integral powers of $\varpi_F$
on these summands in the same order as the weights. It has the
same two radicals, and all its powers belong to $B_i^\times$.
Lemmas~\ref{gl:intertwine} and~\ref{op:translate} give admission.

Conversely, an admitted direction has an admitted opposite by
Theorem~\ref{op:recognition}, since $\lambda$ is terminal.
Choose an apartment representing them both and group its basis
lines into blocks $V_b$ of equal weights. Let $p_b$ be the
projections. They belong to $\frA$ because the apartment contains
$x$. As above, take $z=\sum_b\varpi_F^{c_b}p_b$ with distinct
integral $c_b$ preserving the order of the weights. The same two
lemmas give, for some $h>0$,
\[
               z^h=u g v,\qquad u,v\in U^1,\quad g\in B_i^\times .
\]
The blocks need not be $E_i$-linear. We show first that their
images on the associated graded space are.

Every $\alpha\in E_i^\times$ shifts the chain by some integer $w$,
and $g$ commutes with $\alpha$. Consequently
\begin{equation}\label{gl:transport}
 z^h(v^{-1}\alpha v)z^{-h}=u\alpha u^{-1},\qquad
 v^{-1}\alpha v\equiv u\alpha u^{-1}\equiv\alpha
                                    \pmod{\frP^{w+1}} .
\end{equation}
For $c_b>c_{b'}$ the $(b,b')$-block on the left is
$\varpi_F^{h(c_b-c_{b'})}p_bv^{-1}\alpha v p_{b'}$ and hence
lies in $\frP^{w+1}$, since $\varpi_F\frA=\frP^e$.
For $c_b<c_{b'}$ move $z^h$ to the other side and argue in
the same way. Thus $p_b\alpha p_{b'}\in\frP^{w+1}$ for all
$b\ne b'$. In particular each graded projection commutes with
the leading action of every $\alpha\in E_i^\times$.

We spell out the lifting. In the rest of this chapter $e_i$ and
$f_i$ denote the ramification index and residue degree of $E_i/F$.
We write $e_\pi(t)$ for restriction multiplicities.
Put $c=e/e_i$. The images of the $p_b$ on $L_u/L_{u+1}$
are $k_{E_i}$-subspaces, carried to the
corresponding subspaces at $u+c$ by $\varpi_{E_i}$.
For $0\le u<c$ lift a $k_{E_i}$-basis of each image to $L_u$.
Together these lifts form an $\cO_{E_i}$-basis of $L_0$, since
their reductions give a basis adapted to the flag in
$L_0/\varpi_{E_i}L_0$. This basis splits the whole chain by
periodicity. Group its vectors by $b$ and take the $E_i$-spans.
Their projections $p'_b$ satisfy $p'_b-p_b\in\frP$ since they
agree on every grade. Hence
\[
 w_0=\sum_b p'_b p_b\in1+\frP,\qquad w_0p_b=p'_bw_0 .
\]
The element $w_0$ carries the weighted decomposition to an
$E_i$-linear one and fixes a neighborhood of $x$ by
\eqref{sandwich}. The direction is therefore $E_i$-linear.

Finally, an $E_i$-basis splitting the chain gives a plane of
dimension $N/d_i-1$ by assigning independent weights modulo
constants. Conversely, on the relative interior of a root face the
equality blocks of the weights are fixed. With $h'$ blocks
the face has cone dimension $h'-1$. Each block of an admitted
germ has dimension divisible by $d_i$ by the lifting above, so
$h'\le N/d_i$.
This includes the case $N=d_i$, when the unit link is empty.
Apply Corollary~\ref{op:invariants}.
\end{proof}

The proof uses neither separability of $E_i/F$ nor inclusions
among the fields. Although the $E_i$ depend on the defining
sequence, their sets of directions for the fixed $\lambda$ are
intrinsic. In particular $X_+$ is the link of the vertex
defined by $L_0$ for $\GL_{N/d_0}(E_0)$, since the initial
chain has period one over $E_0$.

\section{Comparing the two lists of numerical invariants}\label{gl:lists}

Put $a=N/e$ and $M=N^2/e$. The group $U^j/U^{j+1}$ has order
$q^M$ for every $j\ge1$, since its elements give $e$ independent
maps between successive lattice grades of dimension $a$ with shift
$j$. We first compute the images of $H^j$ and $J^j$ in this
quotient. Their orders sample the support dimension on opposite
sides of the same depth.

\begin{lem}\label{gl:grades}
For $t=j/e$, $j\ge1$, we have
\[
 \log_q[H^j:H^{j+1}]=a(D_\pi(2t)+1),\qquad
 \log_q[J^j:J^{j+1}]=a(D_\pi(2t+)+1).
\]
\end{lem}
\begin{proof}
For a field $E_i$, the dimension over $k_F$ of the image of
$B_i\cap\frP^j$ in $\frP^j/\frP^{j+1}$ is
\begin{equation}\label{gl:grade}
       \frac e{e_i}\,f_i\left(\frac a{f_i}\right)^2
                  =\frac M{d_i},\qquad
 e_i=e(E_i/F),\quad f_i=[k_{E_i}:k_F].
\end{equation}
Indeed, over $E_i$ the chain has period $e/e_i$, with each
successive quotient of dimension $a/f_i$. A basis adapted to
the chain realizes arbitrary $k_{E_i}$-linear maps of shift $j$
on the grades of one period. The other maps are their translates
by powers of $\varpi_{E_i}$. Explicitly, on each adapted
basis vector of grade $u$ in one period choose a lift in
$L_{u+j}$ of its prescribed image. Extending $E_i$-linearly
then gives an endomorphism in $B_i\cap\frP^j$.

At a critical integer $R$, \eqref{he:hrec} passes to the next
approximation for $H^j$ if $2j>R$, and \eqref{he:jrec} does
so for $J^j$ if $2j\ge R$. Before the indicated cutoff the
respective grade is the centralizer grade \eqref{gl:grade}.
Indeed, in the order recursion of
\cite[(3.1.7)--(3.1.10), (3.1.14)--(3.1.15)]{BK} the summand
besides the centralizer order lies in $\frP^{\lfloor R/2\rfloor+1}$
for $H$ and in $\frP^{\lceil R/2\rceil}$ for $J$.
At a minimal step the next order is $\frA$. Thus the two indices
$i$ in \eqref{gl:grade} are respectively the last with $R_i<2j$
and the last with $R_i\le2j$. Apply \eqref{gl:dimension}.
\end{proof}

\begin{thm}[Numerical invariants in Bushnell--Kutzko theory]\label{gl:numbers}
Let $\pi$ be supercuspidal on $\GL_N(F)$, with the notation of
\S\ref{gl:directions}. The period $e$, the stratum level $k$
and the pairs $(R_i,d_i)$ determine both lists.
\begin{enumerate}[label=\textup{(\roman*)}]
\item The first list starts at $b_0=\depth(\pi)=k/e$, and
\[
 D_\pi(u)=N/d_i-1\qquad(R_i/e<u\le R_{i+1}/e).
\]
Below $b_0$ retain in decreasing order all $R_i/e$ with
$0<R_i<k$. At each positive retained level $b_h$ set
$\ell_h=D_\pi(b_h)$. Append $(0,0)$ if the last positive level
has positive support dimension.
\item The second list has indices $j/e$ for $1\le j\le k$.
With $a=N/e$, the following formulas hold at $t=j/e$ for every
$j\ge1$.
\begin{align}
 2\log_q e_\pi(t)&=a\bigl(D_\pi(2t+)-D_\pi(2t)\bigr),\label{gl:multiplicity}\\
 \log_q o_\pi(t)&=a\bigl(N-1-D_\pi(2t+)\bigr),\label{gl:orbits}\\
 2\log_q a_\pi(t)&=N\int_{(2j-1)/e}^\infty
                       (N-1-D_\pi(u))\,du .\label{gl:degree}
\end{align}
\end{enumerate}
At depth zero the lists are $((0,0))$ and the empty list.
For the dimensions of the two inducing representations see
\eqref{gl:typedim} below.
\end{thm}
\begin{proof}
The depth was computed in \S\ref{gl:directions}. By
Theorem~\ref{gl:cone} the positive jumps of $D_\pi$ are
precisely the $R_i/e$ for $1\le i\le s$, since the degrees
$d_i$ decrease strictly. This gives \textup{(i)} by
\eqref{sel:drops}. The filtration jumps in \textup{(ii)}
follow from \eqref{he:mpgl}.

By \eqref{counts} the square of the multiplicity is the ratio
of the orders of the $J$-grade and the $H$-grade, and the number
of constituents is the index of the $J$-grade in the full grade.
This proves the first two identities by Lemma~\ref{gl:grades}.
With $C(u)=N-1-D_\pi(u)$, equation \eqref{he:degrees} gives
\[
 2\log_q\frac{a_\pi(j/e)}{a_\pi((j+1)/e)}
 =a\bigl(C(2j/e)+C((2j/e)+)\bigr)
 =N\int_{(2j-1)/e}^{(2j+1)/e} C(u)\,du .
\]
The last equality uses constancy on each interval
$((v-1)/e,v/e]$ by Theorem~\ref{gl:cone}. Summing over successive
$j$ gives \eqref{gl:degree} since the degrees are eventually one.
\end{proof}

In particular the indices with $e_\pi(t)>1$ are exactly the
$R_i/(2e)$ with $R_i>0$ even. A change at an odd integer
$R_i>1$ can be recovered by comparing $D_\pi(((R_i-1)/e)+)$
with $D_\pi((R_i+1)/e)$. When $R_i=1$ the first value is
$D_\pi(0+)$, which does not occur in the formulas.

\subsection{Recovering the period and the first interval}

Write $\operatorname{den}(u)$ for the denominator of a rational
number in lowest terms, and take an empty least common multiple
to be one.

\begin{prop}\label{gl:period}
For each $i$ we have
\[
 e_i=\operatorname{lcm}_{h>i}\operatorname{den}(R_h/e)
 \quad(0\le i\le s),
\]
where $h$ ranges up to $s$. In particular $e=e_0$ is the least
common multiple of the denominators of the positive jumps of
$D_\pi$.
\end{prop}
\begin{proof}
Take $1\le h\le s$. First suppose $R_h<k$. Put
$Y=\beta_{h-1}-\beta_h$ and
$\frB_h=B_h\cap\frA$. Let $S_h$ be a tame corestriction relative
to $E_h/F$. By \cite[(2.4.1)(iii)]{BK} the derived stratum
$[\frB_h,R_h,R_h-1,S_h(Y)]$ is equivalent to a simple stratum
$[\frB_h,R_h,R_h-1,c]$. In particular $S_h(Y)$ has shift
$-R_h$, hence so does $Y\in\frP^{-R_h}$ by
\cite[(1.3.4)(ii)]{BK}. Apply \cite[(2.2.8)]{BK} to
$[\frA,k,R_h,\beta_h]$ and $Y$. The refined stratum has
parameter $\beta_h+Y=\beta_{h-1}$, already simple at index
$R_h-1$ by the definition of $R_h$. Thus
\cite[(2.4.1)(ii)]{BK} gives
\[
 e(E_h[c]/E_h)=e_{h-1}/e_h,\qquad
 [E_h[c]:E_h]=d_{h-1}/d_h>1 .
\]
The derived simple stratum has indices $R_h,R_h-1$, so the
critical exponent of $c$ is both at least $-R_h$ and strictly
less than $1-R_h$. Thus $c$ is minimal over $E_h$ by
\cite[(1.4.15)]{BK}. Since the period over $E_h$ is $e/e_h$,
the valuation of $c$ extending the normalized valuation of
$E_h$ is $-R_h e_h/e$. By minimality its denominator is the
relative ramification index \cite[(1.4.14)(i)]{BK}. At a formal
zero step $R_h=k$ use the minimality of $\beta_{h-1}$ over $F$
directly, with $E_h=F$. Thus
\[
 e_{h-1}=e_h\operatorname{den}(e_h R_h/e)
        =\operatorname{lcm}(e_h,\operatorname{den}(R_h/e)).
\]
Descend from $e_s=1$ and use the strict changes in
\eqref{gl:dimension}.
\end{proof}

The first list therefore determines $e$ and $k=e b_0$, hence
the entire list of indices $j/e$ for $1\le j\le k$.
Theorem~\ref{gl:numbers} gives the three entries at each index.

\begin{prop}\label{gl:inverse}
At positive depth the second list determines $e$, $\depth(\pi)$
and $D_\pi(u)$ for every $u>1/e$. The remaining value, on
$(0,1/e]$, is
\begin{equation}\label{gl:first}
 D_\pi(0+)=N-e-\frac{2}{a}
              \log_q\frac{(\dim\tau)_p}{a_\pi(1/e)} ,
\end{equation}
where $m_p$ denotes the $p$-part of a positive integer $m$.
\end{prop}
\begin{proof}
The first and last indices are $1/e$ and $\depth(\pi)$.
By \eqref{gl:orbits} and \eqref{gl:multiplicity} we recover
$D_\pi((2j/e)+)$ and $D_\pi(2j/e)$ for $j\ge1$, using
$o_\pi=e_\pi=1$ beyond the list. These values account for
all intervals except the first.

Put $f=f_0$ and $b=N/d_0$, so $bf=a$ and $D_\pi(0+)=b-1$.
The two finite quotients are
\[
 \frA^\times/U^1\simeq\GL_a(k_F)^e,\qquad
 J_{\rm BK}/J^1\simeq\GL_b(k_{E_0}).
\]
Write $\sigma$ for the finite cuspidal factor of the maximal
simple type. The type is a tensor product of a $\beta$-extension
of $\eta$ with the inflation of $\sigma$ \cite[\S\S5.1, 5.5]{BK}.
The extension restricts to $\eta$ on $J^1$, so the finite
factor supplies exactly the multiplicity $m$. By
Theorems~\ref{glthm} and~\ref{he:wild} and \eqref{he:separate},
\begin{equation}\label{gl:typedim}
 \begin{aligned}
 m&=\dim\sigma,& \dim\rho&=m\dim\eta,\\
 \dim\tau&=[\frA^\times:J_{\rm BK}]\dim\rho,&
 a_\pi(1/e)&=[U^1:J^1]\dim\eta .
 \end{aligned}
\end{equation}
These identities also hold at depth zero, when $J_{\rm BK}=\frA^\times$,
$J^1=U^1$, $\eta=1$ and both inducing representations have
degree $\dim\sigma$.

The degree of $\sigma$ is $\prod_{u=1}^{b-1}(q^{fu}-1)$, by the
mirabolic restriction in \cite[proof of Lemma~3.2(1)]{DPr}.
Indeed, on the mirabolic subgroup $\sigma$ is induced from a
nondegenerate character of the upper unitriangular subgroup,
whose index is the indicated product. For $b=1$ the product is empty.
Since $J_{\rm BK}\cap U^1=J^1$, taking $p$-parts gives
\[
 2\log_q\frac{(\dim\tau)_p}{a_\pi(1/e)}
       =ea(a-1)-fb(b-1)=a(N-e-b+1).
\]
This proves \eqref{gl:first}.
\end{proof}

Here $D_\pi(0)=0$ by supercuspidality, even if $D_\pi(0+)>0$.
By \S\ref{sel:retained} the depth and $D_\pi$ recover the first
list, including a possible initial level of full dimension.
At depth zero the empty second list already determines the first.

\begin{ex}[Two wild representations with the same second list]\label{gl:six}
Suppose $p=3$. Take a totally ramified cubic extension $L/F$
with uniformizer $\varpi_L$ and the chain
$L_u=\varpi_L^u\cO_L^2$ in $L^2$. Thus $N=6$ and $e=3$.
The parameter $\gamma=\varpi_L^{-4}$ is minimal over $F$.
The stratum $[\frA,4,0,\gamma]$ is simple with maximal centralizer
order $\frB=\Mat_2(\cO_L)$. Its only positive critical integer
is $4$.

For a second example refine $[\frA,4,1,\gamma]$. Embed the unramified
quadratic extension of $L$ in $\Mat_2(L)$ by its regular
representation in an integral basis. Choose a unit $z$ generating
the residue extension and take $c=\varpi_L^{-1}z$.
Then $[\frB,1,0,c]$ is simple by minimality. A tame
corestriction relative to $L/F$ maps $\frP^{-1}$ onto
$\varpi_L^{-1}\frB$ by \cite[(1.3.4)(ii)]{BK}. Lift $c$ to
$Y\in\frP^{-1}$, necessarily of shift $-1$. By
\cite[(2.2.8)]{BK}, $[\frA,4,0,\gamma+Y]$ is equivalent to
a simple stratum with parameter $\beta$ of degree six,
ramification index three and critical exponent $-1$.
The centralizer order is maximal since the chain has period
one over $F[\beta]$. At level one $\gamma$ is an approximation
to $\beta$, giving critical integers $1,4$.

Choose supercuspidals $\pi_1,\pi_2$ from maximal simple types
for $\gamma,\beta$, respectively. By \eqref{gl:dimension}
their first lists are
\[
 \pi_1:\quad ((4/3,1),(0,0)),\qquad
 \pi_2:\quad ((4/3,1),(1/3,0)).
\]
The two functions $D_\pi$ differ only on $(0,1/3]$. By
Theorem~\ref{gl:numbers} their common second list is
\[
\begin{array}{c|rrrr}
 t_i&1/3&2/3&1&4/3\\ \hline
 a_\pi(t_i)&q^{12}&q^4&1&1\\
 o_\pi(t_i)&q^8&1&1&1\\
 e_\pi(t_i)&1&q^4&1&1
\end{array}
\]
The first restriction has $q^8$ distinct constituents, each
occurring once. The next has a single constituent with
multiplicity $q^4$. Formula~\eqref{gl:first} gives
$(\dim\tau_1)_p=q^{14}$ and $(\dim\tau_2)_p=q^{15}$.
\end{ex}

\section{The structure function and the Swan exponent}\label{gl:arithmetic}

Let $\Theta$ be the endo-class of a maximal simple type of $\pi$,
trivial in depth zero. In the convention of \cite[\S5.4]{BHram},
the Swan exponent of the self-pair is its Rankin--Selberg
conductor exponent minus $N^2$ plus the number of unramified
self-twists of $\pi$.

The continuous piecewise linear structure function
$\Phi_\Theta$ of \cite[\S\S4.2--4.5]{BHram} equals $u$ for
$u\ge k/e$ and has slope $1/d_i$ on $(R_i/e,R_{i+1}/e)$.
We check the indices by truncation. This avoids a difficulty
in \cite[\S4.3, definition~(3), p.~17]{BHram}. Between the
last two distinct jumps the next larger jump is $k/e$, so
the rule in the cited arXiv version would require $[\frA,k,k,\gamma]$ to be
simple, whereas its third entry must be $<k$.

For $R_i<k$ the successive characters through $\beta_i$ in
\eqref{he:charrec} agree on $H^{R_i+1}$. Indeed for $1\le h\le i$,
\eqref{he:hrec} identifies the groups and the correction is
trivial on $U^{R_h+1}\supseteq U^{R_i+1}$. Thus for $i>0$
the structure function of the approximation agrees with
$\Phi_\Theta$ on $u>R_i/e$ by \cite[\S4.5, Proposition]{BHram}.
Its first normalized jump is $\min(R_{i+1},k)/e$ and its initial slope
is $1/d_i$ by \cite[\S4.3 and \S4.4, Proposition~(3)]{BHram}.
This proves the assertion below $k/e$, including the last
interval for a positive-depth scalar $\beta_s$, where the slope
is already one. Use normalization above $k/e$ and
$\Phi_{\mathbf 0}(u)=u$ in depth zero \cite[(4.4.2)]{BHram}.

\begin{cor}\label{gl:swan}
For $t>0$ one has
\[
          D_\pi(t)+1=N\Phi_\Theta'(t-),\qquad
          D_\pi(t+)+1=N\Phi_\Theta'(t+).
\]
For $t\ge0$ one has
\begin{equation}\label{gl:structure}
 \Phi_\Theta(t)=t+\frac1N\int_t^\infty (N-1-D_\pi(u))\,du .
\end{equation}
In particular the constituent degrees give the values at the
odd lattice indices,
\begin{equation}\label{gl:phidegree}
 2\log_q a_\pi(j/e)
   =N^2\left(\Phi_\Theta\left(\frac{2j-1}{e}\right)
                    -\frac{2j-1}{e}\right)\qquad(j\ge1).
\end{equation}
With $\ell_{-1}=N-1$, the Swan exponent of
the Rankin--Selberg pair is
\begin{equation}\label{gl:conductor}
 \boxed{\quad
 \operatorname{sw}(\pi^\vee\times\pi)
   = N\int_0^\infty (N-1-D_\pi(u))\,du
   = N\sum_{i=0}^n b_i(\ell_{i-1}-\ell_i) .\quad}
\end{equation}
\end{cor}
\begin{proof}
The two slopes follow from \eqref{gl:dimension}, including
the value at a break, where $D_\pi$ is left continuous.
Integrate the derivative of $\Phi_\Theta(t)-t$ from $t$ to
a point above the depth to get \eqref{gl:structure}. At
$t=(2j-1)/e$, substitution in \eqref{gl:degree} gives
\eqref{gl:phidegree}. At the even indices $2j/e$, the change
of slope is $2\log_q e_\pi(j/e)/(aN)$ by \eqref{gl:multiplicity}.

By \cite[Theorem~6.5]{BHK} in the form
\cite[(5.4.1)]{BHram}, the self-pair has Swan exponent
$N^2\Phi_\Theta(0)$, since the distance from $\Theta$ to
itself is zero. For $u>0$, \eqref{sel:dimensions} gives
\[
 N-1-D_\pi(u)=\sum_{\{i:\,u\le b_i\}}(\ell_{i-1}-\ell_i).
\]
Integrating gives \eqref{gl:conductor}.
\end{proof}

\begin{cor}\label{gl:taudegree}
For the canonical inducing pair $(G_{[x]},\tau)$ of $\pi$ on $\GL_N(F)$ we have
\[
 \operatorname{sw}(\pi^\vee\times\pi)
       = 2\log_q\bigl((\dim\tau)_p\bigr)+N-\frac Ne .
\]
\end{cor}
\begin{proof}
On $(0,1/e]$ the integrand in \eqref{gl:conductor} is constant.
Apply \eqref{gl:degree} with $j=1$ to the remaining integral to obtain
\[
 \operatorname{sw}(\pi^\vee\times\pi)
 =\frac Ne\bigl(N-1-D_\pi(0+)\bigr)+2\log_q a_\pi(1/e).
\]
At positive depth substitute \eqref{gl:first}. At depth zero
both sides vanish since $e=1$ and the finite cuspidal degree
is prime to $p$.
\end{proof}

This proves Theorem~\ref{intro:numbers}. In Example~\ref{gl:six}
the Swan exponents are $2\cdot14+6-2=32$ and $2\cdot15+6-2=34$.
Only $(0,1/3]$, missed by the second list, contributes to the difference.
\chapter{Recognition of canonical inducing pairs}\label{ch:op}

We now start with a point $x$ of the building and an irreducible
representation $\tau$ of $G_{[x]}$. When is $(G_{[x]},\tau)$
the canonical inducing pair at $x$ for a supercuspidal
representation? There are two tests. A constituent of
$\tau|_{G_{x,0+}}$ must satisfy opposition at every positive
depth. Once it does, the only remaining condition is the
vanishing of the fixed spaces of $\tau$ under the intersections
of $G_{[x]}$ with the proper parabolic radicals.

We prove this criterion, reformulate opposition as a conjugacy
test, and show that only finitely many points need be considered
up to $G$-conjugacy, independently of the depth. In
Chapter~\ref{ch:complete} we shall prescribe only a constituent
of $\tau|_{G_{x,0+}}$ and ask which choices of $\tau$ are possible.

\section{Testing a proposed inducing pair}\label{op:inducing}

Suppose first that compact induction is already known to give
an irreducible supercuspidal. Local recognition then tests
whether its inducing copy is the terminal costalk at $x$.

\begin{cor}[Testing an inducing pair]\label{testpair}
Let $D=(G_{[x]},\tau)$ be a pair satisfying conditions~\textup{(C)} and \textup{(I)}
of Proposition~\ref{testsprop}. Then $(x,\tau)$ is canonical for $\I(D)$ if and only
if some (equivalently, every) irreducible constituent of $\tau|_{G_{x,0+}}$
satisfies opposition.
\end{cor}

\begin{proof}
If one constituent of $\tau|_{G_{x,0+}}$ satisfies opposition,
Theorem~\ref{op:recognition} shows that the inducing copy $W_{\rm ind}$ meets $W(x)$
nontrivially. Since both are irreducible $G_{[x]}$-modules, they coincide. The
converse and the equivalence with all constituents follow immediately from
Theorem~\ref{op:recognition}.
\end{proof}

\begin{rem}\label{op:quotient}
Because $\cind_{G_{x,0+}}^G\lambda_1$ is finitely generated by a basis of its
inducing copy, Zorn's lemma guarantees a maximal proper $G$-submodule, and the
inducing copy embeds into the resulting irreducible quotient. Thus every
$\lambda_1\in\Irr(G_{x,0+})$ occurs in some smooth irreducible representation of
$G$, and whenever $\lambda_1$ satisfies opposition, $x$ lies in the terminal support
of every such quotient.
\end{rem}

\subsection{A single radical test after opposition}\label{induce}

Fix $x\in\cB$ and normalize representations so that the central lattice $\Lambda$
acts trivially (\S\ref{tests}). Let $\lambda_1\in\Irr(G_{x,0+})$ satisfy the
opposition criterion of Theorem~\ref{op:recognition}—without assuming a priori that
any supercuspidal containing $\lambda_1$ exists—and let
$\tau\in\Irr(G_{[x]}/\Lambda)$ lie above $\lambda_1$ (i.e.,
$\Hom_{G_{x,0+}}(\lambda_1,\tau)\ne0$).

\begin{thm}\label{one}
For $\lambda_1$ satisfying opposition and $\tau\in\Irr(G_{[x]}/\Lambda)$ above
$\lambda_1$, the following conditions are equivalent.
\begin{enumerate}[label=\textup{(\roman*)}]
\item $\tau^{G_{[x]}\cap U}=0$ for the unipotent radical $U$ of every maximal proper
$F$-parabolic subgroup of $G$.
\item $\cind_{G_{[x]}}^G\tau$ is irreducible.
\item $\tau$ occurs in some irreducible supercuspidal representation of $G$.
\end{enumerate}
Whenever these hold, the supercuspidal representation in~\textup{(iii)} is
unique up to isomorphism. It is $\cind_{G_{[x]}}^G\tau$, with
canonical inducing pair $(G_{[x]},\tau)$ at $x$.
\end{thm}

\begin{proof}
Being finitely generated by its inducing copy, $\cind_{G_{[x]}}^G\tau$ admits an
irreducible quotient into which the inducing copy injects. Under~\textup{(i)},
Proposition~\ref{testsprop} implies that all proper Jacquet modules of
$\cind_{G_{[x]}}^G\tau$—and hence of this irreducible quotient—vanish,
proving~\textup{(iii)}. The implication \textup{(ii)} $\Rightarrow$ \textup{(i)}
follows from Proposition~\ref{testsprop} and the compact-coefficient remark
following it.

Finally, assume~\textup{(iii)} and pick a copy of $\tau$ inside an irreducible
supercuspidal representation $V$. Because $\lambda_1$ satisfies opposition,
Theorem~\ref{op:recognition} places $V[\lambda_1]$ inside the canonical space
$W(x)$, so our copy of $\tau$ meets $W(x)$ nontrivially. By irreducibility of both
$G_{[x]}$-modules, they coincide, and Theorem~\ref{orbit} shows that inclusion
induces $\cind_{G_{[x]}}^G\tau\xrightarrow{\sim}V$, establishing~\textup{(ii)} and
uniqueness.
\end{proof}

Thus opposition and local recognition give the converse to
\textup{(I)} $\Rightarrow$ \textup{(C)} of Proposition~\ref{testsprop}
for $(G_{[x]},\tau)$. If the residual link
$X_+=\Cdir_{0+}\cap\{\|v\|=1\}$ is empty, the criterion applies
to every $\tau$ above $\lambda_1$. Intertwining detects this case.

\begin{cor}[Empty residual link]\label{zero}
For $\lambda_1\in\Irr(G_{x,0+})$ satisfying opposition, the following conditions are equivalent.
\begin{enumerate}[label=\textup{(\roman*)}]
\item $\Cdir_{0+}(x,\lambda_1)=\{0\}$ \textup{(}equivalently, $X_+=\varnothing$\textup{)}.
\item $\cind_{G_{[x]}}^G\tau$ is irreducible for every
$\tau\in\Irr(G_{[x]}/\Lambda)$ above $\lambda_1$.
\item $I_G(\lambda_1)\subset G_{[x]}$.
\end{enumerate}
Under these equivalent conditions, every irreducible smooth representation of $G$
containing $\lambda_1$ is supercuspidal, and
$I_G(\lambda_1)=\norm{G_{[x]}}(G_{x,0+},\lambda_1)$.
\end{cor}

\begin{proof}
Every proper $F$-parabolic subgroup can be represented by a direction in an
apartment through $x$ (take an apartment containing $x$ and a chamber at infinity
inside the parabolic). Under~\textup{(i)}, no $G_{[x]}$-conjugate of $\lambda_1$ has
nonzero fixed vectors under $G_{x,0+}\cap U$ for any proper parabolic radical $U$,
so Clifford theory and Theorem~\ref{one} give~\textup{(ii)}. Conversely,
if~\textup{(i)} fails, shrinking the radical of an admitted ray yields a maximal
proper parabolic with radical $U$ such that $\lambda_1^{G_{x,0+}\cap U}\ne0$.
Extending $\lambda_1$ trivially across $\Lambda$, we have
$(\Lambda G_{x,0+})\cap U=G_{x,0+}\cap U$ (since $U\subset\ker\nu$ whereas $\nu$ is
injective on $\Lambda$). Hence functions in
$\Ind_{\Lambda G_{x,0+}}^{G_{[x]}}\lambda_1$ supported on
$(G_{[x]}\cap U)\Lambda G_{x,0+}$ and left-invariant under $G_{[x]}\cap U$ are
parametrized by $\lambda_1^{G_{x,0+}\cap U}\ne0$, so some irreducible constituent
$\tau$ violates condition~\textup{(i)} of Theorem~\ref{one}.

Put $N=G_{x,0+}$. If $g$ intertwines $\tau$, restrict a nonzero
intertwiner to $N\cap{}^gN$ and take a nonzero component between
the isotypic summands for $N$ and $\,{}^gN$. By Clifford theory this
intertwines $\,{}^b\lambda_1$ and $\,{}^{ga}\lambda_1$ there for some
$a,b\in G_{[x]}$. Thus $b^{-1}ga\in I_G(\lambda_1)$.
Under~\textup{(iii)} this forces $g\in G_{[x]}$, and
Proposition~\ref{testsprop} gives~\textup{(ii)}. Conversely, assume~\textup{(ii)} and decompose
$\Ind_{\Lambda G_{x,0+}}^{G_{[x]}}\lambda_1=\bigoplus_\tau m_\tau\tau$. By
Theorem~\ref{one} and uniqueness of the canonical inducing pair at $x$, distinct $\tau$ induce
inequivalent irreducible supercuspidals, so induction in stages gives
\[
 \dim\End_G(\cind_{\Lambda G_{x,0+}}^G\lambda_1) = \sum_\tau m_\tau^2
 = \dim\End_{G_{[x]}}(\Ind_{\Lambda G_{x,0+}}^{G_{[x]}}\lambda_1).
\]
Apply the Mackey calculation of \eqref{mackey} with inducing
group $\Lambda G_{x,0+}$. It applies even if this subgroup does
not contain $Z$, since all the orbit stabilizers contain $\Lambda$
and are open, hence of finite index in the inducing group.
The double cosets inside $G_{[x]}$ already account for the full
endomorphism dimension, forcing
$I_G(\lambda_1^{\rm ext})\subset G_{[x]}$ for the trivial extension across
$\Lambda$. Since $\nu$ vanishes on $G_{x,0+}$ and embeds $\Lambda$, intertwining for
the extension agrees with intertwining for $\lambda_1$, proving~\textup{(iii)}.
Finally, any irreducible representation containing $\lambda_1$, after central
normalization, contains some $\tau$ above $\lambda_1$ and is therefore isomorphic to
$\cind_{G_{[x]}}^G\tau$.
\end{proof}

\filbreak
\begin{ex}[A strict refinement at a midpoint]\label{op:strictrefinement}
Return to the standard edge of $\SL_2(F)$ in \S\ref{twovertices},
now with $q>3$ odd. At its midpoint $x$ the full stabilizer
is the Iwahori subgroup, with $G_{[x]}/G_{x,0+}\simeq k^\times$.
For a nontrivial additive character $\psi$ of $k$ put
\[
 \lambda\begin{pmatrix}a&b\\ \varpi_F c&d\end{pmatrix}
       =\psi(\bar b+\bar c)
       \qquad\text{on }G_{x,0+}.
\]
Here $\bar a=\bar d=1$, so the two coordinates add under
multiplication. Since $\lambda$ is nontrivial on both root
groups at $1/2$ and trivial on $G_{x,1/2+}$, neither direction
is admitted for $0<t\le 1/2$ and both are admitted for $t>1/2$.
Thus opposition holds and $X_+$ is empty.

Conjugation by $\diag(u,u^{-1})$ for $u\in\cO_F^\times$ multiplies
the two coordinates by $\bar u^2$ and $\bar u^{-2}$, respectively.
Consequently the stabilizer of $\lambda$ is
$K=\{\pm1\}G_{x,0+}$. Extend $\lambda$ to a character $\rho$
of $K$ by making $-1$ act trivially. Then $\tau=\Ind_K^{G_{[x]}}\rho$
is irreducible, since its restriction to $G_{x,0+}$ is a sum of
distinct character lines permuted transitively by $G_{[x]}$.
By Corollary~\ref{zero} and Theorem~\ref{one},
$\pi=\cind_{G_{[x]}}^G\tau$ is supercuspidal with canonical
inducing pair $(G_{[x]},\tau)$ at $x$.
Each character line already satisfies \eqref{pair:hom}, and the
test at $G_{x,0+}$ separates any two lines. Thus the refined
inducing pair is $(K,\rho)$ up to conjugacy, and
\[
                   \dim W(x)=(q-1)/2,\qquad \dim L=1 .
\]
\end{ex}

\section{Opposition and conjugacy}\label{op:polystability}

The Hilbert--Mumford criterion tests closedness of an orbit by
taking limits along one-parameter subgroups. For a representation
$\lambda_1$ of $G_{x,0+}$ we can imitate this operation without an
ambient algebraic variety. In a direction $v$ we take fixed vectors
and reconstruct a pure representation from the Levi label by
Lemma~\ref{pure}. We give the conjugacy test at each $t>0$.

\subsection{A conjugacy test at each level}\label{op:limits}

Fix $x\in\cB$ and $t>0$, and set $Q=G_{x,t}$. Choose a geodesic line through $x$ in
an apartment with nonzero forward direction $v$, let $U,M,B$ be the associated
forward radical, Levi subgroup, and backward radical, and put
\[
 A=U\cap Q,\qquad D=M\cap Q,\qquad A^-=B\cap Q.
\]
Given an irreducible $Q$-module $T$ with $T^A\ne0$ and an irreducible
$D$-constituent $N$ of $T^A$, let $T_N\in\Irr(Q)$ denote the unique pure $Q$-module
with label $N$ (Lemma~\ref{pure}). Passing from $T$ to $T_N$
thus uses a chosen opposite $-v$. This opposite need not be admitted.
The point of the following test is that, if \emph{some} opposite
is admitted by $\lambda_1$ and $T$ occurs in $\lambda_1|_Q$, the
choice of $N$ is forced. Moreover the elements conjugating $T_N$
to $T$ in $G_{x,0}\cap U$ recover all the admitted opposites.

\begin{thm}\label{op:limitcriterion}
Let $\lambda_1\in\Irr(G_{x,0+})$ and suppose $v\in\Cdir_t(x,\lambda_1)$ is nonzero.
The following three conditions are equivalent.
\begin{enumerate}[label=\textup{(\roman*)}]
\item The direction $v$ has an admitted opposite in $\Cdir_t(x,\lambda_1)$.
\item There exist a constituent $T$ of $\lambda_1|_Q$ with $T^A\ne0$, an irreducible
$D$-constituent $N$ of $T^A$, and an element $u\in G_{x,0}\cap U$ such that
\begin{equation}\label{op:uniplimit}
 T_N \simeq {}^{u^{-1}}T.
\end{equation}
\item For every constituent $T$ of $\lambda_1|_Q$ with $T^A\ne0$, the $D$-module
$T^A$ is irreducible and \eqref{op:uniplimit} holds for its class $N$ and some
$u\in G_{x,0}\cap U$.
\end{enumerate}
Under these conditions, for each $T$ as in~\textup{(iii)}
the solutions $u\in G_{x,0}\cap U$
of \eqref{op:uniplimit} are exactly those for which
$T^{uA^-u^{-1}}\ne0$. Moreover $u(-v)$ ranges over \emph{all}
admitted opposites of $v$ as $u$ runs over these solutions.
\end{thm}

\begin{proof}
Observe first that every opposite of $v$ in $\Tan_x\cB$ has the form $c(-v)$ for
some $c\in G_{x,0}\cap U$. Indeed, transport the original
apartment onto one containing $v$ and its given opposite by
an element of $G_{x,0}$ fixing the intersection pointwise.
It fixes $v$ and takes $-v$ to that opposite. In the first factorization of
\eqref{germfact}, the $B\cap G_{x,0+}$ factor fixes all germs while the
$M\cap G_{x,0}$ factor fixes both $\pm v$, leaving only a factor in $G_{x,0}\cap U$.
(Moreover, applying \eqref{germfact} to $-v$ shows that the stabilizer of $-v$ in
$G_{x,0}\cap U$ is $G_{x,0+}\cap U$.)

For any $u\in G_{x,0}\cap U$, we have $uAu^{-1}=A$ and $[u,D]\subset A$, so
$({}^{u^{-1}}T)^A$ and $T^A$ coincide as $D$-modules. Consequently,
$T^{uA^-u^{-1}}\ne0$ holds if and only if $({}^{u^{-1}}T)^{A^-}\ne0$, which means
that ${}^{u^{-1}}T$ is pure for $(A,A^-)$. By Lemma~\ref{pure}, this forces $T^A$ to
be irreducible and ${}^{u^{-1}}T\simeq T_N$. Conversely, purity of $T_N$ shows that
\eqref{op:uniplimit} implies $T^{uA^-u^{-1}}\ne0$. This characterizes the solutions for a fixed $T$ and proves
\textup{(ii)} $\Rightarrow$ \textup{(i)}, since $u(-v)$ is an
admitted opposite of $v$.

Now assume~\textup{(i)}. Fix a constituent $T$ with $T^A\ne0$ and
prescribe an admitted opposite $c(-v)$, with $c\in G_{x,0}\cap U$.
Pick a constituent $T'$ of $\lambda_1|_Q$ with
$(T')^{cA^-c^{-1}}\ne0$. By Clifford theory and \eqref{iw},
\[
 T\simeq{}^{amb}T',\qquad
 a\in G_{x,0+}\cap U,\quad m\in G_{x,0+}\cap{}^c M,\quad
 b\in G_{x,0+}\cap{}^c B .
\]
Here we have factored the conjugator using the apartment
translated by $c$. Since $mb$ normalizes $cA^-c^{-1}$, the
representation $T$ has nonzero fixed vectors under
$(ac)A^-(ac)^{-1}$. Thus $u=ac$ solves \eqref{op:uniplimit},
and $u(-v)=c(-v)$ since $a$ fixes every germ. This proves
\textup{(iii)} and the assertion about all admitted opposites.
Finally, admission of $v$ guarantees at least one $T$ with
$T^A\ne0$, so \textup{(iii)} implies \textup{(ii)}.
\end{proof}

Thus, for any occurring $\lambda_1$, terminality $V[\lambda_1]\subset\Endsp_x(V)$ is
equivalent to the conjugacy test \eqref{op:uniplimit} across all positive levels $t$
and admitted directions $v$. The element $u$ may depend on $T$, since conjugating a
ray by $G_{x,0+}$ can permute the constituents of $\lambda_1|_Q$. A single conjugacy
suffices to verify opposition for $v$, yet once it exists, \emph{every} constituent
with forward fixed vectors has an irreducible Levi label. When $T$ factors through
an abelian quotient of $Q$ by a deeper filtration subgroup, the three factors
descend to a direct product and $T_N$ simply retains $T|_D$ while killing both
radicals. In general, however, reconstructing $T_N$ via Lemma~\ref{pure} is
essential, as Example~\ref{first:op:twoaverages} illustrates.

\section{Finiteness of canonical points and finite construction}\label{op:finite}

For a fixed $\bG$, only finitely many $G$-orbits of points
in $\cB$ occur as canonical points of supercuspidal representations,
even as the depth varies. The reason is that opposition depends
only on the order in which the radical filtration subgroups change.

\subsection{A subdivision independent of the depth}

Fix an apartment $\cA\subset\cB$ attached to a maximal $F$-split torus and a closed
alcove $\mathcal{Q}\subset\cA$. Consider the affine functions $\psi$ on $\cA$ that
determine the root-subgroup jumps in the Moy--Prasad filtration. To specify them,
use the apartment over the maximal unramified extension $F'$
as in \S\ref{filtration} and restrict its affine roots to $\cA$,
keeping all nonconstant restrictions (including both gradients for multipliable
roots). Subdivide $\mathcal{Q}$ by the original affine walls together with all
proper hyperplanes of the form
\begin{equation}\label{op:walls}
 \psi = 0,\qquad \psi = \psi'
\end{equation}
meeting $\mathcal{Q}$, where $\psi,\psi'$ range over these nonconstant affine
functions. (Constant restrictions and torus jumps are omitted, as they do not depend
on the point.)

By Proposition~\ref{sel:uniform}, the terminal cosheaf for
every $V$ is already constant on the cells of a single
$e$-subdivision. Here we use the order of the root jumps to give
a more direct list of candidate points. Only intersections with
radicals enter the opposition test, so no comparison with a
torus jump or a constant root level is needed. In the coordinates
used in the proof of that proposition, the gradients of $\psi$
and $\psi-\psi'$ range over a finite set of integral forms and
their constants lie in a common discrete rational lattice.
Thus only finitely many distinct hyperplanes in \eqref{op:walls}
meet $\mathcal Q$, and all are rational.

\begin{thm}[Finiteness of canonical points]\label{op:finitepoints}
For every smooth irreducible $G$-module $V$, the terminal subspace
$\Endsp_x(V)\subset V$ is constant on each relatively open cell of
the subdivision \eqref{op:walls}. Consequently, every point of the closed
alcove $\mathcal{Q}$ that is canonical for some supercuspidal representation of $G$
is a vertex of \eqref{op:walls}. In particular, for fixed $\bG$ there are only
finitely many $G$-orbits of canonical points of supercuspidal representations, all
having uniformly bounded denominators in rational apartment coordinates.
\end{thm}

\begin{proof}
Let $x$ and $y$ lie in the same relatively open cell of \eqref{op:walls}. Since they
lie in the same original facet, we have $G_{x,0}=G_{y,0}$ and $G_{x,0+}=G_{y,0+}$.
Moreover, the signs of every $\psi$ and of every difference $\psi-\psi'$ are the
same at $x$ and $y$, so $\psi(x)\mapsto\psi(y)$ defines an
order-preserving bijection of the two sets of positive values. Since these value sets are locally
finite, piecewise linear interpolation produces an increasing homeomorphism
$\varrho:\R_{\ge0}\to\R_{\ge0}$ with $\varrho(0)=0$ sending $\psi(x)$ to $\psi(y)$
for every $\psi$ with $\psi(x)>0$ (taking $\varrho=\id$ if no such $\psi$ exists).

For every nonzero direction $v\in\vec\cA$, identifying parallel tangent vectors at $x$ and $y$, we have
\begin{equation}\label{op:reparam}
 U_v\cap G_{x,t} = U_v\cap G_{y,\varrho(t)} \qquad (t>0).
\end{equation}
Indeed, over the maximal unramified extension, ordering the root subgroups in $U_v$
shows that only nonconstant roots with positive gradient on $v$ enter $U_v$, and
their depth inequalities at $(x,t)$ and $(y,\varrho(t))$ match identically under
$\varrho$. Uniqueness in the parabolic factorization and intersection with $G$ yield
\eqref{op:reparam}. Now every apartment through $x$ is a $G_{x,0}$-translate of
$\cA$, and since $G_{x,0}=G_{y,0}$ fixes the original facet pointwise, the very same
elements of $G_{x,0}$ sweep out all apartments through $y$. Applying
\eqref{op:reparam} after $G_{x,0}$-conjugation shows that for every
$\lambda_1\in\Irr(G_{x,0+})$, the collections of admitted fine faces in all
apartments at $(x,t)$ and $(y,\varrho(t))$ coincide identically. In particular, the
cone dimensions $d_t$ and the existence of an admitted plane of dimension $d_t$
agree at corresponding levels. Using condition~\textup{(iii)} of
Theorem~\ref{op:recognition} (which avoids even having to match opposite germs
across distinct apartments), we conclude that $\Endsp_x(V)=\Endsp_y(V)$.

For a supercuspidal representation $V$, the terminal support $\Omega(V)$ is
discrete, so any cell meeting $\Omega(V)$ must have dimension zero—a vertex of
\eqref{op:walls}. Since the compact alcove $\mathcal{Q}$ contains finitely many
vertices, all rational, the theorem follows.
\end{proof}

\begin{cor}[Split groups]\label{op:split}
Suppose $\bG$ is split over $F$, and choose a hyperspecial origin in $\cA$. Put
$\Phi_0=\Phi\cup\{0\}$, where $\Phi$ is the root system of $\bG$. If $x\in\cA$ is a
canonical point for some supercuspidal representation of $G$, then
\begin{equation}\label{op:arith}
 \Span_\R\{\alpha-\beta : \alpha,\beta\in\Phi_0,\ (\alpha-\beta)(x)\in\Z\} = (\vec\cA)^*.
\end{equation}
In particular, in simple root coordinates, a uniform common denominator for all
canonical points is the least common multiple of the absolute values of the nonzero
maximal minors of the matrix whose rows are the root differences $\alpha-\beta$
($\alpha,\beta\in\Phi_0$).
\end{cor}

\begin{proof}
For a split group with hyperspecial origin, the affine root levels are $\alpha+n$
($\alpha\in\Phi$, $n\in\Z$), so the normal vectors of the hyperplanes
\eqref{op:walls} passing through $x$ are precisely the nonzero differences
$\alpha-\beta$ ($\alpha,\beta\in\Phi_0$) taking integral values at $x$. At a vertex
these span $(\vec\cA)^*$. Picking a basis among them and applying Cramer's rule
gives the denominator bound (with denominator $1$ in semisimple rank $0$).
\end{proof}

\begin{ex}[Split rank one and type $A_2$]
For a split group of semisimple rank $1$, equation \eqref{op:arith} allows only
integers and half-integers in the root coordinate $\alpha$, so only vertices and
edge midpoints can ever be canonical points at any depth (even when $p=2$). For
$\GL_3(F)$, in simple root coordinates $(a,b)$, the point $(1/4,1/4)$ satisfies
\eqref{op:arith} (via $a-b=0$ and $(a+b)-(-a-b)=1$), yet it is not a facet
barycenter and hence, by Theorem~\ref{glthm}, never occurs as a canonical point for
$\GL_3(F)$. Thus \eqref{op:walls} provides a finite search space, while actual
occurrence still depends on the representation-theoretic tests.
\end{ex}

\subsection{A finite construction of canonical data}\label{finiteconstruction}

Combining Theorems~\ref{orbit}, \ref{one}, and \ref{op:finitepoints} immediately
yields a finite algorithm that enumerates all normalized supercuspidal
representations of bounded depth.

\begin{cor}\label{construct}
Fix a closed alcove $\mathcal{Q}\subset\cB$ and a depth bound $R\ge0$. As $x$ ranges
over the finitely many vertices of the subdivision \eqref{op:walls} in
$\mathcal{Q}$, list all irreducible representations $\tau$ of the finite group
$G_{[x]}/(\Lambda G_{x,R+})$ that pass the radical test~\textup{(C)} of
Proposition~\ref{testsprop} and whose restriction to $G_{x,0+}$ has an irreducible
constituent satisfying opposition. Modulo $G$-conjugacy of pointed data, this finite
list is in bijection with the isomorphism classes of irreducible supercuspidal
representations of $G$ of depth at most $R$ on which $\Lambda$ acts trivially.
\end{cor}

\begin{proof}
By Theorems~\ref{orbit} and \ref{op:finitepoints}, every normalized supercuspidal of
depth at most $R$ has a canonical inducing pair $(G_{[x]},\tau)$
at a vertex $x\in\mathcal{Q}$ of
\eqref{op:walls} and $G_{x,R+}\subset\ker\tau$. By Corollary~\ref{testpair},
$(x,\tau)$ appears on the list. Conversely, by Theorem~\ref{one}, every pair
$(x,\tau)$ on the list compactly induces a normalized irreducible supercuspidal
representation of depth at most $R$ for which $(x,\tau)$ is canonical. Bijectivity
modulo conjugacy follows from Definition~\ref{canonical} and pointed unicity.
\end{proof}

Concretely, one may evaluate the opposition test for
$\lambda_1\in\Irr(G_{x,0+}/G_{x,R+})$ by translating a single model apartment $\cA$
through $x$ by coset representatives of $G_{x,0}/G_{x,0+}$ (which covers all pairs
of opposite germs, since $G_{x,0+}$ fixes a neighborhood of $x$). For each fine face
and each distinct subgroup $G_{x,t}$ ($0<t\le R$), averaging the character of
$\lambda_1$ over the image of $U_v\cap G_{x,t}$ modulo $G_{x,R+}$ computes
$\dim\lambda_1^{U_v\cap G_{x,t}}$. At each cut with $d_t>0$, it then suffices by
Theorem~\ref{op:recognition}\textup{(iii)} to check whether there exists an admitted
opposite pair lying in fine faces of maximal admitted cone dimension
$d_t$. Indeed, the argument for \textup{(ii)} $\Rightarrow$
\textup{(iii)} there uses just this pair to obtain an admitted
$d_t$-plane. Conversely an admitted $d_t$-plane contains a
generic vector and its negative in faces of that dimension.

For the radical test on $\tau$ we may take the finitely many
maximal parabolics defined by directions of $\cA$. Indeed, put a
ray for a given parabolic in an apartment through $x$ and carry
the apartment to $\cA$ by $G_{x,0}$. This conjugation preserves
the test since $G_{x,0}\subseteq G_{[x]}$. For each resulting
radical it suffices to take invariants under the image of
$G_{[x]}\cap U$ in the same finite quotient as $\tau$.
\chapter{Supercuspidal completions}\label{ch:complete}

In Chapter~\ref{ch:op} we tested a representation $\tau$ of
$G_{[x]}$. We now prescribe only a constituent $\lambda_1$ of
its restriction to $G_{x,0+}$. Which $\tau$ above $\lambda_1$
give canonical inducing pairs?

Choose a path starting at $\lambda_1$. It gives the group $J$
and its Heisenberg representation $\eta$. The stabilizer $K$ of
the path preserves the isomorphism class of $\eta$. The operator
implementing any given element of $K$ is determined only up to
a scalar. We must construct a representation of $K$ above $\eta$
without assuming that $\eta$ extends to $K$.

After central normalization the remaining choice is a projective
representation of the finite group $\Delta$ in \eqref{delta}.
For each admitted direction $v$ at $0+$ there is a preferred
lift of a subgroup $A_v$ of $\Delta$. Theorem~\ref{res:canonical}
requires the multiplicity space to have no fixed vector under
any one of these lifts. The problem is to find a single module
satisfying all these conditions. The same groups give the
construction of types on page~\pageref{intro:common}. A trivial
$A_v$ excludes a supercuspidal completion, but its direction
will enter the definition of the compact subgroup for the type. We first check the relations
between the lifts, including the relations invisible in the action
on the link. This gives a splitting over the subgroup generated by
the $A_v$. We then construct a cuspidal representation of that
subgroup and pass to $\Delta$.

\section{The residual projective representation}\label{extension}

We start with a point $x$ and a class $\lambda_1\in\Irr(G_{x,0+})$, without choosing
a representation of $G_{[x]}$. Choose a path $\gamma$ over $\lambda_1$ in the
filtration down to a strict group in its kernel. Write $J,J_+,\phi,\eta$ for the
corresponding data. Put $K=\Stab_{G_{[x]}}(\gamma)$ and
$I=\Stab_{G_{[x]}}(\lambda_1)$. Since $G_{x,0+}$ is transitive on the paths above
$\lambda_1$, we have
\begin{equation}\label{delta}
             I=G_{x,0+}K,\qquad K\cap G_{x,0+}=J,\qquad
             \Delta=K/\Lambda J\simeq I/\Lambda G_{x,0+} .
\end{equation}
The stabilizer $I$ of the initial class may be larger than
the stabilizer $K$ of the path. The isomorphism in \eqref{delta} lets us
compute the group acting on the multiplicity space before
choosing a path. For data supplied
by the recognition test, the identification of the multiplicity
uses \eqref{he:degree}, with intertwining tested on the next
scalar subgroup as in \eqref{he:int}.
All representations of stabilizers in this section are taken with trivial action of
$\Lambda$, as in \S\ref{tests}. We view $\eta$ as a representation of $\Lambda J$
trivial on $\Lambda$, since $\Lambda\cap J=1$. The analogous convention applies to
$\lambda_1$.

\begin{prop}\label{res:equiv}
Induction from $K$ to $I$ gives an equivalence between finite-dimensional
$K/\Lambda$-modules isotypic for $\eta$ on $J$ and finite-dimensional
$I/\Lambda$-modules isotypic for $\lambda_1$ on $G_{x,0+}$. The inverse takes the
$\phi$-space. In particular $\eta$ extends to $K/\Lambda$ if and only if $\lambda_1$
extends to $I/\Lambda$, in the sense of our normalization.
\end{prop}
\begin{proof}
For a $K$-module $(\rho,L)$ as above,
$(\Ind_K^I \rho)|_{G_{x,0+}}=\Ind_J^{G_{x,0+}}(\rho|_J)$ by \eqref{delta}, a sum of
copies of $\lambda_1$ by \eqref{he:suffix}. If $\rho|_J$ consists of $m$ copies of
$\eta$, this induced module has $\phi$-space of dimension $m\dim\eta$ by
\eqref{he:entire} applied to each copy of $\lambda_1$. It is the identity fiber,
which already has that dimension and that scalar action. Conversely in an $I$-module
isotypic for $\lambda_1$, simultaneous projection along $\gamma$ takes the
$\phi$-space by the same calculation. Its translates by $G_{x,0+}$ give the whole
direct decomposition by paths and its stabilizer in $I$ is $K$ for a nonzero module.
The induction map from this space is consequently an isomorphism. Both maps commute
with module homomorphisms. Taking $m=1$ proves the extension assertion.
\end{proof}

By ordinary Clifford theory, further induction from $I$ to $G_{[x]}$ gives exactly
the irreducible representations $\tau$ of $G_{[x]}/\Lambda$ above $\lambda_1$ when
$\rho$ runs over the irreducibles in the first category. Indeed the
$G_{x,0+}$-isotypes in $\tau$ form a single $G_{[x]}$-orbit, and the stabilizer of
the $\lambda_1$-isotype is $I$. Conversely the fibers of an induction from such an
irreducible $I$-module have distinct $G_{x,0+}$-classes, so any nonzero submodule
contains one fiber and hence all. In the notation of Theorem~\ref{he:path},
$\rho=\rho_\gamma$ on $L=L_\gamma$, with $\tau$ acting on $W$.

\subsection{The obstruction to extension}
Put $n=\dim\eta$. Choose representatives $s_a$ for $a\in\Delta$ with $s_1=1$ and
operators $T_a$ on the space of $\eta$ implementing their conjugation action, with
$T_1=1$. They exist by path invariance. Write
$d(a,b)=s_as_bs_{ab}^{-1}\in\Lambda J$. Define $\alpha(a,b)$ by
\begin{equation}\label{res:cocycle}
                 T_aT_b=\alpha(a,b)\,\eta(d(a,b))T_{ab}.
\end{equation}
This scalar exists by Schur's lemma. Associativity gives the cocycle identity, using
$T_a\eta(d)T_a^{-1}=\eta(s_a d s_a^{-1})$. Replacing $s_a$ by $d_a s_a$ permits
replacing $T_a$ by $\eta(d_a)T_a$, with the same cocycle. Rescaling the operators
changes it by a coboundary. Its class vanishes precisely when the operators can be
chosen to give an extension by $d s_a\mapsto\eta(d)T_a$. Such an extension is smooth
since $J$ is open.

For the irreducible representation $(\rho,L)$ above, the action on the multiplicity space
\[
                     \mathcal{M}=\Hom_J(\eta,\rho)
\]
is given by $R_a f=\rho(s_a)fT_a^{-1}$. It satisfies
$R_aR_b=\alpha(a,b)^{-1}R_{ab}$. Conversely every irreducible module $\mathcal{M}$
for this fixed multiplier gives an irreducible $\rho$ on
$L=\eta\otimes \mathcal{M}$, by
\[
                 \rho(d s_a)=\eta(d)T_a\otimes R_a .
\]
The two multipliers cancel. The assertions about irreducibility and equivalence
follow by taking $J$-multiplicity spaces. If $\eta$ extends, choosing an extension
makes $\mathcal{M}$ an ordinary representation. Different choices differ by
characters of $\Delta$.

\begin{prop}\label{pobstruction}
The class of $\alpha$ in $H^2(\Delta,\C^\times)$ has $p$-power order dividing
$|\Delta|$. Its order divides the dimension of every nonzero finite-dimensional
module $\mathcal{M}$ for the inverse multiplier. In particular $\eta$ extends if
$p\nmid|\Delta|$ or if one such dimension is prime to $p$.
\end{prop}
\begin{proof}
The determinant of $\eta$ has finite $p$-power order, say $p^u$, because $J$ is
pro-$p$ and $\Lambda$ acts trivially. Taking determinants in \eqref{res:cocycle} and
raising to $p^u$ shows that $\alpha^{np^u}$ is a coboundary. By
Theorem~\ref{he:generalheis}, $n$ is a power of $p$. Multiplying the cocycle
identity over the third variable gives
\[
 \alpha(a,b)^{|\Delta|}=c(a)c(b)c(ab)^{-1},
 \qquad c(a)=\prod_{z\in\Delta}\alpha(a,z).
\]
The bound by $\dim \mathcal{M}$ follows by taking determinants of the relations for $R_a$.
\end{proof}

\subsection{A test on the multiplicity space}\label{res:test}
From now on assume $\lambda_1$ satisfies opposition at $x$ in the sense of
Theorem~\ref{op:recognition}. We determine which choices of $\mathcal{M}$ give
supercuspidals. For each radical $U$ of a maximal proper parabolic put
\[
 K_U=K\cap U,\quad J_U=J\cap U,\quad \Delta_U=\im(K_U\longrightarrow\Delta),
 \qquad B_U=\eta^{J_U}.
\]
The kernel of $K_U\to\Delta_U$ is $J_U$, since $\nu$ vanishes on $U$ and $J$ and is
injective on $\Lambda$. Using representatives in $K_U$ with the corresponding
adjustment by $\eta$ on $\Lambda J$, the projective action on $\eta$ preserves $B_U$
and gives it multiplier $\alpha|_{\Delta_U}$. To be explicit, write $s=d s_a$ for
$s\in K_U$, $d\in\Lambda J$ and a fixed representative $s_a$ of $a$. Use
$\eta(d)T_a$ on $B_U$. Two choices of $s$ differ by $J_U$, which acts trivially
here. Normality of $J_U$ in $K_U$ gives preservation of $B_U$, and
\eqref{res:cocycle} gives the stated multiplier. Rescaling $T_a$ rescales the action
on $B_U^\vee$ and the compensating action on $\mathcal{M}$ by the same inverse
scalar. Thus the following test is independent of the choices.

\begin{prop}\label{exclude}
The exact condition on $\mathcal{M}$ for $\cind_K^G \rho$ to be irreducible is
\begin{equation}\label{forbid}
       \Hom_{\Delta_U}(B_U^\vee,\mathcal{M}|_{\Delta_U})=0
                  \quad\text{for every such }U ,
\end{equation}
where the Hom is between projective modules with the same multiplier. Only finitely
many tests are needed.
\end{prop}
\begin{proof}
By Proposition~\ref{res:equiv} and Clifford theory $\tau=\Ind_K^{G_{[x]}} \rho$ is
irreducible. Since $K$ has finite index in $G_{[x]}$, taking
$G_{[x]}\cap U$-invariants in the induced model gives
\[
 \tau^{G_{[x]}\cap U}\simeq\bigoplus_{j\in (G_{[x]}\cap U)\backslash G_{[x]}/K} L^{K\cap j^{-1}Uj}.
\]
As $U$ varies, condition (i) of Theorem~\ref{one} is thus equivalent to $L^{K_U}=0$
for all $U$. Taking $J_U$-invariants first gives
$L^{K_U}=(B_U\otimes \mathcal{M})^{\Delta_U}$. This proves \eqref{forbid}. There are
finitely many parabolic types. Since $K$ is open, its orbits on each compact flag
variety are open and there are finitely many of them. One may also compute on the
finite images in the groups acting on the modules.
\end{proof}

At depth zero $J=G_{x,0+}$, $\eta=1$ and $K=G_{[x]}$. Formula \eqref{forbid} is the
ordinary radical test on the quotient. For general depth it singles out explicit
projective constituents to exclude, even if no extension of $\eta$ has been
constructed.

\subsection{Intertwining in the ambient group}
Suppose the test \eqref{forbid} succeeds. The resulting
supercuspidal has refined inducing pair $(K,\rho)$ and the
normalizer identities \eqref{ambient} apply.
The normalizer in \eqref{ambient} must be distinguished from the intertwining set.
In fact $I_G(\phi)=K$ precisely in the situation of Corollary~\ref{zero}. To see
this, put $Q=G_{x,0+}\cap{}^gG_{x,0+}$. Restrict $\Ind_{J_+}^{G_{x,0+}}\phi$ and its
$g$-conjugate to $Q$. By Mackey a nonzero Hom between these restrictions occurs
precisely when, for some $p_1,p_2\in G_{x,0+}$, the characters $\,{}^{p_1}\phi$ and
$\,{}^{gp_2}\phi$ agree on the intersection of their domains. Indeed that
intersection already lies in $Q$, and the double coset calculation within $Q$
permits a further conjugation by $Q$, absorbed in $p_1$. This says
$p_1^{-1}gp_2\in I_G(\phi)$. By isotypy the Hom is nonzero exactly when
$g\in I_G(\lambda_1)$. Hence $I_G(\lambda_1)=G_{x,0+} I_G(\phi)G_{x,0+}$. Use
$I_{G_{[x]}}(\phi)=K$ from \eqref{he:entire} and Corollary~\ref{zero}.
At depth zero $\phi=1$, so $I_G(\phi)=G$ whereas $K=G_{[x]}$
is proper when $G$ has positive semisimple $F$-rank.

\subsection{A dimension identity for the surviving choices}
Fix Haar measure on $G/\Lambda$, and let $d(\pi)$ denote formal degree for that
measure after normalization. For each surviving $\mathcal{M}$ with output
$\pi_{\mathcal{M}}$ one has
\[
 d(\pi_{\mathcal{M}})=\frac{\sqrt{[J:J_+]}\,\dim \mathcal{M}}{\operatorname{vol}(K/\Lambda)} .
\]
Indeed the normalized inducing module is unitary on the compact group $K/\Lambda$. A
coefficient of two unit vectors in the identity fiber vanishes off this group.
Compact Schur orthogonality gives the formula, with the invariant form obtained by
summing the fiber norms. Distinct choices of $\mathcal{M}$ for this fixed path give
inequivalent outputs by the recovery of $L_\gamma$.

Let $e$ be the sum of the central primitive idempotents of the twisted group algebra
$\C^{\alpha^{-1}}[\Delta]$ for the simple modules satisfying \eqref{forbid}.
Semisimplicity gives
\[
 \sum_{\mathcal{M}} d(\pi_{\mathcal{M}})^2
 =\frac{[J:J_+]}{\operatorname{vol}(K/\Lambda)^2}
      \dim_{\C} e\,\C^{\alpha^{-1}}[\Delta].
\]
The sum ranges over the surviving choices. In particular if $\Cdir_{0+}=0$ the last
dimension is $|\Delta|$, even for a nontrivial multiplier. In general the same
expression with $|\Delta|$ is an upper bound. Equality characterizes the zero cone
by Corollary~\ref{zero}. This gives a numerical check on a computation made one
residual representation at a time.

\section{Canonical splittings over the radical subgroups}\label{res:split}
In \eqref{forbid} both factors can be projective. We show that whenever
$B_U\ne0$ there is a canonical choice of the action on $\eta$ over
$K_U$ for which the action on $B_U$ is trivial. Thus one can test the
multiplicity space alone. The key is to normalize intertwiners first
on the representation $\lambda_1$ of $G_{x,0+}$.

Keep the notation of \eqref{delta} and assume opposition.
Use the notation $K_U,J_U,\Delta_U,B_U$ of \S\ref{res:test} for
radicals of all proper parabolics.
For a nonzero direction germ $v$, choose a ray with radical $U=U_v$ and put
\[
       U_{x,0+}=G_{x,0+}\cap U,\qquad T_v=\lambda_1^{U_{x,0+}},\qquad
       A_v=\im(I\cap U\longrightarrow\Delta).
\]
We call $v$ \emph{admitted} in this section if $T_v\ne0$, that is, at $0+$.
The subgroup $A_v$ identifies with $(I\cap U)/U_{x,0+}$ by the valuation map of
\S\ref{tests}. We have $G_{[x]}\cap U=G_{x,0}\cap U$. Indeed each
element of $U$ lies in $G_{y,0+}$ for $y$ far enough along the
ray. Now use $G_{y,0}\cap G_{[x]}\subseteq G_{x,0}$ from
\S\ref{filtration}. The subgroup $A_v$ and
the condition of admission depend only on the germ by \eqref{germfact}.
The subspace $T_v$ is transported when the ray is changed.

Let $\widehat\Delta$ be the group of pairs $(i,T)$ with $i\in I$ and
$T$ implementing conjugation by $i$ on $\lambda_1$, modulo the normal subgroup
$\{(p,\lambda_1(p)):p\in\Lambda G_{x,0+}\}$. Its kernel over $\Delta$ is $\C^\times$
acting by scalars. Choosing a lift of a coset amounts to choosing
an intertwiner for a fixed representative.

\begin{prop}\label{res:opp}
For an admitted germ $v$, $A_v$ acts simply transitively on its admitted
opposites. There is a unique extension of $\lambda_1$ to $G_{x,0+}(I\cap U)$ for which
$I\cap U$ acts trivially on $T_v$. It gives a splitting over $A_v$ with
image $\widehat A_v\subset\widehat\Delta$. The splittings are equivariant
under $I$ and compatible with inclusions for incident admitted faces in
the subdivision by root hyperplanes.
\end{prop}
\begin{proof}
By opposition choose an admitted opposite in a common apartment.
After conjugating the apartment by $G_{x,0+}$ we may use the prescribed
forward radical $U$, by \eqref{germfact}. Write $L$ for the Levi
of the pair. Both fixed spaces in the decomposition of $G_{x,0+}$ in
\eqref{iw} are nonzero. Thus $T_v$ is irreducible over $G_{x,0+}\cap L$
and its class determines $\lambda_1$ among the pure representations for
this decomposition, by Lemma~\ref{pure}.

Apply Theorem~\ref{op:limitcriterion} with $Q=G_{x,0+}$
and $T=\lambda_1$, using the chosen admitted opposite. By purity,
reconstruction from its label gives $T$ itself. Thus the solutions
of \eqref{op:uniplimit} are exactly the elements of $I\cap U$,
and they carry the chosen opposite to every admitted opposite.
The stabilizer of the chosen opposite in $G_{x,0}\cap U$ is
$U_{x,0+}$ by the proof of the same theorem. This gives simple
transitivity.

For $u\in I\cap U$ an implementing operator preserves $T_v$ and
commutes there with $G_{x,0+}\cap L$, since
$[u,G_{x,0+}\cap L]\subseteq U_{x,0+}$.
Its restriction is scalar. Normalize it to be the identity there,
and denote the result by $T_u$. By uniqueness $T_{u_1u_2}=T_{u_1}T_{u_2}$
and $T_u=\lambda_1(u)$ on $U_{x,0+}$. This gives the extension and splitting.
Transport preserves the normalization, and conjugation by $G_{x,0+}$ becomes
trivial modulo the graph of $\lambda_1$. This proves independence of the
representative ray. On the interior of a fine face the radical in
one apartment is constant, hence so is the section. For two incident
faces choose representatives in one apartment. The radical of the smaller face is contained in the
other radical, so its fixed space contains the other fixed space.
On the common subgroup the two normalizations agree by uniqueness.
\end{proof}

\begin{thm}[The test on the multiplicity space]\label{res:canonical}
The central extension $\widehat\Delta$ identifies canonically with the
one defined using $(K,\eta)$ in place of $(I,\lambda_1)$, on realizing $\eta$
in the path space of $\lambda_1$. Whenever $B_U\ne0$, we have
\[
              \Delta_U=A_v,\qquad I\cap U=U_{x,0+}(K\cap U),
\]
and the lifts from Proposition~\ref{res:opp} act trivially on $B_U$.
For an irreducible $K/\Lambda$-module $(\rho,L)$ over $\eta$, let
$\mathcal{M}=\Hom_J(\eta,\rho)$ with its $\widehat\Delta$-action of inverse
central character. Then
\begin{equation}\label{res:fixed}
 \boxed{\quad \cind_K^G \rho\text{ is irreducible supercuspidal}
 \quad\Longleftrightarrow\quad
 \mathcal{M}^{\widehat A_v}=0\quad\text{for every admitted }v .\quad}
\end{equation}
\end{thm}
\begin{proof}
Write $E$ for the path space in a single copy of $\lambda_1$. Then
$\lambda_1=\bigoplus_{pJ\in G_{x,0+}/J}\lambda_1(p)E$ by the path decomposition.
Represent any class of $\widehat\Delta$ by $(s,T)$ with $s\in K$,
using $I=G_{x,0+}K$. Restriction of $T$ to $E$ gives the desired map of
extensions. Changing the representative changes this pair by the
graph on $\Lambda J$. The map is the identity on scalars and on
$\Delta$, so is an isomorphism. Under this identification the action
on $\mathcal{M}$ is $f\mapsto \rho(s)f(T|_E)^{-1}$.

Take $0\ne e\in B_U$ inside $E$. The vector
\[
               f_e=\sum_{p\in U_{x,0+}/(J\cap U)}\lambda_1(p)e
\]
is well defined and belongs to $T_v$. Its component at $E$ is $e$,
and its support in $G_{x,0+}/J$ is precisely $U_{x,0+}J/J$. In particular $v$ is
admitted. Each normalized $T_u$, $u\in I\cap U$, fixes $f_e$ and
permutes the path spaces by the action of $u$ on $I/K=G_{x,0+}/J$.
Consequently $T_u E$ is indexed by $pJ$ for some $p\in U_{x,0+}$.
Thus $p^{-1}u\in K\cap U$, proving both group identities.
For $u\in K\cap U$ the operator preserves $E$.
Projecting $T_u f_e=f_e$ to $E$ gives $T_u e=e$, as claimed.

Conversely, for any admitted $v$, Mackey's formula for
$\lambda_1=\Ind_J^{G_{x,0+}}\eta$ supplies a $G_{x,0+}$-conjugate of $U$ with $B_U\ne0$
for that choice. This conjugation preserves the germ and its splitting.
Now for each nonzero test the space $(B_U\otimes \mathcal{M})^{\Delta_U}$
of \S\ref{res:test} is $B_U\otimes \mathcal{M}^{\widehat A_v}$, by using these
lifts on the two factors. Apply Proposition~\ref{exclude}, allowing
all proper parabolics since each lies in a maximal one with smaller radical.
\end{proof}

One may use a finite central extension in \eqref{res:fixed}. Write
$p^a$ for the order of $\det\lambda_1$ and $p^b$ for the $p$-part of
$|\Delta|$. Retain the pairs with $\det T\in\mu_{p^{a+b}}$.
They contain the graph and still map onto $\Delta$ by rescaling.
Since $G_{x,0+}$ is pro-$p$, we may write $\dim\lambda_1=p^c$.
The scalar kernel is $\mu_{p^{a+b+c}}$, since a scalar $z$ has
determinant $z^{p^c}$. The group $A_v$ is a $p$-group since
$I\cap U$ is a compact subgroup of a unipotent group. Hence for every
normalized lift $T_u^{p^b}=\lambda_1(u^{p^b})$, so all the splittings are retained.

\section{The completion criterion}\label{complete:criterion}
We now vary the multiplicity module in Theorem~\ref{res:canonical}.
Through \S\ref{balance} write $\lambda=\lambda_1$ and denote
the connected reductive quotient at $x$ by $\mathsf G_x$. Thus
$\mathsf G_x(k)=G_{x,0}/G_{x,0+}$.
For a unit tangent direction $v$ let $U(v)$ be the unipotent
radical, using the positive sign of \S\ref{filtration}. Set
\[
 X_t=\{v:\lambda^{G_{x,t}\cap U(v)}\ne0\},\qquad
 \bar U_v=(G_{x,0}\cap U(v))G_{x,0+}/G_{x,0+} .
\]
Both are well defined since changing the ray changes the radical by
$G_{x,0+}$-conjugacy. A subscript $+$ means $t$ so small that $G_{x,t}=G_{x,0+}$.
We call $X_+$, with the subdivision of \S\ref{op:refined}, the
\emph{residual link}. A member of $X_t$ is admitted at $t$. Opposition means antipodality
in a common tangent apartment.

\begin{thm}\label{split:main}
There exists an irreducible supercuspidal representation with canonical point
$x$ and canonical inducing representation containing $\lambda$ if and only if
\begin{enumerate}
\item for every $t>0$, every $v\in X_t$ has an opposite in $X_t$,
\item no $v\in X_+$ has exactly one opposite in $X_+$.
\end{enumerate}
The residual link $X_+$ may be empty.
\end{thm}

The essential point is that the sections constructed separately on
the radical groups respect the relations involving several chambers.
We shall prove this by computing the pointwise stabilizer of an
apartment in the group generated by their lifts. We then construct
a cuspidal representation of the group generated by the radicals.

\subsection{Stabilizers at the successive cuts}
Write $\Omega_t$ for the $G_{x,0+}$-orbit of constituents of $\lambda|_{G_{x,t}}$.
The action of $\mathsf G_x(k)$ here is on the set of orbits. Define
\[
 \Delta_t^0=\Stab_{\mathsf G_x(k)}(\Omega_t),\quad
 A_{v,t}=\Delta_t^0\cap\bar U_v\quad(v\in X_t),\quad
 D_t=\langle A_{v,t}:v\in X_t\rangle.
\]
\begin{lem}[Opposites at one cut]\label{split:onecut}
Fix $t>0$. Let $v\in X_t$ have an opposite $w\in X_t$.
For each apartment realizing the pair there is a constituent
$T\in\Omega_t$ pure for the corresponding factorization of $G_{x,t}$. Moreover $A_{v,t}$
acts simply transitively on the opposites of $v$ in $X_t$.
Only the indicated pair is assumed admitted. No condition at
any other cut is needed.
\end{lem}
\begin{proof}
Choose an apartment containing $v,w$, with forward radical $U$.
Apply the test following Lemma~\ref{labels:normal} to
$G_{x,t}\triangleleft G_{x,0+}$ with the factorizations
\eqref{iw} for this apartment. Since both directions are admitted
it gives a pure constituent $T\in\Omega_t$. Put $A=U\cap G_{x,t}$.

The group $\bar U_v$ acts simply transitively on all opposites
of $v$ by the germ factorization in \S\ref{op:limits}. Given any admitted opposite $w'$ of $v$, apply
Theorem~\ref{op:limitcriterion} to this $T$ with $w$ as the
reference opposite. Since $T$ is already pure, its reconstruction
from $T^A$ is $T$ itself. We therefore get $u\in U\cap G_{x,0}$
with $uw=w'$ and $\,{}^{u^{-1}}T\simeq T$. As $u$ normalizes
$G_{x,0+}$, its image preserves the whole orbit $\Omega_t$ and
lies in $A_{v,t}$. Conversely $\Delta_t^0$ preserves the admission
test. Freeness follows from the ambient action.
\end{proof}

\begin{prop}\label{split:reg}
Assume condition~1 of Theorem~\ref{split:main} at every cut.
Every nonempty $X_t$ is a convex completely reducible
subcomplex of the refined spherical link. The group $A_{v,t}$ acts simply
transitively on the opposites of $v$ in $X_t$. For $0<s\le t$,
\[
 X_s\subset X_t,\quad \Delta_s^0\subset\Delta_t^0,\quad D_s\subset D_t,
 \quad A_{v,s}=A_{v,t}\cap\Delta_s^0\quad(v\in X_s).
\]
The ratios of opposite counts for a surviving direction are powers of $p$.
\end{prop}

\begin{proof}
Corollary~\ref{op:building} gives the assertion on $X_t$
for the fine subdivision of \S\ref{op:refined}.
Restricting the classes in $\Omega_s$ to $G_{x,t}$ and taking
the union of their constituents gives exactly $\Omega_t$. This proves
the stabilizer inclusion, and the others follow at once.

For each $t$, condition 1 supplies the opposite required in
Lemma~\ref{split:onecut}. The number of opposites is therefore
$|A_{v,t}|$. The inclusions just proved give the assertion about
ratios, since the ambient reduced radicals are $p$-groups.
\end{proof}

\section{From fine faces to root groups}\label{common:faces}
Throughout the construction of the root groups and their
simultaneous splitting we assume opposition at every positive
cut, as in Proposition~\ref{split:reg}. This gives convexity
and complete reducibility of each nonempty $X_t$.
Fix such a $t$ and abbreviate $X_t,\Delta_t^0,D_t,A_{v,t}$
to $X,\Delta^0,D,A_v$, respectively.
Thus $X$ here denotes the admitted part of the unit link at $x$. In parallel with $D$ allow a finite
central extension of $D$ with $p$-group kernel and homomorphic sections
of each $A_v$, constant on each relatively open fine face,
equivariant under conjugation and agreeing on incident faces.
More precisely, for $g$ in the extension with image $d\in D$,
conjugation by $g$ carries the section at $v$ to that at $dv$.
For incident faces the section on the larger face restricts
to the section on the smaller one. Let $E$ be the subgroup generated
by the images of the sections. This includes
the identity extension. The kernel of $E\to D$ is a central $p$-group. We shall
prove it is trivial. The kernel of the action of $E$ on $X$
may be larger. To prove injectivity it will suffice to show
that the pointwise stabilizer of one Levi sphere has order
prime to $p$.

\subsection{Apartments}
A fine chamber is a maximal simplex of $X$ in the refinement of \S\ref{op:refined}.
By \cite[\S\S3.1--3.8]{Kra}, any two fine simplices lie in a common
Levi sphere, a round sphere of maximal dimension in $X$. Opposite fine
chambers determine that sphere uniquely.

In fact, as shown in the proof of Corollary~\ref{op:building},
the sphere lies in any ambient tangent apartment containing the
two opposite chambers and is the unit sphere of their span.
Its fine subdivision is given by the ambient root hyperplanes
that do not contain this span.

Fix a Levi sphere $S$. In $S$ a wall is the great sphere
spanned by a fine panel. Its two closed hemispheres in $S$
are its \emph{sides}. A wall is singular if one, hence every, panel
on it is thick. A gallery is a sequence of chambers in which
successive chambers share a panel. Its length is the number of
steps, so a single chamber has length zero.
The singular walls form a finite reflection arrangement.
A \emph{coarse chamber} is the union of the closures of all fine
chambers reachable from a given one by crossing only thin panels.
It lies in every Levi sphere containing that fine chamber.
By \cite[Lemmas~3.3--3.6 and Theorem~3.8]{Kra}, $X$ is the
spherical join of a common round factor $S_0$, the intersection
of the singular walls in $S$, and a thick spherical building.
The coarse chambers are the joins of $S_0$ with the chambers
of this building. Either factor may be absent. When there are
no singular walls $X$ is a sphere. For $\dim S=0$ the unique wall is empty,
a side is one point and $X$ consists of mutually opposite points.

We use the fine chambers until the coarse chambers enter
the BN-pair in \S\ref{common:sphere}. For a fine face $C$
write $A(C)=A_v$ for $v$ in its relative interior.
It is constant there and $A(F)\subset A(C)$ if $F$ is a face of
$\overline C$. Each $A(C)$ fixes $C$ pointwise. For a fine chamber $C$
it acts regularly (that is, freely and transitively) on the Levi
spheres through $C$, by applying
Proposition~\ref{split:reg} to an interior point. A sphere through $C$
is uniquely determined by the antipode of this point. Indeed the
antipode lies in the interior of the opposite fine chamber, and
any such pair lies in a Levi sphere by \cite[Corollary~3.2]{Kra}.
Thus the opposite points and the Levi spheres through $C$ are
in equivariant bijection.

\subsection{Intersections before reduction}
Place $S$ in a tangent apartment as the unit sphere of the span of a fine
chamber. For directions $v,w$ there, write $U_v=U(v)$, $L_w$ for the
stationary Levi and $\pi:G_{x,0}\to\mathsf G_x(k)$ for reduction. We need
\[
\begin{split}
 \bar U_v\cap\bar U_w&=\pi(G_{x,0}\cap U_v\cap U_w),\\
 \bar U_v\cap\Fix_{\mathsf G_x(k)}(\{w,-w\})&=\pi(G_{x,0}\cap U_v\cap L_w).
\end{split}
\]
For the first equality take $g\in G_{x,0}\cap U_v$ with image in $\bar U_w$
and write $g=p^+h$ with $p^+\in G_{x,0+}$, $h\in G_{x,0}\cap U_w$. Factor $p^+$
in the order $U_{-w},L_w,U_w$. Independently order the relative root
groups of $U_v$ by negative, zero and positive sign on $w$, keeping doubles
with their indivisible roots, as in \S\ref{labels}. Uniqueness in the
open cell gives the same three factors of $g$ and puts them all in $U_v$.
The last one represents $\pi(g)$. For the second equality use the germ
factorization at $w$ of \S\ref{filtration}, writing $g=b^+lu$ in the same
order with $b^+\in G_{x,0+}$, $l\in G_{x,0}\cap L_w$ and $u\in G_{x,0}\cap U_w$.
Since $u$ fixes $-w$ it lies in $G_{x,0+}$ by ambient regularity. Now the
middle factor represents $\pi(g)$. The reverse inclusions are immediate.
In particular the common strict signs, or strict and zero signs,
can be used before intersecting with $\Delta^0$. No factorization
of $\Delta^0$ by ambient root intersections is required.

\subsection{One panel}
In this section we write $F$ also for a fine panel of $C$ in $S$, $H$ for its wall,
and $\alpha$ for the
closed hemisphere containing $C$. Set $A(\varnothing)=1$ and
\[
             V_\alpha=A(C)\cap\Fix_D(H)
\]
with pointwise fixer in $D$. Before intersection with $\Delta^0$, the
roots retained are precisely those restricting to positive multiples
of a defining form of $\alpha$ on the span of $S$. Indeed they are positive
on $C$ and zero on $F$, as follows by fixing $F,-F$. Conversely such
roots fix $H$ pointwise. When $F$ is empty this is the one-dimensional
sign condition. Thus $V_\alpha$ fixes $\alpha$ pointwise, is independent of
the chosen incident chamber, and lies in $A_v$ whenever $v$ lies strictly
on that side in $S$.

In the extension use the image of $V_\alpha$ under the chamber section.
This distinction matters since the full inverse image might contain central
scalars. Along a gallery inside the open side, the group lies in each
crossed panel radical by the strict sign there. Incidence therefore
identifies the images. A generic gallery inside the open hemisphere joins
any two of its fine chambers. This also proves compatibility with any
$A_v$ on the open side, by using a chamber incident to $v$.
We continue to use the same symbols for these isomorphic images.

\begin{lem}\label{split:panel}
One has $A(C)=A(F)\rtimes V_\alpha$. The group $V_\alpha$ acts regularly
on the other hemispheres of $X$ with boundary $H$. It is trivial precisely
at a thin wall.
\end{lem}
\begin{proof}
If $F$ is empty then $S$ consists of two points. The
factorization holds by definition and regularity follows
from Proposition~\ref{split:reg}. Suppose now $F\ne\varnothing$.
For $g\in A(C)$ correct the image of an interior point of $-F$ by
$A(F)$ using Proposition~\ref{split:reg}. The corrected element fixes that point
and its antipode. By the second intersection formula above, it
is represented by an element of the Levi for that pair. The
roots of the Levi vanish on $F$, hence on its span, so the
corrected element fixes $H$ pointwise. The intersection is
trivial by freeness. The group $A(C)$ normalizes $A(F)$ by equivariance.

Each chamber at $F$ determines a hemisphere by taking the
convex hull of its closure and the closure of $-F$ in a common
Levi sphere. Indeed the two opposite closed panels generate $H$
by the same argument as for $S$, and adjoining an interior point of the chamber
gives the hemisphere. Conversely, in any Levi sphere containing $H$ a hemisphere
with this boundary has exactly one incident chamber at $F$,
and the convex hull just described recovers the hemisphere.
Thus there is one side per incident chamber. For a third
chamber at $F$, its side can be glued to either side in $S$
to give a Levi sphere by \cite[Lemmas 3.3--3.4]{Kra}. Repeating
this with the resulting sphere gives the same assertion for
any two different sides.
To transport the opposite side to a specified other side, transport $S$
to the sphere obtained by adjoining that side to $\alpha$, using $A(C)$.
For an interior point $f$ of $F$ the transporter fixes $f$ and
takes $-f$ to the antipode of $f$ in the new sphere. This is again $-f$
since $H$ is common to the two spheres. Thus the transporter fixes
$H$ pointwise by the Levi calculation, belongs to $V_\alpha$ and
carries the opposite side as required. An element preserving the original opposite side fixes
the antipode of an interior point of $C$ and is trivial. The same conclusions hold for the
lifts by the chamber splitting.
\end{proof}

\begin{lem}\label{split:gallery}
Orient the walls in $S$ toward a fixed fine chamber $C$. Then $A(C)$
is the product, with unique factors, of the groups $V_\alpha$ of the
positive singular sides in the order in which a generic segment
from the cone of $C$ to that of $-C$ crosses their walls.
For any $v\in S$, $A_v$ is generated by the groups of those sides
having $v$ in their interior. The groups of all sides in $S$ generate $E$.
\end{lem}
\begin{proof}
Work first in $D$. Use a segment in the vector apartment joining generic
vectors in the two chambers, so each separating wall is crossed just once.
When $\dim S=0$ the assertion is Lemma~\ref{split:panel} at the empty panel.
At a crossing $C_i,C_{i+1}$ with common panel $F_i$ the common signs give
$A(C_i)\cap A(C_{i+1})=A(F_i)$. Moreover
\[
 A(C)\cap A(C_{i+1})\subset A(F_i),
\]
since each root positive on $C_{i+1}$ and negative on $C_i$ is
negative on $C$. The departing side $\alpha_i$ contains
$C$ in its interior. Thus $V_{\alpha_i}\subset A(C)$ and
Lemma~\ref{split:panel} gives the exact product
\[
 A(C)\cap A(C_i)
   =V_{\alpha_i}\big(A(C)\cap A(C_{i+1})\big).
\]
Indeed the second factor equals $A(C)\cap A(F_i)$ by the
preceding inclusion and incidence. The factors meet trivially
by Lemma~\ref{split:panel}. At the end the intersection is one
by the absence of common positive roots. This proves the
ordered assertion.
For $v$ take $C$ incident to $v$. Use instead end chambers containing
$v+\epsilon c$ and $-v+\epsilon c$, with $c$ generic in $C$ and
$\epsilon>0$ small. Perturb the segment inside its end chambers for
genericity. Only walls strictly positive at $v$ are crossed, and all
those are crossed. The remaining intersection uses roots zero at $v$,
so it fixes $-v$. It meets $A_v$ trivially by regularity on
opposites. Each removed factor lies in $A_v$. Thus in the
unique expression for an element of $A_v$ the remaining factor
itself belongs to $A_v$ and must be one. Both factorizations lift inside the single
section of $A(C)$ by the compatibility already proved.

Every fine chamber is in a Levi sphere through $C$, and $A(C)$ carries
$S$ onto that sphere. Transport the factorization by this element.
Every face group lies in a chamber group, proving generation in $E$.
\end{proof}

\section{The pointwise stabilizer of a Levi sphere}\label{common:sphere}

\begin{lem}\label{split:rankone}
At a singular wall $H$ let $L\subset E$ be generated by the groups of
two opposite sides of $S$. In $L$ the stabilizer of this ordered pair
of sides has order prime to $p$.
\end{lem}
\begin{proof}
Every generator fixes $H$ pointwise and permutes its sides. The group
assigned to any one side is intrinsic, using the chamber on it incident
to a fixed panel of $H$ and the pointwise wall fixer downstairs, then
taking the designated lift. Hence conjugation transports side groups,
also for elements acting trivially on the sides. By
Lemma~\ref{split:panel}, each side group fixes its side and acts
simply transitively on the remaining sides. There are at least
three sides, so two distinct side groups generate a transitive
group. By equivariance this group contains all the side groups.

In particular the set of sides, with the images of the side
groups as root groups, is a finite Moufang set. This means that
each point has a root group fixing it and acting regularly on its
complement, and conjugation by the generated permutation group
carries each root group to the root group of the image point.
The generated permutation group, here the effective image of $L$,
is called the little projective group.

By \cite[Theorem 1.2]{GSV}, the effective two-point stabilizer has order
prime to $p$. In the sharply doubly transitive case it is trivial.
In the other cases the orders are read from the following table, in
which $u$ is the order of one side group and $r$ is a power of $p$
because $u$ is.
\[
\begin{array}{c|c|c}
 \text{action} &u&\text{two-point stabilizer order}\\\hline
 \mathrm{PSL}_2(r)&r&(r-1)/\gcd(2,r-1)\\
 \mathrm{PSU}_3(r)&r^3&(r^2-1)/\gcd(3,r+1)\\
 {}^2B_2(r)&r^2&r-1\\
 {}^2G_2(r)&r^3&r-1
\end{array}
\]
Indeed the order in the last column is the group order divided
by $u(u+1)$. The first two rows have $r>3$ and $r>2$,
respectively. In the last two rows $r=2^{2a+1}$ with $a\ge1$
and $r=3^{2a+1}$ with $a\ge0$, respectively. In particular
${}^2G_2(3)$ gives order two. The actions of $\mathrm{PSL}_2(2)$,
$\mathrm{PSL}_2(3)$, $\mathrm{PSU}_3(2)$ and ${}^2B_2(2)$
are sharply doubly transitive. This calculation concerns the
faithful action. We still have to control its kernel.

Let $Z$ be the kernel on the sides. It centralizes each side group by
equivariance and faithfulness of that group on the other sides. Thus
$Z$ is central in $L$. Let $Z_p$ be its $p$-part and $V$ the group of
a distinguished side. Write $m$ for the order of the two-point stabilizer in
the faithful image. Since $V$ acts faithfully on the other sides,
$Z_p\cap V=1$. For $Y=Z_p\times V$ we have
\[
      [L:Y]=[Z:Z_p]\,(u+1)m .
\]
Indeed the faithful image has order $(u+1)u m$ by double
transitivity. All three factors of the index are prime to $p$,
so $Y$ is a Sylow $p$-subgroup of $L$.

If $Z_p\ne1$, extend a nontrivial character $\xi$ of $Z_p$ trivially
over $V$. Consider the linear character
\[
       \chi=\det(\Ind_Y^L\xi)\,\det(\Ind_Y^L1)^{-1}.
\]
It restricts on $Z_p$ to $\xi^{[L:Y]}$, which is nontrivial. For $v\in V$
the determinant ratio on a cycle of length $j$ through $gY$ equals
$\xi(g^{-1}v^jg)$, since the permutation signs cancel. If $v^j\ne1$
it fixes just the distinguished side. Its conjugate in $Y$ fixes that
side as well, so $g$ fixes the side. Equivariance gives $g^{-1}v^jg\in V$.
Thus every cycle contributes one, also for $v^j=1$. The character kills
$V$ and its conjugates, contrary to generation. This proves $Z_p=1$
and the lemma.
\end{proof}

\begin{prop}\label{split:BN}
Let $U=A(C)$ for a fine chamber of $S$. The stabilizer in $E$ of the
corresponding coarse chamber is $B=U\rtimes T$, where $T$ is the
pointwise stabilizer of $S$ and has order prime to $p$. When $E\ne1$
there is a split BN-pair with Weyl group the reflection group of the
singular walls, and $U$ is a Sylow $p$-subgroup. The map $E\to D$ is
injective.
\end{prop}
\begin{proof}
If there are no singular walls $E=1$ by Lemma~\ref{split:gallery}. Otherwise
each group $L$ of Lemma~\ref{split:rankone} supplies a representative swapping
the two sides in $S$, by double transitivity. It acts on $S$ as the
wall reflection, since it fixes the wall pointwise. The stabilizer
$T(H)$ of the ordered pair fixes $S$ pointwise. Each $T(H)$ normalizes
all the others, since it normalizes the designated groups of all sides
in $S$ and therefore their pair stabilizers in the corresponding $L$.
Their product $T$ has order prime to $p$.

Let $N$ be generated by $T$ and the reflection representatives. It
normalizes $T$ and maps onto the reflection group $W$ on $S$. We check
the kernel carefully. Modulo $T$ there is one designated representative
for each wall reflection, its square is one, and conjugation among
them agrees with conjugation of reflections, by equivariance of the
rank-one groups. All are generated by the simple ones, since each wall
is a translate of a simple wall. For simple involutions $s,t$ in $N/T$
let $m$ be the order of their product on $S$ and set $z=st$.
If $m$ is even, conjugation by $z^{m/2}$ sends $s$ to $s$.
If $m$ is odd, conjugation by $z^{(m-1)/2}$ sends $s$ to $t$.
These identities hold in $N/T$ by the conjugation rule. Since
$z^jsz^{-j}=z^{2j}s$ and $t=z^{-1}s$, both give $z^m=1$.
Thus the Coxeter presentation gives a homomorphism $W\to N/T$
taking the simple reflections to the chosen generators.
It is onto, and its composite with $N/T\to W$ fixes the simple
reflections. The two maps are therefore inverse.

Put $B=UT$. The group $T$ normalizes $U$ and meets it trivially.
All fine chambers in one coarse chamber have the same group $U$
by the thin case of Lemma~\ref{split:panel}, including equality of lifts.
Thus $B$ fixes the coarse chamber pointwise, and $B\cap N=T$ since
$W$ acts freely on chambers. The groups $B,N$ generate $E$ by
Lemma~\ref{split:gallery} and the representatives of the reflections. The
action on the thick factor preserves types, since each generator in
a side group fixes a chamber pointwise, and types propagate across
panels. These generators also fix the common round factor pointwise.

For $w\in W$ write $n_w$ for a representative. For a simple reflection
$s$ take its representative in the corresponding $L$ and choose a fine
chamber in the base coarse chamber incident to its wall at a fine panel
$F$. Denote its positive group by $V_s$. We have $U=V_sA(F)$,
and $n_s$ normalizes $A(F)$. Since $n_s$ also normalizes $T$,
we may move both $A(F)$ and $T$ past $n_s$ and absorb them
in the last $B$. Thus
\[
        Bn_wBn_sB=Bn_w V_s A(F)T n_sB=Bn_wV_s n_s B.
\]
If $w$ carries the positive side of $s$ to a positive side, then
$n_w V_s n_w^{-1}\subseteq U$ by Lemma~\ref{split:gallery},
so this is $Bn_{ws}B$. Otherwise, for $1\ne u\in V_s$, we have $un_s\in V_{-s}B$.
Indeed it sends the positive side to a side different from the negative
one. Some element of $V_{-s}$ gives that same image, and the stabilizer
of the positive side in $L$ is $V_s T(H)$ by Lemma~\ref{split:panel}.
Now $w$ carries the negative side to a positive side, proving
\[
 Bn_wBn_sB\subset Bn_{ws}B\cup Bn_wB.
\]
The negative group moves the base chamber, so $n_s$ does not normalize
$B$. This proves the BN axioms and the Bruhat covering. If an element
of $Bn_w B$ stabilizes the base chamber, then $w$ does too. Thus $B$
is the full chamber stabilizer. The pointwise stabilizer of $S$ is $T$,
since a member of $U$ fixing $S$ fixes the antipode of an interior
point of $C$ and is trivial. Also $N$ is the full setwise stabilizer
of $S$. Indeed a stabilizer element fixes the round factor and
acts on the thick apartment by a type-preserving automorphism,
hence by an element of $W$. After multiplication by a representative
in $N$ it fixes $S$ pointwise. The action on the thick part is strongly
transitive, meaning transitive on pairs consisting of an apartment
and a chamber in it. For transitivity on coarse chambers, proceed as follows.
Given a chamber, take a Levi sphere containing one of its
fine chambers and $C$ by \cite[Corollary~3.2]{Kra}. Crossing
thin panels stays in this sphere, so it contains both coarse
chambers. Use $U$ to carry it to
$S$, then use $W$ to carry the given chamber to the base one.
The same regularity of $U$ on Levi spheres through $C$ gives
transitivity on the apartments through the base chamber.

Each $Bn_wB/B$ is one $U$-orbit because $N$ normalizes $T$.
If $w\ne1$, the base chamber and its $w$-translate are separated
by a singular wall. The group of the side containing the base
chamber lies in $U$ and acts regularly on the other sides.
It therefore moves the translated chamber. Thus the orbit
has size divisible by $p$, giving $[E:B]\equiv1\pmod p$.
It follows that $U$ is Sylow. Finally $\ker(E\to D)$ is a $p$-group
fixing $S$ pointwise. It lies in $T$ and is trivial.
\end{proof}

\subsection{Parabolic radicals}
For $v\in S$ let $E_v$ be its stabilizer and $O_p(E_v)$ its
$p$-core, the largest normal $p$-subgroup of $E_v$. Then
\[
                       A_v=O_p(E_v).
\]
The left side is a normal $p$-subgroup. Take two fine chambers at $v$
with generic directions $v+\epsilon c$ and $v-\epsilon c$, reversing
exactly the signs of the roots vanishing on $v$ among those not
identically zero on the span of $S$. Their groups fix $v$ and are Sylow in $E$, hence in $E_v$,
by Proposition~\ref{split:BN}. Identifying $E$ with $D$, we may
compute their intersection before reduction as in
\S\ref{common:faces}. The roots positive on both perturbed
directions are exactly those positive on $v$, so the intersection
is $A_v$. Since $O_p(E_v)$ lies in both Sylow subgroups, we have
the reverse inclusion.

If $v$ has a nonzero component in the thick factor, $E_v$ is the parabolic
of the corresponding coarse face. Indeed use a chamber containing $v$
and the Bruhat covering. Its stabilizer fixes $v$, and $n_w$ fixes $v$
precisely for $w$ in the Weyl subgroup of the face. Lemma~\ref{split:gallery}
also shows that $A_v=1$ exactly for $v$ in the round factor. Every
apartment can be carried to $S$ by strong transitivity (or by regularity
on apartments through a fine chamber), so these statements apply everywhere.

\subsection{Simultaneous splitting}
Take now the final cut and the notation of \S\ref{res:split}. Write $I$ for
the stabilizer of $\lambda$ in the full point fixer and
$\Delta=I/(\Lambda G_{x,0+})$, with $\Lambda$ the central lattice of
\S\ref{tests}. Use the extension
\[
     1\longrightarrow\C^\times\longrightarrow
     \widehat\Delta\longrightarrow\Delta\longrightarrow1
\]
of implementing operators modulo the graph of $\lambda$ extended
trivially across $\Lambda$. The groups $A_v$ here agree with those
in Proposition~\ref{res:opp}, since the point fixer and the connected
parahoric have the same intersection with $U(v)$ and $G_{x,0+}$ acts by
inner automorphisms. In particular $D$ is normal in $\Delta$, even if
$\Delta$ is larger than its parahoric part.

\begin{thm}\label{split:extend}
Assume condition~1 of Theorem~\ref{split:main}.
The canonical sections of Proposition~\ref{res:opp} extend uniquely to
a simultaneous section over $D$. Its image is normal in
$\widehat\Delta$, and the extension is inflated from $\Delta/D$.
\end{thm}
\begin{proof}
If $X_+$ is empty then $D=1$ and the assertions are immediate.
Otherwise take the inverse image of $D$ in the finite extension
of $\Delta$ constructed at the end of \S\ref{res:split}. Its kernel
over $D$ is a central $p$-group, and it contains all the canonical
lifts $\widehat A_v$. By Proposition~\ref{res:opp} these sections
are constant on open fine faces, agree on incident faces and are
equivariant under conjugation. Thus Proposition~\ref{split:BN}
applies to $E=\langle\widehat A_v:v\in X_+\rangle$. The map
$E\to D$ is an isomorphism, whose inverse gives the required
section. Uniqueness follows by generation. Equivariance under
all of $\widehat\Delta$ gives normality. Quotient by the split copy of $D$ and take
the fiber product with $\Delta$ over $\Delta/D$ to recover the extension.
\end{proof}

\section{Existence of a cuspidal representation}\label{complete:existence}
For supercuspidal completion the round factor must be absent.
For the construction in \S\ref{common} we need a statement
also when that factor is present.

\begin{prop}\label{split:cuspidal}
Suppose $\lambda$ satisfies opposition. For
$D=\langle A_v:v\in X_+\rangle$ there is an irreducible complex
representation $\delta$ such that
\[
               \delta^{A_v}=0\qquad (v\in X_+,\ A_v\ne1).
\]
\end{prop}

When $X_+$ is empty or has no thick factor, $D=1$ by
definition or by Lemma~\ref{split:gallery}, and its trivial
representation suffices.
Otherwise we work on the thick factor. By
Proposition~\ref{split:BN} and the calculation of $O_p(E_v)$,
the condition is ordinary cuspidality for the resulting BN-pair,
meaning vanishing of invariants under the $p$-cores of proper
parabolics. Indeed, the singular walls contain the round factor,
so Lemma~\ref{split:gallery} identifies $A_v$ with the group for
its normalized thick component whenever that component is nonzero.
We prove the proposition in the following three steps.

\subsection{Rank one}
Suppose first that the thick building has rank one. Write
$E=D$ and use the notation of Proposition~\ref{split:BN}.
Put $u=|U|>1$. The group order is $u(u+1)|T|$ since $U$ acts
regularly on the other chambers. Every noncuspidal irreducible occurs
in $\Ind_B^E\sigma$ for some $\sigma\in\Irr T$ inflated to $B$, by
reciprocity on its $U$-fixed space. For the nonidentity Weyl representative
$n$ one has $B\cap nBn^{-1}=T$ (the two chambers determine the apartment).
The two double cosets give
\[
 \dim\operatorname{Hom}_E(\Ind_B^E\sigma,\Ind_B^E\tau)
    =\mathbf1_{\sigma\simeq\tau}+\mathbf1_{\sigma\simeq{}^n\tau}.
\]
For a two-element orbit on $\Irr T$, both inductions give the same
irreducible of degree $(u+1)\dim\sigma$. For a fixed class the induction
has two inequivalent irreducibles, each of multiplicity one and degree
at least $\dim\sigma$ by reciprocity. Their degrees sum to
$(u+1)\dim\sigma$, so their squares sum to at most $(u^2+1)(\dim\sigma)^2$.
For an orbit of size two the same bound per class holds since
$(u+1)^2\le2(u^2+1)$. The total noncuspidal sum of squares is at most
$(u^2+1)|T|<|E|$. Hence a cuspidal exists.

\subsection{Passage to faithful irreducible factors}
The thick building is a join of irreducible factors. The action is
type preserving. For $v$ a regular point of one factor, $A_v$ fixes
every other factor pointwise. Indeed for a point $w$ of another factor
choose an apartment containing both and an ambient apartment containing it.
All roots strictly positive on $v$ remain strictly positive on
$v+\epsilon w$ for small $\epsilon>0$. Thus
$\bar U_v\subseteq\bar U_{v+\epsilon w}$, so $A_v$ fixes the
direction of this sum. Since the action preserves the factors and the join
coordinates, it fixes $w$. By Lemma~\ref{split:gallery} the group $A_v$
is generated by the positive side groups in the chosen factor, and
every side group is of this form or contained in such a group.
Consequently the effective image is the direct product of the groups
generated on the individual factors.

Write $\bar D$ for the effective image of $D$. The kernel $Z$ of
$D\to\bar D$ is central. For each
$g\in Z$ and $a\in A_v$, the elements $gag^{-1}$ and $a$ both belong
to $A_v$ and induce the same permutation of the opposites of $v$.
Regularity gives equality, and the $A_v$ generate. Also $p\nmid|Z|$
by Proposition~\ref{split:BN}. Consequently, for any point $w$ of
the thick building,
\[
                 O_p(\bar D_w)=\operatorname{im}(A_w\to\bar D).
\]
Indeed $O_p(D_w)=A_w$ by \S\ref{common:sphere}. Its image is a
normal $p$-subgroup of $\bar D_w$. Conversely the preimage in
$D_w$ of $O_p(\bar D_w)$ is the product of $Z$ with any of its
Sylow $p$-subgroups. Since $Z$ is central this Sylow subgroup is
unique, hence normal in $D_w$ and contained in $A_w$.

Write $\bar D=\prod_i D_i$ according to the factors. If $w$ lies
in the $i$th factor, its stabilizer is
$(D_i)_w\times\prod_{j\ne i}D_j$. Thus $O_p((D_i)_w)$ is precisely
the image of $A_w$ on that factor. For $w$ in the relative interior
of a face, $(D_i)_w$ is the stabilizer of the face by preservation
of types.

Each effective factor acts strongly transitively. Indeed a
chamber and apartment in one factor can be completed to a chamber
and apartment of the join by fixing such pairs in the other factors.
Strong transitivity on the join gives the required transporter
on the chosen factor. Thus the chamber and apartment stabilizers
give the usual spherical BN-pair on the factor.

Take a regular point $v$ in a chamber of this factor and use
the image of $A_v$. The opposites of $v$ lie in precisely the
opposite chambers of that factor, one per chamber. The image
of $A_v$ acts regularly on them by Proposition~\ref{split:reg}
and is normal in the chamber stabilizer, which fixes $v$.
Hence the chamber stabilizer is the product of this normal
$p$-group and the ordered opposite-pair stabilizer. The latter
fixes the apartment pointwise and has order prime to $p$.
Indeed it acts on the join by the identity on the other
factors, and all its lifts then fix the corresponding Levi
sphere pointwise. Apply Proposition~\ref{split:BN}.

\subsection{Higher rank and classification inputs}
On a faithful irreducible factor of rank at least two let $B$
be the chamber stabilizer, $H$ the pointwise stabilizer of an
apartment through that chamber, and $U$ the image of the group
$A_v$ just used. We have $B=UH$ with $U$ normal in $B$ and
nilpotent, since it is a finite $p$-group. Here $H=B\cap N$ for the setwise apartment stabilizer $N$,
since a type-preserving apartment automorphism fixing a chamber
fixes the apartment pointwise. The corollary of
\cite[\S2]{DHTV} for this spherical BN-pair therefore gives
the Moufang property and identifies $U$ with the standard
positive unipotent group. Its conjugates generate the effective
group, which is thus the little projective group.

We use the classification of finite irreducible spherical buildings of
rank at least three \cite{Tits} and of finite Moufang polygons in rank
two \cite{FoSe,TW}. The consequence used here is that the building
with its little projective group is the one for a finite group of Lie
type. The exceptional rank-two case that would require a nonordinary
Frobenius endomorphism is the Ree octagon. It cannot occur. The span
of $S$ is rational for ambient cocharacters, being the span of a fine
face. A representative preserving $S$ acts rationally on this span.
Indeed take an ambient apartment containing $S$ and transport its image
back by an apartment identification fixing the common directions
pointwise, using the parahoric transporter of \S\ref{filtration}. The induced
linear part in apartment coordinates is rational. Two adjacent simple
reflections for an octagon would have product with trace
$2\cos(\pi/4)=\sqrt 2$ on their plane and the identity on its complement.
This is impossible.

Thus the factor is the building of a connected adjoint group
$\mathsf H$ over a finite field $k'$ with the usual Frobenius,
allowing a graph twist. We spell out the identification of the
groups acting on this building. The action of $\mathsf H(k')$
is faithful. Indeed, an element of its kernel fixes two opposite
chambers, so belongs to the common maximal torus of the two
corresponding Borels. It centralizes the unipotent group of the
first chamber by regularity on the opposite chambers. In the
unipotent radical of the first Borel take the subgroup generated
over $\overline{k'}$ by the root groups of height at least two.
This subgroup is
connected and defined over $k'$, so Lang's theorem gives
surjectivity on rational points onto the quotient. The quotient
is a vector group with the simple root lines as weight spaces,
permuted semilinearly by Frobenius.
Its rational points span it over $\overline{k'}$, so all simple
roots take value one on our torus element. Adjointness gives
the assertion.

Apply the same corollary of \cite[\S2]{DHTV} to the ordinary
BN-pair of $\mathsf H(k')$. Its chamber unipotent groups are
therefore precisely the intrinsic ones identified above.
In particular the defining prime is $p$ by their order, and
the effective factor group is the subgroup of $\mathsf H(k')$
generated by these unipotent groups. The unipotent radical
of each parabolic on rational points is the intersection of
the unipotent groups of two chambers opposite in the residue
of the corresponding face. Indeed their positive roots agree
off the Levi and are opposite in the Levi. The radical is therefore
contained in the little projective group and is normal in its
face stabilizer. Conversely, the $p$-core of the face stabilizer
lies in both chamber unipotent groups, since each is a Sylow
$p$-subgroup even in $\mathsf H(k')$ by the ordinary Bruhat
decomposition. Thus the radical is exactly the $p$-core identified
above.

Take a cuspidal irreducible complex representation of
$\mathsf H(k')$ by \cite[Theorem 7.2]{AM} or
\cite[Proposition 2.1]{Kr}. Every irreducible constituent of
its restriction to the little projective group is cuspidal
by the identification of radicals.

For a rank-one factor use the preceding degree argument. Tensor the
resulting representations and inflate to $D$. For each direction $v$ with $A_v\ne1$
choose a thick factor in which its component is nonzero. By the side description
of Lemma~\ref{split:gallery}, $A_v$ contains the radical for the normalized
component, acting only on that factor. Thus the tensor product has
no $A_v$-invariants. This proves Proposition~\ref{split:cuspidal}.

\begin{proof}[Proof of Theorem~\ref{split:main}]
Necessity of condition 1 is Theorem~\ref{op:recognition}. Under that condition,
a direction with a unique admitted opposite has $A_v=1$ by
Proposition~\ref{split:reg}. The test of Theorem~\ref{res:canonical} then excludes
every completion.

Conversely, assume both conditions. All the $A_v$ for $v\in X_+$
are then nontrivial. Take $\delta$ from
Proposition~\ref{split:cuspidal}, including the trivial representation
of $D=1$ for the empty complex. In the finite extension
used in Theorem~\ref{split:extend} the inverse image of $D$ is the direct
product of the split copy of $D$ and the scalar kernel. Give the latter
its prescribed inverse scalar character. Induce to the full finite
extension and take any irreducible constituent. Its restriction to $D$
has only conjugate cuspidal constituents, by normality and equivariance.
Extend the action to $\widehat\Delta$ by letting all scalars $z$
act by $z^{-1}$. This is well defined since the finite extension
surjects onto $\Delta$ and the two actions agree on its scalar
kernel. The module satisfies every test in
Theorem~\ref{res:canonical} and yields the required supercuspidal.
\end{proof}

\begin{proof}[Proof of Theorem~\ref{intro:completion}]
First normalize the central action as in \S\ref{tests}. Theorem~\ref{split:main}
decides existence. Under opposition, Corollary~\ref{zero} says that
all choices work exactly when $X_+$ is empty. In particular when
$X_+\ne\varnothing$ and there is a completion, there is also an
unsuccessful choice. Theorem~\ref{one} identifies the resulting
representation. An equivalence between two such inductions identifies
their canonical spaces at $x$ by Theorem~\ref{orbit}, so identifies
the two representations of the fixer. Undoing normalization does not
change any positive restriction or radical test.
\end{proof}

\section{Locating the point and enumerating completions}\label{balance}
The subdivision gives a finite list of candidates. We now keep a single
pro-unipotent constituent fixed and study where it can be terminal. The directions
tangent to the original facet give equations for the point, before one checks the
other directions.

Let $\ffac$ be a relatively open facet of the original building, $E$ its direction
space. Work in an apartment containing it. Fix an irreducible $\lambda_1$ of the
common group $G_{x,0+}$ for $x\in\ffac$. For $0\ne v\in E$ put
\begin{equation}\label{w}
 w_x(v)=\max\bigl(\{0\}\cup\{t>0:\lambda_1^{U_v\cap G_{x,t}}=0\}\bigr).
\end{equation}
This measures existence of a fixed vector, which is weaker than triviality of the
action. We have $v\in\Cdir_t$ exactly when $t>w_x(v)$.

Every apartment through $x$ contains $\ffac$, and the apartment identifications fix
its directions. Thus $v$ has a unique opposite germ of the same length. Also
$w_x(v)=0$ means $\lambda_1^{U_v\cap G_{x,0+}}\ne0$, a condition constant on the
facet for parallel directions. For $y=x+h v\in\ffac$ with $h>0$ and $b=w_x(v)>0$ one
has
\begin{equation}\label{strict}
 w_y(v)>w_x(v),\qquad w_y(-v)\le w_x(-v).
\end{equation}
Indeed $U_v\cap G_{x,b}\subset U_v\cap G_{y,b+}$ by strict increase of every root in
$U_v$, using the filtration description of \S\ref{filtration}. This gives failure of
invariants even just above $b$ at $y$. For the other sign use nesting. By opposition
in Theorem~\ref{op:recognition} the equations
\begin{equation}\label{bal}
                  w_x(v)=w_x(-v)\qquad(0\ne v\in E)
\end{equation}
are necessary for terminality. Their degeneracy when both sides vanish is important.

\begin{cor}
At most one point of $\ffac$ admits a completion of $\lambda_1$.
At this point $w_x(v)=w_x(-v)>0$ for every $0\ne v\in E$.
\end{cor}
\begin{proof}
If both thresholds vanish, the unit direction of $v$ is in $X_+$
with exactly one opposite, contrary to Theorem~\ref{intro:completion}.
For a second point $y$ take $v=y-x$. Inequalities \eqref{strict}
contradict the equality of the two thresholds at $y$.
\end{proof}

\subsection{Enumeration at bounded depth}\label{res:enumerate}
To implement Corollary~\ref{construct}, normalize as in
\S\ref{tests} and fix $R\ge0$. Take one vertex $x$ in each
$G$-orbit of vertices of \eqref{op:walls}. At $x$ use the distinct
positive filtration groups from $G_{x,0+}$ to $G_{x,R+}$ modulo
the last group.
\begin{enumerate}[label=\textup{(\roman*)}]
\item Run \eqref{revD}--\eqref{revtheta} and take one representative of each
$G_{[x]}$-orbit of paths. Use \eqref{char} to test opposition
at the fine vertices as explained after Corollary~\ref{op:building}.
\item For each surviving scalar pair compute $K=\norm{G_{[x]}}(J_+,\phi)$, $\Delta$
and the multiplier \eqref{res:cocycle}. Keep precisely the simple modules for the
inverse multiplier satisfying \eqref{forbid}.
\item For each such module return $\cind_K^G \rho$, with $(\rho,L)$ constructed
above. Its refined inducing pair is $(K,\rho)$, and its canonical
inducing pair at $x$ is $(G_{[x]},\Ind_K^{G_{[x]}}\rho)$.
\end{enumerate}
Every output is supercuspidal by Proposition~\ref{exclude}. Its depth is at most
$R$, since $G_{x,R+}$ acts trivially on its canonical space. Conversely, every
normalized supercuspidal of depth at most $R$ gives a vertex by
Theorem~\ref{op:finitepoints} and a single orbit of paths there by
Theorem~\ref{he:path}. By \eqref{ambient} the scalar character recovers
$L$ and hence its $K$-action. Thus the list is exhaustive
without repetitions. Allowing unramified twists gives all
supercuspidals of depth at most $R$.

\section{Recovering a cuspidal depth-zero factor}\label{cmp1:po:residual}

Return to the tame datum of \eqref{cmp1:po:products}. When
a supercuspidal $\pi$ contains $(D_+,\theta)$,
Theorem~\ref{cmp1:po:recognition} recovers the refined inducing
pair on $\pi[\theta]$ with $(J,J_+,\phi)=(D,D_+,\theta)$.
It remains to extract a cuspidal depth-zero input on $G^0_{[x]}$.

\begin{thm}\label{cmp1:po:iff}
Fix the positive data of Theorem~\ref{cmp1:po:recognition},
using the invariant covector convention of \S\ref{cmp1:po:main}.
Let $\pi$ be irreducible supercuspidal.
\begin{enumerate}[label=\textup{(\roman*)}]
\item Suppose $q>3$. Then $\pi$ contains $(D_+,\theta)$ if and
only if it is the twist by $\chi_d$ of an output of
\cite[Theorem~4.6.9]{FS} for the strict steps and some choice
of depth-zero input and Clifford data.
\item Suppose $p$ is odd and the characters also satisfy \GEt.
Then $\pi$ contains $(D_+,\theta)$ if and only if it is obtained
by the original Yu construction for these data and some choice
of depth-zero input. This includes $q=3$.
\end{enumerate}
\end{thm}

\smallskip
\noindent\phantomsection\label{cmp1:po:twist}\emph{The final twist.}
In \textup{(i)} the twist is applied after the construction.
For an initial equality of groups in \cite[\S4.1, condition~(iv)]{FS},
Definition~4.1.1(b) there still asks for an invariant covector
realizing the leading character. This need not exist.
For example, take $F=\Q_p$, $p\ge5$, and $G=\PGL_p(F)$.
Choose a character of $F^\times$ of order $p$ trivial on $p$,
$\mu_{p-1}$ and $1+p^2\Z_p$, and nontrivial on $1+p\Z_p$.
Indeed $1+p$ generates $(1+p\Z_p)/(1+p^2\Z_p)$ of order $p$.
Its composite with the determinant descends to $G$, since
$G=\GL_p(F)/F^\times$ and changing the lift multiplies the
determinant by a $p$th power.

At any point $y$ use a basis defining an apartment through $y$.
The class of $\diag(1+p,1,\ldots,1)$ belongs to $G_{y,1}$
and has nontrivial character value. In $G_{y,1+}$ the two
unipotent factors for the upper and lower triangular groups
have determinant-one lifts. The torus factor has a diagonal
lift congruent to $1$ modulo $p^2$, by dividing all entries by
the last one. Thus the character has depth one. But
$\Lie\PGL_p$ over $F$ is semisimple in characteristic zero and
has no nonzero invariant linear functional.

\smallskip
\noindent\phantomsection\label{cmp1:po:weil}\emph{The local comparison.}
We identify the residual radicals and their canonical lifts.
This calculation is also used in \S\ref{he:yu}. We take
$\chi_d=1$ and work entirely with the positive data, without
assuming the existence of $\pi$. By Proposition~\ref{cmp1:po:local} these
data give a path $\gamma$ with scalar pair $(D_+,\theta)$ and
Heisenberg representation $\eta$ of $D$. Its initial class satisfies
opposition, since its cones are tangent cones of buildings.
Write $K$ for the stabilizer of the path in $G_{[x]}$.
The groups $D,D_+$ and the
character $\theta$ are preserved by $G^0_{[x]}$, by the filtration
products and the domains of the mixed characters. Thus $B\subset K$,
since the scalar pair determines the path by isotypic induction.
Let $\mathsf M$ denote the connected reductive quotient at $x$ of
the parahoric of $G^0$. We have
\[
 B/D=G^0_{[x]}/G^0_{x,0+},\qquad
 G^0_{x,0}D/D=G^0_{x,0}/G^0_{x,0+}=\mathsf M(k).
\]
Indeed $D\subset G_{x,0+}$ and the tame positive filtration intersection
gives $G^0(F)\cap G_{x,0+}=G^0_{x,0+}$.

\smallskip
\noindent\emph{The radical in the initial group.}
Choose a proper $k$-parabolic $\mathsf Q$ of $\mathsf M$ with
unipotent radical $\mathsf U$. It corresponds to the stabilizer of
a nonzero direction $v$ in the building of $G^0$ at $x$, modulo
the split central directions of $G$. Indeed $x$ is a vertex in
the reduced building of $G^0$ and ellipticity removes just these
central directions. Use an apartment of $G^0$ and extend the
ray to the ambient building. Denote its forward radical in $G$
by $U$. Then $G^0_{x,0}\cap U$ maps onto $\mathsf U(k)$.
These are the usual link and reduction descriptions at a vertex.
In terms of affine roots, the roots of the quotient are given by
the affine roots vanishing at the vertex and the positive ones
for the ray give the root groups of the radical.
The corresponding parahoric root groups in $U$ lift them.
Equivalently use the description of the action on opposites in
the proof of Proposition~\ref{res:opp}, applied to $G^0$.

Use the notation of \S\ref{res:split}, extending $\eta$
trivially across $\Lambda$.
The subgroup $\mathsf M(k)=G^0_{x,0}D/D$ embeds into $\Delta=K/\Lambda D$,
since $\Lambda$ meets the compact group $G^0_{x,0}D$ trivially.
The admitted directions at $0+$ are precisely the directions in
$\cB_0$, by Proposition~\ref{cmp1:po:local} at sufficiently small $u$.
Opposites within this cone are precisely opposites in $\cB_0$,
since two germs there lie in one of its apartments, in which opposition
means that their vectors sum to zero. The group $A_v$ of
Proposition~\ref{res:opp} acts simply transitively on these
opposites. It contains the image of $G^0_{x,0}\cap U$, since $G^0_{x,0}$
is in $K$. But $\mathsf U(k)$ already acts transitively on the
opposites of this particular direction in the link of $G^0$. We conclude that
\begin{equation}\label{cmp1:po:rad}
                  A_v=\mathsf U(k)\subset\Delta .
\end{equation}

\smallskip
\noindent\emph{Comparing the splittings.}
Write $\widehat\Delta$ for the central extension by $\C^\times$
of \S\ref{res:split}. In its realization using $(D,\eta)$ a lift
of the class of $g\in K$ is given by an operator on the space
of $\eta$ implementing conjugation by $g$, with the graph of
$\Lambda D$ divided out. On $G^0_{x,0}D$ take the restriction
of $\kappa^-$ in \textup{(i)}, or of the positive factor
$\kappa$ with the Weil action of \cite[\S2.5]{FC} in \textup{(ii)}.
Either representation restricts to $\eta$ on $D$. Indeed $D_+$
acts by $\theta$ and the product of the mixed Heisenberg degrees
is $[D:D_+]^{1/2}$ by \eqref{cmp1:po:orth}. Thus it defines a
splitting $j$ over $\mathsf M(k)$. We claim that $j$ agrees
on $\mathsf U(k)$ with the canonical splitting over $A_v$.

Suppose first $q>3$. The restriction of $j$ to $\mathsf U(k)$
and the canonical splitting of Proposition~\ref{res:opp}
over $A_v$ differ by a character. This character is invariant
under $\mathsf Q(k)$. Indeed lift an element of $\mathsf Q(k)$
to $G^0_{x,0}$. It fixes the germ $v$, and conjugation by its image
under $j$ preserves the canonical splitting by equivariance.
It preserves the other splitting since $j$ is a homomorphism.
Now \cite[Lemma 4.6.7]{FS} gives
\[
              [\mathsf Q(k),\mathsf U(k)]=\mathsf U(k),
\]
since the connected reductive group over the finite field
is quasi-split. Thus the two splittings agree.
In \textup{(ii)} it remains to consider $q=3$, when
the finite commutator equality need not hold.

Use the same adapted ray. The space $B_U=\eta^{D\cap U}$
is nonzero. Indeed $\theta$ is trivial on $D_+\cap U$ by
the adapted-ray calculation at every step, starting with the
trivial character. For $h\in D\setminus D_+$ the nondegenerate pairing gives a
conjugate of $\eta(h)$ by $\eta(D)$ equal to a nontrivial scalar
multiple of $\eta(h)$. Thus $\tr\eta(h)=0$, and averaging gives
\[
         \dim B_U=\frac{\dim\eta}{[D\cap U:D_+\cap U]}>0.
\]
By Theorem~\ref{res:canonical} the
canonical lifts act trivially on $B_U$. We check this also
for the operators of $\kappa$ on $G^0_{x,0}\cap U$.

Apply the finite Weil calculation in the proof of
\cite[Theorem~3.1, pp.~9--11, in particular (5)]{FC}.
Choose a cocharacter $\nu_0$ in the split torus of the
apartment of $G^0$ with the same root signs as our ray.
Use the signs of all the ambient roots restricted to that
split torus, so the resulting cocharacter gives the same
radicals at every step. Take a compatible maximal
torus $T$ of $G^0$ and a tame Galois splitting field $E$ as in
\cite[Remark~2.2]{FC}. In the $i$th summand
\[
    W_i=\gr_{s_i}\bigl(\Lie G^{i+1}/\Lie G^i\bigr)
\]
of \eqref{cmp1:po:orth} write $W_i^+,W_i^0,W_i^-$ for the
spaces of positive, zero and negative weights of $\nu_0$.
The first and last pair perfectly and $W_i^0$ identifies with
$(W_i^+)^\perp/W_i^+$. Put
\[
      J^{i+1}=(G^i,G^{i+1})_{x,(r_i,s_i)},\qquad
      U_i=J^{i+1}\cap U\subseteq D\cap U .
\]
We verify that $U_i$ maps onto $W_i^+\times\{0\}$ under the
special isomorphism. First factor the whole mixed group into
negative, zero and positive factors for $\nu_0$. Over the tame
Galois splitting field this follows by ordering the root groups.
Indeed the mixed group contains $G^{i+1}(E)_{x,r_i}$, and
modulo this subgroup the root factors commute since $2s_i=r_i$.
The subgroup itself factors by the same signs. Uniqueness in
the open cell and the fact that $\nu_0$ is defined over $F$
give the factorization on rational points. The mixed group
maps onto $W_i$ by \eqref{cmp1:po:orth} and its proof. Its
three factors have images in the corresponding weight spaces,
so the positive factor maps onto $W_i^+$.

To check the central coordinate, work over the splitting field
as in \cite[Lemma~10.3 and Proposition~11.4, pp.~603--604]{Yu}.
A positive-weight root element $u$ outside $G^i$ at depth $s_i$
maps to $(\bar u,0)$, where $\bar u$ is its class in the mixed
quotient. A positive-weight root element in $G^i$ at depth
$r_i$ has trivial image, since the invariant covector vanishes
on root spaces. Positive weights pair trivially with one
another, so the central coordinate stays zero on products.
Restriction of the special isomorphism to rational points
gives the assertion for $U_i$.

On every other tensor factor $U_i$ acts trivially
\cite[\S2.5]{FC}. Indeed for $j<i$ we have
$U_i\subseteq G_{x,s_j+}\cap U$. The $j$th factor acts there
by the extension of $\chi_j$ obtained by projection to
$\Lie G^j$ modulo depth $r_j+$ as in \S\ref{yu:germ}.
The projection respects positive weights, so its image on
$U_i$ is represented by elements of $G^j(F)\cap U$, on which
$\chi_j$ is trivial by contraction as in Lemma~\ref{yu:adapt}.
For $j>i$ we have $U_i\subseteq G^j_{x,0+}\cap U$.
This group acts trivially on $W_j$ by the filtration
commutator bound, and $\chi_j$ kills it by contraction.
Thus $B_U$ lies in the tensor product
of the $W_i^+\times\{0\}$-fixed spaces. On each such space the
Weil action of the stabilizer of $W_i^+$ is the tensor
product of the action through the Weil representation on the
quotient $W_i^0$ and a quadratic character through
$\GL(W_i^+)$ by \cite[(5)]{FC}. For $u\in G^0_{x,0}\cap U$, the operator $u-1$ strictly
raises weights, by the positive root description of the radical.
Thus $u$ acts trivially on $W_i^0$ modulo $W_i^+$ and unipotently
on $W_i^+$. Its order on the latter space is a power of $3$,
so the quadratic character is trivial on it.
The additional characters of $G^i(F)$ are trivial on
$G^0_{x,0}\cap U$ by contraction. Consequently $\kappa$ acts
trivially there on $B_U$. This fixes the scalar in the lift
uniquely and proves the comparison also for $q=3$.

\begin{proof}[Proof of Theorem~\ref{cmp1:po:iff}]
Twisting $\pi$ by $\chi_d^{-1}$ replaces $\theta$ in the
occurrence test by $\theta\chi_d^{-1}|_{D_+}$. We may therefore
take $\chi_d=1$ and use the preceding comparison.
The forward construction gives the required occurrence by
Theorem~\ref{cmp1:po:recognition} in \textup{(i)} and by
Theorem~\ref{he:tame} in \textup{(ii)}. Conversely assume
$\pi$ contains $(D_+,\theta)$. Normalize $\pi$ by an unramified
twist on $\Lambda$ as in \S\ref{tests}. It is now that we use
supercuspidality. By Theorem~\ref{cmp1:po:recognition},
$L=\pi[\theta]$ affords the refined inducing representation
$\rho_\gamma$ of $K$.

In \textup{(i)} choose $\kappa$ as in \cite[\S4.2]{FS}, an
irreducible $B$-representation over $\kappa^-$. In \textup{(ii)}
take the positive factor $\kappa$ used above. Put
\[
         M=\Hom_D(\kappa,L),\qquad
         b\cdot f=\rho_\gamma(b) f\kappa(b)^{-1}\quad(b\in B).
\]
This is a nonzero finite-dimensional ordinary representation of
$B/D$, since both restrictions to $D$ are nonzero multiples of
$\eta$. Its restriction to $\mathsf M(k)$ is a direct sum of copies
of $\Hom_D(\eta,L)$ with the action through $j$. In
\textup{(ii)} this is the definition of $j$. In \textup{(i)}
use $G^0_{x,0}D\subseteq B^-$ and the fact that $\kappa|_{B^-}$
is a sum of copies of $\kappa^-$ by \cite[Lemma 4.5.9]{FS}. In particular the use of $\Hom_D$
does not require $\kappa|_D$ to have multiplicity one.

By Theorem~\ref{res:canonical}, $\Hom_D(\eta,L)$ has no invariants
under the canonical lifts of $A_v$, since $\pi$ is supercuspidal.
By \eqref{cmp1:po:rad} and the comparison of splittings we have
$M^{\mathsf U(k)}=0$. This holds for every proper parabolic of
$\mathsf M$. Take any irreducible subrepresentation $\rho^0$
of $M$ and regard it as a representation of $G^0_{[x]}$.
It is trivial on $G^0_{x,0+}$ and its restriction to $G^0_{x,0}$ is
cuspidal, in the sense that every irreducible summand in the
finite quotient is cuspidal. Hence it satisfies the required
depth-zero condition. In fact the radical calculation above,
applied to every direction at the vertex in $G^0$, gives
$(\rho^0)^{G^0_{[x]}\cap U^0}=0$ for every proper parabolic
radical $U^0$ of $G^0$. The full fixer and the parahoric have
the same intersection with $U^0$. Since the trivial positive
class satisfies opposition, Theorem~\ref{one} in $G^0$ gives
irreducible supercuspidal compact induction after central
normalization, and hence before it as well.
The same equality $B/D=G^0_{[x]}/G^0_{x,0+}$
gives its inflation to $B$ in either construction.
Evaluation gives a nonzero $B$-map
\[
                  \rho^0\otimes\kappa\longrightarrow L .
\]
By compact reciprocity there is a nonzero map to $\pi$ from
$\cind_B^{G(F)}(\rho^0\otimes\kappa)$. In \textup{(i)} the decomposition and irreducibility assertions
of \cite[Theorem 4.6.9(a),(b)]{FS} give the desired conclusion.
In \textup{(ii)} the source is irreducible by the verification in
\S\ref{he:yu} preceding Theorem~\ref{he:tame}, so the map is an
isomorphism. Undoing an unramified twist amounts
to twisting $\rho^0$ by the inverse character restricted to
$G^0_{[x]}$, since it is trivial on $D$. Restore the final
character of the datum if one was removed.
\end{proof}

\section{The common construction in the compact fixer}\label{common}

We now return to the question on page~\pageref{intro:common}.
Suppose a positive class satisfies opposition. A direction with
a unique admitted opposite prevents supercuspidal completion
because the corresponding group $A_b$ is trivial. We shall
impose cuspidality for every \emph{nontrivial} $A_b$ and retain
the directions with $A_b=1$. They determine the compact group
on which we work. The resulting rule always has a solution.
The supercuspidal case is characterized by the vanishing of the
space of retained directions.

We return to the notation of the introduction
and of \cite[\S\S1.1--1.3]{YYtypes}. The table below compares
it with the notation for the full fixer used earlier in this
chapter. Take a point $x$ of the
enlarged building $\cB^{\mathrm e}(G)$, write $\bar x$ for its
reduced image, and put
\[
 F_x=G_{[\bar x]},\qquad K_x=\Stab_G(x)=F_x\cap\ker\nu,\qquad
 N=N_x=G_{x,0+}.
\]
Thus $K_x$ is the unique maximal compact subgroup of $F_x$ by
\S\ref{tests}. It is the same for every lift of $\bar x$.
Fix $\tau\in\Irr N$ satisfying opposition, and choose a path
$\gamma=(\gamma_i)$ over $\tau$ as in Theorem~\ref{back}.
Use all the distinct groups down to $G_{x,r+}$, where
$r=a(\bar x,\tau)$ is the local depth of \S\ref{op:local}.
A deeper endpoint only appends trivial classes. Write $T$ for
a model of $\tau$ and $T_\gamma$ for its simultaneous path space.
The space $V$ below is a space of directions.

\begin{center}\small
\renewcommand{\arraystretch}{1.13}
\begin{tabularx}{\linewidth}{@{}Xll@{}}
\toprule
Object & \S\S\ref{extension}--\ref{cmp1:po:residual} & This section\\ \midrule
Positive class and path & $\lambda_1,(\lambda_i)$ & $\tau,(\gamma_i)$\\
Full stabilizers of the class and path & $I,K$ & $I_f,K_f$\\
Positive path stabilizer and scalar subgroup & $J,J_+$ & $H,H_+$\\
Heisenberg space in the positive class & space of $\eta$ & $T_\gamma$\\
Normalized full residual group & $\Delta$ & $\Delta_f=I_f/(\Lambda N)$\\
\bottomrule
\end{tabularx}
\end{center}
Here $I_f=\Stab_{F_x}(\tau)$ and $K_f=\Stab_{F_x}(\gamma)$.
We keep $\phi$ for the scalar character and $\eta$ for the
Heisenberg representation on $T_\gamma$.

\subsection{The directions with a unique opposite}

Write $X=X_+$ for the residual link of $\tau$ in the reduced
building. For a unit germ $b$ write $U_b$ for the radical of a
ray representing $b$. We use \eqref{germfact} whenever the ray
is changed. Define
\begin{equation}\label{common:plane}
 \begin{split}
 V&=\{0\}\cup\{a b:a>0,\ b\in X,\ 
                     b\text{ has exactly one opposite in }X\},\\
 S&=\Fix_{K_x}(V),\qquad
 I=\Stab_S(\tau),\qquad J=\Stab_S(\gamma).
 \end{split}
\end{equation}
The fixer is pointwise on germs. In particular $N$ lies in $S$,
so $S$ is compact open and $J\cap N=H$. This definition does not
require that $K_x$ preserve the individual class $\tau$.

\begin{lem}[The round directions and the radical groups]\label{common:round}
The set $V$ is a linear subspace of a tangent apartment,
rational for the cocharacter structure modulo the split center.
If $V\ne0$, take a unit vector $v\in V$ at which every relative
root nonzero on $V$ is nonzero. In an apartment realizing $V$,
let $\bM$ be the Levi subgroup defined by the roots vanishing
on $v$. Then
\[
                    V=\avec_M/\avec_G .
\]
For $V=0$ take $\bM=\bG$. For every $b\in X$ we have
\begin{equation}\label{common:radicals}
 I_f\cap U_b=I\cap U_b,\qquad
 A_b=\im(I\cap U_b\longrightarrow I/N),\qquad
 A_b=1\ \Longleftrightarrow\ b\in V .
\end{equation}
Here $I/N$ is viewed as a subgroup of $\Delta_f$.
\end{lem}

\begin{proof}
The injection $I/N\to\Delta_f$ follows from $I\subseteq\ker\nu$
and injectivity of $\nu$ on $\Lambda$.
For $X=\varnothing$ all assertions are immediate with $V=0$
and $M=G$. Otherwise $X$ is completely reducible by
Proposition~\ref{split:reg}. By the description in
\S\S\ref{common:faces}--\ref{common:sphere} the directions
with $A_b=1$ are exactly the common round factor of $X$.
They are exactly those with a unique admitted opposite by
Proposition~\ref{res:opp}. Thus $V$ is the cone on this
factor, with the convention $V=0$ if the factor is absent.

Place a Levi sphere of $X$ in an ambient tangent apartment
as in \S\ref{common:faces}. The common round factor is cut
out by the singular walls, hence gives a vector subspace.
Any change of realizing apartment is linear on the common germs.

Suppose $V\ne0$. Both admission and $A_b$ are constant on the interior of a fine
face, since the signs there determine the radical in a fixed
apartment. Hence the fine face containing $v$ lies in $V$.
Its span is the common kernel of the roots vanishing on $v$,
and this kernel contains $V$ by the choice of $v$. This proves
equality and rationality. One may choose a rational vector in
the open cone over that face and lift a positive multiple to a cocharacter of the
maximal split torus defining the apartment. Its centralizer is
$\bM$, and the common kernel in the reduced apartment is
$\avec_M/\avec_G$.

For arbitrary $V$ and $b\in X$, every element of
$I_f\cap U_b$ belongs to $K_x$, since $\nu$ kills $U_b$.
Its action on the link is the action of its image in $A_b$.
The group generated by these radicals fixes the round factor
pointwise by the proof of Proposition~\ref{split:BN}. Hence the
element belongs to $S$, proving \eqref{common:radicals}.
\end{proof}

\subsection{The fixed space tests}

We seek $\sigma\in\Irr S$ containing $\tau$ on $N$. Put
$V^1=\{b\in V:\|b\|=1\}$, which is empty if $V=0$. Our condition is
\begin{equation}\label{common:rule}
       \boxed{\quad\{b:\sigma^{S\cap U_b}\ne0\}=V^1 .\quad}
\end{equation}
The left side uses all unit germs at $\bar x$. Since $N\subseteq S$,
it is independent of every choice of ray.

The paths above $\tau$ form one $N$-orbit. Thus
\[
           I=NJ,\qquad \Delta=I/N\simeq J/H .
\]
Let $\widehat\Delta$ consist of pairs $(i,B)$ with $i\in I$
and $B$ an invertible operator on $T$ implementing $i$,
modulo the graph $\{(n,\tau(n)):n\in N\}$. This central
extension by $\C^\times$ is the inverse image of $\Delta$
in the extension $\widehat\Delta_f$ of $\Delta_f$ in
\S\ref{res:split}. Indeed,
each coset over $\Delta$ has a representative in $I$, and
the two graph relations agree there. In particular
\eqref{common:radicals} puts the canonical lifts
$\widehat A_b$ of Proposition~\ref{res:opp} inside
$\widehat\Delta$. They use the operators acting identically
on $T^{N\cap U_b}$ for representatives in $I\cap U_b$.

For an irreducible $\widehat\Delta$-module $\mathcal W$ on
which $z\in\C^\times$ acts by $z^{-1}$ the condition is
\begin{equation}\label{common:finite}
       \boxed{\quad \mathcal W^{\widehat A_b}=0\quad
                    (b\in X,\ A_b\ne1) .\quad}
\end{equation}
This is a finite problem. Such modules are the irreducible
modules of a twisted group algebra of the finite group $\Delta$,
as in \S\ref{extension}. The radical groups and their sections
are constant on each of finitely many fine faces.

\begin{thm}[The common construction]\label{common:construction}
For a fixed $x,\tau,\gamma$ as above the following assertions hold.
\begin{enumerate}[label=\textup{(\roman*)}]
\item The modules $\mathcal W$ satisfying \eqref{common:finite}
correspond bijectively up to isomorphism to the $\sigma\in\Irr S$
above $\tau$ satisfying \eqref{common:rule}. Both sets are nonempty.
The correspondence is
\[
  \sigma=\Ind_I^S(T\otimes\mathcal W),\qquad
  i\longmapsto B\otimes\mathcal W([i,B])
                      \quad\text{on the inducing space}.
\]
\item In the identity fiber one has
\begin{equation}\label{common:output}
    L=\sigma[\gamma]=\sigma[\phi]=T_\gamma\otimes\mathcal W,
    \qquad
    J=\Stab_S(L)=\norm{S}(H_+,\phi)=I_S(\phi).
\end{equation}
Here $\sigma[\gamma]=\bigcap_i\sigma[\gamma_i]$. The action
$\lambda$ of $J$ on $L$ is irreducible and inclusion induces
$\Ind_J^S\lambda\simeq\sigma$. It can be constructed directly by
\[
        \lambda(j)=B|_{T_\gamma}\otimes\mathcal W([j,B])
                         \qquad(j\in J).
\]
\item Equivalently take $\lambda\in\Irr J$ containing $\eta$
on $H$. For each unit germ $b$ consider \emph{all} radicals
$U$ of rays representing $b$. Require
\begin{equation}\label{common:direct}
 \{b:\lambda^{J\cap U}\ne0\text{ for some such }U\}=V^1 .
\end{equation}
This gives the same representations $\lambda$. It suffices to
test vanishing for every such $U$ outside $V$. For fixed
$x,\tau,\gamma$ the correspondences between the three sets of
isomorphism classes have no repetitions.
\end{enumerate}
\end{thm}

\begin{proof}
\emph{The two parameter spaces.}
Initially omit the fixed space conditions. If $\sigma$ is
irreducible over $\tau$, its $N$-isotypes are a single
$S$-orbit and $I$ stabilizes the $\tau$-isotype. It acts
irreducibly on that isotype by the direct sum of its translates.
Conversely an irreducible $I$-module isotypic for $\tau$ induces
irreducibly to $S$, since its distinct fibers lie in distinct
$N$-isotypes. These operations are inverse.

On $\mathcal W=\Hom_N(T,\sigma)$ let $[i,B]$ act by
$f\mapsto\sigma(i)fB^{-1}$. The graph acts trivially and the
scalars act by the inverse character. Evaluation identifies the
$\tau$-isotype with the tensor product in \textup{(i)}. Conversely
the scalars in the two factors cancel, giving an $I$-action.
The $I$-submodules correspond to the $\widehat\Delta$-submodules
of $\mathcal W$ by taking the same multiplicity space. This proves
the bijection before testing.

\smallskip
\noindent\emph{Comparison of the tests.}
For $b\in X$ the invariants of the identity fiber under
$I\cap U_b$ are
\[
        T^{N\cap U_b}\otimes\mathcal W^{\widehat A_b}.
\]
Indeed first take $N\cap U_b$-invariants, then use the normalized
operators on the first factor. For $b\notin X$ the first
invariants are zero. By Mackey decomposition,
$\sigma^{S\cap U_b}\ne0$ if and only if the identity fiber has
nonzero invariants for the intersection of $I$ with some
$S$-conjugate of $U_b$. Every $b\in V^1$ already succeeds in
the identity fiber since $A_b=1$. The group $S$ fixes $V$
pointwise, so no direction outside $V$ can be transported
into it. The formula just proved and \eqref{common:radicals}
therefore give the equivalence of \eqref{common:rule} and
\eqref{common:finite}.

\smallskip
\noindent\emph{Existence.}
Put $D=\langle A_b:b\in X\rangle\subseteq\Delta$.
By Theorem~\ref{split:extend} it has a simultaneous lift
$\widehat D$ normal in $\widehat\Delta$. Indeed all the generating
sections for the full fixer already lie in
$\widehat\Delta\subseteq\widehat\Delta_f$ by \eqref{common:radicals}, so we may restrict
the result for the full fixer. Proposition~\ref{split:cuspidal}
gives an irreducible representation of $D$ with no
$A_b$-invariants for every $A_b\ne1$, whether or not a round
factor is present.

Regard the chosen representation as a module of $\widehat D$
and let the central scalars act by $z^{-1}$. This gives a
representation of $\C^\times\times\widehat D$ inside
$\widehat\Delta$. Induce it to $\widehat\Delta$ and take an
irreducible constituent. The index is finite, and complete
reducibility follows by averaging projections modulo the
central scalars. On $\widehat D$ only conjugates of the chosen
module occur. Conjugation permutes the canonical lifts of the
nontrivial radical groups by Proposition~\ref{res:opp}. Thus
every constituent satisfies \eqref{common:finite}.

\smallskip
\noindent\emph{The path space.}
Apply the finite group argument of \S\S\ref{he:chains}--\ref{reverse}
to $N/G_{x,r+}$. In particular the product of path projectors
equals $e_\phi$ by \eqref{he:projector}. This applies to
$\sigma$ since $G_{x,r+}$ kills every $S$-conjugate of $\tau$.
The first projector puts the image in the identity fiber.
The remaining projectors there act on $T$ alone. This proves
the space formula in \eqref{common:output}. The distinct
translates of $L$ are distinct simultaneous isotypic summands,
and they span by irreducibility. Hence $J$ is the stabilizer
of $L$ and the usual direct sum argument gives irreducibility
and induction in \textup{(ii)}. For $j\in J$ any implementing
operator preserves $T_\gamma$, giving the displayed action.

The path determines the scalar pair and conversely by
Theorem~\ref{back}. This proves the normalizer equality.
For the intertwining equality work in the group algebra of
$N/G_{x,r+}$. For $s\in S$, the product
$e_\phi\,{}^se_\phi$ is zero for $s\notin J$ since the path
projectors are orthogonal. If $s$ intertwined $\phi$, the
coefficient of the identity in this product would be positive.
Indeed the characters agree on $H_+\cap{}^s H_+$ and the sum
there is a positive multiple of its order in the finite quotient.
This proves the last equality. The argument concerns
intertwining \emph{in $S$}.

The extension defined by the action of $J$ on $\eta$ is
identified with $\widehat\Delta$ by restricting implementing
operators to $T_\gamma$. Each class has a representative over
$J$ since $I=NJ$. Two such representatives differ by the graph
on $H$ and the restriction gives the identity on the scalar
kernel and the isomorphism $J/H\simeq I/N$ on the quotients.
Since $J$ preserves the class of $\eta$, every irreducible
$J$-module containing $\eta$ is isotypic on $H$. The same
multiplicity space argument now gives all these modules
without repetition, before the test.

\smallskip
\noindent\emph{Testing the path directly.}
Let $Y_\lambda$ denote the set on the left of \eqref{common:direct}.
By Mackey decomposition applied to $\Ind_J^S\lambda$ and
independence of the representing ray for $\sigma$,
\[
       \{b:\sigma^{S\cap U_b}\ne0\}
                   =\bigcup_{s\in S}sY_\lambda .
\]
Indeed a nonzero summand on the left gives invariants under
$J\cap s^{-1}U_bs$ for some $s\in S$. In the other direction
one uses the identity coset for a witnessing radical and
then transports by $S$. Since $S$ fixes $V$ pointwise and
the left side already contains $V^1$ before testing, we have
$V^1\subseteq Y_\lambda$. Equality on the left with $V^1$
is now equivalent to \eqref{common:direct}.
\end{proof}

The quantifier in \eqref{common:direct} is useful. While $N$
is contained in $S$, the subgroup $J$ can be much smaller.
For a fixed germ take one ray and all its $N$-translates.
Their radicals exhaust those of all representing rays by
\S\ref{purity}. Representatives for $H\backslash N$ suffice to
test existence because $H\subseteq J$. A single arbitrary
extension may fail to detect the fixed vectors, as in
\cite[Example~3.6.3]{YYtypes}. For unit directions of one fine face
use representatives in a single apartment, where the radical
is constant. Thus the direct test is finite too. The actions
of all the groups in these tests can be computed modulo
$G_{x,r+}$ on the compact subgroups containing it.

\subsection{Comparison with the full inducing pairs}

The construction is equivariant under $G$. For fixed $x,\tau$,
changing the path amounts to conjugation by $N$ and the
multiplicity module is unchanged under the graph identification.
Changing $\tau$ within its $S$-orbit transports the same data
by $S$. We have classified representations over a fixed positive
class. The relation with inertial equivalence for $V=0$ is
as follows.

\begin{cor}[Compact forms of supercuspidal completion]\label{common:sc}
Suppose $V=0$. Then $S=K_x$ and $J=K_f\cap K_x$.
The representations $\sigma$ and $\lambda$ passing the tests
are precisely the compact constituents, over the given class
and path, of the canonical and refined inducing pairs of
supercuspidal completions, respectively. Both pairs
$(K_x,\sigma)$ and $(J,\lambda)$ are types for the same
supercuspidal inertial class.

If $Z(G)$ is compact, $\cind_J^G\lambda$ is the corresponding
irreducible supercuspidal representation. In general extend
$\sigma$ trivially across $\Lambda$ and take any irreducible
constituent $\omega$ of
\[
           \Ind_{\Lambda K_x}^{F_x}\sigma .
\]
Then $\cind_{F_x}^G\omega$ is a supercuspidal completion.
One can equivalently induce the full path summand
$\omega[\gamma]$ from $K_f$. The unramified twists of any one
output exhaust the inertial class.
\end{cor}

\begin{proof}
Here \eqref{common:rule} says that $\sigma^{K_x\cap U}=0$ for
every proper parabolic radical $U$, since each is represented by
a direction at $\bar x$ as in the proof of Corollary~\ref{zero}.
We have $\Lambda\cap K_x=1$ and $[F_x:\Lambda K_x]<\infty$ by
\S\ref{tests}. The indicated induction is semisimple, factoring
through the compact group $F_x/\Lambda$. Each constituent
contains $\sigma$ on $K_x$ by reciprocity, and all its
$K_x$-constituents are $F_x$-conjugates of $\sigma$. Since
$F_x\cap U=K_x\cap U$, each constituent passes the full radical
test. It contains $\tau$ on $N$, so Theorem~\ref{one} gives
the stated completion. By \eqref{typ} all the outputs from this
$\sigma$ are unramified twists of one another.

Inside $\omega$ a copy of $\sigma$ cuts out a copy of
$\lambda$ in $\omega[\gamma]$. The latter affords the refined
inducing representation of $K_f$ by Theorem~\ref{he:path}.
The type assertion follows from \eqref{typ} and
Corollary~\ref{pair:compact}. Conversely, for a supercuspidal
completion every compact constituent of its canonical inducing
representation containing $\tau$ satisfies \eqref{common:rule}
by the radical test. The path projector preserves those compact
summands and vanishes on the others. Applying it to a direct
sum decomposition on $K_x$ thus gives precisely the
constituents on $J$ of the full path summand, with their
multiplicities. This proves both converse statements.

Finally, when $Z(G)$ is compact, $\Lambda=1$, $F_x=K_x$ and
$K_f=J$. The two inductions then coincide by induction in stages.
\end{proof}

For a fixed $\bar x$ and $\tau$ with $V=0$, two successful
choices $\sigma_1,\sigma_2$ yield the same inertial class
exactly when they are conjugate under $I_f$. Indeed, an
unramified twist is trivial on $K_x$ and preserves the canonical
space. Thus the two choices are conjugate by some $g\in F_x$,
by Clifford theory on that space. The $N$-classes in $\sigma_2$
form a $K_x$-orbit containing both $\tau$ and $\,{}^g\tau$,
so multiplying $g$ on the left by an element of $K_x$ makes it
belong to $I_f$. The converse follows by conjugating the inducing
data. For a fixed path we may further multiply by an element
of $N$ to arrange $g\in K_f$. The same criterion for $\lambda$
then follows by projection and induction. For compact center
there is only one choice up to isomorphism for fixed
$\bar x,\tau,\gamma$ and a fixed supercuspidal representation.

\needspace{28\baselineskip}
\subsection{Examples and the passage to types}

For the midpoint character of Example~\ref{op:strictrefinement}
we have $X=\varnothing$, so $V=0$. There are no radical
conditions on the residual module. For $\tau=1$ at a vertex of the tree of
$\GL_2(F)$ we still have $V=0$, but now $X=\mathbf P^1(k)$
and each direction has $q$ opposites. The test is ordinary
cuspidality in $\GL_2(k)$.

Move the trivial class into the interior of an edge. Now $X$
consists of two opposite germs. The Iwahori subgroup $K_x$
fixes both, so $V$ is a line and $J=S=K_x$. Every character
of the diagonal torus $K_x/N$ passes \eqref{common:finite}.
There is no supercuspidal completion at this point.
The pairs obtained here are types for principal series
components \cite[Theorem~A]{YYtypes}.

In general $V$ determines a Levi subgroup up to conjugacy by
$N$ \cite[Proposition~1.5.1]{YYtypes}. For
$V\ne0$ take a regular $v\in V^1$ as in Lemma~\ref{common:round}.
By \eqref{common:direct} choose a representing radical $U$
with $L_0=L^{J\cap U}\ne0$. Directness of the path decomposition
gives $\Stab_S(L_0)\subseteq J$. Its action on $L_0$ gives a
simultaneous cover for the matched Levi data
\cite[Theorem~A(iii)]{YYtypes}. For $V=0$ take
$U=1$ and $L_0=L$.

Let $\mu$ be the matched Levi path. In the notation of
Theorem~\ref{he:generalheis} the inclusion of the Levi subgroup
induces a symplectic embedding $\sympV_\mu\hookrightarrow\sympV_\gamma$.
By \cite[Proposition~3.3.1 and Corollary~6.4.1]{YYtypes},
\[
 [J:\Stab_J(L_0)]=\frac{\dim L}{\dim L_0}
     =\left(\frac{|\sympV_\gamma|}{|\sympV_\mu|}\right)^{1/2}.
\]
Thus the whole space $L$ gives this cover exactly when the
embedding is surjective. This holds at every chamber point
in \cite[Theorem~B]{YYtypes}.

For tame data Proposition~\ref{cmp1:po:local} computes both spaces
even for nonelliptic data. After the depth-zero test the orthogonal
complement is the sum of the nonzero weight spaces for the split
center of the Levi subgroup in the successive half-depth quotients
\cite[Theorem~C]{YYtypes}.
A root already present in the smaller group contributes nothing
at that step. For two walls in $\GL_3$ with $[J:\Stab_J(L_0)]$
equal to $1$ and $q$, see \cite[Example~6.5.6]{YYtypes}.

\bookmarksetup{startatroot}

\par\bigskip
\noindent\begin{minipage}{\linewidth}
\small\raggedright
\textsc{Jiu-Kang Yu}\par
Hetao Institute of Mathematics and Interdisciplinary Sciences,
Shenzhen, P.~R.~China.\par
\emph{E-mail:} \href{mailto:jiukangyu@himis-sz.cn}{\texttt{jiukangyu@himis-sz.cn}}\par
\medskip
\textsc{Jun Yu}\par
School of Mathematical Sciences and Beijing International Center for
Mathematical Research, Peking University, No.~5 Yiheyuan Road,
Beijing 100871, China.\par
\emph{E-mail:} \href{mailto:junyu@bicmr.pku.edu.cn}{\texttt{junyu@bicmr.pku.edu.cn}}
\end{minipage}
\end{document}